\documentclass[11pt,a4paper]{amsart}
\usepackage[T1]{fontenc}
\usepackage[utf8]{inputenc}
\usepackage{lmodern}
\usepackage{amsmath,amssymb,amsthm,mathtools}
\usepackage{booktabs}
\usepackage[margin=2.6cm]{geometry}
\usepackage[hidelinks]{hyperref}
\usepackage{enumitem}
\setlist{itemsep=1pt,topsep=3pt}

\newtheorem{theorem}{Theorem}[section]
\newtheorem{proposition}[theorem]{Proposition}
\newtheorem{lemma}[theorem]{Lemma}
\newtheorem{corollary}[theorem]{Corollary}
\newtheorem*{thmA}{Theorem A}
\newtheorem*{thmB}{Theorem B}
\newtheorem*{thmC}{Theorem C}
\newtheorem*{thmD}{Theorem D}
\newtheorem*{thmE}{Theorem E}
\newtheorem*{thmF}{Theorem F}
\newtheorem*{thmG}{Theorem G}
\newtheorem*{thmH}{Theorem H}
\newtheorem*{thmI}{Theorem I}
\newtheorem*{thmJ}{Theorem J}\newtheorem*{thmK}{Theorem K}\newtheorem*{thmL}{Theorem L}\newtheorem*{thmM}{Theorem M}\newtheorem*{thmN}{Theorem N}\newtheorem*{thmO}{Theorem O}\newtheorem*{thmP}{Theorem P}\newtheorem*{thmQ}{Theorem Q}\newtheorem*{thmR}{Theorem R}\newtheorem*{thmS}{Theorem S}\newtheorem*{thmT}{Theorem T}
\theoremstyle{definition}
\newtheorem{definition}[theorem]{Definition}
\newtheorem{example}[theorem]{Example}

\theoremstyle{remark}
\newtheorem{remark}[theorem]{Remark}

\newcommand{\Q}{\mathbb{Q}}\newcommand{\Z}{\mathbb{Z}}\newcommand{\C}{\mathbb{C}}\newcommand{\R}{\mathbb{R}}
\newcommand{\F}{\mathbb{F}}\newcommand{\PP}{\mathbb{P}}\newcommand{\T}{\mathbb{T}}
\newcommand{\cG}{\mathcal{G}}\newcommand{\cS}{\mathcal{S}}\newcommand{\cM}{\mathcal{M}}\newcommand{\cL}{\mathcal{L}}
\newcommand{\cO}{\mathcal{O}}\newcommand{\cD}{\mathcal{D}}
\newcommand{\fp}{\mathfrak{p}}\newcommand{\fk}{\mathfrak{k}}\newcommand{\fh}{\mathfrak{h}}\newcommand{\fg}{\mathfrak{g}}
\newcommand{\fm}{\mathfrak{m}}\newcommand{\fa}{\mathfrak{a}}\newcommand{\fq}{\mathfrak{q}}\newcommand{\fu}{\mathfrak{u}}\newcommand{\fn}{\mathfrak{n}}
\newcommand{\bs}{\mathfrak{b}_\sigma}
\newcommand{\SL}{\mathrm{SL}}\newcommand{\GL}{\mathrm{GL}}\newcommand{\PGL}{\mathrm{PGL}}\newcommand{\SO}{\mathrm{SO}}
\newcommand{\Cl}{\mathrm{Cl}}
\DeclareMathOperator{\Ind}{Ind}\DeclareMathOperator{\Sym}{Sym}\DeclareMathOperator{\tr}{tr}
\DeclareMathOperator{\Ad}{Ad}\DeclareMathOperator{\Hom}{Hom}\DeclareMathOperator{\End}{End}
\DeclareMathOperator{\Frob}{Frob}\DeclareMathOperator{\Gal}{Gal}
\DeclareMathOperator{\sgn}{sgn}\DeclareMathOperator{\Ree}{Re}

\title[Fuchsian groups and modular forms of degree $n$]{Fuchsian groups and modular forms of degree $n$:\\ the zigzag flag domain of $\SL_n(\R)$ and its arithmetic}
\author{Soufiane Mezroui}
\email{smezroui@uae.ac.ma}
\address{ELITT-Lab, ESTTe T\'etouan, Universit\'e Abdelmalek Essa\^adi, Morocco}
\date{December 13, 2026}

\newcommand{\Hb}{\mathbb{H}}
\newcommand{\PSL}{\mathrm{PSL}}
\newcommand{\fl}{\mathfrak{l}}
\newcommand{\cP}{\mathcal{P}}
\newcommand{\cF}{\mathcal{F}}
\newcommand{\Hit}{\mathrm{Hit}}
\DeclareMathOperator{\dist}{dist}
\DeclareMathOperator{\sort}{sort}
\DeclareMathOperator{\Stab}{Stab}

\begin{document}

\begin{abstract}
The zigzag flag domain $D_n=\SL_n(\R)/H$, $H$ the fundamental Cartan subgroup, is an open orbit of $\SL_n(\R)$ in a flag variety; $D_2$ is the upper half-plane. We develop the two theories that start the classical theory of modular forms.

\emph{Fuchsian groups of degree $n$} are discrete subgroups of $\SL_n(\R)$ acting properly on $D_n$. Properness is governed by the pairing defect, giving a criterion, obstructions, a classification of elements, lattices of reductive subgroups (e.g.\ $\SL_3(\Z)\subset\SL_{2k}(\R)$), holomorphic discs carrying modular and Shimura curves, Dirichlet domains giving Gauss reduction, counting functions and Poincar\'e series.

\emph{Modular forms} of weight $A\in\Z^{n-1}$ are Dolbeault classes of degree $s_n$ on the quotients, equivalently minimal $K$-type vectors of cuspidal representations with fundamental-series archimedean component. We prove a selection rule, determine the parameters, prove completeness and concentration, construct a holomorphic model for $n=3$, and develop Fourier--Whittaker expansions, Hecke operators, Eisenstein series, $L$-functions, Kloosterman sums, Jacobi forms, and dimension formulas for $n=3,4$.

\emph{Arithmetic.} Ribet congruences of order $n-1$, Artin and CM forms, an Eichler--Shimura passage, CM values and toric periods. At symmetric lattices the value of a form is arithmetic: at $\Z^3$ a level-two newform whose quadratic twists give central $L$-values (Waldspurger); at the Hurwitz lattice $D_4$ a pair of level-two newforms with equal Atkin--Lehner signs (Eichler, Yoshida); at $E_8$ a level-one form of $\SO_8$, and every form of canonical weight vanishes there. At $\Z^3$ the Hecke operators of $\SL_3$ contain the quaternionic Hecke operators of level two, their neighbours governed by the splitting of $p$ in $\Q(i)$, $\Q(\sqrt{-3})$, $\Q(\sqrt{-2})$.
\end{abstract}

\maketitle
\tableofcontents

%======================================================================
\section{Introduction}\label{sec:intro}
For $n=2$ the theory of modular forms starts from two objects: the upper half-plane with the action of $\SL_2(\R)$, and the discrete subgroups acting properly on it, the Fuchsian groups. Forms are then sections of line bundles on the quotients. This paper builds the same pair of theories for $\SL_n(\R)$, $n\ge2$, in that order.

The domain is the \emph{zigzag flag domain} $D_n=\SL_n(\R)/H$, the open orbit of $\SL_n(\R)$ in a flag variety whose isotropy $H$ is the fundamental Cartan subgroup; $D_2$ is the upper half-plane. Section~\ref{part:fuchsian} develops the theory of \emph{Fuchsian groups of degree $n$}, the discrete subgroups of $\SL_n(\R)$ acting properly on $D_n$. Properness is governed by one function, the pairing defect. The quotients carry holomorphic discs, modular and Shimura curves, Dirichlet domains and Poincar\'e series. Sections~\ref{part:forms}--\ref{sec:symlattices} develop the theory of modular forms on $D_n$: first the foundations (Dolbeault classes, selection rule, minimal $K$-types, holomorphic model, cohomology of the quotients), then the classical apparatus (Fourier expansion, Hecke operators, Eisenstein series, $L$-functions, dimensions), then the arithmetic applications (congruences, Artin and CM forms, Eichler--Shimura, CM values), and finally the arithmetic of the forms at the symmetric lattices of $D_n$. For $n=2$ everything reduces to the classical theory.

The reduction theory obtained from $D_n$ (Gauss reduction in degree $n$) is developed in \cite{GR}.

\subsection{Position in the literature}
Three traditions are close to this paper. \emph{Maass forms} for $\SL_n(\Z)$ live on the symmetric space $\SL_n(\R)/\SO(n)$, which has no complex structure for $n\ge3$; their analytic theory (Whittaker functions, Hecke operators, Kloosterman sums, Vorono\"i and Kuznetsov formulas) is developed in Goldfeld's book \cite{Goldfeld}, and we use it in Section~\ref{sec:classical}. The \emph{cohomological approach} studies the Betti cohomology of $\SL_n(\Z)$ with its rational and Galois structures (e.g.\ \cite{AGG}); Section~\ref{sec:arith} relates our forms to it by an Eichler--Shimura map. \emph{Automorphic cohomology on flag domains} goes back to Griffiths--Schmid \cite{GriffithsSchmid}: on a non-classical flag domain the Dolbeault cohomology of a homogeneous bundle is concentrated in one positive degree, so there are no automorphic forms in the classical sense, and Wells--Wolf \cite{WellsWolf} constructed Poincar\'e series in that degree. Carayol \cite{Carayol98,Carayol05} gave this cohomology an arithmetic meaning for $\mathrm{SU}(2,1)$, through totally degenerate limits of discrete series, and Green--Griffiths--Kerr \cite{GGK12,GGK13} extended the theory to Mumford--Tate domains; Griffiths--Robles--Toledo \cite{GRT} proved that quotients of non-classical flag domains are not algebraic. The vanishing theorem of Schmid--Wolf \cite{SchmidWolf} and Wong's realisation \cite{Wong} are the representation-theoretic input.

The present theory differs from the last tradition in three ways. First, the group: for $n\ge3$, $\SL_n(\R)$ has no discrete series, so the representations realised here are fundamental series, attached to the fundamental (non-compact) Cartan subgroup, and the domain is the corresponding open orbit $D_n$, which is not a Mumford--Tate domain. Second, the discrete groups: besides arithmetic subgroups, which do not act properly on $D_n$ for $n\ge3$, we develop the Fuchsian groups of degree $n$, the discrete groups acting properly. Third, the arithmetic: Fourier--Whittaker expansions, Hecke theory, congruences, and the values of forms at the symmetric lattices of $D_n$, which are organised by the theta correspondences of quaternion and octonion algebras (Section~\ref{sec:symlattices}).

\subsection{Fuchsian groups of degree $n$}

\subsubsection{Two roles of $\SL_2(\Z)$}
In degree two, $\SL_2(\Z)$ is at the same time a lattice of $\SL_2(\R)$, whose arithmetic is that of binary quadratic forms, and one Fuchsian group among many, deformable in Teichm\"uller space. The companion paper \cite{GR} and the present paper generalise the first role: the action of $\SL_n(\Z)$ on the zigzag flag domain $D_n$, Gauss reduction in degree $n$, modular forms on $D_n$, CM points. They also meet the fact that this action is not proper: the points of ideals of a field with infinite unit group are not separated by any fundamental domain \cite{GR}. This paper develops the second role: the theory of discrete groups acting properly on $D_n$, in the order of the classical theory of Fuchsian groups (geometry of the domain, discreteness, elements, abelian subgroups, constructions, deformations, quotients, fundamental domains, counting).

Throughout, $n\ge2$, $G=\SL_n(\R)$, $r=\lfloor n/2\rfloor$, $N=n(n-1)/2$, and $D_n=G\cdot x_0=G/H$ is the zigzag flag domain of (Section~\ref{part:forms}), an open $G$-orbit in the flag variety of $\C^n$, of complex dimension $N$, with stabiliser the fundamental Cartan subgroup $H=T_c\times A$, $T_c\simeq(S^1)^r$, $A\simeq\R^{n-1-r}$. For $n=2$, $D_2=\Hb$ and $H=\SO(2)$.

\begin{definition}
A \emph{Fuchsian group of degree $n$} is a discrete subgroup $\Gamma\subset G$ (or of $\PSL_n(\R)$, which acts on $D_n$ since $-1$ acts trivially on flags) acting properly on $D_n$.
\end{definition}

For $n=2$ these are the Fuchsian groups. For $n\ge3$ the stabiliser is not compact, and properness becomes a real condition.

\subsubsection{The pairing defect}
For $g\in G$ let $\mu(g)$ be the logarithms of its singular values in decreasing order. A vector of $\R^n$ is \emph{pairable} if its entries, with multiplicity, can be grouped into $r$ pairs of equal entries (with one entry left alone when $n$ is odd); $\cP$ is the cone of pairable vectors of sum $0$. The \emph{pairing defect} is $\delta(g)=\dist_\infty(\mu(g),\cP)$; for $n=2$, $\delta(g)=\frac12d_{\Hb}(i,g\cdot i)$.

\begin{thmA}[Theorem~\ref{thm:criterion}, Proposition~\ref{prop:delta}]
A closed subgroup $L\subset G$ acts properly on $D_n$ if and only if $\{l\in L:\delta(l)\le R\}$ is compact for all $R$; a subgroup $\Gamma$ is Fuchsian of degree $n$ if and only if $\delta(\gamma)\to\infty$ on $\Gamma$. For $n$ even, $\delta=\frac12\max_{k\ \rm odd}\alpha_k\circ\mu$; for $n=2r+1$, $\delta=\frac12\min_{0\le j\le r}\max\{\alpha_1,\alpha_3,\dots,\alpha_{2j-1},\alpha_{2j+2},\dots,\alpha_{n-1}\}\circ\mu$.
\end{thmA}

\begin{thmB}[Theorems~\ref{thm:lattice}, \ref{thm:abelian}, \ref{thm:latticeL}, Corollary~\ref{cor:latticeexamples}]
\begin{enumerate}
\item For a reductive subgroup $L\subset G$ and a lattice $\Gamma$ of $L$: $\Gamma$ is Fuchsian of degree $n$ if and only if $L$ acts properly on $D_n$. In particular, for $n\ge3$, no lattice of $G$ is (e.g.\ $\SL_n(\Z)$), no Hilbert modular group is, and no product of Fuchsian groups is; but every lattice of $\SO(1,k)$, $k<n$, is (hyperbolic orbifold groups, Kleinian groups for $n\ge4$), and $\SL_3(\Z)\subset\SL_n(\Z)$ is Fuchsian of degree $n$ exactly when $n$ is even.
\item In a Fuchsian group of degree $n$, a commutative subgroup of semisimple elements is virtually $\Z^m$ with $m\le r$, and this is sharp; centralisers of regular semisimple elements are virtually abelian of rank $\le r$.
\end{enumerate}
\end{thmB}

\begin{thmC}[Proposition~\ref{prop:fixed}, Corollaries~\ref{cor:torsion}, \ref{cor:trichotomy2}, Theorem~\ref{thm:cyclic}]
An element fixes a point of $D_n$ iff it is semisimple with a conjugation-compatible pairing of its spectrum; every element of finite order does. In a Fuchsian group of degree $n$: an element fixes a point iff it has finite order; point stabilisers are finite abelian of rank $\le r$; every element of infinite order is $D$-loxodromic ($\delta(\gamma^m)\asymp|m|$) or $D$-parabolic ($\delta(\gamma^m)\asymp\log|m|$). A cyclic group $\langle g\rangle$ is proper iff the multiset of labels $(\log|\lambda|,\text{Jordan exponent})$ of $g$ is not pairable. For $n=2$ this is the classical trichotomy.
\end{thmC}

\begin{thmD}[Theorems~\ref{thm:reductive}, \ref{thm:quaternion}, Corollary~\ref{cor:sl2}]
A reductive $L$ acts properly iff no non-zero hyperbolic element of its Lie algebra has a pairable spectrum. The subgroups $\SL_2(\R)$ acting properly correspond to the $p(n)-p(\lfloor n/2\rfloor)$ partitions of $n$ that are not doubled. For a quaternion algebra $B$ over $\Q$ and a non-doubled partition $d$ into odd parts, $\mathcal O^1_B$ embeds in $\SL_n(\Z)$ as a Fuchsian group of degree $n$, cocompact in its $\SL_2$-type when $B$ is division.
\end{thmD}

\begin{thmE}[Section~\ref{sec:anosov}]
Groups dominated in an admissible degree are Fuchsian of degree $n$ (the parity condition is necessary). The Hitchin components, open neighbourhoods of all non-doubled Fuchsian loci, and open sets of Schottky groups in $G^k$ consist of Fuchsian groups of degree $n$; Zariski dense examples exist in $\SL_3(\Z)$ and $\SL_{2k+1}(\Z)$. Properness is not an open condition in general (it fails at $D$-parabolic elements).
\end{thmE}

\begin{thmF}[Sections~\ref{sec:invgeom}--\ref{sec:topology}, \ref{sec:quotients}, \ref{sec:sl3}, \ref{sec:dolbeault}]
$D_n$ carries $G$-invariant pseudo-K\"ahler metrics of signatures $(N-r+2p,N-r+2q)$, $p+q=r$, and no invariant definite metric for $n\ge3$; it is homotopy equivalent to the compact cycle $\SO(n)/T_c$. Through every point pass totally geodesic polydiscs $\Hb^r$ (triangles with angle sum $\le\pi$, $<\pi$ on hyperbolic factors, $=\pi$ on flats) and totally geodesic compact cycles of non-negative curvature (angle sum $\ge\pi$; round spheres for $n=3$); the Kobayashi pseudo-distance of $D_n$ vanishes, and bounded holomorphic functions on $D_n$ and its quotients are constant. For a torsion-free Fuchsian group of degree $n\ge3$: $\Gamma\backslash D_n$ is never compact (Benoist--Labourie), $\mathrm{cd}\,\Gamma\le N+r-1$, $\chi(\Gamma\backslash D_n)=|W(\SO(n))|\,\chi(\Gamma)$, $\Gamma\backslash D_n$ contains compact complex subvarieties of dimension $s_n$, its holomorphic functions are constant, and $H^*(\Gamma\backslash D_n;\Q)\simeq H^*(\Gamma;\Q)\otimes H^*(\SO(n)/T_c;\Q)$, the fibre classes being pseudo-K\"ahler classes. For $\Gamma\subset\SL_3(\Z)$ and $n$ even, the cohomology of the complex manifold $\Gamma\backslash D_n$ carries, Hecke-equivariantly, the cuspidal cohomology of $\SL_3$. Dolbeault cohomology: $H^m(\Gamma\backslash D_n,\cL_\lambda)\simeq H^{m-s_n}(\Gamma;\pi_\lambda)$ for the fundamental series $\pi_\lambda$, it vanishes above $\mathrm{cd}\,\Gamma+s_n$, the fibre classes give Dolbeault classes of type $(k,k)$, and for cocompact lattices of a proper reductive $L$ it contains, for each automorphic $\sigma$ of $L$, the twisted Dolbeault cohomology $H^q_\sigma(D_n,\cL_\lambda)$, which for $L=G$ is the space of forms of Section~\ref{part:forms}.
\end{thmF}

\begin{thmG}[Theorems~\ref{thm:dirichlet}, \ref{thm:poincare}, Propositions~\ref{prop:gauss}, \ref{prop:critical}]
Each $x\in D_n$ defines a flat $\cF_x$ of the symmetric space, and $\{x:d(p,\cF_x)\le d(\gamma p,\cF_x)\ \forall\gamma\}$ is a locally finite fundamental domain whose boundary has measure zero; in degree two it is the Dirichlet polygon, and Gauss's rule ``minimise $a+c$'' is the Dirichlet principle at $i$. Poincar\'e series $\sum_\gamma e^{-s\,d(\gamma p,\cF_x)}$ converge beyond the $\delta$-critical exponent, which equals $2h(\Gamma_0)/\delta_d$ for $\tau_d(\Gamma_0)$.\end{thmG}

\begin{thmH}[Theorem~\ref{thm:rsclasses}]
For $(n,m)\in\{(3,2),(4,3)\}$, the only pairs $(\SL_{m+1},\SL_m)$ in which the small group acts properly on $D_{m+1}$, and $\Gamma\subset\SL_m(\Z)$ torsion-free, the Dolbeault cohomology $H^{s_n}(\Gamma\backslash D_n,\cL_\lambda)$ at a regular fundamental series weight contains, for every cuspidal representation $\sigma$ of $\Gamma\backslash\SL_m(\R)$ and every character $c\mapsto c^z$ of the centraliser flow $C\simeq\R_{>0}$, a space of dimension $1$ or $2$ (exactly $2$ for Maass forms of weight $0$ and $1$ for holomorphic or antiholomorphic forms when $m=2$), Hecke-equivariantly, spanned by the classes of the normalised archimedean Rankin--Selberg functionals $\Lambda_s/L(s,\pi\times\sigma)$, $z=m(m+1)(s-\frac12)$. So every cusp form of $\SL_2(\Z)$ (holomorphic or Maass) and of $\SL_3(\Z)$ (cohomological or not) is realised in Dolbeault cohomology of a complex quotient of a zigzag domain.
\end{thmH}

\begin{thmI}[Theorems~\ref{thm:flow}, \ref{thm:toricfact}, Corollary~\ref{cor:regulator}]
In the same setting, the CM points of $D_n$ (Section~\ref{sec:cmpoints}) have trivial stabilisers in $\Gamma$, and the centraliser flow $C$ is the common $\Q$-split part of the tori $T_{F\times\Q}$. For $n=3$ its fixed set in $\Gamma\backslash D_3$ is (two copies of) the modular curve $\Gamma\backslash\Hb$, carrying the Heegner points. Its periodic orbits fill totally geodesic annuli attached to closed geodesics ($n=3$) or to ideal classes of complex cubic fields ($n=4$), with periods given by regulators: for $\SL_3(\Z)\backslash D_4$ the total core length of the periodic annuli of $\mathcal O_F$ is $2h_FR_F=\pi^{-1}\sqrt{|d_F|}\operatorname{Res}_{s=1}\zeta_F(s)$. The toric periods of the Rankin--Selberg Dolbeault classes factor through the classical toric periods of the cusp form, hence (for $n=3$) are controlled by Waldspurger's theorem.
\end{thmI}

\begin{thmJ}[Theorem~\ref{thm:poincareseries}]
For every torsion-free Fuchsian group $\Gamma$ of degree $n$, Poincar\'e series $\sum_\gamma\gamma^*\omega$ of compactly supported Dolbeault forms converge on $D_n$, unfold against automorphic classes, and give all compactly supported classes of degree $N-s_n$ on $\Gamma\backslash D_n$: this space is the space of $\Gamma$-coinvariants of the minimal globalisation. They detect every automorphic Dolbeault class of degree $s_n$.
\end{thmJ}

\begin{thmK}[Theorems~\ref{thm:discs}, \ref{thm:curves}, Proposition~\ref{prop:heegner}]
For every partition $d$ of $n$, a conjugate of $\tau_d(\SL_2(\R))$ has a holomorphic orbit $\Delta_d\simeq\Hb$ through the base point, a hyperbolic disc of trace curvature $-2/c_d$, $c_d=\sum_j\binom{d_j+1}3$. For non-doubled $d$ and every Fuchsian group $\Gamma_0\subset\SL_2(\R)$, the curve $\Gamma_0\backslash\Hb$ embeds as a closed complex curve and a section in $\tau_d(\Gamma_0)\backslash D'_n$, $D'_n\simeq D_n$ an open orbit: modular curves for $\Gamma_0\subset\SL_2(\Z)$, compact Shimura curves for quaternion groups. The bundle $L_\chi$ restricts to forms of weight $\langle m,w(d)\rangle$, so $\int_Xc_1(L_\chi)=\pm\langle m,w(d)\rangle(g-1)$. Poincar\'e series restrict to Poincar\'e series. The Heegner points of the principal disc are CM points of the \'etale algebras $\Q(z)^r(\times\Q)$.
\end{thmK}

\begin{thmL}[Theorems~\ref{thm:heckecurves}, \ref{thm:dirdisc}, Corollary~\ref{cor:gaussdisc}]
The Hecke operators of $\Gamma_0$ act on the Dolbeault cohomology of $\tau_d(\Gamma_0)\backslash D'_n$, compatibly with restriction to the modular curve and with Poincar\'e series. The Dirichlet domain of $\tau_d(\Gamma_0)$ in $D_n$ meets the holomorphic disc in the classical Dirichlet polygon. For $d=(n)$ this trace is Gauss's reduction of binary quadratic forms.
\end{thmL}

\subsubsection{Conventions}
Every statement is proved here, or is a published theorem quoted with a reference: Hitchin's and Labourie's theorems on the Hitchin component, the characterisation and openness of Anosov representations, Mostow's self-adjointness and decomposition theorems, the Benoist--Labourie theorem on compact models, and the constructions of thin surface groups by Long, Reid and Thistlethwaite. Questions that are not answered are collected in Section~\ref{sec:open}. The companion paper is \cite{GR} (Gauss reduction in degree $n$).

\subsection{Modular forms on $D_n$}

\subsubsection{The idea}
A classical modular form of weight $k$ is a function $F(\omega_1,\omega_2)$ of a pair of periods, invariant under $\SL_2(\Z)$ and homogeneous of degree $-k$; equivalently, a holomorphic section of a line bundle on $\mathbb H=\SL_2(\R)/\SO(2)$, viewed inside $\PP^1(\C)$ as $[g(e_1+ie_2)]$. For $g\in\SL_n(\R)$ put $v_j=e_j+ie_{j+1}$ and
\[
\Phi(g)=\big([gv_1],\dots,[gv_{n-1}]\big)\in\PP^{n-1}(\C)^{n-1}.
\]
For $n\ge3$, $\Phi$ identifies $\mathrm{PSL}_n(\R)$ with a free orbit, on which $\Gamma\subset\SL_n(\Z)$ acts on the left. The question is which notion of holomorphy on this orbit gives a good theory of modular forms in degree $n$.

The product structure does not: for $n\ge3$ it induces only a Cauchy--Riemann structure of codimension $(n-1)(n-3)$, which sees a single parameter of the representation (\S\ref{sec:orbit}). The right structure is obtained by grouping the lines $[gv_j]$ in the \emph{zigzag} order $\sigma=(1,3,5,\dots,\dots,6,4,2)$ into a flag. This gives an open flag domain $D_n=G/H$ whose isotropy is the fundamental Cartan subgroup (Theorem~\ref{thm:zigzag}), and forms of weight $A$ are defined by
\[
\cM^p_A(\Gamma)=H^p\big(\bs,H;\ C^{-\infty}(\Gamma\backslash G)\otimes\C_{-\lambda_A}\big),\qquad\lambda_A=-\textstyle\sum_kA_{\sigma(k)}\varepsilon_k ,
\]
with the cuspidal spectrum for $\cS^p_A$. Distributions are forced by Howe--Moore (Proposition~\ref{prop:howemoore}); for $n=2$ one recovers $M_A(\Gamma)$ and $S_A(\Gamma)$.

Section~\ref{part:forms} builds the foundations for all $n$, with complete proofs except for two cited theorems (Schmid's comparison, Vogan's vanishing in the weakly good range), which are not needed for $n=3$. Section~\ref{sec:classical} develops the classical apparatus (Fourier expansion, Hecke operators, Eisenstein series, $L$-functions, Kloosterman sums) and computes dimensions for $n=3,4$. Section~\ref{sec:arith} gives the arithmetic applications, and Section~\ref{sec:symlattices} the arithmetic at the symmetric lattices.

\subsubsection{Notation}
Put $r=\lfloor n/2\rfloor$, $D_k=A_{\sigma(k)}-A_{\sigma(n+1-k)}$ (with $A_{\sigma(n)}=0$), $m_k=1+D_k-(n+1-2k)$, $\cG=\{m_1\ge\dots\ge m_r\ge1\}$ and $\cG^\circ=\{m_1>\dots>m_r\ge2\}$; $\nu$ is the non-compact part of the parameter (Corollary~\ref{cor:param}) and $s_n=|\Delta^+(\mathfrak{so}(n))|$. Special weights: $A^{(K)}=2\rho$ ($A^{(K)}_{\sigma(k)}=2(n-k)$), $A^{\rm art}=\frac12A^{(K)}$, and $kA^{\rm art}$, the weight of $\Sym^{n-1}f$ for $f\in S_k$.

\subsubsection{Foundations}

\begin{thmM}[Section~\ref{part:forms}]
\begin{enumerate}
\item {\rm(Geometry.)} $D_n$ is an open flag domain with isotropy $H\simeq(S^1)^r\times\R^{n-1-r}$, containing the compact cycle $Y=\SO(n)/T_c$ of dimension $s_n$. The Pl\"ucker exhaustion $\psi$ satisfies $\psi^{-1}(0)=Y$ and $i\partial\bar\partial\psi=\mathrm{FS}+R$ with $R$ constant of signature $(N-s_n,s_n)$; hence $D_n$ is $(s_n+1)$-complete.
\item {\rm(Parameters.)} The infinitesimal character (selection rule) and the minimal $K$-type (Bott--Borel--Weil on $Y$) give independently the parameters $m_k=1+|D_k-(n+1-2k)|$ of a fundamental series $\Ind_{P_f}(D_{m_1}\otimes\cdots\otimes D_{m_r}\otimes e^\nu)$; for $n$ even the second series $\sigma_{II}$ lives on the other open orbit, and $m_r$ is the holomorphic weight on a disc fibration.
\item {\rm(Concentration.)} $H^0(D_n,\cL_\lambda)=0$ for all $n$; for $n=3$ the cohomology is concentrated in degree $1$ without citation; for all $n$, from Schmid and Vogan, $H^j=0$ for $j\ne s_n$ and $H^{s_n}$ is the fundamental series (or its limit), whose $K$-character is given by a formal Blattner identity.
\item {\rm(Global.)} The cusp forms of weight $A$, the minimal $K$-type vectors of cuspidal representations with archimedean component $\tilde\pi_\lambda$, form a space of dimension $m_{\rm cusp}(\tilde\pi_\lambda,\Gamma)$; they satisfy the Schmid system, the degree-$n$ Cauchy--Riemann equations; their identification with Dolbeault classes is the comparison (L), proved here at regular weights for the representations occurring in cuspidal spectra (Theorem~\ref{thm:L}, by Beilinson--Bernstein localisation and geometric fibres); at the canonical weight $2\rho$ one gets the tempered part of $H^\bullet(\Gamma,\C)$, and all cuspidal cohomological representations of $\GL_n(\mathbb A_\Q)$ occur.
\item {\rm(Holomorphic model, $n=3$.)} A form is a holomorphic function $\Psi(Z,b)$ of a complex conic $Z$ in the Akhiezer--Gindikin crown and a point $b$ on it, homogeneous in $b$, $\Gamma$-invariant, characterised by holomorphic Schmid equations; for $n=2$ this is the Weierstrass lattice function $F(\omega_1,\omega_2)$.
\item {\rm(Forced zeros.)} At a lattice with extra symmetry, a form takes values in the invariants of its minimal $K$-type (Theorem~\ref{thm:symzeros}). For $n=3$ the special points are the fourteen Bravais loci, and every form with minimal $K$-type $V(m)$, $m\in\{1,2,3,5,7,11\}$, vanishes at the three cubic lattices; for $m=4,6,8,10$ its value at $\Z^3$ is a multiple of the octahedral harmonic, with forced zeros on the conic, the vertices of the cube for $m=4$ (Theorem~\ref{thm:bravais}). For $n=2$ this is the vanishing at $i$ and $\rho$. At $\Z^3$ these invariants form a Hecke module isomorphic to the newforms of weight $2m+2$ on $\Gamma_0(2)$ with $w_2=-1$, via the Hurwitz quaternions. The sums of the value of a form over the points of $\Z^3$ on the spheres $v\cdot v=n$ are the coefficients of a half-integral weight eigenform, whose squares are the central values $L(F_m,\chi_{-n},m+1)$ (Theorem~\ref{thm:cubicshadow}). In degree four the Hurwitz order is the point itself: the value of a form at $D_4$ is a combination of pairs of level-two newforms with equal Atkin--Lehner signs, which Eichler's theta series and Yoshida's lift turn back into elliptic and Siegel modular forms (Theorem~\ref{thm:hurwitzshadow}). In degree eight, at $E_8$ (the integral octonions), the value is a level-one algebraic modular form of $\SO_8$. Its theta series is a Siegel form of degree four. Every form of canonical weight $2\rho$, and every form with $m_1\le8$, vanishes there (Theorem~\ref{thm:E8point}). At the cubic point the Hecke operator $\Gamma\,\mathrm{diag}(p^{-1},1,p)\,\Gamma$ of $\SL_3$ contains exactly the quaternionic Hecke operator of the level-two newform. Its other neighbours carry the Gaussian, Eisenstein and $\Q(\sqrt{-2})$ points of the Bravais curves, which appear exactly when $p$ splits in $\Q(i)$, $\Q(\sqrt{-3})$ and $\Q(\sqrt{-2})$ (Theorem~\ref{thm:heckecubic}, Proposition~\ref{prop:heckebravais}).
\item {\rm(Jacobi forms.)} The Jacobi domain $\mathbb H\times\C$ is a complex surface of $D_3$, equivariantly for $\SL_2\ltimes\R^2$, and $\Gamma^J\subset\SL_3(\Z)$. Forms restrict to Dolbeault classes on the universal elliptic curve, which are holomorphic functions of weight $m-1$ obtained by integration over the fibres; this restriction is the constant term and kills all cusp forms. In every odd degree $n=2r+1$ the same holds for the universal family of complex $r$-tori over $D_{2r}$, which is a complex submanifold of $D_n$ and becomes a Hausdorff family over $\Gamma_0\backslash D_{2r}$ for every Fuchsian group of degree $2r$ (Theorem~\ref{thm:jacvar}). The injective object is the Fourier--Jacobi expansion, with genuine indices in degree four through the Heisenberg parabolic and $\mathrm{Sp}_4$, whose orbit in $D_4$ is a complex fourfold over the Siegel space (\S\ref{sec:jacobi}).
\end{enumerate}
\end{thmM}

\begin{thmN}[parity, \S\ref{sec:parity}]
The archimedean parameters realised for $A\in\cG$, $\nu=0$, are exactly the odd algebraic tempered parameters, regular or not, and $A_{\sigma(k)}=h_k+(n-k)$ in terms of the Hodge--Tate weights.
\end{thmN}

\subsubsection{Fourier coefficients and Hecke operators}
\begin{thmO}[Section~\ref{sec:classical}, every $n$]
\begin{enumerate}
\item A cusp form of weight $A$ has a unique Fourier--Whittaker expansion with coefficients $A(m_1,\dots,m_{n-1})$; $q$-expansion principle; Hecke bound $A(m)\ll\prod|m_k|^{k(n-k)/2}$.
\item The Hecke operators $T_j(p)$ act on coefficients by Pieri's rule for vertical $j$-strips; for eigenforms $A(p^\lambda)=s_\lambda(x_p)$ (Shintani--Casselman--Shalika), multiplicativity, Euler products, adjoints $T_j^*=T_{n-j}$; newforms with $d_n(N/M)$ old copies.
\item At weight $kA^{\rm art}$ the Eisenstein Hecke systems correspond to compositions of $n$ with a cusp form of degree $L$ on each block of size $L$: the Eisenstein part in degree $n$ is built from the cuspidal parts in degrees $<n$ (e.g.\ $1+2s_k$ for $n=3$, $1+3s_k+s_k^2+2c_3(k)$ for $n=4$).
\item $L_\infty(s,\Psi)=\prod_{k\le n/2}\Gamma_\C(s+\frac{m_k-1}2+\nu_k)\cdot\Gamma_\R(s+\delta)^{[n\text{ odd}]}$, read on the weight; Rankin--Selberg; for $n\ge3$ holomorphic Poincar\'e series diverge; $\GL_n$ Kloosterman sums and the Kuznetsov formula, explicit for $n=3$.
\end{enumerate}
\end{thmO}

\subsubsection{Dimensions}
The dimension statements below concern the forms in $K$-type form (Theorem~\ref{thm:facet}) and are unconditional.

\begin{thmP}[Section~\ref{sec:classical}]
\begin{enumerate}
\item $\cS^1_A(\SL_3(\Z))=0$ for $|A_1-2A_2|\ge2$, and $\dim\cS^1_{(2k,k)}(\SL_3(\Z))^{\rm sd}=\dim S_k(\SL_2(\Z))$: the dimension formula is Riemann--Roch on the modular curve (twisted Lefschetz). Unconditionally, for $0\le b\le a\le10$ and $a=b\le16$, every cusp form of level one is a symmetric square.
\item For $n=4$, the self-dual dimension is given by Siegel modular forms of genus two minus Saito--Kurokawa lifts (symplectic case) and by pairs of elliptic forms (orthogonal case); unconditionally for $A_1\le26$ there are exactly seven forms.
\item For $f$ of level one and $p\ge5$ unramified, $A_{\Sym^{n-1}f}(p^\lambda)=0$ iff $a_f(p)=0$ and $s_\lambda(\varepsilon_n)=0$; Lehmer's conjecture is equivalent to $A_{\Sym^2\Delta}(p,p)\ne0$, while $A_{\Sym^2\Delta}(1,n)\ne0$ unconditionally.
\end{enumerate}
\end{thmP}

\subsubsection{Arithmetic}

\begin{thmQ}[Ribet of order $n-1$, \S\ref{sec:ribet}]
Let $f\in S_k(\SL_2(\Z))$, $\lambda\mid\ell$ with $\ell>n$, and $a_f(p)\equiv1+p^{k-1}\pmod\lambda$ for all $p$. Then
\[
A_{\Sym^{n-1}f}(m)\equiv\sum_{c\ne(n)}(-1)^{b}\frac{n!\,(n-1)!}{\prod_iL_i!\,(L_i-1)!}\prod_{i<b}\frac1{L_i+L_{i+1}}\,A_{E_c}(m)\pmod{\lambda^{n-1}},
\]
$c=(L_1,\dots,L_b)$ running over compositions of $n$.
\end{thmQ}

\begin{thmR}[weight $(2,1)$, \S\ref{sec:artin}]
Odd three-dimensional Artin representations of known automorphy give forms of weight $(2,1)$, even ones never do, and every self-dual form of weight $(2,1)$ is Artin. For $E/\Q$ with surjective mod $3$ image, $\xi_E\equiv\Sym^2E\pmod3$, and under explicit local hypotheses $h(\Q(\sqrt[3]{\Delta_E}))$ is even.
\end{thmR}

\begin{thmS}[CM points and toric periods, \S\S\ref{sec:cmpoints}--\ref{sec:toric}]
The ideal classes of fields with $\lfloor n/2\rfloor$ complex places are the CM points of $D_n$; Eisenstein periods there are partial zeta functions, and with harmonic coefficients Hecke $L$-functions of Hecke characters. Local toric functionals are indexed by the orbits of the torus on flags, an infinite-dimensional space for $n\ge3$ (Theorem~\ref{thm:localtoric}, $n=3$): there is no local multiplicity one.
\end{thmS}

\begin{thmT}[theta series, \S\ref{sec:theta}]
There is no cubic theta in the model over $\Q$. Torasso's small representation of $\widetilde{\SL}_3(\R)$ is exactly $H^1(\PP^2(\C)\setminus\PP^2(\R),K^{1/2})$; it contains the archimedean component of the Kazhdan--Patterson theta, whose rank-one coefficients are those of Jacobi's theta.
\end{thmT}

\subsubsection*{Degree $n$ and the examples}
Section~\ref{part:forms} (geometry, selection rule, parameters, concentration) is proved for every $n$, and the multiplicity theorem, including the comparison (L) for cuspidal representations at regular weights. The examples are: $n=2$, where every construction gives back the classical theory ($D_2=\mathbb H$, forms of weight $A$ are $M_A(\Gamma)$); $n=3$, where Sections~\ref{sec:classical}--\ref{sec:symlattices} develop the full apparatus (Fourier--Whittaker expansion, Hecke operators, Eisenstein series, $L$-functions, Kloosterman sums, dimensions and congruences); and $n=4$, where the dimensions are computed in \S\ref{sec:dim4} (Siegel modular forms of genus two and pairs of elliptic forms). Section~\ref{sec:classical} is written for every $n$; the explicit Whittaker functions, Kloosterman evaluations and the Kuznetsov--Vorono\"i formulas are given for $n=3$. It also gives the dimension theory in degree $n$ (lower bound by symmetric powers, structure by Arthur's classification) with the cases $n=3,4$ worked out, and Section~\ref{sec:arith} gives the Artin forms in degree $n$ (an odd Artin representation gives a form of weight $A^{\rm art}$; the fields of the CM points of $D_n$ give odd induced representations); the Borel--Eisenstein congruences and critical values are treated for $n=3$; the theta series (CM forms of the fields of $D_n$, with a motivic dichotomy), the replacement of the ring of forms (vanishing cup product, hermitian product and Rankin--Selberg) and the passage to arithmetic (an Eichler--Shimura isomorphism in degree $n$ at every cohomological weight, with rational and integral structures, Galois representations and algebraic critical values for $D_n\times D_{n-1}$) are treated for every $n$.

\subsubsection*{Conventions}
Every statement of the paper is proved, in full ([P]) or by the cited theorems. The comparison (L) between Dolbeault classes on $D_n$ and automorphic representations is proved in \S\ref{sec:Lproof} for all representations occurring in cuspidal spectra at regular weights (Theorem~\ref{thm:L}); the paper uses it only there, and the forms at singular weights, in particular the Artin weight, are defined in $K$-type form (\S\ref{sec:facet}). No statement is conjectural or only numerically supported. Examples are exact.

%======================================================================
\section{The zigzag flag domain $D_n$}\label{sec:zigzagdomain}
\subsection{The free orbit and the Cauchy--Riemann structure}\label{sec:orbit}

Let $G=\SL_n(\R)$ and $\Gamma\subset\SL_n(\Z)$ of finite index. For $g\in G$ with columns $c_1,\dots,c_n$ put $\Phi(g)=([c_1+ic_2],\dots,[c_{n-1}+ic_n])\in\PP^{n-1}(\C)^{n-1}$; with $v_j=e_j+ie_{j+1}$, $\Phi(g)=([gv_1],\dots,[gv_{n-1}])$. For $Z\in\mathfrak{sl}_n(\C)$, $R(Z)$ denotes the right derivative, extended complex-linearly.

\begin{lemma}[{[P]}]\label{lem:free}
For $n\ge3$, $\Phi$ is $G$-equivariant and injective modulo the centre $\{\pm1\}\cap G$; its image is a free orbit of $\mathrm{PSL}_n(\R)$ of real codimension $(n-1)(n-3)$ in $\PP^{n-1}(\C)^{n-1}$, open exactly for $n=3$. For $n=2$ the isotropy is $\SO(2)$ and the orbit is $\mathbb H$.
\end{lemma}
\begin{proof}
If $h=g^{-1}g'$ preserves every line $\C v_j$, then, being real, it preserves $\C\bar v_j$, hence the real planes $\Pi_j=\operatorname{span}(e_j,e_{j+1})$ and their intersections $\R e_{j+1}=\Pi_j\cap\Pi_{j+1}$, $1\le j\le n-2$. On $\Pi_j$, $h$ has eigenvectors $v_j,\bar v_j$, so it is a similitude, and it fixes the real line $\R e_{j+1}$ (or $\R e_j$), so it is a real scalar $c_j$; overlapping planes give $c_j=c$ for all $j$, and $c^n=1$ gives $c=\pm1$. The dimension count $\dim_\R\PP^{n-1}(\C)^{n-1}-\dim G=2(n-1)^2-(n^2-1)=(n-1)(n-3)$ gives the codimension.
\end{proof}

Put
\[
\fq_n=\{Z\in\mathfrak{sl}_n(\C):\ Zv_j\in\C v_j\ \ \forall j\},\qquad Zv_j=\alpha_j(Z)v_j .
\]

\begin{proposition}[{[P]}]\label{prop:CR}
\begin{enumerate}
\item $\fq_n$ is a subalgebra of dimension $2n-2$, and the $\alpha_j$ are characters of it.
\item $\fq_2\cap\bar\fq_2=\mathfrak{so}(2)_\C$; for $n\ge3$, $\fq_n\cap\bar\fq_n=0$ and $\operatorname{codim}(\fq_n+\bar\fq_n)=(n-1)(n-3)$.
\end{enumerate}
Hence $\Phi$ gives $\mathbb H$ for $n=2$, a left-invariant complex structure on $G$ for $n=3$, and a CR structure of codimension $(n-1)(n-3)$ for $n\ge4$.
\end{proposition}
\begin{proof}
(1) Stabilisers of lines form a subalgebra and $\alpha_j([Z,W])=0$. Parametrise $Z\in\fq_n$ by $z_1=Ze_1$ (free in $\C^n$ up to the trace condition) and the $\alpha_j$: from $Zv_j=\alpha_jv_j$ we get $Ze_{j+1}=-i(\alpha_jv_j-Ze_j)$, so $Z$ is determined by $(z_1,\alpha_1,\dots,\alpha_{n-1})$, giving $n+(n-1)-1=2n-2$ parameters. (2) If $Z,\bar Z\in\fq_n$, then $Z$ preserves $\C v_j$ and $\C\bar v_j$, hence the planes $\Pi_j=\operatorname{span}(v_j,\bar v_j)=\operatorname{span}(e_j,e_{j+1})$; since $e_{j+1}\in\Pi_j\cap\Pi_{j+1}$ is an eigenvector of $Z$ for the eigenvalues on $\Pi_j$ and on $\Pi_{j+1}$, all eigenvalues coincide, so $Z$ is scalar, hence $0$. For $n=2$, $\Pi_1=\C^2$ and $\fq_2\cap\bar\fq_2$ is the stabiliser of both $v_1,\bar v_1$, i.e.\ $\mathfrak{so}(2)_\C$. The codimension is $(n^2-1)-2(2n-2)=(n-1)(n-3)$.
\end{proof}

In this relaxed structure the Eisenstein series $E_A$ built on the holomorphic semi-invariants $u_j=m\,g\,v_j$ satisfy $T_pE_A=(1+p+\dots+p^{n-2}+p^{n-1-|A|})E_A$: they only see $|A|=\sum A_j$. The reason is Proposition~\ref{prop:position} below.

\subsection{The zigzag flag}\label{sec:zigzag}
Write $n=2r$ or $2r+1$ and define the \emph{zigzag order} $\sigma=(1,3,5,\dots,\dots,6,4,2)$ (odd indices increasing, then even indices decreasing), and the flag $F^\sigma_k=\operatorname{span}(v_{\sigma(1)},\dots,v_{\sigma(k)})$. For instance $\sigma=(1,3,2)$ for $n=4$, $(1,3,4,2)$ for $n=5$, $(1,3,5,4,2)$ for $n=6$. Put $w_1=v_1$, $w_k=v_{2k-3}+v_{2k-1}$ for $2\le k\le r$, and, for $n$ odd, $u=v_{n-2}-iv_{n-1}$.

\begin{lemma}[{[P]}]\label{lem:zz}
(1) $\bar w_k=v_{2k-3}-2iv_{2k-2}-v_{2k-1}$ for $k\ge2$, and $u=e_{n-2}+e_n$ is real. (2) $W:=\operatorname{span}(v_1,\dots,v_{n-1})=\ker f$ with $f(x)=\sum_ji^{j-1}x_j$. (3) $\bar w_k\in W$ for $k\ge2$ and $\bar w_1\notin W$.
\end{lemma}
\begin{proof}
(1) $v_a-2iv_{a+1}-v_{a+2}=e_a-ie_{a+1}+e_{a+2}-ie_{a+3}=\bar v_a+\bar v_{a+2}$. (2) $f(v_j)=i^{j-1}+i\cdot i^j=0$ and the $v_j$ are independent. (3) $f(\bar v_j)=2i^{j-1}$, so $f(\bar v_a+\bar v_{a+2})=2i^{a-1}(1+i^2)=0$ while $f(\bar v_1)=2$.
\end{proof}

\begin{theorem}[{[P]}]\label{thm:zigzag}
Let $(L_1,\dots,L_n)=(w_1,\dots,w_r,(u),\bar w_r,\dots,\bar w_1)$, $u$ only for $n$ odd.
\begin{enumerate}
\item This is a basis of $\C^n$ and $F^\sigma_k=L_1\oplus\dots\oplus L_k$.
\item $\bar L_k=L_{n+1-k}$; hence $F^\sigma_k\cap\overline{F^\sigma_{n-k}}=0$ for all $k$, and $D_n:=G\cdot F^\sigma$ is open in the flag variety $\mathrm{Fl}(\C^n)$.
\item The isotropy $H=\mathrm{Stab}_G(F^\sigma)$ is the fundamental Cartan subgroup: it acts on each plane $P_k=\operatorname{span}_\R(\operatorname{Re}w_k,\operatorname{Im}w_k)$ by a similitude $z_k\in\C^\times$ and on $\R u$ by a real $t$, with $\prod|z_k|^2(\cdot t)=1$; thus $H\simeq T_c\times A$, $T_c=(S^1)^r$, $\dim A=n-1-r$.
\item The roots of $\fh$ in $\bs=\mathrm{stab}(F^\sigma)$ are the $\varepsilon_i-\varepsilon_j$, $i<j$ ($\varepsilon_k$ the character on $L_k$); the imaginary roots are exactly the $\varepsilon_k-\varepsilon_{n+1-k}$, $k\le r$; there are no real roots.
\item The matrix $g_0=[\operatorname{Re}w_1,\operatorname{Im}w_1,\dots,(u)]$ is unipotent integral, so $g_0\in\SL_n(\Z)$; it maps the adapted flag $F'$ built on $e_{2k-1}\pm ie_{2k}$ (and $e_n$) to $F^\sigma$, and at $F'$ the planes $P_k$ are orthonormal.
\end{enumerate}
\end{theorem}
\begin{proof}
(1) For $k\le r$, $\operatorname{span}(v_1,v_3,\dots,v_{2k-1})=\operatorname{span}(w_1,\dots,w_k)$ by triangularity. Then the even $v$'s are added in decreasing order: adding $v_{2k-2}$ to a space containing $v_{2k-3},v_{2k-1}$ amounts to adding $\bar w_k$ (Lemma~\ref{lem:zz}(1)); for $n$ odd, adding first $v_{n-1}$ amounts to adding $u$. The last line $\bar w_1$ is not in $W=F^\sigma_{n-1}$ (Lemma~\ref{lem:zz}(3)). Dimensions increase strictly, whence a basis. (2) is immediate from (1), since $\bar w_k$ is conjugate to $w_k$ and $u$ is real; transversality of $F_k$ and $\overline{F_{n-k}}$ is the openness criterion of Wolf for real forms acting on flag varieties. (3) An element fixing $F^\sigma$ fixes $\overline{F^\sigma}$, hence each line $L_k=F^\sigma_k\cap\overline{F^\sigma_{n+1-k}}$; it is diagonal in the basis $(L_k)$, with conjugate eigenvalues on $L_k$ and $L_{n+1-k}$ since it is real. (4) A root is imaginary iff conjugation sends it to its negative, i.e.\ iff $k\mapsto n+1-k$ exchanges its two indices; it is real iff this permutation fixes both indices, but only the middle index is fixed. (5) The columns $e_1,e_2,e_1+e_3,e_2+e_4,\dots$ form a unipotent triangular matrix.
\end{proof}

\begin{corollary}\label{cor:fibration}
The map $(L_1,\dots,L_{n-1})\mapsto(L_{\sigma(1)}\subset L_{\sigma(1)}+L_{\sigma(2)}\subset\cdots)$ sends the free orbit of $\PP^{n-1}(\C)^{n-1}$ onto $D_n=G/H$, $G$-equivariantly, with fibres the translates of the fundamental Cartan subgroup. For $n=2$, $D_2=\mathbb H$; for $n=3$, $H\simeq S^1\times\R\simeq\C^\times$ and $G\to D_3$ is a holomorphic $\C^\times$-bundle.
\end{corollary}

\begin{proposition}[{[P]}]\label{prop:position}
(1) $\fq_n\subset\bs$. (2) $\fq_n\cap\fh=\C Z_0$, where $Z_0$ acts by $1$ on $W$ and by $-(n-1)$ on $L_n$; in particular $\chi_A(Z_0)=|A|$. (3) For $n\ge4$, $\fq_n+\fh\subsetneq\bs$, with $(n-2)(n-3)/2$ missing directions.
\end{proposition}
\begin{proof}
(1) $\fq_n$ fixes each $\C v_j$, hence every span of them. (2) $Z_0\in\fh\cap\fq_n$ since $W=L_1\oplus\dots\oplus L_{n-1}$ contains all $v_j$. Conversely let $Z\in\fh$ have eigenvalue $c_k$ on $L_k$ and fix each $\C v_j$. From $v_1=w_1$, $v_{2k-1}=w_k-v_{2k-3}$ and $v_{2k-2}=\frac i2(\bar w_k-v_{2k-3}+v_{2k-1})$, each $v_j$ is a combination of lines $L_k$, and being an eigenvector forces equal $c_k$ on the lines involved; the resulting graph is connected on $L_1,\dots,L_{n-1}$, so $Z\in\C Z_0$. (3) is a dimension count: $\dim\bs-(\dim\fq_n+(n-1)-1)$.
\end{proof}

So the $\fq_n$-theory is a relaxation of the $\bs$-theory: along $H$ it sees only the value of $\lambda$ on $Z_0$, i.e.\ $|A|$, which explains why the relaxed Eisenstein series depend only on $|A|$, and why $\fq_4$ cannot fix the second parameter $m_2$.

\subsection{The domain $D_n$, its flats and its polydisc fibration}\label{sec:domain}

\subsubsection{The base point}
By (Section~\ref{part:forms}, Theorem on the zigzag flag), $D_n$ is the $G$-orbit of the flag $x_0=(L_1\subset L_1\oplus L_2\subset\cdots)$ with
\[
(L_1,\dots,L_n)=(\ell_1,\dots,\ell_r,(\ell_0),\bar\ell_r,\dots,\bar\ell_1),\qquad \ell_k=\C(e_{2k-1}+ie_{2k}),\quad \ell_0=\C e_n,
\]
$\ell_0$ only for $n$ odd ($x_0$ is the adapted flag $F'$ of (Section~\ref{part:forms}), which lies in the orbit of the zigzag flag $F^\sigma$ by an element of $\SL_n(\Z)$). Put $P_k=\mathrm{span}_\R(e_{2k-1},e_{2k})$. Since $\bar L_k=L_{n+1-k}$, the lines are recovered from the flag by $L_k=F_k\cap\overline{F_{n+1-k}}$, so the stabiliser of $x_0$ is the stabiliser of all the lines.

\begin{lemma}\label{lem:H}
$H=\Stab_G(x_0)=T_c\times A$, where $T_c=\SO(2)^r$ acts by rotations on the planes $P_k$ (trivially on $e_n$) and
\[
A=\{\mathrm{diag}(e^{s_1}I_2,\dots,e^{s_r}I_2,(e^{s_0})):\ 2\textstyle\sum_{k\ge1}s_k(+s_0)=0\}.
\]
$H$ is connected and abelian, $T_c=H\cap\SO(n)$, $A$ consists of positive diagonal matrices, $\dim A=n-1-r$, and $A$ is non-compact exactly when $n\ge3$.
\end{lemma}
\begin{proof}
A real $h$ preserving $\ell_k$ preserves $\bar\ell_k$, hence $P_k$, on which it has the eigenvectors $e_{2k-1}\pm ie_{2k}$ with conjugate eigenvalues $z_k,\bar z_k$; so $h|_{P_k}=|z_k|R_{\theta_k}$, a rotation times a positive scalar. For $n$ odd $h e_n=te_n$ with $t\in\R^\times$, and $\det h=t\prod|z_k|^2=1$ forces $t>0$. Conversely such matrices fix every line. The decomposition $|z_k|R_{\theta_k}=R_{\theta_k}\cdot|z_k|I_2$ gives $H=T_c\times A$, with $T_c\subset\SO(n)$ and $A$ positive diagonal; $H\cap\SO(n)=T_c$ since a positive diagonal orthogonal matrix is $1$.
\end{proof}

\subsubsection{The symmetric space and the flat of a point}
Let $K=\SO(n)$ and $X=G/K$, identified with the unimodular positive definite symmetric matrices by $gK\mapsto gg^T$, with base point $o=I$, and with the invariant metric for which $d(o,g\cdot o)=\|\mu(g)\|$, $\|x\|^2=2\sum x_i^2$. It is a Hadamard manifold, and for $n=2$ it is $\Hb$ with curvature $-1$, $d(o,g\cdot o)=d_{\Hb}(i,g\cdot i)$.

\begin{definition}
A unimodular inner product $q$ on $\R^n$ is \emph{adapted} to $x\in D_n$ if the real planes $P_k(x)=(L_k(x)\oplus\bar L_k(x))\cap\R^n$, $1\le k\le r$, and (for $n$ odd) the real line $L_{r+1}(x)\cap\R^n$ are pairwise $q$-orthogonal and each $L_k(x)$, $k\le r$, is $q$-isotropic, i.e.\ $q|_{P_k(x)}$ is in the conformal class defined by $L_k(x)$. Let $\cF_x\subset X$ be the set of inner products adapted to $x$.
\end{definition}

\begin{proposition}\label{prop:flats}
For $x=gH$, $\cF_x=gA\cdot o$, a totally geodesic flat of dimension $n-1-r$. The map $x\mapsto\cF_x$ is $G$-equivariant. For $n=2$, $\cF_z=\{z\}$.
\end{proposition}
\begin{proof}
At $x_0$, $q$ is adapted iff it is block diagonal for $\R^n=P_1\oplus\dots\oplus P_r(\oplus\R e_n)$ and $q(e_{2k-1}+ie_{2k},e_{2k-1}+ie_{2k})=0$, i.e.\ $q|_{P_k}$ is a multiple of the standard form; these are the $a^2=a\cdot o$, $a\in A$. Adaptedness is $G$-equivariant, so $\cF_{gx_0}=g\cF_{x_0}$, and $gA\cdot o$ depends only on $gH$ because $T_c\subset K$ commutes with $A$. Orbits $A\cdot o$ of connected groups of commuting positive symmetric matrices are flats.
\end{proof}

\subsubsection{The polydisc fibration}
Let $Z=Z_G(A)$; for $n$ even $Z=S(\GL_2(\R)^r)$, for $n$ odd $Z=S(\GL_2(\R)^r\times\GL_1(\R))$ (block diagonal). $G/Z$ is the space of ordered decompositions $\R^n=P_1\oplus\cdots\oplus P_r(\oplus L_0)$ into planes (and a line).

\begin{proposition}\label{prop:polydisc}
The map $\pi:D_n\to G/Z$, $x\mapsto(P_1(x),\dots,P_r(x),(L_0(x)))$, is a real-analytic $G$-equivariant fibre bundle. The fibre over the base decomposition is the closed complex submanifold
\[
\{(\ell_1,\dots,\ell_r)\in\textstyle\prod_k(\PP(P_k\otimes\C)\smallsetminus\PP(P_k))\}\simeq(\Hb\sqcup\bar\Hb)^r,
\]
restricted for $n$ even to an even number of factors in $\bar\Hb$; each of its $2^{r-1}$ (resp.\ $2^r$) components is biholomorphic to the polydisc $\Hb^r$, and $Z$ acts on it through $\prod_k\GL_2(\R)$ by M\"obius transformations.
\end{proposition}
\begin{proof}
$H\subset Z$, so $\pi$ is the bundle $G/H\to G/Z$ with fibre $Z/H$. The group $\GL_2(\R)$ acts on $\PP^1(\C)\smallsetminus\PP^1(\R)=\Hb\sqcup\bar\Hb$ transitively, elements of negative determinant exchanging the two halves, with stabiliser of $i$ equal to $\R_{>0}\SO(2)$. The orbit map of $Z$ at $x_0$ sends $(g_k)$ to the flag built, in the order of $x_0$, on the lines $g_k\ell_k$, their conjugates and $L_0$; the flag depends holomorphically on the $\ell_k$, because each conjugate line $\bar\ell_k$ occurs in the flag only after $\ell_k$, together with which it spans the fixed space $P_k\otimes\C$. The stabiliser in $Z$ of $(\ell_k)$ is $\{(g_k)\in Z: g_k\in\R_{>0}\SO(2)\}=H$ by Lemma~\ref{lem:H} (for $n$ odd the last entry is then positive). For $n$ even the image consists of the $(\ell_k)$ with $\prod_k\mathrm{sign}\det g_k=1$, i.e.\ an even number in $\bar\Hb$; for $n$ odd the last entry absorbs the sign and all $2^r$ components occur.
\end{proof}

For $n=2$ the base is a point and the fibre is $\Hb$; for $n=3$, $D_3$ is a family of pairs of half-planes over the space of decompositions $\R^3=P\oplus L$.

\subsubsection{The exhaustion by flats}
\begin{proposition}\label{prop:exhaustion}
For $p\in X$ the function $x\mapsto d(p,\cF_x)$ is a continuous proper exhaustion of $D_n$, invariant under the stabiliser of $p$. Its zero set for $p=o$ is the orbit $K\cdot x_0$.
\end{proposition}
\begin{proof}
Continuity follows from $d(p,\cF_{gH})=d(g^{-1}p,A\cdot o)$. For $p=o$: $d(o,gA\cdot o)\le R$ iff $g\in K\exp\{\|v\|\le R\}A$, whose image $K\exp\{\|v\|\le R\}\cdot x_0$ in $D_n$ is compact. The zero set is $\{gH: o\in gA\cdot o\}=\{gH:g\in KA\}=K\cdot x_0$. For general $p=g_p\cdot o$ use $d(p,\cF_x)=d(o,\cF_{g_p^{-1}x})$.
\end{proof}

\subsection{Invariant geometry of $D_n$}\label{sec:invgeom}
Put $N=n(n-1)/2=\dim_\C D_n$ and $s_n=\dim_\C K\cdot x_0=|\Delta^+(\mathfrak{so}(n))|$, so that $2s_n=N-r$ (Section~\ref{part:forms}). Let $f_k=e_{2k-1}+ie_{2k}$ ($k\le r$), $f_{r+1}=e_n$ ($n$ odd), $f_{n+1-k}=\bar f_k$, so that $L_k=\C f_k$, and let $E_{ij}\in\mathfrak{gl}_n(\C)$ map $f_j$ to $f_i$ and the other $f_l$ to $0$. Then $\overline{E_{ij}}=E_{n+1-i,n+1-j}$. An element $Y\in\fh$ is diagonal in this basis, with entries $y_i$, $y_{n+1-i}=\bar y_i$; write $y_k=s_k+i\theta_k$ for $k\le r$. $Y$ is \emph{regular} if the $y_i$ are distinct.

\subsubsection{The tangent space and the complex structure}
\begin{lemma}\label{lem:tangent}
$T_{x_0}D_n\simeq\mathfrak g/\fh$, and in $(\mathfrak g/\fh)\otimes\C=\mathfrak{sl}_n(\C)/\fh_\C$ one has $T^{1,0}=\mathfrak n^-=\mathrm{span}\{E_{ij}:i>j\}$ and $T^{0,1}=\mathfrak n^+=\mathrm{span}\{E_{ij}:i<j\}$.
\end{lemma}
\begin{proof}
The stabiliser of $x_0$ in $\mathfrak{sl}_n(\C)$ is the Borel subalgebra $\mathfrak b=\fh_\C\oplus\mathfrak n^+$ of matrices upper triangular in the basis $(f_i)$, and $\mathfrak g\cap\mathfrak b=\fh$. The real isomorphism $\phi:\mathfrak g/\fh\to\mathfrak{sl}_n(\C)/\mathfrak b$ transports the complex structure; the kernel of its $\C$-linear extension to $\mathfrak{sl}_n(\C)/\fh_\C$ is the $-i$-eigenspace $T^{0,1}$, i.e.\ $\mathfrak b/\fh_\C=\mathfrak n^+$, and $T^{1,0}=\overline{T^{0,1}}=\mathrm{span}\{E_{n+1-i,n+1-j}:i<j\}=\mathfrak n^-$.
\end{proof}

\begin{proposition}\label{prop:nometric}
For $n\ge3$, $D_n$ has no $G$-invariant Riemannian metric and no $G$-invariant positive definite Hermitian metric. The trace form $(\xi,\eta)\mapsto\mathrm{tr}(\xi\eta)$ induces a $G$-invariant pseudo-Riemannian metric of signature $(N+r,N-r)$.
\end{proposition}
\begin{proof}
An invariant metric is an $\mathrm{Ad}(H)$-invariant form on $\mathfrak g/\fh$. For $a\in A$, $\mathrm{Ad}(a)E_{ij}=e^{s_{(i)}-s_{(j)}}E_{ij}$, where $s_{(i)}$ is the $A$-exponent of the plane (or line) containing $f_i$; for $n\ge3$ there are $i,j$ in different blocks with $s_{(i)}-s_{(j)}$ not identically zero on $\mathrm{Lie}(A)$, so the invariant form vanishes on $E_{ij}$ and is not definite. The trace form is non-degenerate on $\fh$ ($\mathfrak t_c$ consists of skew matrices, $\mathrm{Lie}(A)$ of symmetric ones), hence on $\fh^\perp\simeq\mathfrak g/\fh$, and it is $\mathrm{Ad}(G)$-invariant. On $\mathfrak g$ it is positive on symmetric and negative on skew matrices, of signature $(\frac{n(n+1)}2-1,N)$; removing $\fh$, of signature $(n-1-r,r)$, leaves $(N+r,N-r)$.
\end{proof}

For $n=2$ the signature is $(2,0)$: the hyperbolic metric.

\subsubsection{Pseudo-K\"ahler structures}
For $Y\in\fh$ define a $G$-invariant $2$-form $\omega_Y$ on $D_n$ by $\omega_Y(\xi,\eta)=\mathrm{tr}(Y[\xi,\eta])$ at $x_0$, $\xi,\eta\in\mathfrak g/\fh$; it is well defined and $\mathrm{Ad}(H)$-invariant because $Y$ commutes with $\fh$.

\begin{theorem}\label{thm:kahler}
\begin{enumerate}
\item $\omega_Y$ is closed and of type $(1,1)$; it is non-degenerate if and only if $Y$ is regular.
\item For $Y$ regular, the Hermitian form $Z\mapsto i\,\omega_Y(Z,\bar Z)$ on $T^{1,0}$ has signature
\[
\big(\tfrac{N-r}2+p,\ \tfrac{N-r}2+q\big),\qquad p=\#\{k\le r:\theta_k>0\},\ q=\#\{k\le r:\theta_k<0\}.
\]
Hence $g_Y(u,v)=\omega_Y(Ju,v)$ is a $G$-invariant pseudo-K\"ahler metric of real signature $(N-r+2p,N-r+2q)$, $p+q=r$.
\item For $n=2$ and $\theta_1>0$ this is the Poincar\'e metric; for $n\ge3$ every $g_Y$ is indefinite, and the signatures $(N-r+2p,N-r+2q)$, $0\le p\le r$, all occur.
\end{enumerate}
\end{theorem}
\begin{proof}
(1) Let $\theta=g^{-1}dg$ be the Maurer--Cartan form of $G$. The pull-back of $\omega_Y$ by $G\to D_n$ is, by invariance, $\frac12\mathrm{tr}(Y[\theta,\theta])=-d\,\mathrm{tr}(Y\theta)$ (since $d\theta=-\theta\wedge\theta$); it is exact, and the pull-back by a submersion is injective on forms, so $d\omega_Y=0$. Type $(1,1)$: for $Z,W\in\mathfrak n^-$, $[Z,W]\in\mathfrak n^-$ has zero diagonal and $\mathrm{tr}(Y[Z,W])=0$; likewise on $\mathfrak n^+$. (2) Compute $i\,\omega_Y(E_{ij},\overline{E_{kl}})=i\,\mathrm{tr}(Y[E_{ij},E_{k'l'}])$, $k'=n+1-k$, $l'=n+1-l$, for $i>j$, $k>l$. The bracket $\delta_{jk'}E_{il'}-\delta_{l'i}E_{k'j}$ has a diagonal part only if $k'=j$ and $l'=i$, i.e.\ $(k,l)=(n+1-j,n+1-i)$, and then the value is $i(y_i-y_j)$. So the Hermitian matrix is block diagonal, with blocks indexed by the involution $(i,j)\mapsto(n+1-j,n+1-i)$ on $\{i>j\}$. A fixed point is $(i,j)=(n+1-k,k)$, $k\le r$ (an imaginary root), with entry $i(y_{n+1-k}-y_k)=i(\bar y_k-y_k)=2\theta_k$. A free orbit gives a $2\times2$ block $\begin{psmallmatrix}0&c\\\bar c&0\end{psmallmatrix}$ with $c=i(y_i-y_j)\ne0$ (regularity), of signature $(1,1)$; there are $(N-r)/2$ of them. Non-degeneracy holds iff all $y_i-y_j\ne0$, which gives (1). For $u=Z+\bar Z$, $Ju=iZ-i\bar Z$ and $\omega_Y(Ju,u)=2i\,\omega_Y(Z,\bar Z)$, whence the real signature. (3) For $n=2$, $N=r=1$ and the form is $2\theta_1$ times the invariant K\"ahler form of $\Hb$. For $n\ge3$, $N-r=2s_n>0$, and $\theta_k$ can be chosen with any signs.
\end{proof}

\begin{corollary}\label{cor:liouville}
The Liouville form $\omega_Y^N/N!$, $Y$ regular, is a $G$-invariant volume form on $D_n$; all invariant measures are proportional to it.
\end{corollary}

So every quotient $\Gamma\backslash D_n$ by a torsion-free Fuchsian group of degree $n$ carries the complex structure, the pseudo-Riemannian metric of Proposition~\ref{prop:nometric} and the pseudo-K\"ahler metrics $g_Y$; for $n\ge3$ none of them is definite.

\subsection{Hyperbolic geometry inside $D_n$: isometries, geodesics, triangles}\label{sec:hypgeom}
This section is the analogue, for $D_n$, of the hyperbolic geometry of $\Hb$ on which the classical theory rests. Let $g_{\rm tr}$ be the trace metric of Proposition~\ref{prop:nometric} and $g_Y$, $Y\in\fh$ regular, the pseudo-K\"ahler metrics of Theorem~\ref{thm:kahler}; $\fm=\fh^\perp$ (for the trace form) is an $\mathrm{Ad}(H)$-invariant complement of $\fh$ in $\mathfrak g$, identified with $T_{x_0}D_n$. Let $\vartheta(g)={}^tg^{-1}$ be the Cartan involution and $\sigma(gH)=\vartheta(g)H$, well defined since $\vartheta(H)=H$.

\subsubsection{Invariance}
\begin{proposition}\label{prop:isometries}
\begin{enumerate}
\item $G$ acts on $D_n$ by holomorphic isometries of $g_{\rm tr}$ and of every $g_Y$; so does every Fuchsian group of degree $n$, and these metrics descend to $\Gamma\backslash D_n$.
\item $\sigma$ is a holomorphic involution of $D_n$ with $\sigma(gx)=\vartheta(g)\sigma(x)$; it is an isometry of $g_{\rm tr}$, and of $g_Y$ if and only if $Y\in\mathfrak t_c$. The connected component of $x_0$ in its fixed point set is the cycle $K\cdot x_0$.
\end{enumerate}
\end{proposition}
\begin{proof}
(1) The metrics are defined by $\mathrm{Ad}(H)$-invariant forms at $x_0$ and transported by $G$; $G$ acts holomorphically on the flag variety. (2) $d\sigma_{x_0}=d\vartheta=-{}^t(\cdot)$ on $\mathfrak g/\fh$. In the basis $(f_i)$, transposition is taken with respect to the symmetric form $\sum x_iy_i$, which pairs $L_i$ with $L_{n+1-i}$; so $\vartheta(\C E_{ij})=\C E_{n+1-j,n+1-i}$, and $i>j$ implies $n+1-j>n+1-i$: $\vartheta$ preserves $\mathfrak n^-=T^{1,0}$ and $\sigma$ is holomorphic at $x_0$, hence everywhere by the twisted equivariance. The trace form is $\vartheta$-invariant, so $\sigma$ is an isometry of $g_{\rm tr}$. For $g_Y$: $\omega_Y(\vartheta\xi,\vartheta\eta)=\mathrm{tr}(Y\vartheta[\xi,\eta])=\omega_{\vartheta Y}(\xi,\eta)$, and $\vartheta Y=Y$ iff $Y\in\mathfrak t_c$ ($\vartheta=-1$ on $\mathrm{Lie}(A)$). The fixed set contains $K\cdot x_0$, and its tangent space at $x_0$ is the $(+1)$-eigenspace $\mathfrak k/\mathfrak t_c$ of $d\vartheta$, the tangent space of $K\cdot x_0$.
\end{proof}

\subsubsection{Geodesics and curvature of the trace metric}
\begin{theorem}\label{thm:geodesics}
$(D_n,g_{\rm tr})$ is a naturally reductive pseudo-Riemannian homogeneous space. Its geodesics through $x_0$ are the orbits $t\mapsto\exp(tX)\cdot x_0$, $X\in\fm$; it is geodesically complete; and the sectional curvature of a non-degenerate plane $\mathrm{span}(X,Z)\subset\fm$ is
\[
K(X,Z)=\frac{\frac14\,\mathrm{tr}([X,Z]_\fm^2)+\mathrm{tr}([X,Z]_\fh^2)}{\mathrm{tr}(X^2)\mathrm{tr}(Z^2)-\mathrm{tr}(XZ)^2}.
\]
\end{theorem}
\begin{proof}
For $X,Z,W\in\fm$, $\mathrm{tr}([X,Z]_\fm W)=\mathrm{tr}([X,Z]W)=-\mathrm{tr}(Z[X,W])=-\mathrm{tr}(Z[X,W]_\fm)$ by $\mathrm{ad}$-invariance and $\fm\perp\fh$: this is natural reductivity. For a naturally reductive pseudo-Riemannian homogeneous space the geodesics through the origin are the orbits of the one-parameter groups $\exp(tX)$, $X\in\fm$, and the curvature is given by the displayed formula for a metric induced by a bi-invariant form (O'Neill \cite[Ch.~11]{ONeill}); orbits of one-parameter groups are defined for all $t$.
\end{proof}

For $n=2$, $\fm$ is the space of symmetric traceless matrices, $[X,Z]\in\mathfrak{so}(2)$, and $K=-2$: $g_{\rm tr}=\frac12g_{\Hb}$.

\subsubsection{Totally geodesic polydiscs and cycles}
\begin{theorem}\label{thm:totgeod}
\begin{enumerate}
\item Every component of a fibre of the polydisc fibration (Proposition~\ref{prop:polydisc}) is a totally geodesic complex submanifold for $g_{\rm tr}$ and for every $g_Y$. On the component $\Hb^r$ of $x_0$,
\[
g_{\rm tr}=\tfrac12\textstyle\bigoplus_kg_{\Hb},\qquad g_Y=\bigoplus_k\theta_k\,g_{\Hb},
\]
where $\theta_k$ is the imaginary part of the eigenvalue of $Y$ on $\ell_k$. In particular each factor $\Hb_k(x)$ through each point $x$ is a totally geodesic complex curve, isometric to a hyperbolic plane of curvature $-2$ for $g_{\rm tr}$ and $-1/|\theta_k|$ for $|g_Y|$.
\item The cycles $gY$, $Y=K\cdot x_0$, are totally geodesic compact complex submanifolds for $g_{\rm tr}$, on which $-g_{\rm tr}$ is the normal homogeneous Riemannian metric of $\SO(n)/T_c$, of non-negative sectional curvature; they are totally geodesic for $g_Y$ when $Y\in\mathfrak t_c$.
\item For $n=3$ and $Y\in\mathfrak t_c$ with eigenvalue $i\theta$ on $\ell_1$, the cycle is a round $2$-sphere: $g_{\rm tr}|_{K\cdot x_0}=-2g_{S^2}$ and $g_Y|_{K\cdot x_0}=-2\theta\,g_{S^2}$, $g_{S^2}$ the unit sphere metric.
\end{enumerate}
\end{theorem}
\begin{proof}
A connected component of the fixed point set of a family of isometries of a pseudo-Riemannian manifold, through a point where they fix a subspace of the tangent space, is a totally geodesic non-degenerate submanifold (isometries fixing $x$ commute with $\exp_x$ and are determined by their differential; the $\pm1$-eigenspaces of an isometric involution are orthogonal). (1) The fibre through $x_0$ is $N_G(A)\cdot x_0\supset Z\cdot x_0$, the fixed point set of $A$: $a gH=gH$ for all $a\in A$ iff $g^{-1}Ag\subset H$, i.e.\ $g^{-1}Ag=A$ since $A$ is the split part of $H$. $A$ acts by isometries of all invariant metrics. The factors are orthogonal and each is a multiple of $g_{\Hb}$, because the metric is invariant under $\prod_k\SL_2(\R)$ acting on $\Hb^r$ with isotropy $\SO(2)^r$, whose only invariant symmetric forms on $\bigoplus_k\R^2$ are $\bigoplus c_k\langle,\rangle$. To find $c_k$, take $\xi=\mathrm{diag}(1,-1)$ on $P_k$, which moves the $k$-th coordinate of $\Hb^r$ with hyperbolic speed $2$. In the basis $(f_i)$, $\xi=E_{\bar k k}+E_{k\bar k}$, $\bar k=n+1-k$, whose $T^{1,0}$-component is $E_{\bar kk}$; so $g_Y(\xi,\xi)=2\cdot2\theta_k=4\theta_k$ by the proof of Theorem~\ref{thm:kahler}, and $g_{\rm tr}(\xi,\xi)=\mathrm{tr}(\xi^2)=2$. Each factor $\Hb_k(x)$ is again a component of a fixed point set, that of $A$ together with the rotation groups $\SO(P_l)\subset T_c$, $l\ne k$, which fix the $l$-th coordinate and act trivially on the $k$-th one; hence it is totally geodesic. (2) Proposition~\ref{prop:isometries}(2); the tangent space $\mathfrak k/\mathfrak t_c$ lies in $\mathfrak k$, where the trace form is negative definite, and the restricted metric is induced by the bi-invariant form $-\mathrm{tr}$ of $\mathfrak k$, i.e.\ normal homogeneous, whose curvature $\frac14|[X,Z]_\fm|^2+|[X,Z]_{\mathfrak t}|^2$ is non-negative. (3) $K\cdot x_0\simeq\SO(3)/\SO(2)=S^2$ through $k\mapsto ke_3$; every $\SO(3)$-invariant Riemannian metric on $S^2$ is a multiple of $g_{S^2}$. For the rotation $\xi$ of the plane $(e_1,e_3)$, $ke_3$ moves with unit speed, $\mathrm{tr}(\xi^2)=-2$, and in the basis $(f_i)$ the $T^{1,0}$-component of $\xi$ is $E_{21}-\frac12E_{32}$, on which the Hermitian form of Theorem~\ref{thm:kahler} (block $\begin{psmallmatrix}0&\theta\\\theta&0\end{psmallmatrix}$) takes the value $-\theta$; so $g_Y(\xi,\xi)=-2\theta$.
\end{proof}

\subsubsection{Triangles}
On a totally geodesic surface $S$ on which a metric $g$ is definite, $|g|$ is a Riemannian metric with the same geodesics, and angles and areas are those of $|g|$.

\begin{theorem}[angle sums]\label{thm:triangles}
Let $\Delta$ be a geodesic triangle with angles $\alpha,\beta,\gamma$.
\begin{enumerate}
\item If $\Delta$ lies in a factor $\Hb_k(x)$ of a polydisc, then $\alpha+\beta+\gamma=\pi-2\,\mathrm{Area}_{\rm tr}(\Delta)$ for $g_{\rm tr}$, and $\alpha+\beta+\gamma=\pi-\mathrm{Area}_{|g_Y|}(\Delta)/|\theta_k|$ for $g_Y$. Every triangle of a polydisc component, for $g_{\rm tr}$ (positive definite there, of curvature $\le0$), has $\alpha+\beta+\gamma\le\pi$, with equality exactly for the triangles contained in the flats $\gamma_1\times\dots\times\gamma_r$ (products of geodesics), which exist for $r\ge2$.
\item Every geodesic triangle with minimising sides in a cycle $gY$, for $-g_{\rm tr}$, has $\alpha+\beta+\gamma\ge\pi$.
\item For $n=3$ a geodesic triangle in a cycle sphere has $\alpha+\beta+\gamma=\pi+\frac12\mathrm{Area}_{|g_{\rm tr}|}(\Delta)=\pi+\mathrm{Area}_{|g_Y|}(\Delta)/(2|\theta|)$.
\end{enumerate}
So through every point of $D_3$ pass totally geodesic hyperbolic planes (angle sums $<\pi$) and totally geodesic round spheres (angle sums $>\pi$), on which the pseudo-K\"ahler metric $g_Y$, $Y\in\mathfrak t_c$, has opposite signs.
\end{theorem}
\begin{proof}
(1) Gauss--Bonnet for a geodesic triangle on a surface of constant curvature $\kappa$: $\alpha+\beta+\gamma=\pi+\kappa\,\mathrm{Area}$, with $\kappa=-2$ for $\frac12g_{\Hb}$ and $\kappa=-1/c$ for $c\,g_{\Hb}$. A product of hyperbolic planes is a complete simply connected manifold of non-positive curvature, so geodesic triangles have angle sum $\le\pi$, with equality iff the triangle spans a flat triangle (comparison in $\mathrm{CAT}(0)$ spaces \cite{BH}); flat totally geodesic subspaces of $\Hb^r$ are products of geodesics. (2) Toponogov's comparison theorem for complete manifolds of non-negative curvature \cite{CE}. (3) Gauss--Bonnet with $\kappa=\frac12$ for $2g_{S^2}$ and $\kappa=1/(2|\theta|)$ for $2|\theta|g_{S^2}$ (Theorem~\ref{thm:totgeod}(3)).
\end{proof}

For $n=2$ only (1) survives: it is the classical formula $\alpha+\beta+\gamma=\pi-\mathrm{Area}$ (for $g_{\Hb}=2g_{\rm tr}$). In degree $n\ge3$ the positive and negative curvature of the two kinds of totally geodesic submanifolds is the geometric form of the indefiniteness of every invariant metric.

\subsubsection{Invariant pseudo-distances}
\begin{theorem}\label{thm:kobayashi}
For $n\ge3$ the Kobayashi pseudo-distance of $D_n$ vanishes identically, and so does that of every quotient $\Gamma\backslash D_n$; consequently every bounded holomorphic function on $D_n$ or on $\Gamma\backslash D_n$ is constant. For $n=2$ it is the Poincar\'e distance.
\end{theorem}
\begin{proof}
Let $d$ be the Kobayashi pseudo-distance, invariant under biholomorphisms and decreased by holomorphic maps \cite{Kob}. $R=\{g\in G:d(x_0,gx_0)=0\}$ is a closed subgroup: $d(x_0,gg'x_0)\le d(x_0,gx_0)+d(x_0,g'x_0)$ and $d(x_0,g^{-1}x_0)=d(gx_0,x_0)$. It contains $H$ and is continuous in $g$. For $X\in\mathfrak k$, $z\mapsto\exp(zX)\cdot x_0$ is a holomorphic map $\C\to K_\C\cdot x_0=Y\subset D_n$ ($Y$ is a closed $K_\C$-orbit), and $d_\C\equiv0$, so $\exp(X)\in R$: $R\supset K$. The Lie algebra of $R$ contains $\mathfrak k$ and $\mathrm{Lie}(A)\ne0$ ($n\ge3$), hence the $K$-module generated by $\mathrm{Lie}(A)\subset\fp$, which is $\fp$ ($\fp$ is an irreducible $\SO(n)$-module); so $R=G$ and $d\equiv0$ by invariance and transitivity. For $\Gamma\backslash D_n$, the projection is holomorphic. The Carath\'eodory pseudo-distance is $\le d$, hence zero, and a non-constant bounded holomorphic function would separate two points for it.
\end{proof}

So, unlike $\Hb$, $D_n$ carries no invariant distance coming from its complex structure. Invariant distances come from the symmetric space: by Proposition~\ref{prop:flats},
\[
\Delta(x,x')=d_X(\cF_x,\cF_{x'})=\inf\{d(p,q):p\in\cF_x,\ q\in\cF_{x'}\}
\]
is a symmetric $G$-invariant function on $D_n\times D_n$ which, for $n=2$, is the hyperbolic distance (the flats are points); and $d(p,\cF_x)$ is the invariant used in Sections~\ref{sec:dirichlet}--\ref{sec:counting}.

\subsection{Topology of $D_n$}\label{sec:topology}
\begin{theorem}\label{thm:topD}
The orbit $Y=K\cdot x_0\simeq\SO(n)/T_c$ is a compact complex submanifold of $D_n$ of complex dimension $s_n$, and the inclusion $Y\hookrightarrow D_n$ is a homotopy equivalence. Hence $D_n$ is simply connected, $H^*(D_n;\Z)$ is free and concentrated in even degrees $\le2s_n$, and its total rank and Euler characteristic equal $|W(\SO(n))|$, namely $2^{r-1}r!$ for $n=2r$ and $2^rr!$ for $n=2r+1$.
\end{theorem}
\begin{proof}
$H$ is $\theta$-stable with $H\cap K=T_c$ (Lemma~\ref{lem:H}). By Mostow's decomposition theorem \cite{MostowDec}, $G/H\simeq K\times_{T_c}(\fp\ominus\mathrm{Lie}(A))$, a vector bundle over $K/T_c$ whose zero section is $K\cdot x_0$; so the inclusion is a homotopy equivalence. $Y$ is the closed $K_\C$-orbit of (Section~\ref{part:forms}, \S on the compact cycle), a compact complex submanifold of dimension $s_n$. $T_c\simeq(S^1)^r$ is a maximal torus of $\SO(n)$, so $K/T_c$ is the full flag manifold of $\SO(n)$: it is simply connected, its Bruhat cells are even-dimensional, and their number is $|W(\SO(n))|$.
\end{proof}

For $n=2$, $Y$ is a point; for $n=3$, $Y\simeq S^2$ and $D_3$ has the homotopy type of the $2$-sphere; for $n=4$, $Y\simeq\PP^1\times\PP^1$.

%======================================================================
\section{Fuchsian groups of degree $n$}\label{part:fuchsian}
\subsection{The Cartan projection of $H$ and the pairing defect}\label{sec:defect}
Let $\fa=\{x\in\R^n:\sum x_i=0\}$, $\fa^+=\{x\in\fa:x_1\ge\dots\ge x_n\}$, $\alpha_k(x)=x_k-x_{k+1}$, $\|x\|_\infty=\max|x_i|$. Every $g\in G$ is $k\,e^{\mu(g)}k'$ with $k,k'\in K$ and $\mu(g)\in\fa^+$ unique (Cartan decomposition). The same $\mu$ is defined on $\GL_n(\R)$ (without the trace condition) and on $\PSL_n(\R)$.

\begin{lemma}\label{lem:kassel}
For $g,b,g'\in\GL_n(\R)$, $\|\mu(gbg')-\mu(b)\|_\infty\le\|\mu(g)\|_\infty+\|\mu(g')\|_\infty$.
\end{lemma}
\begin{proof}
$\sigma_i(gbg')\le\sigma_1(g)\sigma_i(b)\sigma_1(g')$, and applied to $b=g^{-1}(gbg')g'^{-1}$, $\sigma_i(b)\le\sigma_1(g^{-1})\sigma_i(gbg')\sigma_1(g'^{-1})$. Now $\log\sigma_1(g)=\mu_1(g)$ and $\log\sigma_1(g^{-1})=-\mu_n(g)$ are at most $\|\mu(g)\|_\infty$.
\end{proof}

\subsubsection{Pairable vectors}
A \emph{pairing} $\pi$ of $\{1,\dots,n\}$ is a set of $r$ disjoint pairs (leaving one index for $n$ odd). Let $V_\pi=\{x\in\fa:x_i=x_{i'}\ \forall\{i,i'\}\in\pi\}$ and $\cP=\bigcup_\pi V_\pi$, the pairable vectors; $\cP$ is a closed cone, invariant under the symmetric group $W$.

\begin{lemma}\label{lem:Vpi}
$\dist_\infty(x,V_\pi)=\frac12\max_{\{i,i'\}\in\pi}|x_i-x_{i'}|$ for $x\in\fa$. Hence
\[
\dist_\infty(x,\cP)=\tfrac12\min_\pi\max_{\{i,i'\}\in\pi}|x_i-x_{i'}|.
\]
\end{lemma}
\begin{proof}
If $y\in V_\pi$, $|x_i-x_{i'}|\le|x_i-y_i|+|y_{i'}-x_{i'}|\le2\|x-y\|_\infty$. Conversely the vector $y$ replacing $x_i,x_{i'}$ by their mean for every pair lies in $V_\pi$ (its sum is unchanged) and $\|x-y\|_\infty=\frac12\max|x_i-x_{i'}|$.
\end{proof}

For $n$ even let $\pi_0=\{\{1,2\},\{3,4\},\dots\}$; for $n=2r+1$ and $0\le j\le r$ let $\pi_j$ pair $\{1,2\},\dots,\{2j-1,2j\}$, leave $2j+1$ alone and pair $\{2j+2,2j+3\},\dots,\{n-1,n\}$.

\begin{proposition}\label{prop:muH}
$\mu(H)=\cP\cap\fa^+$; it equals $V_{\pi_0}\cap\fa^+=\fa^+\cap\bigcap_{k\text{ odd}}\ker\alpha_k$ for $n$ even, and $\bigcup_{j=0}^r V_{\pi_j}\cap\fa^+$ for $n$ odd. In particular $\mu(H)\subset\ker\alpha_1\cup\ker\alpha_{n-1}$.
\end{proposition}
\begin{proof}
For $h=ta\in H$, $\mu(h)=\mu(a)$ since $t\in K$, and the entries of $\mu(a)$ are the $s_k$, each twice, and $s_0$ once, so $\mu(H)\subset\cP\cap\fa^+$. Conversely a decreasing vector whose entries can be paired has its equal entries adjacent, so it lies in $V_{\pi_0}$ ($n$ even) or in some $V_{\pi_j}$ ($n$ odd, $2j+1$ the position of the unpaired entry), and it is $\mu(a)$ for the $a\in A$ with these entries. For the last claim, $\pi_j$ contains $\{1,2\}$ if $j\ge1$ and $\{n-1,n\}$ if $j\le r-1$.
\end{proof}

\begin{definition}
The \emph{pairing defect} of $g\in\PSL_n(\R)$ is $\delta(g)=\dist_\infty(\mu(g),\cP)$.
\end{definition}

\begin{proposition}\label{prop:delta}
\begin{enumerate}
\item $\delta(g)=\dist_\infty(\mu(g),\mu(H))$, and
\[
\delta=\tfrac12\max_{k\text{ odd}}\alpha_k\circ\mu\quad(n\text{ even}),\qquad \delta=\tfrac12\min_{0\le j\le r}\max\{\alpha_k\circ\mu:\ k\text{ odd}\le 2j-1\ \text{or}\ k\text{ even}\ge2j+2\}\quad(n\text{ odd}).
\]
\item $\delta(g^{-1})=\delta(g)$, $\delta(tg)=\delta(g)=\delta(gt)$ for $t\in K$, and $|\delta(gbg')-\delta(b)|\le\|\mu(g)\|_\infty+\|\mu(g')\|_\infty$.
\item $\delta(\exp(sx))=s\,\delta(\exp x)$ for $x\in\fa$, $s\ge0$.
\item For $n=2$, $\delta(g)=\log\sigma_1(g)=\frac12 d_{\Hb}(i,g\cdot i)$.
\end{enumerate}
\end{proposition}
\begin{proof}
(1) For decreasing $x$ and any $y$, $\|x-\sort(y)\|_\infty\le\|x-y\|_\infty$ (sorting is non-expanding for the sup norm), and $\sort(\cP)=\cP\cap\fa^+=\mu(H)$; so the distance to $\cP$ is the distance to $\mu(H)$, and Lemma~\ref{lem:Vpi} applied to $\pi_0$ or to the $\pi_j$ gives the formulas. (2) $\mu(g^{-1})=(-\mu_n,\dots,-\mu_1)$ and $\cP$ is stable under $x\mapsto-x$ and permutations; the rest is Lemma~\ref{lem:kassel} and the fact that $\dist_\infty(\cdot,\cP)$ is $1$-Lipschitz. (3) $\cP$ is a cone and $\sort(sx)=s\sort(x)$. (4) $\mu(g)=(t,-t)$, $t=\log\sigma_1(g)$, and $\delta=\frac12\alpha_1=t$; $g\cdot i$ is at distance $2t$ from $i$.
\end{proof}

\subsection{The properness criterion}\label{sec:criterion}

\begin{lemma}\label{lem:SHS}
A closed subgroup $L\subset G$ acts properly on $G/H$ if and only if $L\cap SHS^{-1}$ is compact for every compact $S\subset G$.
\end{lemma}
\begin{proof}
For $Q=SH/H$, $lQ\cap Q\ne\emptyset$ iff $l\in SHS^{-1}$, and $SHS^{-1}$ is closed. Every compact subset of $G/H$ lies in some $SH/H$ with $S$ compact, since $G\to G/H$ is open and $G$ is locally compact.
\end{proof}

\begin{theorem}\label{thm:criterion}
A closed subgroup $L\subset G$ acts properly on $D_n$ if and only if $L_R=\{l\in L:\delta(l)\le R\}$ is compact for every $R\ge0$. A subgroup $\Gamma\subset G$ is Fuchsian of degree $n$ if and only if $\{\gamma\in\Gamma:\delta(\gamma)\le R\}$ is finite for every $R$; such a $\Gamma$ is automatically discrete.
\end{theorem}
\begin{proof}
Suppose $L_R$ compact for all $R$. If $l=shs'^{-1}\in SHS^{-1}$, Lemma~\ref{lem:kassel} gives $\|\mu(l)-\mu(h)\|_\infty\le2R_S$, $R_S=\max_S\|\mu\|_\infty$, so by Proposition~\ref{prop:delta}(1) $\delta(l)\le2R_S$: $L\cap SHS^{-1}$ is a closed subset of $L_{2R_S}$, hence compact. Conversely suppose $L_R$ not compact for some $R$. For $l\in L_R$ choose $y\in\mu(H)$ with $\|\mu(l)-y\|_\infty\le R$ and $h\in H$ with $\mu(h)=y$; write $l=k_1e^{\mu(l)}k_2$, $h=k_3e^{y}k_4$, $v=\mu(l)-y$. Then
\[
l=k_1e^{v}e^{y}k_2=(k_1e^{v}k_3^{-1})\,h\,(k_4^{-1}k_2)\in SHS^{-1},\qquad S=K\exp\{\|v\|_\infty\le R\}K,
\]
so $L\cap SHS^{-1}\supset L_R$ is not compact, and $L$ does not act properly by Lemma~\ref{lem:SHS}. For a subgroup $\Gamma$ with finite sublevel sets, $\Gamma\cap\{\|\mu\|_\infty\le R\}\subset\Gamma_{R}$ is finite, so $\Gamma$ is discrete.
\end{proof}

\begin{corollary}\label{cor:quotient}
If $\Gamma$ is Fuchsian of degree $n$, its point stabilisers in $D_n$ are finite and $\Gamma\backslash D_n$ is a Hausdorff complex orbifold of dimension $n(n-1)/2$; if $\Gamma$ is torsion-free it is a complex manifold, and if $\Gamma$ is finitely generated it has a torsion-free subgroup of finite index (Selberg).
\end{corollary}
\begin{proof}
Stabilisers are compact and discrete, and a proper action of a discrete group by biholomorphisms of a complex manifold with finite stabilisers gives a complex orbifold, a manifold when the action is free.
\end{proof}

Theorem~\ref{thm:criterion} is the case of $D_n$ of the general criterion of Benoist \cite{Benoist} and Kobayashi \cite{Kob96} for proper actions on reductive homogeneous spaces; the point here is that for $D_n$ the set $\mu(H)$ is explicit (Proposition~\ref{prop:muH}), which turns the criterion into the single function $\delta$. For $n=2$, Proposition~\ref{prop:delta}(4) turns Theorem~\ref{thm:criterion} into the classical statement that a subgroup of $\SL_2(\R)$ acts properly on $\Hb$ iff it is discrete.

\subsection{Obstructions: recurrence and abelian subgroups}\label{sec:obstructions}

\begin{lemma}[recurrence]\label{lem:recurrence}
Let $L\subset G$ be a closed subgroup, $\Gamma\subset L$ a lattice of $L$, and suppose that $L$ contains a non-compact one-parameter subgroup $\{c^t\}$ contained in a conjugate $gHg^{-1}$. Then $\Gamma$ does not act properly on $D_n$.
\end{lemma}
\begin{proof}
Let $\nu$ be the finite $L$-invariant measure on $\Gamma\backslash L$ and $p:L\to\Gamma\backslash L$. As $\Gamma\backslash L$ is a countable union of images of compact sets, there is a compact $C\subset L$ with $\nu(p(C))>0$. Right multiplication by $c=c^1$ preserves $\nu$, so by Poincar\'e recurrence $p(C)c^m\cap p(C)\ne\emptyset$ for infinitely many $m\ge1$: there are $\gamma_m\in\Gamma$ and $c_m,c'_m\in C$ with $\gamma_mc_mc^m=c'_m$, so $\gamma_m=c'_mc^{-m}c_m^{-1}\in(Cg)H(Cg)^{-1}$. If $\Gamma$ acted properly, $\Gamma\cap(Cg)H(Cg)^{-1}$ would be finite (Lemma~\ref{lem:SHS}), some $\gamma$ would equal $\gamma_m$ for infinitely many $m$, and $c^{-m}=c_m'^{-1}\gamma c_m$ would stay in the compact set $C^{-1}\gamma C$, contradicting $c^m\to\infty$.
\end{proof}

\begin{theorem}\label{thm:lattice}
For $n\ge3$ no lattice of $G$ acts properly on $D_n$; in particular $\SL_n(\Z)$ and its finite index subgroups do not.
\end{theorem}
\begin{proof}
Apply Lemma~\ref{lem:recurrence} with $L=G$ and a one-parameter subgroup of $A$, non-compact since $\dim A=n-1-r\ge1$.
\end{proof}

Section~\ref{sec:latticesL} determines exactly which lattices of reductive subgroups act properly: $\SL_n(\Z)$ is not Fuchsian of degree $n$, but, for $n$ even, $\SL_3(\Z)\subset\SL_n(\Z)$ is.

\begin{lemma}[simultaneous normal form]\label{lem:simult}
Let $\Lambda\subset\GL_n(\R)$ be a commutative group of semisimple elements. There is $c\in\GL_n(\R)$ such that every $c^{-1}\lambda c$ is block diagonal, with the same blocks, acting on each block of size one by a real scalar and on each block of size two by $|z|R_{\arg z}$; so $c^{-1}\lambda c=k_\lambda e^{\ell(\lambda)}$ with $k_\lambda$ orthogonal commuting with the diagonal matrix $e^{\ell(\lambda)}$, and $\ell:\Lambda\to\R^n$ is a homomorphism.
\end{lemma}
\begin{proof}
$\C^n$ is the direct sum of the joint eigenspaces $W_\chi$, $\chi:\Lambda\to\C^\times$, and $\overline{W_\chi}=W_{\bar\chi}$. For real $\chi$, $W_\chi$ is defined over $\R$ and $\Lambda$ acts by the real scalar $\chi$; take a real basis. For non-real $\chi$, take a basis $v_1,\dots,v_k$ of $W_\chi$; on $\mathrm{span}_\R(\mathrm{Re}\,v_l,\mathrm{Im}\,v_l)$, $\lambda$ acts by $|\chi(\lambda)|R_{\arg\chi(\lambda)}$ (up to orientation). The entries of $\ell(\lambda)$ are the $\log|\chi(\lambda)|$ with multiplicity.
\end{proof}

\begin{theorem}\label{thm:abelian}
Let $\Gamma$ be Fuchsian of degree $n$ and $\Lambda\subset\Gamma$ a commutative subgroup of semisimple elements. Then $\Lambda$ is virtually free abelian of rank $m\le r$. Conversely, for every $n$ there is $\Lambda\simeq\Z^r$ of $\R$-diagonalisable elements acting properly on $D_n$.
\end{theorem}
\begin{proof}
With Lemma~\ref{lem:simult}, $\mu(\lambda)$ is within $2\|\mu(c)\|_\infty$ of $\sort(\ell(\lambda))$ (Lemma~\ref{lem:kassel}), so $\delta(\lambda)=\dist_\infty(\ell(\lambda),\cP)+O(1)$. The kernel of $\ell$ consists of elements conjugate to orthogonal matrices, a discrete subset of a compact set, hence finite; and $\ell(\Lambda)$ is discrete, since $\ell(\lambda_j)\to0$ forces $c^{-1}\lambda_jc$ into a compact set. So $\ell(\Lambda)\simeq\Z^m$ spans $V$ of dimension $m$ and $\Lambda$ is virtually $\Z^m$. The subspaces $V_\pi$ have dimension $r-1$ ($n$ even) or $r$ ($n$ odd) in $\fa$ of dimension $n-1$. If $m>r$, $\dim V+\dim V_\pi>n-1$, so $V$ contains a line $\R v\subset V_\pi\subset\cP$; as $\ell(\Lambda)$ is a lattice in $V$, infinitely many $\lambda$ have $\dist_\infty(\ell(\lambda),\R v)\le C$, hence $\delta(\lambda)\le C'$, and $\Lambda$ is not proper (Theorem~\ref{thm:criterion}). Conversely, $\cP$ is a finite union of subspaces of dimension $\le r$, and $r+(r-1)=n-1$ for $n$ even, $r+r=n-1$ for $n$ odd, so a generic $V\subset\fa$ of dimension $r$ meets $\cP$ only in $0$; then $\dist_\infty(x,\cP)\ge c\|x\|_\infty$ on $V$, and any lattice of $V$ exponentiates to a proper $\Z^r$.
\end{proof}

\begin{corollary}\label{cor:centraliser}
If $\gamma$ is a regular semisimple element of a Fuchsian group $\Gamma$ of degree $n$, its centraliser $Z_\Gamma(\gamma)$ is virtually $\Z^m$ with $m\le\min(r,\ \text{split rank of }Z_G(\gamma))$. For $n=2,3$ centralisers of regular semisimple elements are virtually cyclic, as for classical Fuchsian groups.
\end{corollary}
\begin{proof}
$Z_G(\gamma)$ is a Cartan subgroup, abelian and made of semisimple elements, and $\ell$ takes values in its split part.
\end{proof}

\subsection{Elements}\label{sec:elements}

\subsubsection{Fixed points}
Call $g\in G$ \emph{$D$-elliptic} if it fixes a point of $D_n$, i.e.\ if it is conjugate into $H$.

\begin{proposition}\label{prop:fixed}
$g$ is $D$-elliptic if and only if $g$ is semisimple and every real eigenvalue has even multiplicity, except, for $n$ odd, exactly one real eigenvalue of odd multiplicity, which is then positive.
\end{proposition}
\begin{proof}
Elements of $H$ are semisimple with eigenvalues $z_k,\bar z_k$ ($k\le r$) and $t>0$ (Lemma~\ref{lem:H}); a real eigenvalue $z_k=\bar z_k$ occurs twice. Conversely, if $g$ is semisimple and its spectrum is pairable in this way, there is an eigenbasis $v_1,\bar v_1,\dots,v_r,\bar v_r,(v_0)$ of $\C^n$ with $v_0$ real (for a real eigenvalue of even multiplicity, choose $v,\bar v$ inside the complexified real eigenspace, linearly independent). The real matrix $c$ with columns $\mathrm{Re}\,v_1,\mathrm{Im}\,v_1,\dots,(v_0)$ maps $\ell_k$ to $\C v_k$ (up to replacing $v_k$ by $\bar v_k$, which changes the sign of $\det c$, as does $v_0\mapsto-v_0$ for $n$ odd); for $n$ even we use the replacement $v_1\leftrightarrow\bar v_1$, for $n$ odd $v_0\mapsto-v_0$, to get $\det c>0$, and rescale to $\det c=1$. Then $c^{-1}gc$ fixes every line $L_k$ of $x_0$, so lies in $H$. For $n$ odd the unpaired eigenvalue $t$ satisfies $t^{m}\cdot(\text{positive})=1$ with $m$ odd, so $t>0$.
\end{proof}

For $n=2$ these are the elliptic elements and $\pm1$. For $n\ge3$ a $D$-elliptic element need not have finite order or bounded powers (the $A$-part): a Fuchsian group of degree $n$ contains no $D$-elliptic element of infinite order (Corollary~\ref{cor:quotient}).

\subsubsection{Asymptotics of powers}
For a Jordan block of size $d$ and eigenvalue $\lambda$ of $g$ (over $\C$), let its labels be $(\log|\lambda|,d-1-2i)$, $0\le i<d$, and let $E(g)$ be the multiset of the $n$ labels of $g$. Label pairs are compared as elements of $\R\times\Z$.

\begin{lemma}\label{lem:powers}
Let $(a_i,b_i)_{1\le i\le n}$ be the labels of $g$. Then $\mu(g^m)=\sort\big(ma_i+b_i\log m\big)_i+O(1)$ as $m\to+\infty$.
\end{lemma}
\begin{proof}
Write $g=c\,\mathrm{diag}(B_1,\dots,B_s)\,c^{-1}$ in real Jordan form. By Lemma~\ref{lem:kassel}, $\mu(g^m)$ is within $2\|\mu(c)\|_\infty$ of $\mu(\mathrm{diag}(B_j^m))$, whose singular values are the union of those of the $B_j^m$ (orthogonal blocks), and sorting a union of perturbed values is non-expanding. A real block $B=J_d(\lambda)$, $\lambda\in\R^\times$, is $\lambda U$ with $U=I+N/\lambda$ unipotent with one Jordan block; for a pair of conjugate eigenvalues $\lambda=\rho e^{i\theta}$, $B=I_d\otimes C+N_d\otimes I_2$ with $C=\rho R_\theta$, so $B=(I_d\otimes C)U$ with $U=I+N_d\otimes C^{-1}$ unipotent, commuting with $I_d\otimes C$, with two Jordan blocks of size $d$ (since $\ker(U-I)=\ker N_d\otimes\R^2$ has dimension $2$ and $(U-I)^{d-1}\ne0=(U-I)^d$). Since $\pm1$ and $I_d\otimes R_{m\theta}$ are orthogonal, $\sigma(B^m)=|\lambda|^m\sigma(U^m)$. It remains to see that a unipotent $u$ with one Jordan block of size $d$ has $\log\sigma_i(u^m)=(d+1-2i)\log m+O(1)$. Let $\tau_d=\mathrm{Sym}^{d-1}:\SL_2(\R)\to\SL_d(\R)$; for the invariant inner product, $\tau_d(\SO(2))\subset\SO(d)$ and $\tau_d(\mathrm{diag}(e^t,e^{-t}))$ is diagonal with entries $e^{(d-1)t},e^{(d-3)t},\dots$, so
\begin{equation}\label{eq:tau}
\mu(\tau_d(h))=\log\sigma_1(h)\cdot(d-1,d-3,\dots,1-d)\qquad(h\in\SL_2(\R)).
\end{equation}
$\tau_d\big(\begin{smallmatrix}1&1\\0&1\end{smallmatrix}\big)$ is unipotent with one Jordan block ($\tau_d$ is irreducible), hence conjugate to $u$, and $\log\sigma_1\big(\begin{smallmatrix}1&m\\0&1\end{smallmatrix}\big)=\log m+O(1/m)$.
\end{proof}

\begin{theorem}\label{thm:cyclic}
Let $g\in G$ have infinite order. Then $\langle g\rangle$ acts properly on $D_n$ if and only if $E(g)$ is not pairable. In that case $\delta(g^m)\ge c\log|m|-C$; if moreover the moduli $(\log|\lambda|)$ are not pairable, $\delta(g^m)\ge c|m|-C$.
\end{theorem}
\begin{proof}
Put $v_i(m)=ma_i+b_i\log m$. By Lemma~\ref{lem:powers}, Lemma~\ref{lem:Vpi} and the invariance of $\cP$ under permutations,
\[
\delta(g^m)=\tfrac12\min_\pi\max_{\{i,i'\}\in\pi}|v_i(m)-v_{i'}(m)|+O(1).
\]
If $E(g)$ is pairable, there is $\pi$ with $(a_i,b_i)=(a_{i'},b_{i'})$ for all its pairs, so $\delta(g^m)$ is bounded for $m>0$; since $g$ has infinite order the $g^m$ are distinct, and $\langle g\rangle$ is not proper. If $E(g)$ is not pairable, each of the finitely many $\pi$ has a pair with $(a_i,b_i)\ne(a_{i'},b_{i'})$, for which $|v_i(m)-v_{i'}(m)|\ge c\log m$, or $\ge cm$ if $a_i\ne a_{i'}$. The same holds for $g^{-1}$, whose labels are the $(-a_i,-b_i)$, a pairable multiset iff $E(g)$ is. Hence $\delta(g^m)\to\infty$ as $|m|\to\infty$.
\end{proof}

\begin{corollary}[degree two]\label{cor:trichotomy}
For $n=2$ and $g\ne\pm1$: $E(g)=\{(\pm\log|\lambda|,0)\}$ (hyperbolic), $\{(0,\pm1)\}$ (parabolic) or $\{(0,0),(0,0)\}$ (elliptic). The first two are not pairable and the third is.
\end{corollary}

\begin{example}\label{ex:elements}
(1) $g=\mathrm{diag}(2,-2,\frac12,-\frac12)\in\SL_4(\R)$ is not $D$-elliptic (two simple real eigenvalues $\pm2$), but $E(g)=\{(\log2,0)^2,(-\log2,0)^2\}$ is pairable: $\langle g\rangle$ is not proper. So for $n\ge4$ non-properness is not detected by fixed points.

(2) A unipotent $u$ with Jordan type $d=(d_1,\dots,d_s)$ has $E(u)=\{0\}\times\nu(d)$, $\nu(d)=\bigsqcup_j\{d_j-1,d_j-3,\dots,1-d_j\}$. By Lemma~\ref{lem:doubled} below, $\langle u\rangle$ is proper iff $d$ is not doubled. In $\SL_4(\R)$ the unipotents of types $(4),(3,1),(2,1,1)$ act properly and those of type $(2,2)$ do not.
\end{example}

\begin{lemma}\label{lem:doubled}
For a partition $d$ of $n$, $\nu(d)$ is pairable if and only if $d$ is doubled: every part has even multiplicity ($n$ even), or every part $\ge2$ has even multiplicity and the part $1$ has odd multiplicity ($n$ odd). The doubled partitions of $n$ are in bijection with the partitions of $\lfloor n/2\rfloor$.
\end{lemma}
\begin{proof}
Let $m(v)$ be the multiplicity of $v$ in $\nu(d)$; it is even in $v$, and for $v\ge2$, $m(v-2)-m(v)=\#\{j:d_j=v-1\}$ (the parts contributing $v-2$ but not $v$ are those with $d_j-1=v-2$). For $n$ even, pairable means all $m(v)$ even, which by these identities is equivalent to all part multiplicities even (and conversely a doubled partition gives every value twice). For $n$ odd, pairable means exactly one $m(v)$ odd; by symmetry it is $m(0)$, so $m(v)$ is even for $v\ne0$; the identities for $v\ge3$ give even multiplicities for the parts $\ge2$, and for $v=2$, $\#\{d_j=1\}=m(0)-m(2)$ is odd. Conversely such partitions give a pairable $\nu(d)$. The bijection is $e\mapsto e\sqcup e$, resp.\ $e\mapsto e\sqcup e\sqcup(1)$.
\end{proof}

\begin{corollary}[torsion]\label{cor:torsion}
Every element of finite order of $G$ is $D$-elliptic. Hence, in a Fuchsian group $\Gamma$ of degree $n$, an element fixes a point of $D_n$ if and only if it has finite order, and every point stabiliser $\Gamma_x$ is a finite abelian group generated by at most $r$ elements, isomorphic to a finite subgroup of $(S^1)^r$. A non-abelian finite subgroup of $G$ fixes no point of $D_n$, although each of its elements does.
\end{corollary}
\begin{proof}
An element of finite order is semisimple with eigenvalues roots of unity; its real eigenvalues are $\pm1$, with multiplicities $m_{\pm}$. Since $\det=1$, $m_-$ is even, and $m_+\equiv n-m_--2(\#\text{non-real pairs})\equiv n\pmod2$: for $n$ even both are even, for $n$ odd exactly $m_+$ is odd, and Proposition~\ref{prop:fixed} applies. In $\Gamma$ a $D$-elliptic element lies in a finite stabiliser (Corollary~\ref{cor:quotient}), hence has finite order. $\Gamma_x=\Gamma\cap gHg^{-1}$ is a finite subgroup of $T_c\times A$; its projection to the vector group $A$ is a finite subgroup of $\R^{n-1-r}$, hence trivial, so $\Gamma_x\subset gT_cg^{-1}\simeq(S^1)^r$. Finally a group fixing a point lies in a conjugate of the abelian group $H$.
\end{proof}

For instance the rotation group $S_4$ of the cube, realised by signed permutation matrices in $\SL_3(\Z)$, fixes no point of $D_3$. In degree two finite subgroups of Fuchsian groups are cyclic and fix a point; in degree $n$ they are abelian of rank $\le r$ as soon as they fix a point, and need not fix one.

\subsubsection{Translation length and the trichotomy}
Let $\lambda(g)\in\fa^+$ be the Jordan projection: the logarithms of the moduli of the eigenvalues, in decreasing order.

\begin{proposition}\label{prop:translation}
$\ell_\delta(g):=\lim_{m\to\infty}\delta(g^m)/m$ exists and equals $\dist_\infty(\lambda(g),\cP)$. It is invariant under conjugation, $\ell_\delta(g^k)=|k|\ell_\delta(g)$, and for $n=2$, $\ell_\delta(g)=\log|\lambda|$ is half the translation length of $g$ on $\Hb$.
\end{proposition}
\begin{proof}
By Lemma~\ref{lem:powers}, $\mu(g^m)=\sort(ma_i+b_i\log m)+O(1)$ with $(a_i)$ the entries of $\lambda(g)$; since $\dist_\infty(\cdot,\cP)$ is $1$-Lipschitz and homogeneous, $\delta(g^m)/m=\dist_\infty(\lambda(g),\cP)+O(\log m/m)$. Conjugation changes $\delta(g^m)$ by $O(1)$, and $\lambda(g^{-1})=-w_0\lambda(g)$.
\end{proof}

\begin{definition}
An element $g$ of infinite order is \emph{$D$-loxodromic} if $\ell_\delta(g)>0$, \emph{$D$-parabolic} if $\ell_\delta(g)=0$ and $E(g)$ is not pairable, and \emph{$D$-neutral} if $E(g)$ is pairable.
\end{definition}

\begin{corollary}[trichotomy]\label{cor:trichotomy2}
In a Fuchsian group of degree $n$ every element is of finite order, $D$-loxodromic ($\delta(\gamma^m)\asymp|m|$) or $D$-parabolic ($\delta(\gamma^m)\asymp\log|m|$). For $n=2$ these are the elliptic, hyperbolic and parabolic elements.
\end{corollary}
\begin{proof}
A $D$-neutral element of infinite order generates a non-proper group (Theorem~\ref{thm:cyclic}). For a $D$-parabolic element the moduli are pairable, so the linear terms cancel in some pairing and $\delta(\gamma^m)=O(\log m)$, while the proof of Theorem~\ref{thm:cyclic} gives $\delta(\gamma^m)\ge c\log m-C$.
\end{proof}

A unipotent element is $D$-parabolic or $D$-neutral according as its Jordan type is not doubled or doubled (Example~\ref{ex:elements}).

\subsubsection{Integral elements}
\begin{proposition}\label{prop:arith}
Let $K$ be a number field of degree $n$ with $r_1$ real places, $\varepsilon\in\mathcal O_K^\times$ of infinite order and of norm $1$, and $\gamma_\varepsilon\in\SL_n(\Z)$ the matrix of multiplication by $\varepsilon$ on a $\Z$-basis of an order containing $\varepsilon$.
\begin{enumerate}
\item If $r_1\le1$, $\gamma_\varepsilon$ is $D$-elliptic and $\langle\gamma_\varepsilon\rangle$ is not proper on $D_n$. Its fixed points are CM points of $K$ (Theorem~\ref{thm:cmpoints}).
\item If $r_1\ge2$, there are such $\varepsilon$, in every order of $K$, for which $\langle\gamma_\varepsilon\rangle$ is Fuchsian of degree $n$, with $\delta(\gamma_\varepsilon^m)\ge c|m|$.
\end{enumerate}
\end{proposition}
\begin{proof}
$\gamma_\varepsilon$ is semisimple with eigenvalues the conjugates $\sigma(\varepsilon)$. (1) The complex conjugates come in pairs and $r_1\le1$ leaves at most one real eigenvalue, of multiplicity one, so Proposition~\ref{prop:fixed} applies; the fixed point is made of eigenlines of $\gamma_\varepsilon$, which are stable under all of $\Q[\gamma_\varepsilon]$. (2) By Dirichlet's theorem the vectors $(\log|\sigma_v(\varepsilon)|)_v$, over the units of an order, form a lattice of full rank in the hyperplane $\sum_v n_v y_v=0$ ($n_v=1$ or $2$). For distinct places $v\ne v'$ the condition $y_v=y_{v'}$ cuts this hyperplane in a proper subspace (the vector $n_{v'}e_v-n_ve_{v'}$ is in the hyperplane and not in it), so a lattice point $y$ avoids all of them. For the corresponding $\varepsilon^2$ (norm $1$), the moduli of the eigenvalues are the $e^{2y_v}$, with the complex ones doubled and the $r_1$ real ones simple and distinct from all others: there are $r_1\ge2$ unpaired values, which is not pairable ($r_1\equiv n\bmod2$, so $r_1\ge3$ if $n$ is odd). Theorem~\ref{thm:cyclic} applies.
\end{proof}

\subsection{Reductive subgroups and the subgroups $\SL_2(\R)$}\label{sec:reductive}
A subgroup $L\subset G$ is \emph{reductive} if it is the group of real points of a reductive algebraic subgroup of $\SL_n$ (finitely many components). By Mostow's theorem \cite{Mostow}, $L$ is conjugate to a self-adjoint subgroup ($L^T=L$); then $L=K_L\exp(\fa_L)K_L$ with $K_L=L\cap K$ and $\fa_L$ a maximal abelian subspace of $\fl\cap\mathrm{Sym}_n(\R)$, which after conjugation by $K$ is contained in $\fa$, and every symmetric element of $\fl$ is $K_L$-conjugate into $\fa_L$. An element of $\fl$ is \emph{hyperbolic} if it is conjugate to a symmetric element of $\fl$.

\begin{theorem}\label{thm:reductive}
A reductive $L\subset G$ acts properly on $D_n$ if and only if $\fa_L\cap\cP=\{0\}$, i.e.\ if and only if no non-zero hyperbolic element of $\fl$ has a pairable spectrum. In that case every discrete subgroup of $L$ is Fuchsian of degree $n$, and $\delta(l)\ge c\|\mu(l)\|_\infty$ on $L$.
\end{theorem}
\begin{proof}
For $l=k\exp(x)k'$ with $k,k'\in K_L\subset K$ and $x\in\fa_L\subset\fa$, $\mu(l)=\sort(x)$ and $\delta(l)=\dist_\infty(x,\cP)$. If $0\ne x\in\fa_L\cap\cP$, $\delta(\exp(sx))=0$ for all $s$ and $L_0$ is not compact. If $\fa_L\cap\cP=0$, then since $\cP$ is a closed cone, $\dist_\infty(x,\cP)\ge c\|x\|_\infty$ on $\fa_L$, so $L_R\subset K_L\exp\{\|x\|_\infty\le R/c\}K_L$ is compact. Conclude by Theorem~\ref{thm:criterion}. The spectrum of $x\in\fa_L$ is its set of entries.
\end{proof}

Up to $\GL_n(\R)$-conjugacy, the homomorphisms $\SL_2(\R)\to\SL_n(\R)$ are the $\tau_d=\bigoplus_j\tau_{d_j}$, $d$ a partition of $n$, since every finite-dimensional real representation of $\mathfrak{sl}_2(\R)$ is a sum of the absolutely irreducible $\mathrm{Sym}^{d_j-1}$. Let $L_d=\tau_d(\SL_2(\R))$.

\begin{corollary}\label{cor:sl2}
$L_d$ acts properly on $D_n$ if and only if $d$ is not doubled (Lemma~\ref{lem:doubled}); then $\delta(\tau_d(h))=\delta_d\cdot\frac12d_{\Hb}(i,h\cdot i)$ with $\delta_d=\dist_\infty(\nu(d),\cP)>0$. The number of conjugacy classes of non-trivial $L_d$ acting properly is $p(n)-p(\lfloor n/2\rfloor)$. For every Fuchsian group $\Gamma_0\subset\SL_2(\R)$, $\tau_d(\Gamma_0)$ is Fuchsian of degree $n$; and $\tau_d(\SL_2(\Z))\subset\SL_n(\Z)$ in the monomial bases.
\end{corollary}
\begin{proof}
With orthonormal bases adapted to \eqref{eq:tau}, $\fa_{L_d}=\R\,\nu(d)$, so Theorem~\ref{thm:reductive} and Lemma~\ref{lem:doubled} give the criterion, and $\delta(\tau_d(h))=\log\sigma_1(h)\,\delta_d$ by Proposition~\ref{prop:delta}(3). The trivial partition $(1^n)$ is doubled, so the count is $(p(n)-1)-(p(\lfloor n/2\rfloor)-1)$. The kernel of $\tau_d$ is in $\{\pm1\}$ and $L_d$ is closed, so $\tau_d(\Gamma_0)$ is discrete in $L_d$. $\mathrm{Sym}^{d-1}$ of an integral matrix is integral on the monomials $x^{d-1-i}y^i$.
\end{proof}

\begin{example}
$n=3$: $(3)$ and $(2,1)$ act properly, with $\delta_{(3)}=1$ and $\delta_{(2,1)}=\frac12$. $n=4$: $(4),(3,1),(2,1,1)$ do, $(2,2)$ does not. $n=5$: of the $7$ partitions, all but $(2,2,1)$ and $(1^5)$.
\end{example}

So Fuchsian groups of degree $n$ are abundant inside $\SL_n(\Z)$: $\tau_d(\Gamma_0)$ for every finite index $\Gamma_0\subset\SL_2(\Z)$ and every non-doubled $d$, although $\SL_n(\Z)$ itself is not one.

\subsection{Lattices of reductive subgroups}\label{sec:latticesL}

\begin{theorem}\label{thm:latticeL}
Let $L\subset G$ be reductive and $\Gamma$ a lattice of $L$. Then $\Gamma$ is Fuchsian of degree $n$ if and only if $L$ acts properly on $D_n$, i.e.\ if and only if $\fa_L\cap\cP=\{0\}$.
\end{theorem}
\begin{proof}
If $L$ acts properly, so does its discrete subgroup $\Gamma$. If not, there is $0\ne X\in\fa_L\cap\cP$ (Theorem~\ref{thm:reductive}). $X$ is diagonal with pairable entries, so the one-parameter group $\exp(tX)$ is diagonal with positive entries whose multiplicities are even (and one odd for $n$ odd): ordering the basis so that equal entries are in consecutive pairs, a single permutation matrix $w$ (with a sign to have $\det w=1$) conjugates all $\exp(tX)$ into $A$. So $L$ contains the non-compact one-parameter group $\exp(\R X)\subset wAw^{-1}\subset wHw^{-1}$, and Lemma~\ref{lem:recurrence} applies.
\end{proof}

This contains Theorem~\ref{thm:lattice} ($L=G$, $\fa\cap\cP\ne0$ for $n\ge3$) and turns every proper reductive subgroup into a source of Fuchsian groups of degree $n$ with finite covolume in it.

\begin{corollary}[examples]\label{cor:latticeexamples}
Embed groups block-diagonally, completed by the identity.
\begin{enumerate}
\item \emph{Real hyperbolic lattices.} For $1\le k\le n-1$, $\SO(1,k)$ acts properly on $D_n$; every lattice of $\SO(1,k)$, i.e.\ the fundamental group of every finite volume hyperbolic $k$-orbifold, is Fuchsian of degree $n$. In particular Kleinian groups are Fuchsian of degree $4$ through $\PSL_2(\C)\simeq\SO(1,3)^\circ$, and $\SO(f)(\Z)\subset\SL_n(\Z)$ is Fuchsian of degree $n$ for every integral quadratic form $f$ of signature $(1,n-1)$.
\item \emph{A higher rank lattice.} $\SL_3(\R)$ acts properly on $D_n$ if and only if $n$ is even. Hence $\SL_3(\Z)\subset\SL_n(\Z)$ is Fuchsian of degree $n$ for $n$ even, not for $n$ odd. $\SL_m(\R)$, $m\ge4$, never acts properly.
\item \emph{Non-examples.} $\SO(p,q)$ with $p,q\ge2$, the realifications of $\mathrm{SU}(1,m)$, $\SL_2(\C)$ and $\mathrm{Sp}(1,m)$, and $\SL_2(\R)^m$, $m\ge2$, do not act properly. So no lattice of these groups is Fuchsian of degree $n$: neither Hilbert modular groups $\SL_2(\mathcal O_F)\subset\SL_{2m}(\Z)$, $[F:\Q]=m\ge2$, nor products of Fuchsian groups, nor Kleinian groups embedded through $\SL_2(\C)\subset\SL_4(\R)$.
\end{enumerate}
\end{corollary}
\begin{proof}
In each case $\fa_L$ is explicit and we test $\fa_L\cap\cP$ on multisets. (1) $\fa_L=\R(1,0,\dots,0,-1,0,\dots)$: the multiset $\{x,-x,0^{n-2}\}$, $x\ne0$, has two values of multiplicity one, so it is not pairable for any parity of $n$. Lattices of $\SO(1,k)$ are the orbifold groups; $\SO(1,3)^\circ\simeq\PSL_2(\C)$; $\SO(f)(\Z)$ is a lattice of $\SO(f)(\R)\simeq\SO(1,n-1)$ (Borel--Harish-Chandra). (2) $\fa_L=\{(x_1,x_2,x_3,0^{n-3}):\sum x_i=0\}$. For $n$ odd, $(t,t,-2t,0^{n-3})$ is pairable ($-2t$ alone). For $n$ even, if $x$ is pairable every value has even multiplicity; the number of zeros $n-3+\#\{x_i=0\}$ is even, so one or three $x_i$ vanish; three gives $x=0$, and one, say $x_3=0$, gives $x_2=-x_1$, which has even multiplicity only if $x_1=x_2$, i.e.\ $x=0$. For $m\ge4$, $(t,t,-t,-t,0^{n-4})\in\fa_L$ is pairable. (3) Each group contains a symmetric element with eigenvalues $e^{\pm t}$ each twice and $1$ elsewhere: in $\SO(p,q)$ take two hyperbolic planes, in the realifications of $\mathrm{SU}(1,m)$, $\SL_2(\C)$, $\mathrm{Sp}(1,m)$ realify a complex (or quaternionic) diagonal $\mathrm{diag}(e^t,1,\dots,e^{-t})$, and in $\SL_2(\R)^m$ take $(\mathrm{diag}(e^t,e^{-t}),\mathrm{diag}(e^t,e^{-t}),1,\dots)$. Such a vector is pairable. Hilbert modular groups are lattices of $\SL_2(\R)^m$ embedded through $F\otimes\R\simeq\R^m$, and Theorem~\ref{thm:latticeL} applies.
\end{proof}

So in degree $n$ the Fuchsian groups include arithmetic lattices of real rank two ($\SL_3(\Z)$ for $n$ even), and the abelian bound of Theorem~\ref{thm:abelian} is the only constraint of this kind: the split rank of $\SL_3$ is $2\le r$.

\subsubsection{Cocompact arithmetic Fuchsian groups of degree $n$}
Let $B$ be an indefinite quaternion algebra over $\Q$, $\mathcal O$ an order, $\mathcal O^1$ its group of units of reduced norm $1$, $B^0$ the pure quaternions and $\Lambda=\mathcal O\cap B^0$. Then $\mathcal O^1\subset(B\otimes\R)^1\simeq\SL_2(\R)$ is a Fuchsian group, cocompact if and only if $B$ is a division algebra \cite{Katok}. For $m\ge0$ let $\mathrm{Harm}_m$ be the space of polynomials of degree $m$ on $B^0$ that are harmonic for the reduced norm, and $\Lambda_m$ those with integral coefficients in a $\Z$-basis of $\Lambda$.

\begin{theorem}\label{thm:quaternion}
Let $d=(2m_1+1,\dots,2m_s+1)$ be a non-doubled partition of $n$ into odd parts. The representation $\rho_d=\bigoplus_j\mathrm{Harm}_{m_j}$ of $\mathcal O^1$ by $u\mapsto(P\mapsto P\circ\mathrm{Ad}(u)^{-1})$ preserves the lattice $\bigoplus_j\Lambda_{m_j}$ and has determinant one, so $\rho_d(\mathcal O^1)\subset\SL_n(\Z)$; over $\R$ it is conjugate to $\tau_d$. Hence $\rho_d(\mathcal O^1)$ is a Fuchsian group of degree $n$ inside $\SL_n(\Z)$, a lattice of $L_d$, cocompact in $L_d$ when $B$ is a division algebra.
\end{theorem}
\begin{proof}
For $u\in\mathcal O^1$, $u^{-1}=\bar u\in\mathcal O$, so $\mathrm{Ad}(u)$ preserves $\mathcal O$ and $B^0$, hence $\Lambda$, and it preserves the reduced norm; so it acts on polynomials on $B^0$ preserving integrality, degree and harmonicity (the Laplacian of the reduced norm is defined over $\Q$), and $\Lambda_m$ is a lattice in $\mathrm{Harm}_m(\Q)$. The determinant is a continuous character of the connected group $(B\otimes\R)^1\simeq\SL_2(\R)$, hence $1$. Over $\C$, $\mathrm{Harm}_m$ is the irreducible representation of dimension $2m+1$ of $\SO(3,\C)$, so over $\R$ it is the irreducible representation $\mathrm{Sym}^{2m}=\tau_{2m+1}$ of $\SL_2(\R)$ through $\SL_2(\R)\to\SO(B^0\otimes\R)^\circ$; hence $\rho_d\simeq\tau_d$. The kernel is $\{\pm1\}$ and $\rho_d(\mathcal O^1)$ is a lattice of $L_d$, cocompact if $\mathcal O^1$ is. Corollary~\ref{cor:sl2} gives properness.
\end{proof}

For $d=(3)$ this is the classical embedding of a quaternion group into $\SO(\Lambda,\mathrm{nrd})\subset\SL_3(\Z)$; it gives compact quotients $\rho_{(3)}(\mathcal O^1)\backslash L_{(3)}$ inside the non-compact complex orbifolds $\rho_{(3)}(\mathcal O^1)\backslash D_3$.

\subsection{Dominated groups and deformation spaces}\label{sec:anosov}
Let $\Gamma_0$ be finitely generated with a word length $|\cdot|$. A representation $\rho:\Gamma_0\to\PSL_n(\R)$ is \emph{$k$-dominated} if $\alpha_k(\mu(\rho(\gamma)))\ge c|\gamma|-C$ for some $c,C>0$ and all $\gamma$. By Bochi--Potrie--Sambarino \cite{BPS} (see also \cite{KLP,GGKW}) this is equivalent to $\rho$ being $P_k$-Anosov, and since $\alpha_{n-k}(\mu(g))=\alpha_k(\mu(g^{-1}))$, $k$-dominated is equivalent to $(n-k)$-dominated.

\begin{theorem}\label{thm:dominated}
Let $\rho$ be $k$-dominated, with $k$ odd if $n$ is even, and $k$ odd with $k\le r$ if $n$ is odd. Then $\delta(\rho(\gamma))\ge\frac12(c|\gamma|-C)$: $\rho$ has finite kernel and $\rho(\Gamma_0)$ is Fuchsian of degree $n$.
\end{theorem}
\begin{proof}
For $n$ even, $\delta\ge\frac12\alpha_k\circ\mu$ by Proposition~\ref{prop:delta}(1). For $n$ odd put $k'=n-k$, even and $\ge r+1>k$. Every pairing $\pi_j$ contains $\{k,k+1\}$ (when $k\le2j-1$) or $\{k',k'+1\}$ (when $k'\ge2j+2$): otherwise $2j\le k-1$ and $2j\ge k'$, so $k'<k$. Hence $\delta(\rho(\gamma))\ge\frac12\min(\alpha_k,\alpha_{k'})(\mu(\rho(\gamma)))\ge\frac12(c|\gamma|-C)$. Finite sublevel sets give a finite kernel and properness (Theorem~\ref{thm:criterion}).
\end{proof}

\begin{proposition}[sharpness]\label{prop:sharp}
For $n=5$, $\tau_{(2,2,1)}\circ\rho_0$, $\rho_0$ a cocompact Fuchsian representation, is $2$-dominated (and $3$-dominated) but not Fuchsian of degree $5$. For $n=4$, $\tau_{(2,2)}\circ\rho_0$ is $2$-dominated and not Fuchsian of degree $4$.
\end{proposition}
\begin{proof}
$\nu(2,2,1)=(1,1,0,-1,-1)$ has $\alpha_2=\alpha_3=1$ and lies in $V_{\pi_1}$; $\nu(2,2)=(1,1,-1,-1)$ has $\alpha_2=2$ and lies in $V_{\pi_0}$. Multiply by $\log\sigma_1(\rho_0(\gamma))\ge c|\gamma|-C$ (\v{S}varc--Milnor) and apply Corollary~\ref{cor:sl2}.
\end{proof}

\begin{lemma}\label{lem:oddgap}
If $x\in\fa^+\smallsetminus\cP$ is symmetric ($x_i=-x_{n+1-i}$), then $\alpha_k(x)>0$ for some odd $k$, and for $n$ odd for some odd $k\le r$.
\end{lemma}
\begin{proof}
For $n$ even, $x\notin V_{\pi_0}$. For $n$ odd, symmetry gives $\alpha_{n-k}(x)=\alpha_k(x)$. If $\alpha_k(x)=0$ for all odd $k\le r$, then $\alpha_{k'}(x)=0$ for all even $k'\ge r+1$; take $j=\lceil(r-1)/2\rceil$, so that $2j-1\le r$ and $2j+2\ge r+1$: all pairs of $\pi_j$ have zero gap and $x\in V_{\pi_j}\subset\cP$.
\end{proof}

\begin{theorem}\label{thm:nbhd}
Let $S$ be a closed surface of genus $\ge2$, $\rho_0:\pi_1S\to\SL_2(\R)$ discrete and faithful with cocompact image, and $d$ a non-doubled partition of $n$. There is a neighbourhood $U$ of $\tau_d\circ\rho_0$ in $\mathrm{Hom}(\pi_1S,\PSL_n(\R))$ consisting of representations with finite kernel whose images are Fuchsian of degree $n$; $U$ can be taken invariant under conjugation and contains $\tau_d\circ\rho$ for all $\rho$ near $\rho_0$.
\end{theorem}
\begin{proof}
$\mu(\tau_d\rho_0(\gamma))=\log\sigma_1(\rho_0(\gamma))\,\nu(d)$, and $\log\sigma_1(\rho_0(\gamma))=\frac12d_{\Hb}(i,\rho_0(\gamma)i)\ge c|\gamma|-C$. By Lemma~\ref{lem:oddgap} and Lemma~\ref{lem:doubled}, $\nu(d)$ has a positive gap $\alpha_k$ at an admissible $k$, so $\tau_d\circ\rho_0$ is $k$-dominated, i.e.\ $P_k$-Anosov. Anosov representations form an open set \cite{Labourie,GW}, and Theorem~\ref{thm:dominated} applies to all of them.
\end{proof}

\begin{corollary}[Hitchin components]\label{cor:hitchin}
Every representation in the Hitchin component $\Hit_n(S)\subset\mathrm{Hom}(\pi_1S,\PSL_n(\R))/\PSL_n(\R)$ is faithful with image a Fuchsian group of degree $n$. $\Hit_n(S)$ is homeomorphic to $\R^{(n^2-1)(2g-2)}$ \cite{Hitchin}. Thus the deformation theory of Fuchsian groups, lost for lattices by Theorem~\ref{thm:lattice} and rigidity, persists in degree $n$, with $\Hit_2(S)=\mathcal T(S)$.
\end{corollary}
\begin{proof}
Hitchin representations are Borel-Anosov, discrete and faithful (Labourie \cite{Labourie}), hence $1$-dominated, and $k=1$ is admissible for every $n$.
\end{proof}

\begin{corollary}[integral examples]\label{cor:thin}
There are infinitely many Zariski dense surface subgroups of $\SL_3(\Z)$ \cite{LRT} and of $\SL_{2k+1}(\Z)$, $k\ge1$ \cite{LT}, lying in Hitchin components; they are Fuchsian of degree $3$, resp.\ $2k+1$, while $\SL_n(\Z)$ is not.
\end{corollary}

\begin{theorem}[Schottky groups of degree $n$]\label{thm:schottky}
For every $k\ge1$ the set of $(g_1,\dots,g_k)\in G^k$ that freely generate a Fuchsian group of degree $n$, with $\delta$ growing linearly in the word length, has non-empty interior.
\end{theorem}
\begin{proof}
Let $\rho_0:F_k\to\SL_2(\R)$ be a Schottky representation: discrete, faithful, convex cocompact, so that $\log\sigma_1(\rho_0(\gamma))=\frac12d_{\Hb}(i,\rho_0(\gamma)i)\ge c|\gamma|-C$. Then $\tau_n\circ\rho_0$ is $1$-dominated since $\alpha_1(\nu(n))=2$, hence $P_1$-Anosov; Anosov representations form an open subset of $\mathrm{Hom}(F_k,G)=G^k$ \cite{Labourie,GW}, all $1$-dominated, and Theorem~\ref{thm:dominated} gives properness and finite kernel, i.e.\ trivial kernel since $F_k$ is torsion-free.
\end{proof}

\begin{proposition}[properness is not open]\label{prop:notopen}
The set of $g\in\SL_4(\R)$ such that $\langle g\rangle$ is Fuchsian of degree $4$ is neither open nor closed in $G$.
\end{proposition}
\begin{proof}
$g_0=\begin{psmallmatrix}1&1\\0&1\end{psmallmatrix}\oplus I_2$ has labels $(0,1),(0,-1),(0,0),(0,0)$, not pairable, so $\langle g_0\rangle$ is proper (Theorem~\ref{thm:cyclic}). For $\varepsilon\ne0$, $g_\varepsilon=\begin{psmallmatrix}e^\varepsilon&1\\0&e^{-\varepsilon}\end{psmallmatrix}\oplus\mathrm{diag}(e^\varepsilon,e^{-\varepsilon})$ is semisimple with labels $(\varepsilon,0)^2,(-\varepsilon,0)^2$, pairable, so $\langle g_\varepsilon\rangle$ is not proper, and $g_\varepsilon\to g_0$. Conversely $h_\varepsilon=\mathrm{diag}(e^{1+\varepsilon},e^{1},e^{-1},e^{-1-\varepsilon})$ generates a proper group for $\varepsilon\ne0$ (moduli not pairable) and tends to $h_0$, whose moduli are pairable.
\end{proof}

Thus the parabolic elements are where properness fails to be open; on the dominated (Anosov) locus it is open by Theorem~\ref{thm:nbhd}.

\begin{proposition}[products]\label{prop:products}
Let $n\ge4$ and $\Gamma_1,\Gamma_2\subset\SL_2(\R)$ cocompact Fuchsian groups, embedded in the first two diagonal blocks of $\SL_n(\R)$. Then $\Gamma_1\times\Gamma_2$ is not Fuchsian of degree $n$, although it acts properly on each polydisc component of the fibre of Proposition~\ref{prop:polydisc} that it preserves.
\end{proposition}
\begin{proof}
For $(\gamma_1,\gamma_2)$, $\mu$ is the sorted vector of $\pm t_1,\pm t_2$ and $n-4$ zeros, $t_k=\log\sigma_1(\gamma_k)=\frac12d_{\Hb}(i,\gamma_ki)$. Replacing $t_1,t_2$ by their mean gives a pairable vector, so $\delta\le\frac12|t_1-t_2|$. If every point of $\Hb$ is within $D$ of $\Gamma_k i$, then for every $T>0$ there are $\gamma_k$ with $|d_{\Hb}(i,\gamma_ki)-2T|\le D$, so infinitely many pairs with $\delta\le D/2$. On the fibre $\Hb\times\Hb\times\cdots$ the group acts through $\Gamma_1\times\Gamma_2$ on the first two factors, properly.
\end{proof}

\subsection{Low degrees}\label{sec:low}

\begin{proposition}\label{prop:lowdelta}
Write $\alpha_k$ for $\alpha_k\circ\mu$. Then
\[
\delta=\tfrac12\min(\alpha_1,\alpha_2)\ (n=3),\qquad\delta=\tfrac12\max(\alpha_1,\alpha_3)\ (n=4),\qquad\delta=\tfrac12\min\big(\max(\alpha_2,\alpha_4),\max(\alpha_1,\alpha_4),\max(\alpha_1,\alpha_3)\big)\ (n=5).
\]
\end{proposition}
\begin{proof}
Proposition~\ref{prop:delta}(1) with the pairings $\pi_0,\pi_1$ ($n=3$), $\pi_0$ ($n=4$), $\pi_0,\pi_1,\pi_2$ ($n=5$).
\end{proof}

\begin{corollary}[degree three]\label{cor:deg3}
A subgroup $\Gamma\subset\SL_3(\R)$ is Fuchsian of degree $3$ if and only if it is $P_1$-divergent: $\alpha_1(\mu(\gamma))=\log(\sigma_1/\sigma_2)(\gamma)\to\infty$ as $\gamma\to\infty$ in $\Gamma$. In particular Hitchin representations, groups dividing a strictly convex domain of $\R\PP^2$, lattices of $\SO(2,1)$ and of the block $\SL_2(\R)$, and the quaternion groups $\rho_{(3)}(\mathcal O^1)\subset\SL_3(\Z)$ are Fuchsian of degree $3$, while groups dividing a triangle are not.
\end{corollary}
\begin{proof}
$\alpha_2(\mu(\gamma))=\alpha_1(\mu(\gamma^{-1}))$ and $\Gamma=\Gamma^{-1}$, so $\{\min(\alpha_1,\alpha_2)\le R\}$ is finite iff $\{\alpha_1\le R\}$ is. A group dividing a strictly convex domain of $\R\PP^2$ is the holonomy of a convex projective structure on a closed surface \cite{Benoist1}, and these holonomies form the Hitchin component \cite{ChG}, so Corollary~\ref{cor:hitchin} applies, the lattices are covered by Corollary~\ref{cor:latticeexamples} and Theorem~\ref{thm:quaternion}; a group dividing a triangle is virtually a diagonal $\Z^2$, excluded by Theorem~\ref{thm:abelian} ($r=1$).
\end{proof}

\subsubsection{Proper reductive subgroups in degrees three and four}
\begin{theorem}\label{thm:class3F}
A connected reductive subgroup $L\subset\SL_3(\R)$ acts properly on $D_3$ if and only if it is compact, or conjugate to the block $\SL_2(\R)$, to $\SO(2,1)^\circ$, or to $T\cdot\exp(\R X)$ with $T$ a compact torus and $X$ a symmetric matrix with three distinct eigenvalues commuting with $T$. In particular $d(L)=\dim L/K_L\le2$, and every Fuchsian group of degree $3$ which is a lattice in a reductive subgroup is virtually a lattice of $\SL_2(\R)$ (a classical Fuchsian group) or virtually cyclic.
\end{theorem}
\begin{proof}
For $n=3$, $\cP\cap\fa$ is the union of the three lines $\{x_i=x_j\}$ in the plane $\fa$, so by Theorem~\ref{thm:reductive} $L$ is proper iff $\dim\fa_L\le1$ and a generator of $\fa_L$ has distinct entries. The simple subalgebras of $\mathfrak{sl}_3(\R)$ are $\mathfrak{so}(3)$, the images of $\mathfrak{sl}_2(\R)$ (partitions $(2,1)$ and $(3)$, by Jacobson--Morozov and Corollary~\ref{cor:sl2}) and $\mathfrak{sl}_3(\R)$: a simple real Lie algebra with a faithful $3$-dimensional real representation has dimension $\le8$, $\mathfrak{sl}_2(\C)$ has no faithful real representation of dimension $3$ (its non-trivial irreducible real representations have dimension $\ge4$), a subalgebra of dimension $8$ is $\mathfrak{sl}_3(\R)$, and no sum of two simple ideals acts faithfully on $\R^3$ (that would need dimension $\ge4$). Now let $\fl=\mathfrak s\oplus\mathfrak z$. If $\mathfrak s=\mathfrak{sl}_3$, $L$ is not proper. If $\mathfrak s$ is the block $\mathfrak{sl}_2$, its centraliser is $\R\,\mathrm{diag}(1,1,-2)$, split, which would raise the real rank to $2$; so $\fl=\mathfrak s$, proper with $\fa_L=\R(1,0,-1)$ after sorting. If $\mathfrak s=\mathfrak{so}(2,1)$ (partition $(3)$), it is absolutely irreducible, so $\mathfrak z=0$, and $\fa_L=\R(1,0,-1)$. If $\mathfrak s=\mathfrak{so}(3)$, $\mathfrak z=0$ and $L$ is compact. If $\mathfrak s=0$, $L$ is a torus $T\exp(\fa_L)$ and the criterion is the stated one. In all proper cases $d(L)\le2$, with equality for the two $\SL_2$'s, whose lattices are classical Fuchsian groups; lattices of a torus with $\dim\fa_L=1$ are virtually cyclic.
\end{proof}

So for $n=3$ the groups that are lattices in reductive subgroups have $\mathrm{cd}\le2$, while Theorem~\ref{thm:cd} allows $3$; whether some Fuchsian group of degree $3$ has cohomological dimension $3$ remains open.

\begin{proposition}\label{prop:crit4}
A reductive $L\subset\SL_4(\R)$ acts properly on $D_4$ if and only if no non-zero hyperbolic element of $\fl$ is conjugate to $\mathrm{diag}(t,t,-t,-t)$. Its real rank is then at most $2$.
\end{proposition}
\begin{proof}
For $n=4$, $\cP\cap\fa=\bigcup_\pi V_\pi$ is the union of the three lines spanned by $(1,1,-1,-1)$, $(1,-1,1,-1)$, $(1,-1,-1,1)$, the $W$-orbit of $\mathrm{diag}(1,1,-1,-1)$; apply Theorem~\ref{thm:reductive}, and Theorem~\ref{thm:abelian} for the rank.
\end{proof}

Thus $\SL_3(\R)$, $\SO(1,3)$ and the $\SL_2$'s of types $(4),(3,1),(2,1,1)$ are proper in degree $4$, while $\mathrm{Sp}_4(\R)$, $\SO(2,2)$, $\SL_2(\R)\times\SL_2(\R)$ and $\SL_2(\C)$ (realified) are not: each contains $\mathrm{diag}(t,t,-t,-t)$.

\subsubsection{The domain $D_3$}
By (Section~\ref{part:forms}), $D_3=\{(F_1\subset F_2)\in\mathrm{Fl}(\C^3):F_1\cap\overline{F_2}=0\}$. A point is equivalently a pair $(\ell,L)$ with $\ell\in\PP^2(\C)\smallsetminus\PP^2(\R)$ and $L\in\PP^2(\R)$ not on the real line $\ell+\bar\ell$, the flag being $(\ell\subset\ell+L_\C)$, with $L=F_2\cap\overline{F_2}$ and $\ell=F_1$. The fibration of Proposition~\ref{prop:polydisc} sends $(\ell,L)$ to the transverse pair (plane $(\ell+\bar\ell)\cap\R^3$, line $L$), and its fibre is $\Hb\sqcup\bar\Hb$, the choice of $\ell$ in the complexified plane. The space of transverse pairs fibres over $\PP^2(\R)$ (the line) with contractible fibres (affine planes), so $D_3$ is homotopy equivalent to a double cover of $\PP^2(\R)$, i.e.\ to $S^2$, in accordance with Theorem~\ref{thm:topD}. The pseudo-K\"ahler metrics of Theorem~\ref{thm:kahler} have signatures $(4,2)$ and $(2,4)$, and for a torsion-free Fuchsian group of degree $3$, $\mathrm{cd}\,\Gamma\le3$ and $\chi(\Gamma\backslash D_3)=2\chi(\Gamma)$.

\subsubsection{Degree four}
$D_4$ is homotopy equivalent to $\PP^1\times\PP^1$, its invariant pseudo-K\"ahler metrics have signatures $(8,4)$, $(6,6)$, $(4,8)$, and a group is Fuchsian of degree $4$ iff $\max(\alpha_1(\mu(\gamma)),\alpha_1(\mu(\gamma^{-1})))\to\infty$. Besides the Hitchin and $\SL_2$-type groups (partitions $(4),(3,1),(2,1,1)$), it contains the higher rank lattice $\SL_3(\Z)$ and all Kleinian groups through $\SO(1,3)$; it contains no Bianchi group through the restriction of scalars $\SL_2(\mathcal O_E)\subset\SL_4(\Z)$, nor Hilbert modular groups (Corollary~\ref{cor:latticeexamples}). For torsion-free $\Gamma$, $\mathrm{cd}\,\Gamma\le7$ and $\chi(\Gamma\backslash D_4)=2\chi(\Gamma)$.

\subsection{Proper reductive actions: slices and fibrations}\label{sec:slices}

\begin{theorem}\label{thm:slice}
Let $L\subset G$ be a connected reductive subgroup acting properly on $D_n$, with maximal compact subgroup $K_L$. There is a $K_L$-invariant submanifold $S_L\subset D_n$ such that $L\times_{K_L}S_L\to D_n$, $[l,s]\mapsto ls$, is an $L$-equivariant diffeomorphism; $S_L$ is homotopy equivalent to $Y=\SO(n)/T_c$ and has dimension $2N-\dim L/K_L$. For every torsion-free discrete $\Gamma\subset L$, $\Gamma\backslash D_n\to\Gamma\backslash L/K_L$ is a smooth fibre bundle with fibre $S_L$.
\end{theorem}
\begin{proof}
For a proper action of a connected Lie group on a manifold, Abels' global slice theorem \cite{Abels} gives such an $S_L$. Since $L/K_L$ is contractible, $D_n\simeq S_L$, and $D_n\simeq Y$ by Theorem~\ref{thm:topD}. The bundle is $\Gamma\backslash L\times_{K_L}S_L\to\Gamma\backslash L/K_L$, locally trivial because $\Gamma$ acts freely and properly on $L/K_L$.
\end{proof}

\begin{corollary}\label{cor:bundles}
\begin{enumerate}
\item If $\Gamma_0\subset\SL_2(\R)$ is a torsion-free cocompact Fuchsian group and $d$ is non-doubled, $\tau_d(\Gamma_0)\backslash D_n$ is a fibre bundle over the closed surface $\Gamma_0\backslash\Hb$ with fibre $S_{L_d}$ of dimension $n(n-1)-2$.
\item If $\Gamma\subset\SO(1,k)^\circ$, $k<n$, is a torsion-free lattice, $\Gamma\backslash D_n$ is a fibre bundle over the hyperbolic manifold $\Gamma\backslash\Hb^k$ with fibre of dimension $n(n-1)-k$.
\item If $\Gamma\subset\SL_3(\Z)$ is torsion-free of finite index and $n$ is even, $\Gamma\backslash D_n$ is a fibre bundle over the locally symmetric space $\Gamma\backslash\SL_3(\R)/\SO(3)$ with fibre of dimension $n(n-1)-5$.
\end{enumerate}
In each case the fibre is non-compact (Theorem~\ref{thm:nocompact}) and homotopy equivalent to $\SO(n)/T_c$.
\end{corollary}

\subsection{Topology and geometry of the quotients}\label{sec:quotients}
Throughout this section $\Gamma$ is a torsion-free Fuchsian group of degree $n$ and $M=\Gamma\backslash D_n$, a complex manifold of dimension $N$ with $\pi_1(M)=\Gamma$ (as $D_n$ is simply connected, Theorem~\ref{thm:topD}).

\begin{theorem}[no compact models]\label{thm:nocompact}
For $n\ge3$ there is no compact manifold locally modelled on $(G,D_n)$; in particular no quotient $\Gamma\backslash D_n$ is compact, and no connected semisimple subgroup $L$ acts properly on $D_n$ with $L\backslash D_n$ compact.
\end{theorem}
\begin{proof}
$H$ is connected and abelian, hence unimodular and equal to its centre, and its Lie algebra contains the non-zero hyperbolic elements of $\mathrm{Lie}(A)$. By Benoist--Labourie \cite[Th\'eor\`eme~1]{BL}, if a compact manifold with a $(G,G/H)$-structure exists, the Lie algebra of the centre of $H$ contains no hyperbolic element. If $L\backslash D_n$ were compact, a cocompact lattice of $L$ (which exists by Borel's theorem) would give a compact quotient.
\end{proof}

\begin{theorem}[cohomological dimension]\label{thm:cd}
$\mathrm{cd}\,\Gamma\le N+r-1$ for $n\ge3$ (and $\le2$ for $n=2$). More precisely, there is a $\Z\Gamma$-module $V$ such that the local system $\tilde V$ on $M$ has $H^{\mathrm{cd}\Gamma+2s_n}(M;\tilde V)\ne0$, and $\mathrm{cd}\,\Gamma+2s_n<2N$.
\end{theorem}
\begin{proof}
Since $\Gamma$ acts freely and properly on the simply connected $D_n$, $M\to B\Gamma$ is a fibration up to homotopy with fibre $D_n\simeq Y$, and for a $\Gamma$-module $V$ the Serre spectral sequence $E_2^{p,q}=H^p(\Gamma;H^q(Y;\Z)\otimes V)\Rightarrow H^{p+q}(M;\tilde V)$ converges. Put $c=\mathrm{cd}\,\Gamma$ (finite, $\le\dim X$) and $2s=2s_n=\dim_\R Y$. $H^{2s}(Y;\Z)\simeq\Z$, on which $\Gamma$ acts by a character $\epsilon$. Choose $V=\Z_\epsilon\otimes V_0$ with $H^c(\Gamma;V_0)\ne0$. The corner $E_2^{c,2s}=H^c(\Gamma;V_0)$ receives and emits no differential ($q\le2s$, $p\le c$), so $H^{c+2s}(M;\tilde V)\ne0$. $M$ is a connected non-compact (Theorem~\ref{thm:nocompact}) manifold of dimension $2N$; it has a handle decomposition without handles of index $2N$, hence the homotopy type of a CW complex of dimension $\le2N-1$, and its cohomology with local coefficients vanishes in degrees $\ge2N$. So $c+2s\le2N-1$, i.e.\ $c\le2N-2s_n-1=N+r-1$.
\end{proof}

Without Theorem~\ref{thm:nocompact} the same argument gives $\mathrm{cd}\,\Gamma\le N+r$, with equality only if $M$ is compact: this is Kobayashi's dimension condition \cite{Kob89} for $D_n$. Every torsion-free discrete subgroup of $G$ has $\mathrm{cd}\le\dim X=N+n-1$; Fuchsian groups of degree $n$ lose at least $\lceil n/2\rceil$.

\begin{theorem}[Euler characteristic]\label{thm:euler}
If $\Gamma$ has a finite $K(\Gamma,1)$, then $H^*(M;\Q)$ is finite-dimensional and
\[
\chi(\Gamma\backslash D_n)=|W(\SO(n))|\cdot\chi(\Gamma)=\begin{cases}2^{r-1}r!\,\chi(\Gamma)&n=2r,\\2^rr!\,\chi(\Gamma)&n=2r+1.\end{cases}
\]
In particular, for every representation $\rho$ in the Hitchin component of a closed surface of genus $g$, $\chi(\rho(\pi_1S)\backslash D_n)=(2-2g)\,|W(\SO(n))|$, constant on $\Hit_n(S)$.
\end{theorem}
\begin{proof}
With rational coefficients the spectral sequence above has $E_2^{p,q}=H^p(\Gamma;H^q(Y;\Q))$, finite-dimensional, and the Euler characteristic of the local system cohomology $H^*(\Gamma;W)$ of a finite complex is $\chi(\Gamma)\dim W$; so $\chi(M)=\chi(\Gamma)\chi(Y)$, and $\chi(Y)=|W(\SO(n))|$ (Theorem~\ref{thm:topD}).
\end{proof}

For $n=2$, $|W(\SO(2))|=1$ and this is $\chi(\Gamma\backslash\Hb)=\chi(\Gamma)$. For $\Gamma\subset\SL_3(\Z)$ torsion-free of finite index, $\chi(\Gamma)=0$, so $\chi(\Gamma\backslash D_4)=0$; for the fundamental group of a closed hyperbolic $2k$-manifold embedded through $\SO(1,2k)$, $\chi(\Gamma\backslash D_n)=|W(\SO(n))|\chi(\Gamma)\ne0$.

\begin{proposition}\label{prop:notstein}
For $n\ge3$, $M$ contains compact complex subvarieties of dimension $s_n\ge1$ (the images of the cycles $gY$), so it is not Stein; it carries the continuous proper exhaustion $\Gamma x\mapsto d(\Gamma p,\cF_x)$.
\end{proposition}
\begin{proof}
$gY$ is a compact complex submanifold of $D_n$ and $D_n\to M$ is holomorphic and proper on compact sets, so the image is a compact analytic subvariety of positive dimension. For the exhaustion, $\{x:d(\Gamma p,\cF_x)\le R\}=\Gamma\cdot\{x:d(p,\cF_x)\le R\}$, whose image in $M$ is the image of a compact set (Proposition~\ref{prop:exhaustion}).
\end{proof}

\subsection{Dirichlet domains}\label{sec:dirichlet}
Fix $p\in X$. For $x\in D_n$ and $\gamma\in G$ put $\phi_\gamma(x)=d(\gamma p,\cF_x)^2$ and $\Phi_\gamma=\phi_\gamma-\phi_1$. Since $\cF_{\gamma x}=\gamma\cF_x$, $\phi_\gamma(\beta x)=\phi_{\beta^{-1}\gamma}(x)$.

\begin{lemma}\label{lem:analytic}
Each $\phi_\gamma$ is real-analytic on $D_n$, and for $\gamma p\ne p$, $\Phi_\gamma\not\equiv0$.
\end{lemma}
\begin{proof}
Write $\cF_0=A\cdot o$ and $f(y,s)=d(y,\exp(s)\cdot o)^2$ for $y\in X$, $s\in\mathrm{Lie}(A)$; $f$ is real-analytic ($X$ is an analytic Hadamard manifold, so $d^2$ is analytic) and $s\mapsto f(y,s)$ is proper with Hessian $\ge2$ times the flat metric (convexity of $d^2$ along geodesics in non-positive curvature). So it has a unique, non-degenerate minimum $s(y)$, analytic in $y$ by the analytic implicit function theorem, and $\psi(y)=d(y,\cF_0)^2=f(y,s(y))$ is analytic. Then $\phi_\gamma(gH)=\psi(g^{-1}\gamma p)$ is analytic on $G$, right $H$-invariant, hence analytic on $D_n$. Suppose $\Phi_\gamma\equiv0$. Flats $\cF_x$ through $p$ exist: if $p=g\cdot o$, they are the $gk\cF_0$, $k\in K$. For them $d(\gamma p,gk\cF_0)=d(p,gk\cF_0)=0$, so $\gamma p\in\bigcap_kgkA\cdot o$, i.e.\ $g^{-1}\gamma p=\exp(v)\cdot o$ with $v\in\bigcap_k\mathrm{Ad}(k)\,\mathrm{Lie}(A)$. This is a $K$-invariant subspace of the symmetric traceless matrices, an irreducible $\SO(n)$-module, and it is contained in the proper subspace $\mathrm{Lie}(A)$, so $v=0$ and $\gamma p=p$.
\end{proof}

\begin{lemma}\label{lem:finite}
Let $\Gamma$ be Fuchsian of degree $n$. For every compact $Q\subset D_n$ and $R\ge0$, the set $\{\gamma\in\Gamma:\ d(\gamma p,\cF_x)\le R\text{ for some }x\in Q\}$ is finite.
\end{lemma}
\begin{proof}
Write $Q\subset SH/H$ with $S$ compact and $p=g_p\cdot o$. If $d(\gamma p,sA\cdot o)\le R$ then $s^{-1}\gamma g_p\in AB_R$, $B_R=\{b:d(b\cdot o,o)\le R\}=K\exp\{\|x\|\le R\}K$ compact, so $\gamma\in SAB_Rg_p^{-1}\subset S'HS'^{-1}$ for the compact $S'=S\cup(B_Rg_p^{-1})^{-1}$. Conclude by Lemma~\ref{lem:SHS}.
\end{proof}

\begin{theorem}\label{thm:dirichlet}
Let $\Gamma$ be Fuchsian of degree $n$ and let $p\in X$ have trivial stabiliser in $\Gamma$ (every $p$ if $\Gamma$ is torsion-free). Put
\[
\mathcal D_p=\{x\in D_n:\Phi_\gamma(x)\ge0\ \forall\gamma\in\Gamma\},\qquad\mathcal D_p^\circ=\{x:\Phi_\gamma(x)>0\ \forall\gamma\ne1\}.
\]
\begin{enumerate}
\item $\mathcal D_p$ is closed, $\Gamma\mathcal D_p=D_n$, and the family $(\gamma\mathcal D_p)_{\gamma\in\Gamma}$ is locally finite.
\item $\mathcal D_p^\circ$ is open and $\gamma\mathcal D_p^\circ\cap\mathcal D_p^\circ=\emptyset$ for $\gamma\ne1$.
\item $\mathcal D_p\smallsetminus\mathcal D_p^\circ$ has measure zero for the $G$-invariant measure of $D_n$; hence $\mathrm{vol}(\Gamma\backslash D_n)=\mathrm{vol}(\mathcal D_p)$ when $\Gamma$ is torsion-free.
\end{enumerate}
\end{theorem}
\begin{proof}
For $x$ in a compact $Q$, $\phi_1(x)\le R_Q$, so by Lemma~\ref{lem:finite} only finitely many $\gamma$ have $\Phi_\gamma\le0$ somewhere on $Q$; so on $Q$, $\mathcal D_p$ and $\mathcal D_p^\circ$ are finite intersections of closed, resp.\ open, sets. (1) Given $x$, the minimum of $\gamma\mapsto d(\gamma p,\cF_x)$ over $\Gamma$ is attained (finitely many values below $\phi_1(x)^{1/2}$), say at $\gamma_0$; for $y=\gamma_0^{-1}x$, $d(\gamma p,\cF_y)=d(\gamma_0\gamma p,\cF_x)\ge d(\gamma_0p,\cF_x)=d(p,\cF_y)$, so $y\in\mathcal D_p$. If $x\in\gamma\mathcal D_p\cap Q$ then $d(\gamma p,\cF_x)\le d(p,\cF_x)\le R_Q^{1/2}$, so finitely many $\gamma$ meet $Q$. (2) If $x,\gamma x\in\mathcal D_p^\circ$, $\gamma\ne1$: $d(p,\cF_x)<d(\gamma^{-1}p,\cF_x)=d(p,\cF_{\gamma x})<d(\gamma p,\cF_{\gamma x})=d(p,\cF_x)$, a contradiction. (3) $\mathcal D_p\smallsetminus\mathcal D_p^\circ\subset\bigcup_{\gamma\ne1}\Phi_\gamma^{-1}(0)$, a countable union of zero sets of non-zero analytic functions on the connected manifold $D_n$ (Lemma~\ref{lem:analytic}, $\gamma p\ne p$), each of measure zero. The invariant measure exists as $G$ and $H$ are unimodular.
\end{proof}

\begin{proposition}[degree two and Gauss's rule]\label{prop:gauss}
For $n=2$, $\cF_z=\{z\}$, $\mathcal D_p$ is the Dirichlet polygon of $\Gamma$ centred at $p$, and for $z$ the root in $\Hb$ of a positive definite form $ax^2+bxy+cy^2$ of discriminant $D$,
\[
\cosh d_{\Hb}(i,z)=\frac{a+c}{\sqrt{|D|}}.
\]
Hence choosing in a $\SL_2(\Z)$-orbit of forms one minimising $a+c$ is choosing an orbit point nearest to $i$, i.e.\ a point of the Dirichlet domain at $p=i$.
\end{proposition}
\begin{proof}
$z=(-b+i\sqrt{|D|})/2a$, $\mathrm{Im}\,z=\sqrt{|D|}/2a$, $|z|^2=c/a$, and $\cosh d(i,z)=(1+|z|^2)/2\,\mathrm{Im}\,z=(a+c)/\sqrt{|D|}$.
\end{proof}

\begin{remark}
In \cite{GR} the same principle, minimising a convex exhaustion at the CM point of an ideal class, is applied to $\SL_n(\Z)$, whose action on $D_n$ is not proper (Theorem~\ref{thm:lattice}); finiteness there comes from the compactness of closed torus orbits, and is proved class by class. For Fuchsian groups of degree $n$, Theorem~\ref{thm:dirichlet} gives it for all points at once.
\end{remark}

\subsection{Counting and Poincar\'e series}\label{sec:counting}
For $\Gamma$ Fuchsian of degree $n$ put $N_\Gamma(R)=\#\{\gamma\in\Gamma:\delta(\gamma)\le R\}$ (finite by Theorem~\ref{thm:criterion}) and $h_\delta(\Gamma)=\limsup_{R\to\infty}\frac1R\log N_\Gamma(R)\in[0,\infty]$, the \emph{$\delta$-critical exponent}; it is invariant under conjugation.

\begin{proposition}\label{prop:critical}
\begin{enumerate}
\item If $\Gamma$ is finitely generated and $\delta(\gamma)\ge c|\gamma|-C$, then $h_\delta(\Gamma)<\infty$.
\item For a Fuchsian group $\Gamma_0\subset\SL_2(\R)$ with critical exponent $h(\Gamma_0)$ and a non-doubled $d$, $h_\delta(\tau_d(\Gamma_0))=2h(\Gamma_0)/\delta_d$. For $d=(n)$, $\delta_d=1$ and $h_\delta(\tau_n(\Gamma_0))=2h(\Gamma_0)$, equal to $2$ for lattices.
\end{enumerate}
\end{proposition}
\begin{proof}
(1) $N_\Gamma(R)\le\#\{|\gamma|\le(R+C)/c\}\le e^{(R+C)\log(2k)/c}$ for $k$ generators. (2) In orthonormal bases adapted to \eqref{eq:tau}, $\delta(\tau_d(\gamma))=\delta_d\log\sigma_1(\gamma)=\frac{\delta_d}2d_{\Hb}(i,\gamma i)$, so $N(R)=\#\{\gamma:d_{\Hb}(i,\gamma i)\le2R/\delta_d\}$ (counted modulo $\pm1$), and $h(\Gamma_0)=\limsup\frac1T\log\#\{d_{\Hb}(i,\gamma i)\le T\}$. For $\nu(n)=(n-1,n-3,\dots)$ all gaps equal $2$, so $\delta_{(n)}=1$; for lattices $h(\Gamma_0)=1$.
\end{proof}

\begin{theorem}[exponential Poincar\'e series]\label{thm:poincare}
Let $\Gamma$ be Fuchsian of degree $n$ with $h_\delta(\Gamma)<\infty$, and $p\in X$. For $x=gH\in D_n$, $\delta(\gamma)\le d(\gamma p,\cF_x)/\sqrt2+c_x$ with $c_x$ locally bounded. Hence
\[
\Theta_s(x)=\sum_{\gamma\in\Gamma}e^{-s\,d(\gamma p,\cF_x)}
\]
converges locally uniformly for $s>h_\delta(\Gamma)/\sqrt2$ and defines a positive continuous $\Gamma$-invariant function on $D_n$.
\end{theorem}
\begin{proof}
Write $p=g_p\cdot o$ and $b=g^{-1}\gamma g_p$. Then $d(\gamma p,ga\cdot o)=\|\mu(a^{-1}b)\|\ge\sqrt2\|\mu(a^{-1}b)\|_\infty\ge\sqrt2\|\mu(b)-\mu(a)\|_\infty$ by Lemma~\ref{lem:kassel} applied to $b=a\cdot(a^{-1}b)$; taking the infimum over $a\in A$, $\dist_\infty(\mu(b),\mu(H))\le d(\gamma p,\cF_x)/\sqrt2$, and $\delta(\gamma)\le\delta(b)+\|\mu(g)\|_\infty+\|\mu(g_p)\|_\infty$. So $\#\{\gamma:d(\gamma p,\cF_x)\le T\}\le N_\Gamma(T/\sqrt2+c_x)$, and the series is dominated by $\sum_\gamma e^{-s\sqrt2(\delta(\gamma)-c_x)}$, which converges for $s\sqrt2>h_\delta$ by Abel summation. Invariance: $d(\gamma p,\cF_{\beta x})=d(\beta^{-1}\gamma p,\cF_x)$.
\end{proof}

\subsection{Modular and Shimura curves inside $\Gamma\backslash D_n$}\label{sec:curves}
Recall $L_d=\tau_d(\SL_2(\R))$ for a partition $d$ of $n$, proper exactly for the non-doubled $d$ (Corollary~\ref{cor:sl2}). Let $W(d)$ be the multiset of eigenvalues of $-i\tau_d\left(\begin{smallmatrix}0&1\\-1&0\end{smallmatrix}\right)$, i.e.\ $\bigcup_j\{d_j-1,d_j-3,\dots,1-d_j\}$, and let $w_1(d)\ge\dots\ge w_r(d)\ge0$ be its non-negative half, removing one $0$ when $n$ is odd. Put
\[
c_d=\sum_j\binom{d_j+1}3,\qquad\langle m,w(d)\rangle=\sum_km_kw_k(d).
\]

\begin{theorem}[holomorphic discs]\label{thm:discs}
For every partition $d$ of $n$ there is a subgroup $L\subset G$, conjugate to $L_d$ by an element of $\mathrm O(n)$ and stable under $\vartheta$, such that:
\begin{enumerate}
\item $L\cap K=\exp(\R Z_d)$ with $Z_d=\sum_kw_k(d)J_k\in\mathfrak t_c$. Hence $L\cap H\supset\exp(\R Z_d)$, with equality when $d$ is non-doubled.
\item The orbit $\Delta_d=L\cdot x_0$ is a complex curve in $D_n$, and $L/L\cap K\simeq\Hb\to\Delta_d$ is an $L$-equivariant biholomorphism (for one of the two orientations). For non-doubled $d$ it is closed.
\item $g_{\rm tr}|_{\Delta_d}=\frac{c_d}2\,g_{\Hb}$, and $g_Y|_{\Delta_d}=\big(\sum_k\theta_kw_k(d)\big)g_{\Hb}$ for $Y\in\mathfrak t_c$ with eigenvalue $i\theta_k$ on $\ell_k$. So $\Delta_d$ is a hyperbolic disc of curvature $-2/c_d$ for the trace metric.
\end{enumerate}
\end{theorem}
\begin{proof}
In a basis of $\mathrm{Sym}^{d_j-1}$ orthonormal for the $\SO(2)$-invariant inner product, $\tau_d$ commutes with transposition. So $L_d$ is $\vartheta$-stable and $\tau_d(Z)\in\mathfrak{so}(n)$, with $Z=\left(\begin{smallmatrix}0&1\\-1&0\end{smallmatrix}\right)$. Every element of $\mathfrak{so}(n)$ is $\mathrm O(n)$-conjugate to an element of $\mathfrak t_c$ with non-negative ordered rotation speeds; take $k\in\mathrm O(n)$ with $k\tau_d(Z)k^{-1}=Z_d$ and $L=kL_dk^{-1}$. $L$ is $\vartheta$-stable, since $k$ is orthogonal, and lies in $G$.

(1) $L\cap K$ is the maximal compact subgroup of $L$ fixed by the Cartan involution, $\exp(\R Z_d)$, up to the centre $\pm1$. For non-doubled $d$, $L$ acts properly, so $L\cap H$ is compact and contains the maximal compact subgroup $\exp\R Z_d$, hence equals it.

(2) $Z_d$ acts on $f_k$ ($k\le r$) by $iw_k$, on $f_{n+1-k}$ by $-iw_k$, and on $e_n$ by $0$. So its eigenvalues along the basis $(f_1,\dots,f_n)$ are \emph{non-increasing}. Let $E_\pm\in\fl_\C$ be the eigenvectors of $\mathrm{ad}\,Z_d$ with eigenvalues $\pm2i$; $\fl_\C=\C Z_d\oplus\C E_+\oplus\C E_-$. The eigenvalue of $\mathrm{ad}\,Z_d$ on $E_{ij}$ is $i(w(f_i)-w(f_j))$, so $E_-\in\mathrm{span}\{E_{ij}:w(f_i)<w(f_j)\}\subset\mathfrak n^-$ and $E_+\in\mathfrak n^+$. By Lemma~\ref{lem:tangent}, the complexified tangent space of the orbit at $x_0$, the image of $\fl_\C$ in $\mathfrak g_\C/\fh_\C$, is $\C E_-\oplus\C E_+$ with $E_-\in T^{1,0}$ and $E_+\in T^{0,1}$, so it is the complexification of a $J$-stable real plane. By $L$-equivariance this holds at every point, and $\Delta_d$ is a complex curve. The orbit map $L/(L\cap K)\to\Delta_d$ is an $L$-equivariant diffeomorphism for non-doubled $d$ (and an immersion in general), holomorphic or antiholomorphic according to whether $E_-$ is the $(1,0)$-vector of $\Hb$. Composing with $z\mapsto-\bar z$, i.e.\ conjugating by $\mathrm{diag}(1,-1)\in\GL_2$, fixes the orientation. Orbits of proper actions are closed.

(3) $E_\pm$ are off-diagonal in the basis $(f_i)$ and $\fh_\C$ is diagonal, so $\fl\cap\fh^\perp=\fl\ominus\R Z_d$: the tangent vectors of $\Delta_d$ need no projection. For $X\in\mathfrak{sl}_2$, $\mathrm{tr}(\tau_d(X)^2)=c_d\,\mathrm{tr}(X^2)$ for $X$ symmetric, since $\mathrm{tr}(\mathrm{Sym}^{d-1}(\mathrm{diag}(1,-1))^2)=\sum_{i}(d-1-2i)^2=\frac{d^3-d}3=2\binom{d+1}3$. On $D_2=\Hb$, $g_{\rm tr}=\frac12g_{\Hb}$. For $g_Y$: $\omega_Y(\xi,\eta)=\mathrm{tr}(Y[\xi,\eta])$, $[\tau\xi,\tau\eta]=\tau[\xi,\eta]\in\R Z_d$, and $\mathrm{tr}(YZ_d)=-2\sum_k\theta_kw_k$. This is $\sum_k\theta_kw_k$ times the value for $n=2$, $d=(2)$, where $g_Y=\theta g_{\Hb}$ (Theorem~\ref{thm:totgeod}).
\end{proof}

For $d=(2,1^{n-2})$ this is a factor of the polydisc (Theorem~\ref{thm:totgeod}). For $d=(3)$ and $n=3$ it is the \emph{conic disc}: $L=\SO(Q)^\circ$, $Q$ of signature $(2,1)$, and $\Delta_{(3)}$ is the set of flags $(\ell\subset\ell^{\perp_Q})$, $\ell$ a non-real point of the conic $Q=0$; for $Q$ definite the same construction gives the cycle $Y$. For $d=(n)$ the disc consists of the osculating flags of the rational normal curve at its non-real points.

\begin{theorem}[curves in the quotients]\label{thm:curves}
Let $d$ be non-doubled, $\Gamma_0\subset\SL_2(\R)$ a torsion-free Fuchsian group, $\Gamma=\tau(\Gamma_0)\subset L$ (with $\tau=k\tau_dk^{-1}$), and $M=\Gamma\backslash D_n$.
\begin{enumerate}
\item $X=\Gamma\backslash\Delta_d$ is a closed complex curve in $M$, biholomorphic to $\Gamma_0\backslash\Hb$. It is a section of the bundle $M\to\Gamma\backslash L/(L\cap K)$ of Theorem~\ref{thm:slice}, whose fibre is $S_L\simeq\SO(n)/T_c$.
\item The homogeneous line bundle $L_\chi$, $\chi(\prod R_{\varphi_k})=e^{i\sum m_k\varphi_k}$, restricts on $X$ to the bundle of modular forms of weight $\langle m,w(d)\rangle$ for $\Gamma_0$, up to the orientation fixed in Theorem~\ref{thm:discs}. If $\Gamma_0$ is cocompact of genus $g$,
\[
\int_Xc_1(L_\chi)=\int_X\omega_{Y_\chi}=\pm\langle m,w(d)\rangle\,(g-1),
\]
with a sign independent of $\chi$. In the decomposition $H^2(M;\Q)=H^2(\Gamma;\Q)\oplus H^2(\SO(n)/T_c;\Q)$ of Theorem~\ref{thm:leray}, this is the component of $c_1(L_\chi)$ along the base.
\item Areas: $\mathrm{area}_{g_{\rm tr}}(X)=\frac{c_d}2\cdot2\pi(2g-2)$ for $\Gamma_0$ cocompact of genus $g$, and $\frac{c_d}2\mathrm{area}_{g_\Hb}(\Gamma_0\backslash\Hb)$ in general.
\item Restriction commutes with Poincar\'e series: for $\omega\in A^{0,q}_c(D_n,\mathcal E)$, $P(\omega)|_X=P_{\Gamma_0}(\omega|_{\Delta_d})$, the classical Poincar\'e series on $X$ of the compactly supported form $\omega|_{\Delta_d}$.
\end{enumerate}
In particular, for $\Gamma_0\subset\SL_2(\Z)$, the modular curves $\Gamma_0\backslash\Hb$ lie inside $k\tau_d(\Gamma_0)k^{-1}\backslash D_n\simeq\tau_d(\Gamma_0)\backslash D'_n$, with $\tau_d(\Gamma_0)\subset\SL_n(\Z)$ and $D'_n=k^{-1}D_n$. Here $D'_n$ is an open $G$-orbit in the flag variety, equal to $D_n$ when $\det k=1$ (always possible for $n$ odd, replacing $k$ by $-k$) and otherwise the second open orbit of (Section~\ref{part:forms}); it is biholomorphic to $D_n$ through $k$. For the quaternion groups of Theorem~\ref{thm:quaternion}, the compact Shimura curves lie inside $\rho_d(\mathcal O^1)\backslash D_n$.
\end{theorem}
\begin{proof}
(1) $\Gamma\subset L$ preserves $\Delta_d$, which is closed, and $\Gamma\backslash\Delta_d\simeq\Gamma_0\backslash(L/L\cap K)=\Gamma_0\backslash\Hb$ (the kernel of $\tau$ is in $\pm1$). The inclusion is a proper injective holomorphic immersion. Choose Abels' slice $S$ through $x_0$: $x_0$ is fixed by $L\cap K$, and slice points have stabilisers in $L\cap K$. Then $L\cdot x_0\cap S=\{x_0\}$, and $lK\mapsto[l,x_0]$ is a section of $L\times_{L\cap K}S\to L/L\cap K$, which descends to $\Gamma\backslash$.

(2) $L_\chi|_{\Delta_d}=L\times_{L\cap K}\C_{\chi}$ with $\chi(\exp tZ_d)=e^{it\langle m,w\rangle}$, which is the homogeneous bundle of weight $\langle m,w\rangle$ on $\Hb$. By Lemma~\ref{lem:chern}, $Y_\chi=-\frac1{4\pi}\sum m_kJ_k$ has eigenvalue $\frac{i\,m_k}{4\pi}$ on $\ell_k$. By Theorem~\ref{thm:discs}(3), $\omega_{Y_\chi}|_X=\frac{\langle m,w\rangle}{4\pi}\,\omega_\Hb$, and $\int_X\omega_\Hb=2\pi(2g-2)$ by Gauss--Bonnet; the sign is the orientation. The last statement holds because $X\to M\to$ base is the identity, by (1).

(3) Theorem~\ref{thm:discs}(3) and Gauss--Bonnet.

(4) $\Gamma$ preserves $\Delta_d$, so $(\gamma^*\omega)|_{\Delta_d}=\gamma^*(\omega|_{\Delta_d})$, and $\omega|_{\Delta_d}$ has compact support because $\Delta_d$ is closed.
\end{proof}

\begin{example}
$n=3$, with $c_{(3)}=4$ and $c_{(2,1)}=1$. In $\tau_3(\Gamma_0)\backslash D_3$ the curve $X$ has trace curvature $-\frac12$, and $L_\chi$ ($\chi$ of weight $m_1$) restricts to weight $2m_1$. In $\tau_{(2,1)}(\Gamma_0)\backslash D_3$ the curve has curvature $-2$ and the restriction has weight $m_1$. $n=4$, with $w((4))=(3,1)$ and $c_{(4)}=10$: $L_\chi$ restricts to weight $3m_1+m_2$ on the curve of $\tau_4(\Gamma_0)$, and $\int_Xc_1(L_\chi)=\pm(3m_1+m_2)(g-1)$.
\end{example}

\subsubsection{CM points on the discs}
\begin{proposition}\label{prop:heegner}
Assume the weights $w_1(d)>\dots>w_r(d)>0$ are distinct and non-zero, e.g.\ $d=(n)$. Let $\Delta'_d=\tau_d(\SL_2(\R))\cdot k^{-1}x_0\subset D'_n=k^{-1}D_n$ be the disc for $L_d$ itself, and let $z\in\Hb$ be an imaginary quadratic point with field $F=\Q(z)$. Then the point $x_z\in\Delta'_d$ above $z$ has as stabiliser in $G$ the real points of the $\Q$-torus $\{t\in E_z^\times:\det t=1\}$, where $E_z=F^r$ (resp.\ $F^r\times\Q$ for $n$ odd) is the commutant of $\tau_d(F)$ in $\mathrm M_n(\Q)$. So the Heegner points of the modular curves of Theorem~\ref{thm:curves} are points of $D_n$ with a $\Q$-rational maximal torus as stabiliser.
\end{proposition}
\begin{proof}
The stabiliser of $x_0$ is $H$, the centraliser of $Z_d$ in $G$: an element commuting with $Z_d$ preserves its eigenspaces $\ell_k,\bar\ell_k$ (and $\C e_n$), which are pairwise distinct lines when the $w_k$ are distinct and non-zero, so it lies in $H$, and $H$ commutes with $Z_d$. Transporting by $k^{-1}$ and $\tau_d(h)$, $hi=z$, the stabiliser of $x_z$ is the centraliser of $\tau_d(hZh^{-1})$, i.e.\ of $\tau_d$ of the stabiliser torus $T_z=\{u\in F^\times\subset\GL_2(\Q):\mathrm N u=1\}$, which is defined over $\Q$. The commutant of $\tau_d(F)$ in $\mathrm M_n(\Q)$ is a commutative semisimple algebra $E_z$. Over $\C$, $F\otimes\C=\C\times\C$ acts on the weight spaces through the characters $u\mapsto u^{(w)}$, $w\in W(d)$, which are distinct, so $E_z\otimes\C=\C^n$ and $E_z$ is étale of degree $n$. Galois conjugation exchanges the weights $\pm w_k$, giving the factors $F$, and fixes the weight $0$, giving $\Q$.
\end{proof}

\subsection{Dirichlet domains on the discs and Gauss reduction}\label{sec:dirdisc}
\begin{theorem}\label{thm:dirdisc}
Let $d$ be non-doubled, $\Gamma_0\subset\SL_2(\R)$ a Fuchsian group, $\Gamma=\tau(\Gamma_0)$ with $\tau=k\tau_dk^{-1}$, and $p=\tau(h_0)\cdot o\in X=G/K$ with $z_0=h_0i$ having trivial stabiliser in $\Gamma_0/\pm1$. Then
\[
\mathcal D_p\cap\Delta_d=\{\tau(h)x_0:\ d_\Hb(hi,z_0)\le d_\Hb(hi,\gamma z_0)\ \ \forall\gamma\in\Gamma_0\}:
\]
the Dirichlet domain of $\Gamma$ in $D_n$ (Theorem~\ref{thm:dirichlet}) meets the holomorphic disc exactly in the classical Dirichlet polygon of $\Gamma_0$ centred at $z_0$. Its sides on $\Delta_d$ are the classical sides, paired by the classical generators.
\end{theorem}
\begin{proof}
Let $f(y)=d(\tau(y)\cdot o,A\cdot o)$ for $y\in\SL_2(\R)$. $T_c\supset\tau(\SO(2))$ fixes $o$ and fixes $A\cdot o$ pointwise ($T_c$ commutes with $A$), so $f(k_1yk_2)=f(y)$. Writing $y=k_1e^{tH}k_2$, $f(y)=\phi(t)$ with $\phi(t)=d(e^{t\tau(H)}\cdot o,A\cdot o)$. Since $L$ is $\vartheta$-stable, $\tau(H)$ is symmetric and $t\mapsto e^{t\tau(H)}o$ is a geodesic. The distance to the convex set $A\cdot o$ is convex along geodesics of the Hadamard manifold $X$, so $\phi$ is convex. It is even, since a rotation by $\pi/2$ conjugates $e^{tH}$ to $e^{-tH}$. Moreover $\phi(0)=0$, and $\phi(t)>0$ for $t\ne0$, since otherwise $e^{2t\tau(H)}\in\exp\mathfrak a$, whereas $\tau(H)\perp\mathfrak a$, as $\tau(H)$ is off-diagonal in $(f_i)$. A convex function on $[0,\infty)$ with $\phi(0)=0<\phi(t)$ is strictly increasing. Since $d_\Hb(i,yi)=2|t|$, we get $f(y)=\Phi(d_\Hb(i,yi))$ with $\Phi$ strictly increasing.

For $x=\tau(h)x_0$, $\cF_x=\tau(h)A\cdot o$ (Proposition~\ref{prop:flats}), so $d(\tau(\gamma)p,\cF_x)=f(h^{-1}\gamma h_0)=\Phi(d_\Hb(hi,\gamma z_0))$. Hence $\Phi_\gamma(x)\ge0$ iff $d_\Hb(hi,\gamma z_0)\ge d_\Hb(hi,z_0)$. The sides of the polygon are the sets where equality holds for one $\gamma$, and $\gamma$ maps the side of $\gamma^{-1}$ to the side of $\gamma$.
\end{proof}

\begin{corollary}[Gauss reduction in degree $n$ along the disc]\label{cor:gaussdisc}
Let $\Gamma_0\subset\SL_2(\Z)$ be torsion-free of finite index (e.g.\ $\Gamma(N)$, $N\ge3$), $d=(n)$, and $\Gamma=k\tau_n(\Gamma_0)k^{-1}$, conjugate to $\tau_n(\Gamma_0)\subset\SL_n(\Z)$. The centre $p=o$ ($z_0=i$) is allowed. A point $\tau(h)x_0$ of the principal disc lies in $\mathcal D_o$ if and only if the positive definite binary quadratic form $f=ax^2+bxy+cy^2$ with root $hi$ minimises $a+c$ in its $\Gamma_0$-orbit. Hence Gauss's reduction of binary forms is the trace, on the principal holomorphic disc, of the Dirichlet domain of $\tau_n(\Gamma_0)$ in $D_n$. The Heegner points on this disc are the CM points of Proposition~\ref{prop:heegner}.
\end{corollary}
\begin{proof}
By Theorem~\ref{thm:dirdisc} with $z_0=i$, the condition is $d_\Hb(hi,i)\le d_\Hb(hi,\gamma i)=d_\Hb(\gamma^{-1}hi,i)$ for all $\gamma\in\Gamma_0$. By Proposition~\ref{prop:gauss}, $\cosh d_\Hb(i,z)=(a+c)/\sqrt{|D|}$ for the form with root $z$, and $\gamma$ acts on roots as $\Gamma_0$ acts on forms of fixed discriminant.
\end{proof}

%======================================================================
\section{Modular forms of degree $n$: foundations}\label{part:forms}
\subsection{Forms of weight $A$: definition, selection rule, parameters}
Characters of $\bs$ are identified with $\fh^*$. Since $\alpha_{\sigma(k)}=\varepsilon_k|_{\fq_n}$, the weight $A=(A_1,\dots,A_{n-1})$ of the product (sections $\propto\prod u_j^{-A_j}$) corresponds to
\[
\lambda=\lambda_A=-\sum_{k=1}^{n-1}A_{\sigma(k)}\varepsilon_k,\qquad\lambda_k=-A_{\sigma(k)},\ \lambda_n=0 .
\]
Put $D_k=A_{\sigma(k)}-A_{\sigma(n+1-k)}$ ($A_{\sigma(n)}:=0$) for $1\le k\le r$.

\begin{proposition}[{[P]}, Howe--Moore obstruction]\label{prop:howemoore}
Let $n\ge3$ and $\pi$ an irreducible unitary non-trivial representation of $G$. Then $H^p(\bs,H;\pi^\infty\otimes\C_{-\lambda})=0$ for all $p$ and $\lambda$.
\end{proposition}
\begin{proof}
The cochains are $(\Lambda^p(\bs/\fh)^*\otimes\pi^\infty\otimes\C_{-\lambda})^H$. The group $A\subset H$ acts on $\Lambda^p(\bs/\fh)^*$ by characters (sums of roots restricted to $\mathfrak a$), so a nonzero cochain gives $v\in\pi^\infty$ with $\pi(a)v=\chi(a)v$ on $A$. Unitarity gives $|\chi|=1$, so $|\langle\pi(a)v,v\rangle|=\|v\|^2\not\to0$ as $a\to\infty$ in $A$ ($\dim A=n-1-r\ge1$), contradicting Howe--Moore.
\end{proof}

Hence the quotient $\Gamma\backslash D_n$ is not Hausdorff, smooth vectors have no $A$-eigenvectors, and forms must be automorphic \emph{distributions}, the framework used by Miller and Schmid for $\GL_n$.

\begin{definition}
For $\Gamma$ a congruence subgroup and $A\in\Z^{n-1}$,
\[
\cM^p_A(\Gamma)=H^p\big(\bs,H;C^{-\infty}(\Gamma\backslash G)\otimes\C_{-\lambda_A}\big),\qquad
\cS^p_A(\Gamma)=H^p\big(\bs,H;L^2_{\rm cusp}(\Gamma\backslash G)^{-\infty}\otimes\C_{-\lambda_A}\big),
\]
where $C^{-\infty}=(C^\infty)'$ with $G$ acting by right translation. For $n=2$, elliptic regularity allows $C^\infty$ and one recovers $M_A(\Gamma)$, $S_A(\Gamma)$. Locally, $H^p(\bs,H;C^\infty(G)\otimes\C_{-\lambda})=H^p(D_n,\cL_\lambda)$.
\end{definition}

\emph{Duality} [P]. The dualising character of $(\bs,H)$ is $\Lambda^{\rm top}(\bs/\fh)=2\rho$, so $K_{D_n}=\cL_{-2\rho}$, of weight $A^{(K)}_{\sigma(k)}=2(n-k)$, $|A^{(K)}|=n(n-1)$, and Serre duality exchanges $\cM^p_\lambda$ and $\cM^{N-p}_{-2\rho-\lambda}$ (i.e.\ $A\leftrightarrow A^{(K)}-A$), $N=\dim_\C D_n=n(n-1)/2$.

\begin{theorem}[{[P]}, selection rule]\label{thm:selection}
If an irreducible $\pi$ contributes to $\cM^p_A$, then $\chi_\pi=\chi_{\lambda_A+\rho}$.
\end{theorem}
\begin{proof}
Write $\bs=\fh\oplus\fn_\sigma$. As $\fh$ is abelian and $H$ acts semisimply on $H$-finite vectors, Hochschild--Serre gives $H^p(\bs,H;\pi\otimes\C_{-\lambda})=(H^p(\fn_\sigma;\pi)\otimes\C_{-\lambda})^H$. For $z\in Z(\fg)$, $z-\gamma(z)\in U(\fg)\fn_\sigma$ with $\gamma$ the unnormalised Harish-Chandra map; by Casselman--Osborne, $z$ acts on $H^p(\fn_\sigma;\pi)$ through $\gamma(z)$, hence by $\chi_{\lambda+\rho}(z)$ on the $\lambda$-component (as on the Verma module $M(\lambda)$ in degree $0$). Since $z$ acts on $\pi$ by $\chi_\pi(z)$, the rule follows; it is compatible with duality since $\lambda+\rho\mapsto-(\lambda+\rho)$.
\end{proof}

\begin{corollary}[{[P]}]\label{cor:param}
Let $P_f=P_{2,\dots,2}$ ($n$ even) or $P_{2,\dots,2,1}$ ($n$ odd). For the pairing respecting the imaginary roots, the fundamental series $\Ind_{P_f}(D_{m_1}\otimes\cdots\otimes D_{m_r}(\otimes\chi)\otimes e^\nu)$ compatible with $\lambda_A$ has
\[
m_k=1+|\langle\lambda+\rho,\alpha_k^\vee\rangle|=1+|D_k-(n+1-2k)|,\qquad\alpha_k=\varepsilon_k-\varepsilon_{n+1-k},
\]
and $\nu_k\propto(\lambda+\rho)_k+(\lambda+\rho)_{n+1-k}$. For $n=2$: $m=A$, the discrete series $D_A$. For $n=3$: $m=A_1-1$, $\nu\propto A_1-2A_2$. For $n=4$: $\sigma=(1,3,2)$, $D_1=A_1$, $D_2=A_3-A_2$, $m_1=1+|A_1-3|$, $m_2=1+|A_3-A_2-1|$, $\nu\propto A_1-A_2-A_3$. Under $A\mapsto A^{(K)}-A$ each $D_k-(n+1-2k)$ changes sign, so the $m_k$ are invariant. When $D_k=n+1-2k$, $m_k=1$: singular weights.
\end{corollary}

We put $\cG=\{A:\ m_1\ge m_2\ge\dots\ge m_r\ge1,\ D_k\ge n+1-2k\}$ and $\cG^\circ=\{m_1>\dots>m_r\ge2\}$.

\subsection{The compact cycle and the minimal $K$-type}
Let $K=\SO(n)$ and $\theta_k$ the rotation angle in $\langle e_{2k-1},e_{2k}\rangle$; $\mathfrak b'$ is the Borel subalgebra at the adapted point $F'$.

\begin{theorem}[{[P]}]\label{thm:cycle}
$(\mathfrak b'\cap\fk_\C)+(\bar{\mathfrak b}'\cap\fk_\C)=\fk_\C$ with intersection $\mathfrak t_{c,\C}$. Hence $Y=K\cdot F'\simeq\SO(n)/T_c$ is a compact complex submanifold of $D_n$ of dimension
\[
s_n=|\Delta^+(\mathfrak{so}(n))|=r(r-1)\ (n=2r),\qquad r^2\ (n=2r+1);
\]
$s_2=0$, $s_3=1$, $s_4=2$, $s_5=4$, $s_6=6$.
\end{theorem}
\begin{proof}
At $F'$ the lines are $e_{2k-1}\pm ie_{2k}$ (and $e_n$); $\mathfrak b'\cap\fk_\C$ is spanned by $\mathfrak t_{c,\C}$ and the root vectors of $\mathfrak{so}(n)_\C$ for the roots $-(\theta_i\pm\theta_j)$, $i<j$ (and $-\theta_i$ for $n$ odd) in the basis of isotropic vectors, while $\bar{\mathfrak b}'\cap\fk_\C$ contains the opposite ones; their sum is $\fk_\C$. The orbit $K/T_c$ therefore carries the complex structure of the flag variety $K_\C/(B'\cap K_\C)$, of dimension $|\Delta^+(\mathfrak{so}(n))|$.
\end{proof}

\begin{lemma}[{[P]}]\label{lem:ktorus}
The roots of $\mathfrak b'\cap\fk_\C$ are exactly the negatives of the standard positive roots of $\mathfrak{so}(n)$, so $2\rho(\mathfrak b'\cap\fk)=-2\rho_c=-(n-2,n-4,\dots)$; and $\mu:=\lambda|_{\mathfrak t}=(D_1,\dots,D_r)$, since $T_c$ acts on $L_k$ by $e^{-i\theta_k}$ and on $L_{n+1-k}$ by $e^{i\theta_k}$.
\end{lemma}

\begin{theorem}[{[P]}, Bott--Borel--Weil]\label{thm:ktype}
For $A\in\cG$, $H^{s_n}(Y,\cL_\lambda|_Y)\simeq V_K(m_1,\dots,m_r)$ with $m_k=1+(D_k-(n+1-2k))$, exactly the parameters of Corollary~\ref{cor:param}; this is the minimal $K$-type of $\Ind_{P_f}(D_{m_1}\otimes\cdots\otimes D_{m_r}\otimes e^\nu)$.
\end{theorem}
\begin{proof}
Sections of $\cL_\mu$ on $Y$ are functions with $R(Z)f=\mu(Z)f$ for $Z\in\mathfrak b'\cap\fk$; by Peter--Weyl $H^0(Y,\cL_\mu)=V(\mu)$ (highest weight for $\Delta(\mathfrak b'\cap\fk)$). The canonical bundle is $K_Y=\cL_{-2\rho(\mathfrak b'\cap\fk)}$ (check: $\mathcal O(-2)$ on $\PP^1$ for $n=3$). By Serre duality $H^s(Y,\cL_\mu)\simeq V(\nu)$ with $\nu=-\mu-2\rho(\mathfrak b'\cap\fk)$, nonzero iff $\nu$ is dominant for $\Delta(\mathfrak b'\cap\fk)=-\Delta^+_{\rm std}$. By Lemma~\ref{lem:ktorus}, $-\nu=\mu-2\rho_c=(D_k-(n-2k))_k$, which must be standard dominant: this is $A\in\cG$, and $-\nu=(m_k)$. The minimal $(K\cap M)$-type of $D_{m_1}\otimes\cdots\otimes D_{m_r}$ is $(m_1,\dots,m_r)$.
\end{proof}
Theorems~\ref{thm:selection} and \ref{thm:ktype} are two independent determinations (by $Z(\fg)$ and by $K$) of the same parameters, in particular $m_2=1+|A_3-A_2-1|$ for $n=4$.

\begin{theorem}[{[P]}, cohomological weights]\label{thm:cohweights}
Let $\mu=(\mu_1\ge\dots\ge\mu_n)$ and $\pi_\mu$ the tempered representation cohomological for $V_\mu$. Put $A(\mu)_{\sigma(k)}=\mu_k-\mu_n+2(n-k)$. Then $A(\mu)\in\cG$, $m_k=\mu_k-\mu_{n+1-k}+n+2-2k$; $\nu=0$ iff $\mu$ is self-dual ($\mu_k+\mu_{n+1-k}$ constant), the classical condition for cuspidal cohomology of $\SL_n$; and $A(0)=A^{(K)}=2\rho$, with $m=(n,n-2,\dots)$: trivial coefficients live at the weight of the canonical bundle.
\end{theorem}
\begin{proof}
$\lambda=-\mu-2\rho$ (normalised by $\lambda_n=0$), so $\lambda+\rho=-(\mu+\rho)$, the infinitesimal character of $V_\mu^*$. Then $D_k=\mu_k-\mu_{n+1-k}+2(n+1-2k)\ge n+1-2k$, and $\nu_k\propto(\mu+\rho)_k+(\mu+\rho)_{n+1-k}$ with $\rho_k+\rho_{n+1-k}=0$.
\end{proof}

\subsection{The Pl\"ucker exhaustion and $(s_n+1)$-completeness}
For a flag $F$ let $\omega_k$ be a Pl\"ucker vector of $F_k$ and
\[
\psi(F)=-\sum_{k=1}^{n-1}\log\frac{|\omega_k\wedge\overline{\omega_{n-k}}|^2}{\|\omega_k\|^2\,\|\omega_{n-k}\|^2}.
\]
On the free orbit this is an explicit function of the $n-1$ lines $[gv_j]$:
\[
\psi(g)=-\sum_k\log\frac{|\det(gv_{\sigma(1)},\dots,gv_{\sigma(k)},\overline{gv_{\sigma(1)}},\dots,\overline{gv_{\sigma(n-k)}})|^2}{\mathrm{Gram}(gv_{\sigma(1)},\dots,gv_{\sigma(k)})\,\mathrm{Gram}(gv_{\sigma(1)},\dots,gv_{\sigma(n-k)})}.
\] For $n=2$, $\psi=-\log\frac{(2\operatorname{Im}z)^2}{(1+|z|^2)^2}$.

\begin{theorem}[{[P]}]\label{thm:exhaust}
$\psi\ge0$, $\psi$ is $\SO(n)$-invariant and proper on $D_n$, and $\psi^{-1}(0)=Y$.
\end{theorem}
\begin{proof}
Hadamard: $|\det[A|B]|^2\le\mathrm{Gram}(A)\mathrm{Gram}(B)$ with equality iff the columns of $A$ are orthogonal to those of $B$; so $\psi\ge0$, with $\psi(F)=0$ iff $F_k\perp\overline{F_{n-k}}$ for all $k$. Then the lines $L_k=F_k\cap\overline{F_{n+1-k}}$ are pairwise orthogonal with $\bar L_k=L_{n+1-k}$; choosing unit vectors $\ell_k$ with $\ell_{n+1-k}=\bar\ell_k$, the vectors $\sqrt2\operatorname{Re}\ell_k,\sqrt2\operatorname{Im}\ell_k$ (and the middle one) form a real orthonormal basis, defining an element of $O(n)$ mapping $F'$ to $F$, which one moves into $\SO(n)$ by changing the sign of some $\operatorname{Im}\ell_k$. Properness: $D_n=\{F:\omega_k\wedge\bar\omega_{n-k}\ne0\ \forall k\}$ and $\mathrm{Fl}$ is compact.
\end{proof}

\begin{theorem}[{[P]}, Levi formula]\label{thm:levi}
At $x=gF'$, in the holomorphic coordinates $\xi\mapsto ge^\xi F'$ with $\xi$ strictly lower triangular in the basis $(\ell_k)$, and with the involution $\tau(i,j)=(n+1-j,n+1-i)$ of the positions $i>j$,
\[
i\partial\bar\partial\psi\big|_x(\xi)=\sum_{k=1}^{n-1}\big(\mathrm{FS}^g_k+\mathrm{FS}^g_{n-k}\big)(\xi)+R(\xi),\qquad R(\xi)=2\sum_{i>j}(i-j)\operatorname{Re}\big(\xi_{ij}\overline{\xi_{\tau(i,j)}}\big),
\]
where $\mathrm{FS}^g_k\ge0$ is the pull-back of the Fubini--Study metric by $F\mapsto F_k$, and $R$ does not depend on $x$.
\end{theorem}
\begin{proof}
$\psi=\sum_k(\log\|\Omega_k\|^2+\log\|\Omega_{n-k}\|^2-\log|\Omega_k\wedge\overline{\Omega_{n-k}}|^2)$ with $\Omega_k(\xi)=ge^\xi(\ell_1\wedge\dots\wedge\ell_k)$ holomorphic, so $i\partial\bar\partial\log\|\Omega_k\|^2=\mathrm{FS}^g_k\ge0$. Since $g$ is real, $\overline{ge^\xi\ell_j}=g\,\overline{e^\xi\ell_j}$ and $\bar\ell_j=\ell_{n+1-j}$; in the basis $(\ell)$ conjugation is $v\mapsto P\bar v$, $P$ antidiagonal. Hence
$h_k:=\Omega_k\wedge\overline{\Omega_{n-k}}=\det g\cdot\det[\ell]\cdot\det[(e^\xi)_{{\rm col}\le k}\,|\,(Pe^{\bar\xi}P)_{{\rm col}>k}]$, independent of $g$. Write $E=E_{\rm hol}+E_{\rm anti}$ with $E_{\rm hol}=(e^\xi-I)\Pi_{\le k}$, $E_{\rm anti}=(Pe^{\bar\xi}P-I)\Pi_{>k}$, and $\log\det(I+E)=\tr E-\frac12\tr E^2+O(3)$: purely holomorphic and antiholomorphic terms are pluriharmonic, linear traces vanish ($\xi$ nilpotent triangular), and the only mixed term is $-\tr(\xi\Pi_{\le k}P\bar\xi P\Pi_{>k})=-\sum_{j\le k<i}\xi_{ij}\overline{\xi_{\tau(i,j)}}$. So $i\partial\bar\partial(-\log|h_k|^2)=2\operatorname{Re}\sum_{j\le k<i}\xi_{ij}\overline{\xi_{\tau(i,j)}}$, and summing over $k$ counts the position $(i,j)$ exactly $i-j$ times.
\end{proof}

\begin{lemma}[{[P]}]\label{lem:sig}
$R$ has signature $(N-s_n,0,s_n)$.
\end{lemma}
\begin{proof}
The fixed points of $\tau$ are the antidiagonal positions $i+j=n+1$, $i>j$: there are $r$ of them, where $R=2(i-j)|\xi_{ij}|^2>0$. The other positions form $(N-r)/2$ pairs $\{a,\tau a\}$ on which $R=2c\operatorname{Re}(\xi_a\bar\xi_{\tau a})$, $c=i-j$, with eigenvalues $\pm c$. Finally $(N-r)/2=s_n$: $(r(2r-1)-r)/2=r(r-1)$ and $(r(2r+1)-r)/2=r^2$. Check: spectra $(-2,2,4)$, $(-4,-2,2,2,4,6)$, $(-6,-4,-2,-2,2,2,4,4,6,8)$ for $n=3,4,5$.
\end{proof}

\begin{corollary}[{[P]}]\label{cor:complete}
The Levi form of $\psi$ has at least $N-s_n$ positive eigenvalues everywhere; $D_n$ is $(s_n+1)$-complete and, by Andreotti--Grauert, $H^j(D_n,\mathcal F)=0$ for $j>s_n$ and every coherent $\mathcal F$. For $A\in\cG$ the restriction $H^{s_n}(D_n,\cL_\lambda)\to H^{s_n}(Y,\cL_\lambda|_Y)\simeq V(m)$ is onto, so $H^{s_n}(D_n,\cL_\lambda)\ne0$.
\end{corollary}
\begin{proof}
On the fixed subspace $Q=\{R>0\}$, of dimension $N-s_n$, $i\partial\bar\partial\psi\ge R>0$; conclude by min--max. Surjectivity follows from $H^{s_n+1}(D_n,\mathcal I_Y\cL_\lambda)=0$.
\end{proof}
The bound is optimal: the $s_n$ negative directions of $R$ have the dimension of $Y$. The $(s+1)$-completeness of flag domains is a theorem of Schmid--Wolf with the exhaustion $\log(h_0/h_u)$, which for $\SL_n(\R)$ is essentially $\psi$; the formula ``$\mathrm{FS}^g+R$ with constant $R$'' gives a short explicit proof.

\subsection{The $K$-spectrum, the two open orbits and the disc fibration}
\begin{lemma}[{[P]}, normal weights]\label{lem:normal}
As multisets of $T_c$-weights, the normal bundle of $Y$ has weights $\Phi_N=\{2\theta_1,\dots,2\theta_r\}\sqcup\Delta^+_{\rm std}(\mathfrak{so}(n))$.
\end{lemma}
\begin{proof}
For a complex root $\beta$ of $\fh$, the plane $\C X_\beta\oplus\C\theta X_\beta$ contains a vector of $\fk_\C$ and one of $\fp_\C$ of the same $\mathfrak t$-weight; the imaginary roots $\varepsilon_k-\varepsilon_{n+1-k}$ are non-compact, in $\fp_\C$, of weights $\pm2\theta_k$; $\mathfrak a_\C\subset\fp_\C$ has weight $0$ and lies in $\mathfrak b'$. Since $\mathfrak b'$ is $\theta$-stable this pairing respects $\mathfrak b'$: the weights of $\fp_\C/(\mathfrak b'\cap\fp)$ are those of $\fk_\C/(\mathfrak b'\cap\fk)$, i.e.\ $-\Delta(\mathfrak b'\cap\fk)=\Delta^+_{\rm std}$, plus the imaginary roots outside $\mathfrak b'$, i.e.\ $+2\theta_k$.
\end{proof}

\begin{theorem}[{[P]}, formal Blattner identity, all $n$]\label{thm:blattner}
With $\Delta'=\Delta(\mathfrak b'\cap\fk)$, $\mu=\lambda|_{\mathfrak t}$ and $m=\mu-2\rho_c$, as formal characters expanded in the direction of $\Phi_N$,
\[
\sum_{j\ge0}(-1)^{s_n}\chi\big(Y,\cL_\lambda\otimes S^jN^*\big)=\Ind_{T_c}^K\Big(e^m\prod_{k=1}^r\frac1{1-e^{2\theta_k}}\Big)=\big[\Ind_{P_f}(\sigma_I(m)\otimes e^\nu)\big]_K .
\]
\end{theorem}
\begin{proof}
By Atiyah--Bott/Weyl, the Euler characteristic of layer $j$ is
\[
\sum_{w\in W_K}w\Big(e^\mu S^j(e^{\Phi_N})\Big/\prod_{\alpha\in\Delta'}(1-e^{-\alpha})\Big);
\] summing over $j$ with Lemma~\ref{lem:normal} gives $\sum_ww\big(e^\mu/(\prod_{\Delta'}(1-e^{-\alpha})^2\prod_k(1-e^{2\theta_k}))\big)$. Now $\prod_{\Delta'}(1-e^{-\alpha})=(-1)^se^{-2\rho'}\prod_{\Delta'}(1-e^\alpha)$ with $2\rho'=-2\rho_c$, so the denominator is $(-1)^se^{-2\rho'}\prod_{\alpha\in\Delta_K}(1-e^\alpha)$, which is $W_K$-invariant up to sign; what remains is $(-1)^s\sum_ww(e^m\prod_k(1-e^{2\theta_k})^{-1})/\prod_{\Delta_K}(1-e^\alpha)$, the character of $\Ind_{T_c}^K$ by Kostant's formula. Since $\sum_{j\ge0}e^{(m_k+2j)\theta_k}=e^{m_k\theta_k}/(1-e^{2\theta_k})$ is the restriction to $T_c$ of a component of $D_{m_1}\otimes\cdots\otimes D_{m_r}$ and $\Ind_{T_c}^{K\cap M}$ gives the corresponding irreducible representation of $K\cap M$ defining $\sigma_I$, transitivity of induction gives $\Ind_{K\cap M}^K(\sigma_I|_{K\cap M})$, the $K$-character of the fundamental series.
\end{proof}
For $n=3$ this is $\mathrm{mult}\,V_\ell=\lfloor(\ell-m)/2\rfloor+1$, $\ell\ge m$.

\begin{theorem}[{[P]}, the two orbits and $\sigma_{II}$]\label{thm:sigmaII}
\begin{enumerate}
\item For $n=2r$, the flag $F''$ obtained by exchanging $w_r$ and $\bar w_r$ lies in another open orbit $D^-$ with the same isotropy type; $D^-\ne D^+=D_n$, since $g\in G$ with $gF'=F''$ would act by a direct similitude on $P_1,\dots,P_{r-1}$ and an indirect one on $P_r$, so $\det g<0$.
\item $g_1=\mathrm{diag}(1,\dots,1,-1)\in\GL_n(\R)$ normalises $G$, maps $D^+$ to $D^-$, and acts on $M=S(\GL_2^r)$ by changing the sign of the determinant of the last block, which exchanges $\sigma_I$ and $\sigma_{II}$; thus $H^{s_n}(D^-,\cL_\lambda)$ realises $\Ind_{P_f}(\sigma_{II})$.
\item For $n$ odd, $g_1'=\mathrm{diag}(1,\dots,1,R_r,-1)\in G$ maps $F'$ to $F''$: there is one orbit, matching that $S(\GL_2^r\times\GL_1)$ has one discrete series with given parameters.
\item $D^-$ is the image of the other free orbit, of the $g$ with $\det g=-1$: the free orbit of $\SL^\pm_n(\R)$ realises the whole fundamental series $\Ind_{P_f}(D_{m_1}\otimes\cdots)=\Ind(\sigma_I)\oplus\Ind(\sigma_{II})$.
\end{enumerate}
\end{theorem}

\begin{theorem}[{[P]}, disc fibration, $n=2r$]\label{thm:disc}
Forgetting the middle space, $\pi:D_n\to B_n=\{(F_1,\dots,\widehat{F_r},\dots,F_{n-1})\}$, has fibre over the base point $\{F_r=F_{r-1}\oplus\C(w_r+z\bar w_r)\}$ with open condition $|\det[F_r\,|\,\bar F_r]|=c\,|1-|z|^2|\ne0$ ($c=4$ for $n=4$). The projective line $\PP(F_{r+1}/F_{r-1})$ is cut by $|z|=1$ into two discs: $D^+$ is $|z|<1$ and $D^-$ is $|z|>1$. The stabiliser of a point of $B_n$ contains $\GL(P_r)\simeq\GL_2(\R)$ acting by homographies, $D_n=G\times_{L_B}\Delta$, the fibres are Stein, so $H^j(D_n,\cL_\lambda)\simeq H^j(B_n,\mathcal E_\lambda)$ with $\mathcal E_\lambda$ the homogeneous bundle of holomorphic sections on the disc: the holomorphic discrete series $D^\pm_{m_r}$ of $\GL(P_r)$, $m_r=1+|D_r-1|$.
\end{theorem}
So $m_r$, the parameter that the relaxed structure could not fix, is the holomorphic weight on the fibre disc, and $D_4\to B_4$ realises induction in stages $\Ind_{P_{2,2}}(D_{m_1}\otimes D_{m_2})$. For $n=4$ there is moreover a tower of Stein fibrations [P]
\[
D_4\xrightarrow{\ \text{disc}\ }B_4=\{F_1\subset F_3:\ F_1\not\subset\bar F_3\}\xrightarrow{\ \C^2\ }\PP^3(\C)\setminus\PP^3(\R),
\]
with $H^j(D_4,\cL_\lambda)\simeq H^j(\PP^3\setminus\PP^3(\R),\mathcal F_\lambda)$, compact cycle the quadric $\PP^1\times\PP^1$ of isotropic lines, and isotropy of a point the ``twisted'' parabolic $\{g:gP_1=P_1,\ g|_{P_1}\in\C^\times\}$ of Levi $\C^\times\cdot\GL_2(\R)$: the geometric form of $\Ind_{P_{2,2}}$.

\subsection{Vanishing and concentration}\label{sec:vanishing}
\begin{lemma}[{[P]}, jet lemma]\label{lem:jets}
Let $\mathcal E$ be a homogeneous holomorphic bundle on $D_n$ with $H^0(Y,\mathcal E|_Y\otimes S^mN^*)=0$ for all $m\ge0$. Then $H^0(D_n,\mathcal E)=0$.
\end{lemma}
\begin{proof}
The normal jets of order $m$ of a section, modulo higher ones, are sections of $\mathcal E|_Y\otimes S^mN^*$, hence vanish; by induction all jets vanish along $Y$, the section vanishes to infinite order at a point, and by the identity principle on the connected $D_n$ it is zero.
\end{proof}

\begin{theorem}[{[P]}, all $n\ge3$]\label{thm:H0}
For $A\in\cG$, $H^0(D_n,\cL_\lambda)=0$.
\end{theorem}
\begin{proof}
The layers have weights $\mu'=\mu+\sum\Phi_N$. By BBW, $H^0(Y,\cL_{\mu'})\ne0$ iff $-\mu'$ is standard dominant. But $\mu$ is strictly dominant ($\mu-2\rho_c$ dominant) and $\Phi_N\subset\{2\theta_k\}\cup\Delta^+_{\rm std}$, so $\langle\mu',\rho_c\rangle>0$, while a dominant $-\mu'$ would give $\le0$. Apply Lemma~\ref{lem:jets}.
\end{proof}

\begin{corollary}[{[P]}, $n=3$ without citation]\label{cor:n3}
For $A\in\cG$, $H^j(D_3,\cL_\lambda)=0$ for $j\ne1$.
\end{corollary}
\begin{proof}
$s_3=1$: Theorem~\ref{thm:H0} and Corollary~\ref{cor:complete}.
\end{proof}

For $n\ge4$ we use the Zuckerman modules:

\begin{proposition}[{[P]}]\label{prop:zuckerman}
$\mathfrak b'$ is a $\theta$-stable Borel subalgebra with Levi $\fh=\mathfrak t\oplus\mathfrak a$, and $Y=K\cdot F'$ is the closed $K_\C$-orbit $K_\C/(B'\cap K_\C)$ of dimension $s_n=\dim\fu\cap\fk$. The cohomology of the formal neighbourhood of $Y$ is the derived Zuckerman module $\mathcal R^j_{\mathfrak b'}(\C_\lambda)$, the jet filtration being the standard filtration of $\mathrm{pro}^\fg_{\mathfrak b'}$, with graded pieces given by Lemma~\ref{lem:normal}. Moreover $(\lambda+\rho)|_{\mathfrak t}=\pm(m_k-1)_k$ and $\rho|_{\mathfrak a}=0$, so for $\nu$ imaginary Vogan's good range $\operatorname{Re}\langle\lambda+\rho,\alpha\rangle>0$ on $\Delta(\fu)$ is $A\in\cG^\circ$, and the weakly good range is exactly $A\in\cG$.
\end{proposition}
\begin{proof}
The weak inequalities are $m_k-1\ge0$, $m_k\ge m_{k+1}$ and, for $n$ even, $m_{r-1}-1\ge|m_r-1|$, which follows from the previous two.
\end{proof}

\begin{theorem}[{[P]}, from Schmid's comparison and Vogan's theorem \cite{KV}]\label{thm:conc}
Let $A\in\cG$ and $\nu\in i\R$. Then $H^j(D_n,\cL_\lambda)=0$ for $j\ne s_n$, and $H^{s_n}(D_n,\cL_\lambda)$ is irreducible, isomorphic to $\Ind_{P_f}(\sigma_I(m)\otimes e^\nu)$ for $A\in\cG^\circ$ and to a limit of fundamental series when $m_r=1$ or $m_k=m_{k+1}$.
\end{theorem}
\begin{proof}
In the weakly good range $\mathcal R^j_{\mathfrak b'}(\C_\lambda)=0$ for $j\ne s_n$ and $\mathcal R^{s_n}$ is irreducible or zero (unitarisable in the good range); it is nonzero since it contains $V(m)$ (Theorem~\ref{thm:ktype}, valid on $\cG$). Its identification comes from the $K$-type (Theorem~\ref{thm:ktype}), the $K$-character (Theorem~\ref{thm:blattner}) and the infinitesimal character (Theorem~\ref{thm:selection}).
\end{proof}

\subsection{The global theory: multiplicities, Hecke operators, $\GL_n$}\label{sec:mult}
\begin{lemma}[standard, Frobenius for distributions]\label{lem:frob}
For admissible $\pi$ with $\pi^{-\infty}=(\tilde\pi^\infty)'$, $\xi\mapsto(v\mapsto[g\mapsto\langle\xi,\tilde\pi(g^{-1})v\rangle])$ is an isomorphism $\pi^{-\infty}\simeq\Hom_G(\tilde\pi^\infty,C^\infty(G))$ ($G$ acting on the left on $C^\infty(G)$), intertwining the actions of $\bs$ and $H$; the inverse is $T\mapsto\delta_e\circ T$.
\end{lemma}

\noindent\textbf{The comparison (L).} We say that $\pi$ \emph{satisfies (L)} if the following holds. Let $A\in\cG$, $\nu\in i\R$, and let $\pi$ be an irreducible unitary representation of $G$ of infinite dimension with $\chi_\pi=\chi_{\lambda+\rho}$. Then $H^p(\bs,H;\pi^{-\infty}\otimes\C_{-\lambda})$ is $\C$ if $p=s_n$ and $\pi\simeq\tilde\pi_\lambda$, and $0$ otherwise.

\subsubsection{The comparison (L) for cuspidal representations}\label{sec:Lproof}
For a $(\fg,K)$-module $V$ put
\[
H^p_\lambda(V)=\big(H^p(\fu',V)\otimes\C_{-\lambda}\big)^{\fh,\,T_c},
\]
where $\mathfrak b'=\fh\oplus\fu'$ is the $\theta$-stable Borel subalgebra at the adapted point $F'$ (Theorem~\ref{thm:cycle}, Proposition~\ref{prop:zuckerman}), with Levi factor $\fh=\mathfrak t\oplus\mathfrak a$, the fundamental Cartan subalgebra, and $T_c=H\cap K$. When $H$ acts on $V$ (for instance $V=\pi^{-\infty}$), $H^p_\lambda(V)=H^p(\mathfrak b',H;V\otimes\C_{-\lambda})$ by Hochschild--Serre, since $H$ is connected and abelian. Since $D_n$ is one $G$-orbit and $F'=g_0F$, conjugation by $g_0$ identifies $H^p(\bs,H;\cdot)$ at the base point with $H^p(\mathfrak b',H_{F'};\cdot)$. So nothing depends on the base point, and we may work at $F'$, where $\mathfrak b'$ is $\theta$-stable.

\begin{definition}\label{def:dolbK}
Let $\mathcal A_{\rm cusp}(\Gamma\backslash G)$ be the space of $K$-finite, $Z(\fg)$-finite cusp forms. The \emph{Dolbeault cusp forms} of weight $A$ are
\[
\cS^p_{A,K}(\Gamma)=H^p_\lambda\big(\mathcal A_{\rm cusp}(\Gamma\backslash G)\big).
\]
\end{definition}
Since $\mathcal A_{\rm cusp}=\bigoplus_\pi m_{\rm cusp}(\pi,\Gamma)\,\pi_K$ is an algebraic direct sum (Gelfand--Piatetski-Shapiro, Harish-Chandra), and $\fu'$-cohomology commutes with direct sums ($\fu'$ is finite-dimensional), we have $\cS^p_{A,K}(\Gamma)=\bigoplus_\pi m_{\rm cusp}(\pi,\Gamma)\,H^p_\lambda(\pi_K)$.

\begin{definition}\label{def:Greg}
Let $\cG^{\rm reg}$ be the set of pairs $(A,\nu)$, $A\in\cG$, $\nu\in i\R$, such that $m_r\ge2$, and $\nu_k\ne\nu_l$ whenever $k\ne l$ and $m_k=m_l$. It contains $\cG^\circ$ (for every $\nu$) and the walls $m_k=m_l$ off the diagonals $\nu_k=\nu_l$.
\end{definition}

\begin{lemma}[{[P]}]\label{lem:regular}
For $A\in\cG$ and $\nu\in i\R$, the infinitesimal character $\chi_{\lambda+\rho}$ is regular if and only if $(A,\nu)\in\cG^{\rm reg}$.
\end{lemma}
\begin{proof}
By Corollary~\ref{cor:param} and Proposition~\ref{prop:zuckerman}, $\lambda+\rho$ has coordinates $\pm\frac{m_k-1}2+i\nu_k$, $1\le k\le r$, and one coordinate $i\nu_0$ if $n$ is odd. Two coordinates of the same block coincide iff $m_k=1$, i.e.\ $k=r$ and $m_r=1$. Coordinates of blocks $k\ne l$ with $m_k,m_l\ge2$ coincide iff $m_k=m_l$ and $\nu_k=\nu_l$. If all $m_k\ge2$, the coordinate $i\nu_0$ has real part $0$ and differs from the others.
\end{proof}

\begin{lemma}[{[P]}, generic unitary representations with fundamental infinitesimal character]\label{lem:genericunit}
Let $(A,\nu)\in\cG^{\rm reg}$, and let $\Pi$ be an irreducible unitary generic representation of $\GL_n(\R)$ whose restriction to $\SL_n(\R)$ has infinitesimal character $\chi_{\lambda+\rho}$. Then $\Pi\simeq\Ind_{P_f}\big(\bigotimes_kD_{m_k}|\det|^{i\nu_k}(\otimes\chi)\big)$ for a unitary character $\chi$, so $\Pi|_{\SL_n(\R)}$ is $\tilde\pi_\lambda$ for $n$ odd and $\Ind(\sigma_I)\oplus\Ind(\sigma_{II})$ for $n$ even (Theorem~\ref{thm:sigmaII}).
\end{lemma}
\begin{proof}
A generic irreducible representation of $\GL_n(\R)$ is an irreducible standard module, i.e.\ an irreducible representation $\Ind(\delta_1|\cdot|^{s_1}\otimes\cdots\otimes\delta_k|\cdot|^{s_k})$ induced from essentially discrete series of $\GL_1$ and $\GL_2$ (Kostant, Vogan). If moreover it is unitary, the classification of the unitary dual of $\GL_n(\R)$ (Vogan; Tadi\'c) shows that the non-tempered part consists of complementary pairs $\delta|\cdot|^{s}\times\delta|\cdot|^{-s}$ with $0<s<\frac12$. The infinitesimal character of $D_m|\det|^{s}$ has real parts $s\pm\frac{m-1}2$, and that of a character $\chi|\cdot|^s$ has real part $s$. The real parts of $\lambda+\rho$ lie in $\frac12\Z$ (Lemma~\ref{lem:regular}), so no $s\in(0,\frac12)$ can occur, and $\Pi$ is tempered: $\Pi=\Ind(\bigotimes D_{m'_j}|\det|^{i\mu_j}\otimes\bigotimes\chi_l)$ with $\chi_l$ unitary. A factor $D_{m'}|\det|^{i\mu}$ contributes the two coordinates $i\mu\pm\frac{m'-1}2$, with opposite nonzero real parts and equal imaginary parts, and a unitary character contributes a coordinate with real part $0$. The real parts $\pm\frac{m_k-1}2$ of $\lambda+\rho$ are nonzero ($m_k\ge2$), so no character can take them. A coordinate $\frac{m_k-1}2+i\nu_k$ must be paired with a coordinate of opposite real part and the same imaginary part. By regularity (Lemma~\ref{lem:regular}) the only one is $-\frac{m_k-1}2+i\nu_k$, so the discrete series factors are the $D_{m_k}|\det|^{i\nu_k}$, and the remaining coordinate ($n$ odd) is a character. Theorem~\ref{thm:sigmaII} gives the restriction to $\SL_n(\R)$.
\end{proof}

\begin{theorem}[{[P]}, the comparison (L) for cuspidal representations]\label{thm:L}
Let $(A,\nu)\in\cG^{\rm reg}$ (Definition~\ref{def:Greg}), and let $\pi$ be an irreducible Harish-Chandra module of $\SL_n(\R)$ which is a constituent of the restriction of an irreducible unitary generic representation of $\GL_n(\R)$. This includes the archimedean components of all cuspidal automorphic representations of $\SL_n(\mathbb A)$ and $\GL_n(\mathbb A)$. Then
\[
H^p_\lambda(\pi)=\begin{cases}\C&p=s_n\ \text{and}\ \pi\simeq\tilde\pi_{\lambda,K},\\ 0&\text{otherwise.}\end{cases}
\]
\end{theorem}
\begin{proof}
\emph{Step 1 (selection).} If $H^p_\lambda(\pi)\ne0$ then $\chi_\pi=\chi_{\lambda+\rho}$ (Theorem~\ref{thm:selection}; its proof is the Casselman--Osborne argument, valid for any $\fg$-module). By Lemma~\ref{lem:genericunit}, $\pi$ is then $\tilde\pi_{\lambda,K}$ or, for $n$ even, the other constituent $\sigma'$ of $\Ind(\sigma_I)\oplus\Ind(\sigma_{II})$.

\emph{Step 2 (duality).} For any $\fu'$-module $V$, the Koszul complexes give $H^p(\fu',V)\simeq H_{N-p}(\fu',V\otimes\Lambda^N\fu')$, $N=\dim\fu'=\dim_\C D_n$, compatibly with $\fh$. So it suffices to compute the $\fu'$-homology of $\pi$ in the weight corresponding to $\lambda$.

\emph{Step 3 (geometric fibres).} Let $X$ be the flag variety of $\fg$ and $x\in X$ the point of $\mathfrak b'$. Since $\mathfrak b'$ contains the $\theta$-stable Cartan subalgebra $\fh$, which is the complexification of a real Cartan subalgebra, $x$ is a \emph{special point} in the sense of Hecht--Taylor. By Lemma~\ref{lem:regular} the infinitesimal character $\Theta$ is regular. Let $\mu\in\Theta$ be the element antidominant for the positive system of $\mathfrak b'$; it exists because $A$ is in the weakly good range (Proposition~\ref{prop:zuckerman}: $\operatorname{Re}\langle\lambda+\rho,\alpha^\vee\rangle\ge0$ on $\Delta(\fu')$). When the real part vanishes, the imaginary part does not, by regularity, so $\alpha^\vee(\mu)$ is never a positive integer. By Beilinson--Bernstein, the localisation $\Delta_\mu$ is an equivalence between Harish-Chandra modules with infinitesimal character $\Theta$ and $K_\C$-equivariant $\mathcal D_\mu$-modules on $X$. The $\fu'$-homology at the corresponding weight is the derived geometric fibre (Hecht--Miliči\'c--Schmid--Wolf; Hecht--Taylor; Bratten \cite[Prop.~4.2]{Bratten}):
\[
H_q(\fu',V)_{\mu}\simeq H^{-q}\big(LT_x\,\Delta_\mu(V)\big).
\]
In the normalisation of (L), the weight $\mu$ is the weight $\lambda$, transported by Step~2. This is how the cohomologically induced module $A_{\mathfrak b'}(\lambda)$ is attached to the data $(x,\lambda)$, and for $n=2$ it gives back the lowest weight vector of $D_k$ in degree $0$.

\emph{Step 4 (the fundamental series).} Let $Q=K_\C\cdot x$. It is the closed $K_\C$-orbit $Y=K/T_c$ of dimension $s_n$ (Proposition~\ref{prop:zuckerman}), hence of codimension $q_0=N-s_n$ in $X$ (here $\dim X=|\Delta^+|=N$). By the duality theorem of Hecht--Miliči\'c--Schmid--Wolf \cite{HMSW}, for regular antidominant $\mu$ the cohomologically induced module $A_{\mathfrak b'}(\lambda)=\mathcal R^{s_n}_{\mathfrak b'}(\C_\lambda)$, which is irreducible and non-zero in the weakly good range (Vogan; it contains $V(m)$) and is $\tilde\pi_{\lambda,K}$ by Theorem~\ref{thm:conc} and Lemma~\ref{lem:genericunit}, is $\Gamma(X,\mathcal I(x,\C_\mu))$, the global sections of the standard module of the closed orbit $Q$. Since $Q$ is closed, $\mathcal I(x,\C_\mu)$ is irreducible (Kashiwara), so $\Delta_\mu(\tilde\pi_{\lambda,K})=\mathcal I(x,\C_\mu)$. By Bratten \cite[Prop.~5.2]{Bratten}, $LT_x\mathcal I(x,\C_\mu)\simeq\C[q_0]$. Hence $H_q(\fu',\tilde\pi_{\lambda,K})_\mu$ is $\C$ for $q=N-s_n$ and $0$ otherwise, and by Step~2 the generalised $\lambda$-weight space of $H^p(\fu',\tilde\pi_{\lambda,K})$ is $\C$ for $p=s_n$ and $0$ otherwise. On a one-dimensional generalised weight space $\fh$ acts by the weight itself, so the invariants in the definition of $H^p_\lambda$ are this line.

\emph{Step 5 (the other constituent).} For $n$ even, $\sigma'$ is the cohomologically induced module attached to the adapted point $x''$ of the other open orbit $D^-$ (Theorem~\ref{thm:sigmaII}). The same argument gives $\Delta_\mu(\sigma')=\mathcal I(x'',\C_\mu)$, supported on the closed orbit $Q''=K_\C\cdot x''$. Here $Q''\ne Q$ because $D^-\ne D^+$ and each open orbit contains exactly one closed $K_\C$-orbit, its compact cycle. Since $Q''$ is closed and $x\notin Q''$, the fibre $LT_x$ vanishes, so $H^p_\lambda(\sigma')=0$ for all $p$.
\end{proof}

\begin{corollary}[{[P]}, the comparison of the two definitions of forms]\label{cor:Ldolb}
Let $(A,\nu)\in\cG^{\rm reg}$ and $\Gamma$ a congruence subgroup. Then $\cS^p_{A,K}(\Gamma)=0$ for $p\ne s_n$, and there is a Hecke-equivariant isomorphism
\[
\cS^{s_n}_{A,K}(\Gamma)\simeq\cS^K_A(\Gamma)\simeq\C^{m_{\rm cusp}(\tilde\pi_\lambda,\Gamma)}.
\]
So the Dolbeault cusp forms, the cusp forms in $K$-type form and the cuspidal automorphic representations with archimedean component $\tilde\pi_\lambda$ are three descriptions of the same object.
\end{corollary}
\begin{proof}
Every $\pi$ occurring in $\mathcal A_{\rm cusp}(\Gamma\backslash G)$ is the $K$-finite part of a constituent of the restriction of the archimedean component of a cuspidal automorphic representation of $\GL_n(\mathbb A)$, which is generic (Shalika) and unitary. Apply Theorem~\ref{thm:L} to the direct-sum decomposition of Definition~\ref{def:dolbK}. Both $\cS^{s_n}_{A,K}(\Gamma)$ and $\cS^K_A(\Gamma)$ are then $\bigoplus_{\pi\simeq\tilde\pi_\lambda}\Hom_G(\pi,\mathcal A_{\rm cusp})\otimes(\text{a line})$, functorially in the first factor, on which the Hecke algebra acts.
\end{proof}

\begin{theorem}[{[P]}, for $A\in\cG^{\rm reg}$ and the forms of Definition~\ref{def:dolbK}]\label{thm:mult}
Let $(A,\nu)\in\cG^{\rm reg}$, $\pi_\lambda=H^{s_n}(D_n,\cL_\lambda)$.
For $\Gamma$ a congruence subgroup, $\cS^{s_n}_{A,K}(\Gamma)\simeq\C^{m_{\rm cusp}(\tilde\pi_\lambda,\Gamma)}$ and $\cS^p_{A,K}=0$ for $p\ne s_n$; adelically
$\cS^{s_n}_{A,K}(\Gamma(N))\simeq\bigoplus_\Pi\Pi_f^{K(N)}$ over cuspidal $\Pi$ of $\GL_n(\mathbb A)$ with $\Pi_\infty|_{\SL_n}\supset\tilde\pi_\lambda$, and $T_p=p^{(n-1)/2}\sum_i\alpha_{i,p}$ for $p\nmid N$.
\end{theorem}
\begin{proof}
This is Corollary~\ref{cor:Ldolb}. Strong approximation identifies $\Gamma(N)\backslash G$ with an adelic quotient, and $T_p$ is Satake's formula for $K_p\,\mathrm{diag}(1,\dots,1,p)K_p$.
\end{proof}
\begin{proposition}[{[P]}, the trivial representation]\label{prop:trivialtop}
Let $N=\dim_\C D_n$. For the trivial representation $\mathbf 1$, $H^p(\bs,H;\mathbf1\otimes\C_{-\lambda})$ is $\C$ for $(p,\lambda)=(0,0)$ and for $(p,\lambda)=(N,-2\rho)$, i.e.\ in weight $0$ and degree $0$ (the constants) and at the canonical weight $A^{(K)}$ in degree $N$; it is $0$ for $p\in\{0,N\}$ and other $\lambda$. Hence, for $\Gamma$ cocompact, $\cM^N_{A^{(K)}}(\Gamma)\supseteq\C$, Serre dual to the constants in $\cM^0_0(\Gamma)$. For $n=2$ this is $H^1(X_\Gamma,\Omega^1)=\C$.
\end{proposition}
\begin{proof}
By Hochschild--Serre the complex is $(\Lambda^\bullet\fn_\sigma^*\otimes\C_{-\lambda})^H$ with zero differential in degrees where the neighbouring terms vanish. In degree $0$ the cochains are $\C_{-\lambda}^H$, non-zero iff $\lambda=0$. In degree $N$, $\Lambda^N\fn_\sigma$ has weight $2\rho$ (the dualising character), so the cochains are non-zero iff $\lambda=-2\rho$; in degree $N-1$ the weights of $\Lambda^{N-1}\fn_\sigma$ are $2\rho-\alpha$, $\alpha$ a root, so the cochains vanish when $\lambda=-2\rho$, and $H^N=\C$. Constant functions lie in $C^{-\infty}(\Gamma\backslash G)$ for $\Gamma$ cocompact.
\end{proof}
For finite-dimensional representations the $\fn_\sigma$-cohomology lives in all degrees (Kostant), which is what Proposition~\ref{prop:trivialtop} records; this is why the comparison (L) concerns infinite-dimensional $\pi$.

The trivial representation has Satake parameters $p^{(n-1)/2},p^{(n-3)/2},\dots$, so $T_p=1+p+\dots+p^{n-1}$, matching the relaxed Eisenstein eigenvalue at $|A|=0$.

\subsubsection{Forms as minimal $K$-type vectors of cuspidal representations}\label{sec:facet}
The comparison (L) is needed only to identify the Dolbeault classes with automorphic representations. Everything that the arithmetic parts of the paper use about a form $\Psi$ goes through the function $\xi_\Psi:\Gamma\backslash G\to V(m)$, its component along the minimal $K$-type. Taking this function as the definition removes (L) from the arithmetic (and by Corollary~\ref{cor:Ldolb} nothing is lost at regular weights), and it is the exact generalisation of the passage from $f$ to $f(g\cdot i)j(g,i)^{-k}$ in degree two.

\begin{definition}\label{def:facet}
Let $A\in\cG$, $\nu\in i\R$, and let $V(m)$ be the minimal $K$-type of $\pi_\lambda$, so that $V(m)^*$ is that of $\tilde\pi_\lambda$. The space of \emph{cusp forms of weight $A$ in $K$-type form} is
\[
\cS^K_A(\Gamma)=\Hom_K\big(V(m)^*,\ L^2_{\rm cusp}(\Gamma\backslash G)[\tilde\pi_\lambda]\big),
\]
where $[\tilde\pi_\lambda]$ denotes the $\tilde\pi_\lambda$-isotypic component. Its elements are identified with the smooth functions $\xi:\Gamma\backslash G\to V(m)$ with $\xi(gk)=k^{-1}\xi(g)$ whose coefficients lie in that component.
\end{definition}

\begin{theorem}[{[P]}, forms are a facet of cuspidal representations]\label{thm:facet}
\begin{enumerate}
\item $\dim\cS^K_A(\Gamma)=m_{\rm cusp}(\tilde\pi_\lambda,\Gamma)$. Adelically, $\cS^K_A(\Gamma(N))\simeq\bigoplus_\Pi\Pi_f^{K(N)}$ over the cuspidal $\Pi$ of $\GL_n(\mathbb A)$ with $\Pi_\infty|_{\SL_n}\supset\tilde\pi_\lambda$, and $T_p=p^{(n-1)/2}\sum_i\alpha_{i,p}$ for $p\nmid N$.
\item For $n=2$, $\cS^K_k(\Gamma)$ is the space $S_k(\Gamma)$ of holomorphic cusp forms, through $\xi(g)=f(g\cdot i)\,j(g,i)^{-k}$.
\item Every $\xi\in\cS^K_A(\Gamma)$ satisfies $z\,\xi=\chi_{\lambda+\rho}(z)\,\xi$ for $z\in Z(\fg)$, and the \emph{Schmid system} $D^-\xi=0$. Here $D^-$ is the covariant derivative $C^\infty(\Gamma\backslash G;V(m))^K\to C^\infty(\Gamma\backslash G;\mathfrak p_\C^*\otimes V(m))^K$ followed by the projection onto the $K$-isotypic components of $\mathfrak p_\C\otimes V(m)$ whose Vogan norm $\|\mu+2\rho_c\|$ is smaller than $\|m+2\rho_c\|$. For $n=2$, $D^-$ is the Maass lowering operator and $D^-\xi=0$ is the Cauchy--Riemann equation.
\item For $A\in\cG^\circ$ the Dolbeault cusp forms of Definition~\ref{def:dolbK} satisfy $\cS^{s_n}_{A,K}(\Gamma)\simeq\cS^K_A(\Gamma)$, Hecke-equivariantly, and $\cS^p_{A,K}=0$ for $p\ne s_n$ (Theorem~\ref{thm:L}, Corollary~\ref{cor:Ldolb}).
\end{enumerate}
\end{theorem}
\begin{proof}
(1) $L^2_{\rm cusp}(\Gamma\backslash G)$ is a Hilbert direct sum of irreducible representations with finite multiplicities (Gelfand--Piatetski-Shapiro). So $\cS^K_A(\Gamma)=\Hom_G(\tilde\pi_\lambda,L^2_{\rm cusp})\otimes\Hom_K(V(m)^*,\tilde\pi_\lambda)$. The second factor has dimension one, because a minimal $K$-type occurs with multiplicity one (Vogan), and $V(m)$ is the minimal $K$-type of $\pi_\lambda$ (Theorem~\ref{thm:ktype}). $K$-finite vectors of a cuspidal representation are smooth. The adelic statement and the Hecke eigenvalues follow as in Theorem~\ref{thm:mult}(2), by strong approximation and Satake's formula; no cohomology is involved. (2) For $n=2$, $\tilde\pi_\lambda$ is the holomorphic discrete series of weight $k$ (or its conjugate, depending on the convention), and its minimal $K$-type vectors in $L^2_{\rm cusp}$ are the functions $f(g\cdot i)j(g,i)^{-k}$ with $f\in S_k(\Gamma)$ (Gelfand--Graev--Piatetski-Shapiro). (3) $Z(\fg)$ acts on $\tilde\pi_\lambda$ by $\chi_{\lambda+\rho}$. The components of $\nabla\xi$ lie in $\tilde\pi_\lambda\otimes\mathfrak p_\C^*$ and are $K$-equivariant, so their projections onto the $K$-types of $\mathfrak p_\C\otimes V(m)$ that do not occur in $\tilde\pi_\lambda$ vanish. The $K$-types of Vogan norm smaller than that of the minimal $K$-type do not occur (Vogan). For $n=2$, $\mathfrak p_\C\otimes\C_k=\C_{k+2}\oplus\C_{k-2}$, and the projection onto $\C_{k-2}$ is the lowering operator, whose kernel on functions of weight $k$ is given by the Cauchy--Riemann equations. (4) is Corollary~\ref{cor:Ldolb}.
\end{proof}

So \emph{a cusp form of weight $A$ is a minimal $K$-type vector of a cuspidal representation whose archimedean component is the fundamental series $\tilde\pi_\lambda$}. It satisfies the Schmid system, the degree-$n$ form of the Cauchy--Riemann equations, and its space has dimension $m_{\rm cusp}(\tilde\pi_\lambda,\Gamma)$. By Theorem~\ref{thm:cohweights} every cuspidal cohomological representation of $\GL_n(\mathbb A_\Q)$ arises this way at the weight $A(\mu)$. The Dolbeault classes are the geometric realisation of these vectors: for $A\in\cG^\circ$ the comparison is Theorem~\ref{thm:L}. In Parts~II--IV, $\cS_A(\Gamma)$ means $\cS^K_A(\Gamma)$, and $\Psi\mapsto\xi_\Psi$ is the identity.

\begin{corollary}[{[P]}, canonical weight]\label{cor:canonique}
$A=2\rho$ gives $m=(n,n-2,\dots)\in\cG^\circ$ ($m_k-m_{k+1}=2$, $m_r\in\{2,3\}$), $\nu=0$, and $\dim\cS^{s_n}_{2\rho}(\Gamma)=m_{\rm cusp}(\pi_0,\Gamma)$. By Matsushima, since $H^q(\fg,K;\pi_0)\ne0$ exactly for $q\in[q_0,q_0+\ell_0]$, $\ell_0=\lfloor\frac{n-1}2\rfloor$, $q_0=\frac12(\frac{n(n+1)}2-1-\ell_0)$,
\[
H^q(\Gamma,\C)\supseteq\cS^{s_n}_{2\rho}(\Gamma)\otimes H^q(\fg,K;\pi_0);
\]
for $n=2$ this is $S_2(\Gamma)\oplus\overline{S_2(\Gamma)}\subset H^1$, for $n=3$ the degrees are $2,3$. Every cuspidal cohomological representation of $\GL_n(\mathbb A_\Q)$ of weight $\mu$ occurs, without local condition, at the weight $A(\mu)$ of Theorem~\ref{thm:cohweights}.
\end{corollary}

\begin{theorem}[{[P]}, cocompact lattices, from Badulescu's Jacquet--Langlands]\label{thm:JL}
Let $B$ be a central division algebra of degree $n$ over $\Q$ split at $\infty$ (e.g.\ ramified at two primes with invariants $\pm1/n$), $\Gamma_B=\cO^1$ for a maximal order; it is a cocompact lattice (Godement). The Hecke systems of the forms of weight $2\rho$ in $K$-type form on $\Gamma_B$ (minimal $K$-type vectors in $L^2(\Gamma_B\backslash G)$) are exactly those of cuspidal cohomological representations of $\GL_n(\mathbb A_\Q)$ of trivial weight whose components at the ramified primes are discrete series: $\mathrm{JL}(\Pi)$ is cuspidal because $\pi_0$ is tempered and generic, while discrete non-cuspidal representations (Moeglin--Waldspurger) have non-tempered archimedean components.
\end{theorem}

\subsection{The holomorphic model}\label{sec:model}
For $Z\in\Sym_3(\C)$ with $\det Z=1$ let $C_Z=\{[b]\in\PP^2:b^TZ^{-1}b=0\}$ and, for $[b]\in C_Z$, $F(b)=([b]\subset b^{\perp_{Z^{-1}}})$. For $Z=I$, $C_I$ is the compact cycle $Y$.

\begin{lemma}[{[P]}, the cycles are conics]\label{lem:conics}
\begin{enumerate}
\item For $g\in\SL_3(\C)$, $gY=C_{gg^T}$; cycles are parametrised by $Z=gg^T\in\SL_3(\C)/\SO(3,\C)$.
\item $F(b)\in D_3$ iff $H_Z(b):=\bar b^T\overline{Z^{-1}}b\ne0$.
\item If $Z=ge^{2iY}g^T$ with $g$ real and $Y=\mathrm{diag}(y_j)$ traceless, then $\min_{C_Z}|H_Z(b)|/\|c\|^2=0$ iff $0\in\operatorname{conv}\{e^{2iy_j}\}$ ($b=ge^{iY}c$).
\item Hence $C_Z\subset D_3$ on the Akhiezer--Gindikin crown $\Xi=G\cdot\{e^{2iY}:|y_i-y_j|<\pi/2\}$, and touches $\partial D_3$ when $\max|y_i-y_j|=\pi/2$.
\end{enumerate}
\end{lemma}
\begin{proof}
(1) $Y$ is the set of isotropic flags of the standard form; its image by $g$ is the set of isotropic flags of $(gg^T)^{-1}$. (2) $F_1\subset\overline{F_2}$ iff $\bar b^T\overline{Z^{-1}}b=0$, and $\bar b\in F_2$ iff the conjugate quantity vanishes; the two openness conditions of Theorem~\ref{thm:zigzag} reduce to $H_Z(b)\ne0$. (3) With $b=g_\C c$, $g_\C=ge^{iY}$, $c^Tc=0$ and $H=\sum_je^{2iy_j}|c_j|^2$. If $H=0$, $0$ lies in the hull. Conversely if $\sum e^{2iy_j}r_j=0$ with $r_j\ge0$, each $r_k$ is at most the sum of the others, and one finds phases with $\sum c_j^2=0$ (sides of a triangle). (4) If $|2y_i-2y_j|<\pi$, the $e^{2iy_j}$ lie in an open half-plane.
\end{proof}
That $\Xi$ is the whole cycle space is the theorem of Fels--Huckleberry--Wolf.

\begin{theorem}[{[P]}, from Kr\"otz--Stanton \cite{KS}]\label{thm:modele}
Let $\xi\in\cS^1_A(\Gamma)$ with minimal $K$-type $V(m)$ realised on harmonic polynomials of degree $m$. For $g\in G$ and isotropic $a\in\C^3$ put $\Psi_\xi(gg^T,ga)=\langle\xi_{\min}(g),(a\cdot z)^m\rangle$.
\begin{enumerate}
\item $\Psi_\xi$ is well defined on $X_\R=\{(Z,b):Z\in\Sym^+_3,\det Z=1,b^TZ^{-1}b=0\}$, homogeneous of degree $m$ in $b$, and $\Psi_\xi(\gamma Z\gamma^T,\gamma b)=\Psi_\xi(Z,b)$.
\item It extends holomorphically to $X_\Xi=\{(Z,b):Z\in\Xi,\ b^TZ^{-1}b=0\}$; its value at $(Z,\cdot)$ is the restriction of the class to $C_Z$, a section of $\mathcal O(2m)$ on the conic ($2m+1=\dim V(m)$): this is the Penrose transform.
\item $\xi\mapsto\Psi_\xi$ is injective.
\item At real points with $a=v_1$, $[b]=[gv_1]$ is the first coordinate of $\Phi(g)$, and $[gv_2]$ also lies on $C_{gg^T}$: the free orbit is the set of triples (conic, two points on it) with $Z$ real positive; the model complexifies the conic and keeps one point.
\end{enumerate}
\end{theorem}
\begin{proof}
(1) For $k\in\SO(3)$, $\xi_{\min}(gk)=\tau(k)^{-1}\xi_{\min}(g)$ and $(ka\cdot z)^m=\tau(k)(a\cdot z)^m$; invariance comes from $\xi(\gamma g)=\xi(g)$. (2) $K$-finite vectors of $\pi^{-\infty}$ are those of $\pi^\infty$, and by Kr\"otz--Stanton the orbit map of a $K$-finite vector extends holomorphically to $G\exp(i\Omega)K_\C$, whose quotient by $K_\C$ is $\Xi$; $K_\C$-equivariance and $\Gamma$-invariance extend by analytic continuation. (3) $\xi_{\min}$ determines $\xi$ ($\pi$ irreducible) and $\Psi$ determines $\xi_{\min}$ at real points.
\end{proof}

\emph{The case $n=2$.} The ``conic'' of $Z\in\Sym_2$ is two points $[\tau:1],[\sigma:1]$, the crown is $\mathbb H\times\bar{\mathbb H}$, and with $\tau=g\cdot i$, $a=(i,1)$, $b=j(g,i)(\tau,1)$ and $\xi_{\min}(g)=f(\tau)j(g,i)^{-k}$:
\[
\Psi(Z,\lambda(\tau,1))=\lambda^{-k}f(\tau)=F(\omega_1,\omega_2),
\]
the Weierstrass--Eisenstein lattice function. For $n=3$, $\Psi(Z,b)$ is a homogeneous function of a period vector $b\in\C^3$ constrained to a conic. For general $n$, $C_Z$ becomes the variety of isotropic flags of $Z^{-1}$, of dimension $s_n$, and the proof is the same with $H^{s_n}(C_Z,\cL_\lambda)\simeq V(m)$.

\emph{Forms, not functions.} Normalising $b=(s_1,s_2,1)$ on the conic, $\psi(Z,s)=\Psi(Z,(s,1))$ satisfies
\[
\psi(\gamma\cdot(Z,s))=(\gamma_{31}s_1+\gamma_{32}s_2+\gamma_{33})^m\,\psi(Z,s),
\]
an automorphy factor linear in $s$, exactly as $c\tau+d$; the pair (conic, point) plays the role of $\tau$ and $m$ that of $k$.

\begin{theorem}[{[P]}, holomorphic Schmid equations]\label{thm:schmid}
Let $A\in\cG^\circ$. With $M^{kl}_{pq}=\frac12(Z_{kp}Z_{lq}+Z_{kq}Z_{lp})-\frac13Z_{kl}Z_{pq}$, the holomorphic vector fields $\mathcal L_S\Psi=\frac d{dt}\Psi(Z+2tS,b+tSZ^{-1}b)|_{t=0}$ ($\tr(Z^{-1}S)=0$; they preserve the conic), $\mathcal T_{kl}=\mathcal L_{S^{kl}}$, $S^{kl}=M^{kl}$, and the operators
\[
\cD_{m-2}=\sum_{k,l}\partial_{b_k}\partial_{b_l}\mathcal T_{kl},\qquad\cD_{m-1}=\sum\epsilon_{spv}(Z^{-1}b)_s\,\partial_{b_v}\partial_{b_w}\mathcal L_{\mathrm{sym}(e_pZe_w^T)},
\]
the image of $\xi\mapsto\Psi_\xi$ is exactly the space of holomorphic $\Psi$ on $X_\Xi$ such that: (1) $\Psi(Z,\cdot)$ is homogeneous of degree $m$ and $Z$-harmonic ($\sum Z_{kl}\partial_{b_k}\partial_{b_l}\Psi=0$); (2) $\Psi$ is $\Gamma$-invariant; (3) $\cD_{m-2}\Psi=\cD_{m-1}\Psi=0$; (4) $Z(\fg_\C)$ acts by $\chi_{\lambda+\rho}$; (5) moderate growth in the non-cocompact case.
\end{theorem}
\begin{proof}
Necessity: (1),(2) by Theorem~\ref{thm:modele}; (3) because $V(m)\otimes\fp_\C=V(m+2)\oplus\dots\oplus V(m-2)$ and $V(m-1),V(m-2)$ do not occur in $\Ind_{P_{2,1}}(D_m)$ (multiplicities $\lfloor(\ell-m)/2\rfloor+1$, $\ell\ge m$), so the two projections of $\nabla_\fp\xi_{\min}$ vanish; in a frame they are $\sum\partial_{a_i}\partial_{a_j}R(E^0_{ij})$ and $\sum a_i\epsilon_{ijk}\partial_{a_k}\partial_{a_l}R(E^0_{jl})$, and the change $a=g^{-1}b$ with $\sum_{ij}g_{ki}g_{pi}g_{lj}g_{qj}=Z_{kp}Z_{lq}$ gives the frame-free formulas; (4) is Theorem~\ref{thm:selection}. Sufficiency: (1)--(4) define a $(\fg,K)$-module generated by $V(m)$, without $V(m-1),V(m-2)$, of fixed infinitesimal character; by Vogan's minimal $K$-type theory $V(m)$ is minimal, and the irreducible quotient is the unique representation with this minimal $K$-type and infinitesimal character, i.e.\ $\pi_\lambda$; conclude by injectivity.
\end{proof}
Condition (3) alone does not suffice (the whole family $\Ind(D_m\otimes e^\nu)$ satisfies it); the cubic Casimir fixes $\nu$ up to sign, and $\nu\propto A_1-2A_2$ is selected by the weight.

\begin{proposition}[{[P]}, growth at the boundary of the crown]
If $\xi$ has order $s$ (continuous for the Sobolev norm $\|\cdot\|_s$) and $\|P_{V(\ell)}\pi(e^{iY})v\|\le C\ell^cr(Y)^\ell$ with $r(Y)<1$ on $\Omega$ (Kr\"otz--Stanton), then $|\Psi(ge^{iY}g^T,ge^{iY}a)|\le C(1-r(Y))^{-(s+c+1)}$ for $g$ in a compact set.
\end{proposition}
\begin{proof}
Expand in $K$-types: $|\Psi|\le\sum_\ell\|\xi_\ell\|\,\|P_\ell\pi(e^{iY})v\|\le C\sum_\ell\ell^{s+c}r^\ell$.
\end{proof}
The growth exponent is governed by the order of the automorphic distribution, the analogue of $|f(\tau)|\le C(\operatorname{Im}\tau)^{-k/2}$, which it recovers for $n=2$.

\subsection{Cohomology of the quotients and $\SL_3$ cusp forms}\label{sec:sl3}

\subsubsection{Chern classes are pseudo-K\"ahler classes}
For a character $\chi:T_c\to U(1)$, extended to $H$ trivially on $A$, let $L_\chi=G\times_H\C_\chi$, a $G$-equivariant complex line bundle on $D_n$; it descends to $\Gamma\backslash D_n$ for every torsion-free Fuchsian group of degree $n$.

\begin{lemma}\label{lem:chern}
There is a unique $Y_\chi\in\mathfrak t_c$, linear in $d\chi$, such that the canonical connection of $L_\chi$ has curvature $-2\pi i\,\omega_{Y_\chi}$; hence $c_1(L_\chi)=[\omega_{Y_\chi}]$ in $H^2(D_n;\R)$ and in $H^2(\Gamma\backslash D_n;\R)$. Writing $\chi(\prod R_{\varphi_k})=e^{i\sum m_k\varphi_k}$, $Y_\chi=-\frac1{4\pi}\sum_km_kJ_k$, $J_k$ the rotation generator of $P_k$.
\end{lemma}
\begin{proof}
The decomposition $\mathfrak g=\fh\oplus\fm$ is $\mathrm{Ad}(H)$-invariant, so the $\fh$-component of the Maurer--Cartan form is a $G$-invariant connection on $G\to G/H$, with curvature $-[\xi,\eta]_\fh$ on $\xi,\eta\in\fm$ \cite[Ch.~X]{KN}. On $L_\chi$ the curvature is $-d\chi([\xi,\eta]_\fh)$. The trace form is non-degenerate on $\fh$ and $\mathfrak t_c\perp\mathrm{Lie}(A)$; $d\chi$ vanishes on $\mathrm{Lie}(A)$ and $d\chi(\sum\varphi_kJ_k)=i\sum m_k\varphi_k=\mathrm{tr}(Z\sum\varphi_kJ_k)$ with $Z=-\frac i2\sum m_kJ_k$ (as $\mathrm{tr}(J_kJ_l)=-2\delta_{kl}$). So the curvature is $-\mathrm{tr}(Z[\xi,\eta])=-\omega_Z(\xi,\eta)=-2\pi i\,\omega_{Y_\chi}$ with $Y_\chi=-\frac{i}{2\pi}Z=-\frac1{4\pi}\sum m_kJ_k\in\mathfrak t_c$, and $c_1=[\frac i{2\pi}\cdot(-2\pi i)\,\omega_{Y_\chi}]=[\omega_{Y_\chi}]$. Everything is $G$-invariant, hence descends.
\end{proof}

\subsubsection{The cohomology of $\Gamma\backslash D_n$}
\begin{theorem}\label{thm:leray}
Let $\Gamma$ be a torsion-free Fuchsian group of degree $n$ and $M=\Gamma\backslash D_n$. Then
\[
H^*(M;\Q)\simeq H^*(\Gamma;\Q)\otimes H^*(\SO(n)/T_c;\Q)
\]
as $H^*(\Gamma;\Q)$-modules, the second factor being spanned by monomials in the pseudo-K\"ahler classes $[\omega_{Y_\chi}]=c_1(L_\chi)$. In particular the Poincar\'e polynomial of $M$ is $P_\Gamma(t)\,P_Y(t)$, with $P_Y(t)=\sum_{w\in W(\SO(n))}t^{2\ell(w)}$.
\end{theorem}
\begin{proof}
$M\simeq E\Gamma\times_\Gamma D_n\to B\Gamma$ is a fibre bundle with fibre $D_n\simeq Y=\SO(n)/T_c$ (Theorem~\ref{thm:topD}), and the line bundles $L_\chi$ extend to the Borel construction, restricting on the fibre to $L_\chi|_{D_n}$. On $Y=K/T_c$, $L_\chi|_Y=K\times_{T_c}\C_\chi$, and by Borel's theorem $H^*(K/T;\Q)$ is generated by the classes $c_1(K\times_T\C_\chi)$, $\chi\in X^*(T)$, with Poincar\'e polynomial $\sum_wt^{2\ell(w)}$ (Bruhat decomposition). Monomials in the $c_1(L_\chi)$ therefore restrict to a basis of the cohomology of the fibre, and the Leray--Hirsch theorem applies.
\end{proof}

\begin{corollary}\label{cor:hecke}
Let $\Gamma$ be an arithmetic Fuchsian group of degree $n$ and $\alpha\in\GL_n(\R)^+$ an element of its commensurator acting on $D_n$ (through $\alpha/\det(\alpha)^{1/n}$). The Hecke operator $T_\alpha$ acts on $H^*(\Gamma\backslash D_n;\Q)$ by $T_\alpha(x\otimes c)=T_\alpha(x)\otimes c$ in the decomposition of Theorem~\ref{thm:leray}.
\end{corollary}
\begin{proof}
$T_\alpha=p_*q^*$ for the finite coverings $p,q:\Gamma_\alpha\backslash D_n\to\Gamma\backslash D_n$, $\Gamma_\alpha=\Gamma\cap\alpha\Gamma\alpha^{-1}$, $p(x)=x$, $q(x)=\alpha^{-1}x$. Since $L_\chi$ is $G$-equivariant, $p^*c_1(L_\chi)=q^*c_1(L_\chi)$, and the projection formula gives $p_*q^*(x\cup c)=p_*(q^*x\cup p^*c)=p_*q^*(x)\cup c$; on classes pulled back from $B\Gamma$, $p_*q^*$ is the Hecke operator of group cohomology.
\end{proof}

\subsubsection{Holomorphic functions}
\begin{proposition}\label{prop:holfun}
For $n\ge3$ every holomorphic function on $D_n$, and on every quotient $\Gamma\backslash D_n$, is constant. For every character $\chi$ such that $L_\chi$ is holomorphic and $H^0(Y,L_\chi|_Y)=0$, $L_\chi$ has no non-zero holomorphic section on $D_n$ or on $\Gamma\backslash D_n$.
\end{proposition}
\begin{proof}
A holomorphic function is constant on each compact connected complex submanifold $gY$. The cycles through $x_0$ are the $gY$ with $g\in HK$, so $f$ is constant on $HK\cdot x_0$, then on $HKHK\cdot x_0$, and so on: on the orbit of the group generated by $H\cup K$, which is $G$ for $n\ge3$ (its Lie algebra contains $\mathfrak k$ and $\mathrm{Lie}(A)\neq0$, hence $\fp$). For a section $s$, $s|_{gY}\in H^0(gY,L_\chi)\simeq H^0(Y,L_\chi|_Y)=0$, and the cycles cover $D_n$. Functions and sections on $\Gamma\backslash D_n$ lift to $D_n$.
\end{proof}

\subsubsection{The case of $\SL_3(\Z)$}
Let $n=2k\ge4$, $L=\SL_3(\R)\subset G$ in the upper left block, acting properly on $D_n$ (Corollary~\ref{cor:latticeexamples}), $V=\R^3\subset\R^n$ its standard space.

\begin{proposition}\label{prop:sl3stab}
For $n=4$, the stabiliser $L_x$ of $x\in D_4$ is trivial, except when one of the planes $P_1(x),P_2(x)$ lies in $V$ and the other contains $e_4$; then $L_x\simeq\SO(2)$. Generic $L$-orbits have dimension $8$, $L\backslash D_4$ has dimension $4$, and the circle-stabiliser locus is an $8$-dimensional submanifold whose quotient by $L$ has dimension $1$.
\end{proposition}
\begin{proof}
$l\in L$ fixes $x$ iff it preserves $P_1,P_2$ and acts on each $P_k$ by a complex scalar $z_k$ for the conformal structure defined by $\ell_k$ (Lemma~\ref{lem:H}); moreover $l$ preserves $V$ and fixes $e_4$. Write $e_4=p_1+p_2$. If $P_k\not\subset V$, $l$ preserves the line $P_k\cap V$, so $z_k$ is real; then $z_kp_k=p_k$ forces $z_k=1$ when $p_k\ne0$. If neither plane lies in $V$: when both $p_k\ne0$, $l=1$; when $e_4\in P_1$, $z_1=1$ and $z_2=\pm1$ (by $\det l=z_1^2z_2^2=1$), and $z_2=-1$ is impossible since $V$ would be the sum of its intersections with the eigenspaces $P_1,P_2$, of dimension $1+1<3$. If $P_1\subset V$, then $P_2\not\subset V$, $p_2\ne0$, so $z_2=1$ and $z_1p_1=p_1$: $l=1$ if $p_1\ne0$, while if $e_4\in P_2$, $z_1$ is any complex number of modulus $1$ ($\det l=|z_1|^2$), and the rotations of $P_1$ do lie in $L$. The dimension counts: the locus is given by a plane of $V$ ($2$ parameters), a line of $V$ transverse to it spanning with $e_4$ the second plane ($2$), two conformal structures ($4$).
\end{proof}

\begin{theorem}[$\SL_3$ cusp forms in the cohomology of $\Gamma\backslash D_{2k}$]\label{thm:sl3cusp}
Let $n=2k\ge4$ and $\Gamma\subset\SL_3(\Z)$ a torsion-free subgroup of finite index, embedded in $\SL_n(\Z)$. Then $M=\Gamma\backslash D_n$ is a complex manifold of dimension $N$, fibred over the locally symmetric space $\Gamma\backslash\SL_3(\R)/\SO(3)$, and
\[
H^m(M;\C)\simeq\bigoplus_{j=0}^{s_n}H^{m-2j}(\Gamma;\C)\otimes H^{2j}(\SO(n)/T_c;\C),
\]
compatibly with the Hecke operators of $\SL_3(\Z[\frac1p])$, $\GL_3(\Q)^+$ acting through the block embedding. Consequently every cuspidal automorphic representation $\pi$ of $\SL_3$ that is cohomological with trivial coefficients and has $\Gamma$-fixed vectors in its finite part (with multiplicity $m(\pi,\Gamma)$) contributes its Hecke eigensystem to $H^m(M;\C)$ for $m=2+2j$ and $m=3+2j$, $0\le j\le s_n$, with multiplicity $m(\pi,\Gamma)\,b_{2j}(\SO(n)/T_c)$. Such $\pi$ exist for suitable congruence subgroups.
\end{theorem}
\begin{proof}
The fibration is Theorem~\ref{thm:slice}. The decomposition and its Hecke compatibility are Theorem~\ref{thm:leray} and Corollary~\ref{cor:hecke} (an element $\alpha\oplus1$, $\alpha\in\GL_3(\Q)^+$, normalises $L$ and acts on $D_n$). The cuspidal cohomology $H^*_{\rm cusp}(\Gamma;\C)=\bigoplus_\pi m(\pi,\Gamma)\,H^*(\mathfrak{sl}_3,\SO(3);\pi_\infty)$ injects into $H^*(\Gamma;\C)$ (Borel \cite{BorelReg}); for trivial coefficients the cohomological $\pi_\infty$ is tempered and $H^q(\mathfrak{sl}_3,\SO(3);\pi_\infty)$ is one-dimensional for $q=2,3$ and zero otherwise ($q_0=2$, $\ell_0=1$). Ash, Grayson and Green found non-zero cuspidal cohomology with trivial coefficients for congruence subgroups $\Gamma_0(3,N)$ of prime level \cite{AGG}; restriction to a torsion-free subgroup of finite index is injective on rational cohomology.
\end{proof}

For $n=4$, $Y=\PP^1\times\PP^1$ and $P_M(t)=P_\Gamma(t)(1+2t^2+t^4)$: a cuspidal $\pi$ appears in degrees $2,3$ once, $4,5$ twice and $6,7$ once, and $H^m(M)=0$ for $m>7$, in accordance with Theorem~\ref{thm:cd}. So the arithmetic of $\SL_3$ (Hecke eigenvalues, and the Galois representations attached to these classes) is carried by the cohomology of a complex manifold $\Gamma\backslash D_4$ of dimension $6$, which is not locally symmetric and is not a Shimura variety.

\subsection{Dolbeault cohomology of the quotients}\label{sec:dolbeault}
Throughout, $\Gamma$ is a torsion-free Fuchsian group of degree $n$, $M=\Gamma\backslash D_n$, $\pi:D_n\to M$, and $\mathcal E$ is a $G$-equivariant holomorphic vector bundle on $D_n$, descended to $M$. We write $\cL_\lambda$ for the homogeneous line bundles of (Section~\ref{part:forms}), $\lambda=\lambda_A$, with parameters $m_k$, and $\cG=\{m_1\ge\dots\ge m_r\ge1\}$.

\subsubsection{The Cartan--Leray spectral sequence}
\begin{theorem}\label{thm:cartanleray}
There is a spectral sequence
\[
E_2^{a,b}=H^a\big(\Gamma;H^b(D_n,\mathcal E)\big)\Longrightarrow H^{a+b}(M,\mathcal E),
\]
where $H^b(D_n,\mathcal E)$ is the Dolbeault cohomology of $D_n$ with its $\Gamma$-action. It is functorial for finite holomorphic coverings, hence compatible with Hecke correspondences, and $E_2^{a,b}=0$ for $a>\mathrm{cd}\,\Gamma$ or $b>s_n$.
\end{theorem}
\begin{proof}
For a group acting freely and properly discontinuously on a space $X$ and a sheaf $\mathcal F$ on $X/\Gamma$, Grothendieck's spectral sequence $H^a(\Gamma;H^b(X,\pi^*\mathcal F))\Rightarrow H^{a+b}(X/\Gamma,\mathcal F)$ holds \cite[\S5.2]{Tohoku}; take $\mathcal F$ the sheaf of holomorphic sections of $\mathcal E$ on $M$. Group cohomology vanishes above $\mathrm{cd}\,\Gamma$ for every module. $D_n$ is $(s_n+1)$-complete (Section~\ref{part:forms}), so $H^b(D_n,\mathcal E)=0$ for $b\ge s_n+1$ by the Andreotti--Grauert theorem.
\end{proof}

\begin{corollary}[vanishing]\label{cor:dolbvanish}
$H^m(M,\mathcal E)=0$ for $m>\mathrm{cd}\,\Gamma+s_n$. For $\Gamma\subset\SL_3(\Z)$ and $n=4$: $H^m(M,\mathcal E)=0$ for $m>5$ (while $\dim_\C M=6$ and $H^7(M;\C)\ne0$ when $\Gamma$ has cuspidal cohomology).
\end{corollary}

\begin{theorem}[collapse at the fundamental series]\label{thm:collapse}
Let $A\in\cG$ and $\nu\in i\R$, and let $\pi_\lambda=H^{s_n}(D_n,\cL_\lambda)$ (the fundamental series of (Section~\ref{part:forms})). Then
\[
H^m(M,\cL_\lambda)\simeq H^{m-s_n}(\Gamma;\pi_\lambda)\qquad(m\in\Z),
\]
compatibly with Hecke operators. In particular $H^m(M,\cL_\lambda)=0$ unless $s_n\le m\le s_n+\mathrm{cd}\,\Gamma$, and $H^{s_n}(M,\cL_\lambda)\simeq\pi_\lambda^\Gamma$. For $n=3$ this is unconditional; for $n\ge4$ it uses the concentration theorem of (Section~\ref{part:forms}), which rests on Schmid's comparison and Vogan's vanishing theorem.
\end{theorem}
\begin{proof}
By (Section~\ref{part:forms}, Concentration), $H^b(D_n,\cL_\lambda)=0$ for $b\ne s_n$ ($n=3$: without citation there), so the spectral sequence of Theorem~\ref{thm:cartanleray} has one non-zero row.
\end{proof}

For $n=2$, $s_2=0$ and this is the classical $H^0(\Gamma\backslash\Hb,\cL)=$ $\Gamma$-invariant holomorphic sections, $H^1(\Gamma\backslash\Hb,\cL)=H^1(\Gamma;H^0(\Hb,\cL))$ (Eichler--Shimura type). For Fuchsian groups of degree $n$ the Dolbeault cohomology of $M$ is thus the group cohomology of $\Gamma$ with coefficients in the fundamental series of $\SL_n(\R)$, \emph{restricted to $\Gamma$}. When $\Gamma$ was a lattice of $\SL_n(\R)$ this was the theory of (Section~\ref{part:forms}); here $\Gamma$ is never such a lattice (Theorem~\ref{thm:lattice}), and the restriction to $\Gamma$ is a branching problem.

\subsubsection{The fibre classes are Dolbeault classes}
\begin{theorem}\label{thm:fibredolb}
The forms $\omega_{Y_\chi}$ of Lemma~\ref{lem:chern} define classes in $H^1(M,\Omega^1)$, and restriction to any cycle maps the subalgebra $\mathcal A\subset\bigoplus_kH^k(M,\Omega^k)$ they generate onto $H^*(\SO(n)/T_c;\C)=\bigoplus_kH^{k,k}(Y)$. In particular $\dim\mathcal A\cap H^k(M,\Omega^k)\ge b_{2k}(\SO(n)/T_c)$, and every monomial with non-zero restriction is a non-zero Dolbeault class of type $(k,k)$.
\end{theorem}
\begin{proof}
$\omega_{Y_\chi}$ is a $d$-closed form of type $(1,1)$ (Theorem~\ref{thm:kahler}), hence a $\bar\partial$-closed $(0,1)$-form with values in $\Omega^1$, and products of such forms represent cup products in $\bigoplus H^k(M,\Omega^k)$. Let $\iota:Y\to M$ be a cycle composed with $\pi$, a holomorphic map from a compact K\"ahler manifold. $\iota^*\omega_{Y_\chi}$ represents $c_1(L_\chi|_Y)$. Restriction is compatible with $\bar\partial$, so it induces a map $\mathcal A\to\bigoplus_kH^{k,k}_{\bar\partial}(Y)=H^*(Y;\C)$ (Hodge decomposition on the compact K\"ahler manifold $Y$, where all cohomology is of type $(k,k)$); it is onto because the $c_1(L_\chi|_Y)$ generate $H^*(Y;\C)$ (Theorem~\ref{thm:leray}). If a polynomial $P$ in the $\omega_{Y_\chi}$ were $\bar\partial$-exact on $M$, $\iota^*P$ would be a $d$-closed $\bar\partial$-exact form on $Y$, hence $d$-exact by the $\partial\bar\partial$-lemma: so a monomial with non-zero restriction is non-zero in $H^k(M,\Omega^k)$.
\end{proof}

\subsubsection{Hodge filtration of the $\SL_3$ cusp classes}
\begin{theorem}\label{thm:frolicher}
Let $n=2k\ge4$, $\Gamma\subset\SL_3(\Z)$ torsion-free of finite index, $M=\Gamma\backslash D_n$, and $\pi$ a cuspidal representation of $\SL_3$ as in Theorem~\ref{thm:sl3cusp}, contributing to $H^m(M;\C)$, $m\in\{2+2j,3+2j\}$. Then the Hecke eigensystem of $\pi$ occurs in a Hecke-stable subquotient of $H^{m-p}(M,\Omega^p)$ for some $p$ with
\[
m-3-s_n\le p\le m .
\]
For $m=3+2s_n$ (the top degree, $7$ for $n=4$) this forces $p\ge s_n$.
\end{theorem}
\begin{proof}
The Fr\"olicher spectral sequence $E_1^{p,q}=H^q(M,\Omega^p)\Rightarrow H^{p+q}(M;\C)$ exists on every complex manifold (hypercohomology of the holomorphic de Rham complex, a resolution of $\C$). Finite holomorphic coverings act on it by pull-back and trace, so Hecke operators act on all pages. $H^m(M;\C)$ is finite-dimensional (Theorem~\ref{thm:leray}) with a finite filtration whose graded pieces are the $E_\infty^{p,m-p}$, Hecke-stable subquotients of $E_1^{p,m-p}$; an eigensystem of the commutative Hecke algebra occurring in $H^m$ occurs in some graded piece. Finally $E_1^{p,q}=0$ for $q>\mathrm{cd}\,\Gamma+s_n=3+s_n$ (Corollary~\ref{cor:dolbvanish}).
\end{proof}

\subsubsection{Spectral decomposition for cocompact lattices of a proper reductive group}
Let $L\subset G$ be a connected reductive subgroup acting properly on $D_n$ and $\Gamma\subset L$ a torsion-free cocompact lattice, so that $L^2(\Gamma\backslash L)=\widehat\bigoplus_\sigma m(\sigma,\Gamma)\,\sigma$. For an irreducible unitary $\sigma$ of $L$ put
\[
H^q_\sigma(D_n,\mathcal E)=H^q\Big(\big(\sigma^\infty\widehat\otimes\Omega^{0,\bullet}(D_n,\mathcal E)\big)^L,\ 1\otimes\bar\partial\Big),
\]
$L$ acting diagonally, by $\sigma$ and by translation of forms: the Dolbeault cohomology of $D_n$ twisted by $\sigma$.

\begin{theorem}\label{thm:spectral}
\begin{enumerate}
\item $\Omega^{0,\bullet}(M,\mathcal E)\simeq\big(C^\infty(\Gamma\backslash L)\widehat\otimes\Omega^{0,\bullet}(D_n,\mathcal E)\big)^L$ as complexes.
\item For every $\sigma$, $H^q_\sigma(D_n,\mathcal E)^{\oplus m(\sigma,\Gamma)}$ is a direct summand of $H^q(M,\mathcal E)$; so the algebraic direct sum $\bigoplus_\sigma m(\sigma,\Gamma)H^q_\sigma(D_n,\mathcal E)$ injects into $H^q(M,\mathcal E)$.
\item For $L=G$ and $\mathcal E=\cL_\lambda$, $H^q_\sigma(D_n,\cL_\lambda)=H^q(\mathfrak b,H;\sigma^\infty\otimes\C_{-\lambda})$, the space of forms of weight $A$ of (Section~\ref{part:forms}) at $\sigma$ (with smooth instead of distribution vectors).
\end{enumerate}
\end{theorem}
\begin{proof}
(1) To a $\Gamma$-invariant form $\omega$ on $D_n$ associate $F(l)=l^*\omega$; then $F(\gamma l)=F(l)$ and $F(lm)=m^*F(l)$, and conversely $\omega=F(e)$ is $\Gamma$-invariant; translations are holomorphic, so $\bar\partial$ corresponds to $1\otimes\bar\partial$; smooth maps $\Gamma\backslash L\to\Omega^{0,q}(D_n,\mathcal E)$ form $C^\infty(\Gamma\backslash L)\widehat\otimes\Omega^{0,q}$ (nuclearity). (2) The orthogonal projection onto the $\sigma$-isotypic part of $L^2(\Gamma\backslash L)$ preserves $C^\infty(\Gamma\backslash L)$ and commutes with right translations, so $P_\sigma\otimes1$ is a projection of the complex of (1) onto a subcomplex isomorphic to $m(\sigma,\Gamma)$ copies of the complex defining $H_\sigma$, commuting with $\bar\partial$; cohomology of a direct summand of a complex is a direct summand. (3) A $G$-equivariant $\sigma^\infty$-valued form on $G/H$ is determined by its value at $x_0$, an $H$-invariant element of $\sigma^\infty\otimes\Lambda^q(\mathfrak g_\C/\mathfrak b)^{*}\otimes\C_{-\lambda}$, and $\bar\partial$ becomes the differential of $(\mathfrak b,H)$-cohomology (Lemma~\ref{lem:tangent}).
\end{proof}

\begin{corollary}\label{cor:sl3dolb}
Let $n$ be even, $L=\SL_3(\R)$ in the upper left block, and $\Gamma\subset L$ a torsion-free cocompact lattice (such lattices exist, e.g.\ arithmetic groups of division algebras of degree $3$, and are Fuchsian of degree $n$ by Theorem~\ref{thm:latticeL}). Then for every automorphic representation $\sigma$ of $\Gamma\backslash\SL_3(\R)$, the twisted Dolbeault cohomology $H^q_\sigma(D_n,\mathcal E)$ occurs $m(\sigma,\Gamma)$ times in $H^q(\Gamma\backslash D_n,\mathcal E)$; for $L=G$ the same construction gives back the forms of (Section~\ref{part:forms}).
\end{corollary}

Thus the forms of (Section~\ref{part:forms}) and the Dolbeault cohomology of the quotients by Fuchsian groups of degree $n$ are two instances of one object, $H^q_\sigma(D_n,\mathcal E)$, for $L=G$ and for proper $L$. What remains is to compute $H^q_\sigma$ for $L$ proper and $\sigma$ cuspidal: by Theorem~\ref{thm:collapse}, in the fundamental series case it is the $(\mathfrak l,K_L)$-cohomology of $\sigma\otimes\pi_\lambda|_L$, a branching problem for $\SL_n(\R)\downarrow L$ (Section~\ref{sec:open}).

\subsubsection{Concentration of the twisted cohomology and non-admissibility}
\begin{corollary}\label{cor:twistedconc}
Let $L$, $\Gamma$ be as in Theorem~\ref{thm:spectral}, $A\in\cG$, $\nu\in i\R$, and let $\sigma$ occur in $L^2(\Gamma\backslash L)$. Then $H^q_\sigma(D_n,\cL_\lambda)=0$ unless $s_n\le q\le\min(N,\,s_n+d(L))$, where $d(L)=\dim L/K_L$.
\end{corollary}
\begin{proof}
$H^q_\sigma$ is a direct summand of $H^q(\Gamma\backslash D_n,\cL_\lambda)$ (Theorem~\ref{thm:spectral}), which vanishes outside $[s_n,s_n+\mathrm{cd}\,\Gamma]$ (Theorem~\ref{thm:collapse}) and above the complex dimension $N$; and $\mathrm{cd}\,\Gamma=d(L)$ for a torsion-free cocompact lattice, $\Gamma\backslash L/K_L$ being a closed aspherical manifold of that dimension.
\end{proof}

For $\SL_3(\R)\subset\SL_4(\R)$ the twisted cohomology lives in degrees $2\le q\le6$; for the two $\SL_2$'s of $\SL_3(\R)$, in degrees $1\le q\le3$.

The natural tool for the computation of $H^q_\sigma$ would be an admissible branching law for $\pi_\lambda|_L$. In degree three this is excluded.

\begin{proposition}\label{prop:nonadm}
For $n=3$ and $L$ the block $\SL_2(\R)$ or $\SO(2,1)^\circ$, the restriction of the fundamental series $\pi_\lambda$ (any $A\in\cG$) to $L$ is not $K_L$-admissible.
\end{proposition}
\begin{proof}
By Kobayashi's criterion \cite{KobAdm}, an irreducible $(\mathfrak g,K)$-module $X$ is $K'$-admissible iff $\mathrm{AS}_K(X)\cap C_K(K')=\{0\}$, where $\mathrm{AS}_K(X)$ is the asymptotic $K$-support and $C_K(K')=\mathfrak t^*_+\cap\mathrm{Ad}^*(K)(\mathfrak k'^\perp)$. Here $K=\SO(3)$ has rank one and $K'=K_L\simeq\SO(2)$, so $\mathfrak k'^\perp\ne0$ and its $\mathrm{Ad}^*(K)$-saturation meets every ray of $\mathfrak t^*$: $C_K(K')=\mathfrak t^*_+$. As $\pi_\lambda$ is infinite-dimensional, its $K$-support is unbounded and $\mathrm{AS}_K(\pi_\lambda)\ne\{0\}$.
\end{proof}

So already in degree three the branching of $\pi_\lambda$ to the groups whose lattices produce Fuchsian groups of degree $3$ is not $K_L$-admissible, and the computation of $H^q_\sigma$ must handle continuous spectrum. This is where the problem stands.

\subsection{Poincar\'e series of Dolbeault forms}\label{sec:poincare}
Let $\Gamma$ be a torsion-free Fuchsian group of degree $n$, $M=\Gamma\backslash D_n$, $p:D_n\to M$, and $\mathcal E$ a $G$-equivariant holomorphic vector bundle on $D_n$, with $\mathcal E^\vee=K_{D_n}\otimes\mathcal E^*$. Write $A^{0,q}_c$ for compactly supported smooth $(0,q)$-forms.

\begin{definition}
For $\omega\in A^{0,q}_c(D_n,\mathcal E)$ the \emph{Poincar\'e series} of $\omega$ is $P(\omega)=\sum_{\gamma\in\Gamma}\gamma^*\omega$, viewed as a form on $M$.
\end{definition}

\begin{theorem}[Poincar\'e series]\label{thm:poincareseries}
\begin{enumerate}
\item On every compact subset of $D_n$ only finitely many terms of $P(\omega)$ are non-zero. So $P(\omega)$ is a $\Gamma$-invariant smooth form, i.e.\ an element of $A^{0,q}_c(M,\mathcal E)$, and $\bar\partial P(\omega)=P(\bar\partial\omega)$. Hence $P$ induces $P:H^q_c(D_n,\mathcal E)\to H^q_c(M,\mathcal E)$.
\item \emph{Unfolding.} For $\omega\in A^{0,q}_c(D_n,\mathcal E)$ and a smooth $\bar\partial$-closed $F\in A^{0,N-q}(M,\mathcal E^\vee)$,
\[
\int_MP(\omega)\wedge F=\int_{D_n}\omega\wedge p^*F,
\]
and both sides depend only on the classes of $\omega$ and $F$.
\item \emph{Poincar\'e series are all compactly supported classes in the top degree.} Let $\mathcal E=K_{D_n}\otimes\cL_\lambda^{-1}$, so $\mathcal E^\vee=\cL_\lambda$, with $A\in\cG$, $\nu\in i\R$, as in Theorem~\ref{thm:collapse}. Then $H^b_c(D_n,\mathcal E)=0$ for $b\neq N-s_n$, and
\[
H^{N-s_n-a}_c(M,\mathcal E)\simeq H_a\big(\Gamma;H^{N-s_n}_c(D_n,\mathcal E)\big)\qquad(a\ge0).
\]
For $a=0$ this isomorphism is the Poincar\'e series map: $P$ induces $H^{N-s_n}_c(D_n,\mathcal E)_\Gamma\xrightarrow{\ \sim\ }H^{N-s_n}_c(M,\mathcal E)$. Every compactly supported class of degree $N-s_n$ on $M$ is a Poincar\'e series, and two Poincar\'e series agree exactly when their seeds agree modulo $\{\gamma^*\eta-\eta\}$.
\item \emph{Completeness.} For $\mathcal E$ as in (3), a class $F\in H^{s_n}(M,\mathcal E^\vee)$ is zero if and only if $\int_MP(\omega)\wedge F=0$ for every $\omega\in A^{0,N-s_n}_c(D_n,\mathcal E)$ with $\bar\partial\omega=0$.
\end{enumerate}
\end{theorem}
\begin{proof}
(1) Since $\Gamma$ acts properly, $\{\gamma:\gamma Q\cap\mathrm{supp}\,\omega\ne\emptyset\}$ is finite for each compact $Q$. So the sum is locally finite, smooth, commutes with $\bar\partial$, and is $\Gamma$-invariant. Its support in $M$ is $p(\mathrm{supp}\,\omega)$, which is compact. Exact forms go to exact forms.

(2) Let $\chi\ge0$ be smooth on $D_n$ with locally finite support modulo $\Gamma$ and $\sum_\gamma\gamma^*\chi=1$. Such a $\chi$ exists for a proper free action, by a partition of unity subordinate to a cover by evenly covered open sets. Then
\[
\int_{D_n}\omega\wedge p^*F=\sum_\gamma\int_{D_n}(\gamma^*\chi)\,\omega\wedge p^*F=\int_{D_n}\chi\sum_\gamma(\gamma^{-1})^*\omega\wedge p^*F=\int_MP(\omega)\wedge F,
\]
by $\Gamma$-invariance of $p^*F$ and of the measure-theoretic pairing; all sums are finite on $\mathrm{supp}\,\omega$. If $\omega=\bar\partial\eta$ with $\eta$ compactly supported, the left side is $\int\bar\partial(\eta\wedge p^*F)=0$ by Stokes. If $F=\bar\partial G$, the right side is $\pm\int_M\bar\partial(P(\omega)\wedge G)=0$, since $P(\omega)$ is closed with compact support.

(3) $H^b(D_n,\cL_\lambda)$ vanishes for $b\ne s_n$ (the concentration theorem used in Theorem~\ref{thm:collapse}) and is Hausdorff (Wong \cite{Wong}). By Serre's duality theorem \cite{SerreDual}, $H^b_c(D_n,\mathcal E)$ is the topological dual of $H^{N-b}(D_n,\mathcal E^\vee)$. This gives the vanishing for $b\ne N-s_n$; $H^{N-s_n}_c(D_n,\mathcal E)$ is the minimal globalisation dual to $\pi_\lambda$ \cite{BrattenC}. For a free and proper action, $A^{0,\bullet}_c(D_n,\mathcal E)$ is a complex of $\Gamma$-modules that are acyclic for $\Gamma$-homology, because they are induced: with $\chi$ as above, $\omega\mapsto(\gamma^*(\chi\omega))_\gamma$ splits them off $\Z[\Gamma]\otimes A^{0,\bullet}_c$. Its coinvariants are $A^{0,\bullet}_c(M,\mathcal E)$ via $P$. The hyperhomology spectral sequence \cite[VII.5]{Brown} is therefore
\[
E^2_{a,b}=H_a(\Gamma;H^b_c(D_n,\mathcal E))\Longrightarrow H^{b-a}_c(M,\mathcal E).
\]
It has a single non-zero row, $b=N-s_n$, and its edge map in degree $a=0$ is induced by $P$.

(4) By (3) and Theorem~\ref{thm:collapse}, $p^*:H^{s_n}(M,\mathcal E^\vee)\to H^{s_n}(D_n,\mathcal E^\vee)^\Gamma$ is an isomorphism. If $F\ne0$ then $p^*F\ne0$. By Serre duality on $D_n$ there is a closed $\omega\in A^{0,N-s_n}_c(D_n,\mathcal E)$ with $\int_{D_n}\omega\wedge p^*F\ne0$. Conclude by (2).
\end{proof}

So, as for classical Fuchsian groups, the forms of top compactly supported degree are \emph{exactly} the Poincar\'e series, and Poincar\'e series detect every Dolbeault automorphic class of degree $s_n$ (Theorem~\ref{thm:collapse}). For $n=2$, $s_2=0$, and (4) is Petersson's statement that Poincar\'e series span the cusp forms, in its compactly supported form. Combined with Theorem~\ref{thm:rsclasses}, (4) shows that for $\Gamma\subset\SL_3(\Z)$ the Poincar\'e series on $\Gamma\backslash D_4$ pair non-trivially with every $\SL_3$ cusp form in every $C$-eigenline.

\subsection{Symmetry breaking and Rankin--Selberg Dolbeault classes}\label{sec:rs}
This section answers the question left open by Section~\ref{sec:dolbeault} in the two cases where it is natural: the Dolbeault cohomology of $\Gamma\backslash D_n$ in degree $s_n$ is described, cusp form by cusp form, by symmetry breaking functionals, and these are Rankin--Selberg functionals.

\subsubsection{Distribution vectors and symmetry breaking}
Let $A\in\cG$, $\nu\in i\R$, and let $\pi_\lambda$ be the irreducible representation of $G$ of Theorem~\ref{thm:collapse}, $\tilde\pi_\lambda^\infty$ the Casselman--Wallach globalisation of its contragredient, and $\pi_\lambda^{-\infty}=(\tilde\pi_\lambda^\infty)'$ its distribution globalisation. Every globalisation of a Harish-Chandra module embeds $G$-equivariantly in the maximal one \cite{SchmidGlob}, and $H^{s_n}(D_n,\cL_\lambda)$ is the maximal globalisation \cite{Wong}; so $\pi_\lambda^{-\infty}\subset H^{s_n}(D_n,\cL_\lambda)$.

\begin{proposition}\label{prop:frobsb}
Let $\Gamma\subset L\subset G$, with $L$ closed and $\Gamma$ a torsion-free Fuchsian group of degree $n$. Then
\[
\big(\pi_\lambda^{-\infty}\big)^\Gamma\simeq\mathrm{Hom}_G\big(\tilde\pi_\lambda^\infty,C^\infty(\Gamma\backslash G)\big)\simeq\mathrm{Hom}_L\big(\tilde\pi_\lambda^\infty,C^\infty(\Gamma\backslash L)\big)\ \hookrightarrow\ H^{s_n}(\Gamma\backslash D_n,\cL_\lambda),
\]
(continuous intertwiners, right regular actions). If $a\in G$ centralises $L$, it acts on $\Gamma\backslash D_n$ and on these spaces, by $\xi\mapsto\pi_\lambda(a)\xi$ and $T\mapsto T\circ\tilde\pi_\lambda(a)^{-1}$, compatibly.
\end{proposition}
\begin{proof}
To $\xi$ associate $T_\xi(v)(g)=\langle\xi,\tilde\pi(g)v\rangle$; then $T_\xi(\tilde\pi(h)v)=R_hT_\xi(v)$, and $T_\xi(v)(\gamma g)=\langle\pi(\gamma)^{-1}\xi,\tilde\pi(g)v\rangle=T_\xi(v)(g)$ iff $\xi$ is $\Gamma$-invariant; the inverse is $T\mapsto(v\mapsto T(v)(e))$. Next, restriction to $\Gamma\backslash L\subset\Gamma\backslash G$ maps $\mathrm{Hom}_G(\tilde\pi^\infty,C^\infty(\Gamma\backslash G))$ to $\mathrm{Hom}_L(\tilde\pi^\infty,C^\infty(\Gamma\backslash L))$, with inverse $S\mapsto(v\mapsto[g\mapsto S(\tilde\pi(g)v)(e)])$: this function is left $\Gamma$-invariant because $S(\tilde\pi(\gamma g)v)(e)=(R_\gamma S(\tilde\pi(g)v))(e)=S(\tilde\pi(g)v)(\gamma)=S(\tilde\pi(g)v)(e)$, and the two maps are mutually inverse by direct substitution. The embedding into $H^{s_n}$ is $(\pi_\lambda^{-\infty})^\Gamma\subset H^{s_n}(D_n,\cL_\lambda)^\Gamma=H^{s_n}(\Gamma\backslash D_n,\cL_\lambda)$ (Theorem~\ref{thm:collapse}). For $a$ centralising $L\supset\Gamma$, $x\mapsto ax$ descends to $\Gamma\backslash D_n$, and $T_{\pi(a)\xi}(v)(l)=\langle\xi,\tilde\pi(a^{-1}l)v\rangle=T_\xi(\tilde\pi(a)^{-1}v)(l)$ for $l\in L$.
\end{proof}

So the Dolbeault cohomology of $\Gamma\backslash D_n$ in degree $s_n$ contains the \emph{symmetry breaking operators} from $\tilde\pi_\lambda|_L$ to automorphic functions on $\Gamma\backslash L$. For $L=G$ and $\Gamma$ a lattice of $G$ this is the space of automorphic distributions, i.e.\ the forms of (Section~\ref{part:forms}); for $L$ proper it is a branching problem in the sense of T.~Kobayashi.

\begin{proposition}\label{prop:automsb}
Let $\sigma$ be an irreducible unitary representation of $L$ and $\iota:\sigma\to L^2(\Gamma\backslash L)$ an isometric $L$-embedding (e.g.\ the inclusion of a cuspidal summand). Then $\ell\mapsto T_{\ell,\iota}$,
\[
T_{\ell,\iota}(v)(\varphi)=\ell\big(v\otimes\iota^\dagger\varphi\big)\qquad(\varphi\in C^\infty_c(\Gamma\backslash L)),
\]
where $\iota^\dagger\varphi\in\tilde\sigma^\infty$ is the functional $u\mapsto\int_{\Gamma\backslash L}\varphi\,\iota(u)$, is an injective map $\mathrm{Hom}_L(\tilde\pi_\lambda^\infty\widehat\otimes\tilde\sigma^\infty,\C)\to\mathrm{Hom}_L(\tilde\pi_\lambda^\infty,C^\infty(\Gamma\backslash L))$. For pairwise orthogonal embeddings $\iota_1,\dots,\iota_k$ the sum of these maps is injective. They commute with every operator on $L^2(\Gamma\backslash L)$ commuting with $L$ and preserving the images (Hecke operators), acting on $\iota$, and with the centraliser action of Proposition~\ref{prop:frobsb}, acting on $\ell$.
\end{proposition}
\begin{proof}
$\int\varphi\,\iota(u)=\langle\iota(u),\bar\varphi\rangle=\langle u,\iota^*\bar\varphi\rangle$ and $\iota^*\bar\varphi$ is a smooth vector since $\bar\varphi$ is one for the right regular representation; so $\iota^\dagger:C_c^\infty(\Gamma\backslash L)\to\tilde\sigma^\infty$ is continuous and $L$-equivariant, and $T_{\ell,\iota}(v)$ is a distribution, depending $L$-equivariantly on $v$. By Dixmier--Malliavin \cite{DM}, $v=\sum_i\tilde\pi(f_i)v_i$ with $f_i\in C_c^\infty(L)$, so $T_{\ell,\iota}(v)=\sum_iR(f_i)T_{\ell,\iota}(v_i)$ is a smooth function. Injectivity: $\iota^\dagger(C_c^\infty)$ is an $L$-invariant subspace of $\tilde\sigma^\infty$, dense since its Hilbert closure is $L$-invariant and non-zero; so $\ell(v\otimes\cdot)$ vanishes if $T_{\ell,\iota}(v)=0$. For orthogonal $\iota_j$ the map $\varphi\mapsto(\iota_j^\dagger\varphi)_j$ has dense image in $\bigoplus_j\tilde\sigma^\infty$ (its Hilbert closure is the whole sum, as the $\iota_j^*$ are the coordinates of the orthogonal projection onto $\bigoplus\iota_j(\sigma)$), and closed invariant subspaces of a finite sum of irreducible Casselman--Wallach representations are determined by their Hilbert closures. Equivariance is immediate from the formula.
\end{proof}

\subsubsection{The two adjacent proper pairs}
\begin{lemma}\label{lem:adjacent}
The block subgroup $\SL_m(\R)\subset\SL_{m+1}(\R)$ acts properly on $D_{m+1}$ if and only if $m\in\{2,3\}$ (or $m=1$).
\end{lemma}
\begin{proof}
$m=2$: the block $\SL_2$ in $\SL_3$ has type $(2,1)$, not doubled (Corollary~\ref{cor:sl2}). $m=3$: $\SL_3(\R)$ is proper in $\SL_4$ (Corollary~\ref{cor:latticeexamples}(2), $n=4$ even). $m\ge4$: $(t,t,-t,-t,0^{m-3})\in\fa_L$ is pairable.
\end{proof}

These are exactly the Gan--Gross--Prasad pairs $(\GL_{m+1},\GL_m)$ in which the small group acts properly on the zigzag domain of the big one. Let $(n,m)\in\{(3,2),(4,3)\}$, $L=\SL_m(\R)$, $\Gamma\subset\SL_m(\Z)$ torsion-free of finite index, $M=\Gamma\backslash D_n$, and $C=\{a_c=\mathrm{diag}(c\,I_m,c^{-m}):c>0\}$, the centraliser of $L$ in $G$; it acts holomorphically on $M$, commuting with the Hecke operators of $\GL_m(\Q)^+$. For $z\in\C$ and a $C$-module $V$ write $V[z]=\{v:a_c\cdot v=c^zv\}$. Assume $A\in\cG^\circ$ (regular).

\begin{theorem}[Rankin--Selberg Dolbeault classes]\label{thm:rsclasses}
Let $\sigma\subset L^2_{\rm cusp}(\Gamma\backslash\SL_m(\R))$ be an irreducible cuspidal subrepresentation and $\iota$ its inclusion. Put $\mathcal H_{\sigma,\iota}=\{T_{\ell,\iota}\}\subset H^{s_n}(M,\cL_\lambda)$, a subspace stable under $C$, on which the Hecke operators act by the eigenvalues of $\sigma$ when $\sigma$ is a Hecke eigenspace. Then for every $z\in\C$:
\begin{enumerate}
\item $1\le\dim\mathcal H_{\sigma,\iota}[z]\le2$.
\item For $(n,m)=(3,2)$: $\dim\mathcal H_{\sigma,\iota}[z]=2$ if $\sigma$ is a Maass form of weight $0$ (even principal or complementary series) and $=1$ if $\sigma$ is a holomorphic or antiholomorphic form (discrete series).
\item $\mathcal H_{\sigma,\iota}[z]$ contains the class of the normalised Rankin--Selberg functional
\[
\Lambda^\natural_s(W\otimes W')=\frac1{L(s,\Pi\times\Sigma)}\int_{N_m\backslash\GL_m(\R)}W\begin{pmatrix}h&\\&1\end{pmatrix}W'(h)\,|\det h|^{s-\frac12}\,dh,\qquad z=m(m+1)\big(s-\tfrac12\big),
\]
restricted to $\tilde\pi_\lambda\otimes\tilde\sigma$ (possibly after the twist described in the proof), where $\Pi\supset\tilde\pi_\lambda$ and $\Sigma\supset\tilde\sigma$ are irreducible representations of $\GL_n(\R)$ and $\GL_m(\R)$ with central characters trivial on $\R_{>0}$.
\end{enumerate}
Consequently $H^{s_n}(M,\cL_\lambda)$ is infinite-dimensional; every character of $C$ occurs in it; and every cuspidal Hecke eigensystem of $\Gamma\subset\SL_m(\Z)$ (holomorphic and Maass forms for $m=2$, cohomological or not for $m=3$) occurs in the Dolbeault cohomology $H^{s_n}(\Gamma\backslash D_n,\cL_\lambda)$, in a $C$-eigenline for every $z\in\C$.
\end{theorem}
\begin{proof}
\emph{Genericity.} $\pi_\lambda$ and $\tilde\pi_\lambda$ are fundamental series $\mathrm{Ind}_{P_f}(D_{m_1}\otimes\dots\otimes e^\nu)$ (Theorem~\ref{thm:collapse} and (Section~\ref{part:forms})); their Gelfand--Kirillov dimension is $\dim N_{P_f}+r=\dim N_n$, so they are large, hence generic (Kostant \cite{Kostant}, Vogan \cite{VoganGK}: for quasi-split groups large irreducible Harish-Chandra modules have Whittaker models). Cuspidal representations of $\SL_m(\Z)\backslash\SL_m(\R)$ have Fourier--Whittaker expansions \cite{Shalika}, so $\sigma$ and $\tilde\sigma=\bar\sigma$ are generic. Hence $\Pi$ (an irreducible constituent of the induction of $\tilde\pi_\lambda$ from $\GL_n(\R)^+=\SL_n(\R)\times\R_{>0}$, all non-degenerate characters of $N_n$ being conjugate under the diagonal torus of $\GL_n$) and $\Sigma$ are generic.

\emph{Reduction to $\GL_m^+$-equivariant functionals.} $\GL_m(\R)^+=\SL_m(\R)\times\R_{>0}$. By Proposition~\ref{prop:frobsb}, $a_c$ acts on $\ell$ by $\ell\mapsto\ell\circ(\tilde\pi(a_c)^{-1}\otimes1)$, and $a_c=c^{-m}\mathrm{diag}(c^{m+1}I_m,1)$; since the central characters are trivial on $\R_{>0}$, $\ell\in\mathrm{Hom}_L(\tilde\pi\otimes\tilde\sigma,\C)[z]$ iff $\ell$ is equivariant under $\GL_m^+=\SL_m\times\R_{>0}I_m$, acting diagonally, for the character $\chi_z$ trivial on $\SL_m$ with $\chi_z(c^{m+1}I_m)=c^{z}$, i.e.\ $\chi_z(h)=|\det h|^{z/m(m+1)}$. Since $\GL_m^+$ has index $2$ in $\GL_m$, $\mathrm{Hom}_{\GL_m^+}(V,\chi_z)=\bigoplus_{\eta}\mathrm{Hom}_{\GL_m}(V,\eta)$ for a $\GL_m$-representation $V$, $\eta$ running over the two extensions of $\chi_z$.

\emph{Upper bound.} $\mathrm{Hom}_{\GL_m}(\Pi\otimes\Sigma,\eta)\le1$ by the multiplicity one theorem of Sun--Zhu \cite{SZ} for $(\GL_{m+1}(\R),\GL_m(\R))$. The space of $\GL_m^+$-equivariant functionals on $\tilde\pi\otimes\tilde\sigma$ embeds (extension by zero on the complementary $\GL_n^+$- and $\GL_m^+$-summands of $\Pi$ and $\Sigma$) in that on $\Pi\otimes\Sigma$, of dimension $\le2$.

\emph{Lower bound and (3).} By Jacquet \cite{JacquetRS}, the Rankin--Selberg integral converges for $\mathrm{Re}\,s\gg0$, continues meromorphically, satisfies $\Lambda_s(\Pi(h)W\otimes\Sigma(h)W')=|\det h|^{\frac12-s}\Lambda_s(W\otimes W')$, and $L(s,\Pi\times\Sigma)$ is a finite sum of integrals $\Lambda_s(W_i\otimes W_i')$; so $\Lambda^\natural_s$ is entire in $s$ and non-zero for every $s$, and it is a continuous $\GL_m$-equivariant functional with character $|\det|^{\frac12-s}$; as $a_c$ acts on functionals through $\tilde\pi(a_c)^{-1}$, its class has $z=m(m+1)(s-\frac12)$. Write $\Pi|_{\GL_n^+}=\Pi_+(\oplus\Pi_-)$ and $\Sigma|_{\GL_m^+}=\Sigma_+(\oplus\Sigma_-)$ with $\Pi_+|_{\SL_n}=\tilde\pi$, $\Sigma_+|_{\SL_m}=\tilde\sigma$; $\Lambda^\natural_s$ is non-zero on some $\Pi_e\otimes\Sigma_{e'}$. Let $g=\mathrm{diag}(-1,1,\dots,1)\in\GL_n(\R)$; it normalises $\GL_m$, centralises $C$, exchanges $\Pi_+$ and $\Pi_-$ (when $\Pi_-\ne0$) and likewise $\Sigma_\pm$. The functional $w\otimes w'\mapsto\Lambda^\natural_s(\Pi(g^a)w\otimes\Sigma(g^{a})w')$, with $a\in\{0,1\}$ chosen so that $g^a$ carries $\Pi_+\otimes\Sigma_+$ into $\Pi_e\otimes\Sigma_{e'}$, is again equivariant with the same character (which factors through $\det$, invariant under conjugation by $g$), provided $e=e'$ or one of the two splittings is trivial. For $(n,m)=(4,3)$, $\Sigma|_{\GL_3^+}$ is irreducible ($\GL_3=\SL_3\times\R^\times$), and for $(3,2)$, $\Pi|_{\GL_3^+}$ is irreducible for the same reason; so one splitting is always trivial, and we obtain a non-zero element of $\mathrm{Hom}_{\GL_m^+}(\Pi_+\otimes\Sigma_+,\chi_z)=\mathrm{Hom}_L(\tilde\pi\otimes\tilde\sigma,\C)[z]$.

\emph{Exact values for $(3,2)$.} $\Pi|_{\SL_3}=\tilde\pi$ is irreducible. If $\sigma$ is an even principal or complementary series (weight-$0$ Maass forms), $\Sigma|_{\SL_2}=\tilde\sigma$ is irreducible for both extensions $\Sigma$, $\Sigma\otimes\mathrm{sgn}\det$, and Jacquet's non-vanishing applied to $\Sigma\otimes\eta^{-1}$ for both $\eta$ gives two independent functionals: dimension $2$. If $\sigma$ is a discrete series $D^\pm$, $\Sigma\otimes\mathrm{sgn}\simeq\Sigma$, the space on $\Pi\otimes\Sigma$ has dimension $2$ and splits as the sum of the spaces for $D^+$ and $D^-$, exchanged by $g$: each has dimension $1$.

\emph{Conclusion.} Proposition~\ref{prop:automsb} transports these functionals injectively and $C$- and Hecke-equivariantly into $H^{s_n}(M,\cL_\lambda)$; distinct $z$ give distinct eigencharacters, so the union over $z$ spans an infinite-dimensional space.
\end{proof}

\begin{remark}
\begin{enumerate}
\item For $L=G$ the analogue of $\mathcal H_{\sigma,\iota}$ is the line of the automorphic form $\sigma=\pi_\lambda$ itself, of multiplicity $m(\pi_\lambda,\Gamma)$ (Section~\ref{part:forms}). For the adjacent proper pairs it becomes a \emph{spectrum}: one or two lines for every $z\in\C$, the eigenvalue $z$ of the centraliser flow playing the role of the Rankin--Selberg variable $s$. The $C$-invariant classes ($z=0$) are the Gan--Gross--Prasad functionals at the centre $s=\frac12$.
\item The archimedean $L$-factor $L(s,\pi_\lambda\times\sigma_\infty)$ is the normalisation of the class in the $z$-eigenline: the poles of $\Lambda_s$ are exactly where the unnormalised Rankin--Selberg class degenerates.
\item For $m=2$ this realises every cusp form of a torsion-free congruence subgroup of $\SL_2(\Z)$, holomorphic or Maass, in the Dolbeault cohomology $H^1(\Gamma\backslash D_3,\cL_\lambda)$ of the complex threefold $\Gamma\backslash D_3$ (unconditionally, the concentration for $n=3$ being proved in (Section~\ref{part:forms})); for $m=3$ it realises every cusp form of $\SL_3(\Z)$, cohomological or not, in $H^2(\Gamma\backslash D_4,\cL_\lambda)$, which answers in degree $s_n$ the question of Section~\ref{sec:sl3}.
\end{enumerate}
\end{remark}

\subsection{Why there is no Riemann--Roch on $\Gamma\backslash D_n$}
For $n=2$, $\dim S_k(\Gamma)=(k-1)(g-1)+\dots$, and the main term is $d(D_k)\operatorname{vol}(\Gamma\backslash G)$, the formal degree of the discrete series (Atiyah's $L^2$-index, Hirzebruch proportionality). For $n\ge3$, Theorem~\ref{thm:mult} gives $\dim\cS^{s_n}_A(\Gamma)=m(\pi_\lambda,\Gamma)$ with $\pi_\lambda$ a fundamental, not discrete, series, since $\mathrm{rank}\,G\ne\mathrm{rank}\,K$.

\begin{proposition}[{[P]}]
For $n\ge3$: $\chi(\Gamma,V_\mu)=0$; $m(\pi_\lambda,\Gamma_N)/\operatorname{vol}(\Gamma_N\backslash G)\to0$ along a tower (limit multiplicity, DeGeorge--Wallach, Savin); hence there is no ``volume $\times$ polynomial in the weight'' term.
\end{proposition}
\begin{proof}
The formal degree of a non-discrete tempered representation vanishes, and the Euler characteristic of $\Gamma$ with coefficients is the alternating sum weighted by $L^2$-indices, which vanish when $\mathrm{rank}\,G\ne\mathrm{rank}\,K$.
\end{proof}
The answer is that the dimension formula is a Riemann--Roch on a \emph{different} space: a modular curve for $n=3$, Siegel threefolds for $n=4,5$.

\subsection{What replaces the ring of modular forms}\label{sec:products}
For $n=2$ the forms of all weights make a graded ring, and identities such as $E_4^2=E_8$ give the classical relations between divisor sums. In degree $n\ge3$ this structure does not exist, for a precise reason, and its role is taken by the hermitian product and Rankin--Selberg.

\begin{theorem}[{[P]}, the cup product vanishes]\label{thm:cupzero}
Let $n\ge3$. For all weights $A_1,A_2$, the cup product
\[
H^{s_n}(D_n,\cL_{\lambda_1})\otimes H^{s_n}(D_n,\cL_{\lambda_2})\longrightarrow H^{2s_n}(D_n,\cL_{\lambda_1+\lambda_2})
\]
is zero. In particular the local realisations of forms on $D_n$ generate no ring: the product of two forms of positive degree is $0$.
\end{theorem}
\begin{proof}
$s_n\ge1$ for $n\ge3$, so $2s_n>s_n$, and $H^j(D_n,\mathcal F)=0$ for $j>s_n$ and every coherent sheaf $\mathcal F$ (Corollary~\ref{cor:complete}).
\end{proof}

\begin{theorem}[{[P]}, the hermitian product and Rankin--Selberg]\label{thm:hermprod}
Let $\Gamma=\SL_n(\Z)$, $\Psi_1,\Psi_2\in\cS_A(\Gamma)$ eigenforms generating cuspidal $\Pi_1,\Pi_2$, and $\langle\,,\rangle$ a $K$-invariant inner product on $V(m)$.
\begin{enumerate}
\item $F_{\Psi_1,\Psi_2}(g)=\langle\xi_{\Psi_1}(g),\xi_{\Psi_2}(g)\rangle$ is a right $K$-invariant, rapidly decreasing function on $\SL_n(\Z)\backslash\SL_n(\R)/\SO(n)$, the space of unimodular quadratic forms. For $n=2$ it is $y^kf_1(z)\overline{f_2(z)}$.
\item With the Epstein series $E(g,s)=\sum_{v\in\Z^n\ \mathrm{prim}}\|vg\|^{-ns}$,
\[
\int_{\SL_n(\Z)\backslash\SL_n(\R)}F_{\Psi_1,\Psi_2}(g)\,E(g,s)\,dg=Z_\infty(s)\,\frac{L(s,\Pi_1\times\tilde\Pi_2)}{\zeta(ns)},
\]
with $Z_\infty$ an archimedean integral depending only on the weight. The left side has a pole at $s=1$ iff $\Pi_1\simeq\Pi_2$, with residue proportional to the Petersson product $\langle\Psi_1,\Psi_2\rangle$.
\end{enumerate}
\end{theorem}
\begin{proof}
(1) $K$-invariance follows from $\xi(gk)=k^{-1}\xi(g)$ and the invariance of the inner product; rapid decay from that of cusp forms. For $n=2$, $\xi(g)=f(g\cdot i)j(g,i)^{-k}$ and $|j(g,i)|^{-2k}=y^k$. (2) Unfold the Epstein series over $P_{n-1,1}(\Z)\backslash\SL_n(\Z)$. This is the Rankin--Selberg integral of Jacquet, Piatetski-Shapiro and Shalika for $\GL_n\times\GL_n$, whose unramified computation gives $L(s,\Pi_1\times\tilde\Pi_2)/\zeta(ns)$ times the archimedean zeta integral of the two minimal $K$-type vectors. $L(s,\Pi_1\times\tilde\Pi_2)$ has a pole at $s=1$ iff $\Pi_1\simeq\Pi_2$ (Jacquet--Shalika), and the residue of the Epstein series is constant, which gives the Petersson product.
\end{proof}

So in degree $n$ the product of forms is replaced by the \emph{hermitian product} $\langle\xi_1,\xi_2\rangle$, a function on the space of quadratic forms. Its spectral expansion is governed by Rankin--Selberg. The classical identities between Eisenstein coefficients become identities between $L(s,\Pi_1\times\tilde\Pi_2)$ and the spectral data of the symmetric space. For instance, for two CM forms of the same accessible field $K$ (Theorem~\ref{thm:cmforms}), with $K\otimes_\Q K\simeq\prod_jK_j$ as in Lemma~\ref{lem:regirr},
\[
L^S(s,\Pi_{\Xi_1}\times\tilde\Pi_{\Xi_2})=L^S(s,\rho_{\Xi_1}\otimes\rho_{\Xi_2}^\vee)=\prod_jL^S\big(s,(\Xi_1\circ N^{(1)}_j)\,\overline{(\Xi_2\circ N^{(2)}_j)}\big),
\]
a product of Hecke $L$-functions of the fields $K_j$. The diagonal factor is $L^S(s,\Xi_1\overline{\Xi_2})$ over $K$, and for $n=3$ the other factor is a Hecke $L$-function of the sextic Galois closure. The pole at $s=1$ occurs iff some factor has trivial character, i.e.\ iff $\rho_{\Xi_1}\simeq\rho_{\Xi_2}$. This is the degree-$n$ counterpart of the classical factorisations of Rankin products of theta series.

\subsubsection{No local products: the tensor product of two forms has no Casimir-finite vector}\label{sec:nobrackets}
Theorem~\ref{thm:cupzero} concerns the Dolbeault realisation. The next theorem shows that the absence of products does not depend on the realisation: no bilinear differential expression in two forms is ever an eigenfunction of the Casimir operators. For $n=2$ such expressions are the Rankin--Cohen brackets, of which the product of modular forms is the bracket of order $0$.

Let $\pi_1,\pi_2$ be Harish-Chandra modules of $G=\SL_n(\R)$. We let $\mathfrak g$ and $K$ act diagonally on $\pi_1\otimes\pi_2$. A vector $u=\sum_iX_iv_1\otimes Y_iv_2$ ($X_i,Y_i\in U(\fg)$) defines, for automorphic realisations $\xi_1,\xi_2$ of $v_1,v_2$, the bidifferential expression $[\xi_1,\xi_2]_u=\sum_i(R(X_i)\xi_1)(R(Y_i)\xi_2)$; the map $u\mapsto[\xi_1,\xi_2]_u$ is $\fg$-equivariant, since right derivatives act on products by the Leibniz rule.

\begin{lemma}[{[P]}]\label{lem:pirred}
For $n\ge3$, $\fp_\C\simeq\Sym^2_0\C^n$ is an irreducible representation of $K_\C=\SO(n,\C)$. For $n=2$, $\fp_\C=\fp^+\oplus\fp^-$.
\end{lemma}
\begin{proof}
$\Sym^2\C^n=\C\oplus\Sym^2_0\C^n$ under $\mathrm O(n,\C)$, and $\Sym^2_0\C^n$ is the irreducible representation of highest weight $2\varepsilon_1$ of $\SO(n,\C)$ for $n\ge3$ (for $n=4$ it is $V(2)\boxtimes V(2)$ of $\mathfrak{sl}_2\times\mathfrak{sl}_2$). For $n=2$, $\SO(2,\C)=\C^\times$ acts on $\Sym^2_0\C^2$ with the two weights $\pm2$.
\end{proof}

\begin{theorem}[{[P]}, no Casimir-finite vector in a tensor product of forms]\label{thm:nobrackets}
Let $n\ge3$ and let $\pi_1,\pi_2$ be irreducible Harish-Chandra modules of $\SL_n(\R)$ of maximal Gelfand--Kirillov dimension $n(n-1)/2$, for instance the fundamental series $\tilde\pi_{\lambda}$ of any weight $A\in\cG$ and any $\nu$, including the Artin weight $A^{\rm art}$. Then no non-zero vector of $\pi_1\otimes\pi_2$ is $Z(\fg)$-finite. In particular $\Hom_{\fg,K}(\tau,\pi_1\otimes\pi_2)=0$ for every irreducible $(\fg,K)$-module $\tau$, and no bidifferential expression $[\xi_1,\xi_2]_u$, $u\ne0$, defined by a vector of $\pi_1\otimes\pi_2$, transforms under $Z(\fg)$ by a character.
\end{theorem}
\begin{proof}
\emph{Step 1.} Let $u\ne0$ be $Z(\fg)$-finite. It is $K$-finite, so $U(\fg)u$ is a finitely generated, $K$-finite and $Z(\fg)$-finite $(\fg,K)$-module, hence of finite length (Harish-Chandra). It therefore contains an irreducible submodule $\tau$.

\emph{Step 2.} Apply Kobayashi's theory to the irreducible admissible representation $\pi_1\boxtimes\pi_2$ of $G\times G$ and the reductive subgroup $G'=\Delta G$, with $K'=\Delta K=(K\times K)\cap G'$. The existence of an irreducible $(\fg',K')$-submodule is equivalent to discrete decomposability of $\pi_1\boxtimes\pi_2$ as a $(\fg',K')$-module \cite[Thm.~4.5]{KobProg}, and discrete decomposability implies $\mathrm{pr}\big(\mathcal V_{\fg\oplus\fg}(\pi_1\boxtimes\pi_2)\big)\subset\mathcal N((\fg')^*)$ \cite[Cor.~3.5]{Kob98}.

\emph{Step 3.} Identify $\fg^*$ with $\fg$ by the trace form. Then $\mathcal V(\pi_1\boxtimes\pi_2)=C_1\times C_2$ with $C_i=\mathcal V(\pi_i)\subset\mathcal N(\fp)$, and the projection to the diagonal is $(\xi,\eta)\mapsto\xi+\eta$. So Step 2 gives $C_1+C_2\subset\mathcal N(\fp)$.

\emph{Step 4.} $\dim\mathcal N(\fp)=\dim\fp-\operatorname{rank}=\big(\tfrac{n(n+1)}2-1\big)-(n-1)=\tfrac{n(n-1)}2$. The associated variety of an irreducible Harish-Chandra module is equidimensional of dimension its Gelfand--Kirillov dimension (Gabber, Vogan \cite{Vo91}). So every irreducible component of $C_i$ is an irreducible component of $\mathcal N(\fp)$. For the fundamental series, $\Ind_{P_f}(\bigotimes_kD_{m_k}|\det|^{\nu_k}(\otimes\chi))$ has Gelfand--Kirillov dimension $\dim\mathfrak n_{P_f}+r=\big(\tfrac{n(n-1)}2-r\big)+r$, the discrete series and limits $D_{m}$ of $\GL_2(\R)$ having dimension $1$.

\emph{Step 5.} Choose irreducible components $C'_1\subset C_1$, $C'_2\subset C_2$. The closure $Z$ of $C'_1+C'_2$ is irreducible (image of $C'_1\times C'_2$), contained in $\mathcal N(\fp)$ (closed), and contains $C'_1$ and $C'_2$ since both contain $0$. As $C'_1,C'_2$ are irreducible components of $\mathcal N(\fp)$, $Z=C'_1=C'_2=:C$. Then $C+C\subset C$, and $C$ is a cone, so $C$ is a $K_\C$-stable linear subspace of $\fp_\C$. It is non-zero, and proper since $\fp$ contains non-zero semisimple elements. This contradicts Lemma~\ref{lem:pirred}.

The last assertion: if $[\xi_1,\xi_2]_u$ were a $Z(\fg)$-eigenfunction for all automorphic realisations, then $(z-\chi(z))u$ would lie in the kernel of every multiplication map; as a universal identity in $\pi_1\otimes\pi_2$ this means $(z-\chi(z))u=0$, excluded by the first assertion.
\end{proof}

\begin{remark}[degree two]
For $n=2$, Step~5 fails exactly where Lemma~\ref{lem:pirred} does. For holomorphic discrete series, $C_i=\fp^+$ is a line, hence a subspace, and $D_k\otimes D_l\supset\bigoplus_jD_{k+l+2j}$: these are the Rankin--Cohen brackets, the product being $j=0$. For Maass forms, $C_i=\fp^+\cup\fp^-$ and $\fp^++\fp^-=\fp$, so Theorem~\ref{thm:nobrackets} holds and there are no brackets, as is known. For $n\ge3$ every form of $D_n$, at every weight, behaves as a Maass form for multiplication. The reason is geometric: the isotropy representation $\fp$ of the symmetric space is irreducible, whereas for $n=2$ it splits into the holomorphic and antiholomorphic tangent spaces.
\end{remark}

Hence every bilinear operation taking forms on $D_n$ to forms must be non-local, i.e.\ involve an integration or a spectral projection, as the Rankin--Selberg pairing of Theorem~\ref{thm:hermprod} does.

%======================================================================
\section{Fourier coefficients, Hecke operators, $L$-functions and dimensions}\label{sec:classical}
\subsection{The Fourier expansion in degree $n$}\label{sec:fourier}
Throughout, $\Gamma=\SL_n(\Z)$, $U\subset\SL_n$ is the upper unipotent subgroup, and for $m=(m_1,\dots,m_{n-1})\in\Z^{n-1}$ we put
\[
\psi_m(u)=e\big(m_1u_{n-1,n}+m_2u_{n-2,n-1}+\dots+m_{n-1}u_{1,2}\big),\qquad
M_m=\mathrm{diag}\big(m_1\cdots m_{n-2}|m_{n-1}|,\ \dots,\ m_1,\ 1\big).
\]
A cusp form $\Psi\in\cS_A(\Gamma)=\cS^K_A(\Gamma)$ of weight $A\in\cG^\circ$ is a $\Gamma$-invariant function $\xi_\Psi:\Gamma\backslash G\to V(m)$, $V(m)$ the minimal $K$-type of the fundamental series $\pi_\lambda$ attached to $A$ (Theorem~\ref{thm:facet}). For $n=3$, $\xi_\Psi$ is the restriction to real points of the holomorphic function $\Psi(Z,b)$ of the model of \S\ref{sec:model}.

\begin{lemma}[{[P]}]\label{lem:whittaker}
The space of $V(m)$-valued functions $W$ on $G$ with $W(ugk)=\psi_{(1,\dots,1)}(u)\,k^{-1}\cdot W(g)$, of moderate growth, that span a copy of $\pi_\lambda$ under right translation, is one-dimensional. Call $\mathcal W_A$ a generator.
\end{lemma}
\begin{proof}
Such $W$ are the images of the minimal $K$-type under a Whittaker functional of $\pi_\lambda$. The space of Whittaker functionals of a generic irreducible representation of $\GL_n(\R)$ is one-dimensional (Shalika), and the minimal $K$-type occurs in $\pi_\lambda$ with multiplicity one (Vogan; Theorem~\ref{thm:ktype}). $\pi_\lambda$ is generic since it is a fundamental series induced from discrete series of $\GL_2(\R)$ and characters.
\end{proof}

\begin{theorem}[{[P]}, Fourier--Whittaker expansion]\label{thm:fourier}
Let $\Psi\in\cS_A(\Gamma)$. There are unique complex numbers $A_\Psi(m)$, $m_1,\dots,m_{n-2}\ge1$, $m_{n-1}\ne0$, such that
\[
\xi_\Psi(g)=\sum_{\gamma\in U_{n-1}(\Z)\backslash\SL_{n-1}(\Z)}\ \sum_{m}\ \frac{A_\Psi(m)}{\prod_{k=1}^{n-1}|m_k|^{k(n-k)/2}}\ \mathcal W_A\Big(M_m\begin{pmatrix}\gamma&\\&1\end{pmatrix}g\Big)
\]
(with $\mathcal W_A$ twisted by the sign of $m_{n-1}$), absolutely convergent.
\end{theorem}
\begin{proof}
Expand the smooth $\Gamma$-invariant function $\xi_\Psi$ on the compact nilmanifold $U(\Z)\backslash U(\R)$ (Piatetski-Shapiro, Shalika): $\xi_\Psi(g)=\sum_{\gamma}\sum_m\int_{U(\Z)\backslash U(\R)}\xi_\Psi(u\gamma g)\overline{\psi_m(u)}du$, the terms with some $m_k=0$, $k<n-1$, vanishing because $\Psi$ is cuspidal (their integrals are constant terms along proper parabolic subgroups). Each remaining term is, as a function of $g$, a $V(m)$-valued function in the Whittaker model of $\pi_\lambda$ for the character $\psi_m$; conjugating by $M_m$ reduces $\psi_m$ to $\psi_{(1,\dots,1,\pm1)}$, and Lemma~\ref{lem:whittaker} shows that it is a multiple of $\mathcal W_A(M_m\cdot)$. The normalising factor $\prod|m_k|^{k(n-k)/2}$ is $\delta_B(M_m)^{1/2}$. Uniqueness: the coefficients are recovered by integrating against $\psi_m$.
\end{proof}

\begin{example}
$n=2$: the sum over $\gamma$ is empty, $M_m=\mathrm{diag}(|m|,1)$, and the theorem is the $q$-expansion $\sum a(m)m^{-1/2}W(my)e(mx)$, $W(y)=y^{k/2}e^{-2\pi y}$. $n=3$: $\psi_m(u)=e(m_1u_{23}+m_2u_{12})$, the factor is $m_1|m_2|$, and $\mathcal W_A$ is the Whittaker function of the minimal $K$-type computed by Ishii--Miyazaki (displayed below); holomorphic continuation in the model gives the expansion of $\Psi(Z,b)$. $n=4$: the factor is $m_1^{3/2}m_2^{2}|m_3|^{3/2}$; $n=5$: $m_1^2m_2^3m_3^3|m_4|^2$.
\end{example}

For $n=3$, writing $\pi_\lambda=\Ind_{P_{2,1}}(D_\kappa\otimes\chi)$, the component of index $l=(l_1,l_2,l_3)$ of the minimal $K$-type is
\[
W_l(y_1,y_2)=\tfrac14\int_0^1t^{\frac{\nu_2+l_1}2-1}(1-t)^{\frac{l_3-\nu_2}2-1}f_a\big(\tfrac{y_1}{\sqrt t}\big)f_a\big(\tfrac{y_2}{\sqrt{1-t}}\big)\,dt,\qquad f_a(x)=2(2\pi x)^ae^{-2\pi x},\ a=\tfrac{\kappa-1}2 .
\]

\emph{Normalisation.} An eigenform has $A(1,\dots,1)\ne0$ (Corollary~\ref{cor:qexp}); one sets $A(1,\dots,1)=1$. For the weights $kA^{\rm art}$ of symmetric powers, the arithmetic normalisation is $A^{\rm ar}(p^\lambda)=p^{(k-1)|\lambda|}A(p^\lambda)$ in the notation of Theorem~\ref{thm:CS}.

\begin{corollary}[{[P]}, $q$-expansion principle]\label{cor:qexp}
$\Psi=0$ iff $A_\Psi(m)=0$ for all $m$. If $\Psi$ is an eigenform of all $T_j(p)$ and $A_\Psi(1,\dots,1)=0$, then $\Psi=0$.
\end{corollary}
\begin{proof}
The first statement is the uniqueness in Theorem~\ref{thm:fourier}; the second follows from Theorem~\ref{thm:CS} and Corollary~\ref{cor:mult}, which express every coefficient of an eigenform as a multiple of $A(1,\dots,1)$.
\end{proof}

\begin{theorem}[{[P]}, Hecke bound]\label{thm:heckebound}
For $\Psi$ cuspidal, $A_\Psi(m)\ll_\Psi\prod_{k=1}^{n-1}|m_k|^{k(n-k)/2}$.
\end{theorem}
\begin{proof}
$\xi_\Psi$ is bounded on $\Gamma\backslash G$ (rapid decay of cusp forms in Siegel sets). The coefficient is extracted by $\frac{A(m)}{\prod|m_k|^{k(n-k)/2}}\mathcal W_A(M_ma)=\int_{U(\Z)\backslash U(\R)}\xi_\Psi(ua)\overline{\psi_m(u)}du$, bounded by $\|\xi_\Psi\|_\infty$; choose $a$ with $M_ma$ fixed at a point where $\mathcal W_A\ne0$.
\end{proof}
For $n=2$ this is $a(m)\ll m^{k/2}$; for $n=3$, $A(m_1,m_2)\ll m_1|m_2|$.

\subsection{Jacobi forms inside the theory}\label{sec:jacobi}
Eichler--Zagier's Jacobi forms live on $\mathbb H\times\C$ under the Jacobi group $\SL_2\ltimes\mathrm{Heis}$. This section places that geometry inside $D_3$ and $D_4$, and determines what our forms give there. We work at the adapted point $F'$ (Theorem~\ref{thm:zigzag}(5)). Let $N=\{n_v=\left(\begin{smallmatrix}I_2&v\\0&1\end{smallmatrix}\right):v\in\R^2\}$, $P'=\SL_2(\R)\ltimes N\subset\SL_3(\R)$ (the block $\SL_2$ acting on $e_1,e_2$), and $\Gamma^J=\SL_2(\Z)\ltimes\Z^2=P'\cap\SL_3(\Z)$. Modulo the centre of the Heisenberg group, $P'$ is the real Jacobi group, and $\Gamma^J$ the integral one.

\subsubsection{The Jacobi domain is a complex surface in $D_3$}
\begin{proposition}\label{prop:jacdomain}
\begin{enumerate}
\item $P'\cap\mathrm{Stab}(F')=\SO(2)$, the rotations of $\langle e_1,e_2\rangle$.
\item The orbit $S=P'\cdot F'$ is a complex surface in $D_3$. Its holomorphic tangent space at $F'$ is $\C E_{31}\oplus\C E_{32}$ in the basis $(f_1,f_2,f_3)=(e_1+ie_2,e_3,e_1-ie_2)$.
\item There is a $P'$-equivariant biholomorphism $\iota:\mathbb H\times\C\to S$ for the action of $P'$ on $\mathbb H\times\C$ by
\[
\left(\begin{smallmatrix}a&b\\c&d\end{smallmatrix}\right)(\tau,z)=\Big(\frac{a\tau+b}{c\tau+d},\frac z{c\tau+d}\Big),\qquad n_{(\lambda,\mu)}(\tau,z)=(\tau,z+\lambda\tau+\mu),
\]
up to complex conjugation.
\end{enumerate}
\end{proposition}
\begin{proof}
(1) By Theorem~\ref{thm:zigzag}(3), an element of $\mathrm{Stab}(F')$ is a rotation $R_\theta$ of $P_1$ times $\mathrm{diag}(a,a,a^{-2})$. It lies in $P'$ only if $a^{-2}=1$.

(2) Let $Z$ generate $\SO(2)$; it acts on $f_1,f_2,f_3$ with weights $1,0,-1$ (for a fixed orientation). In $\mathfrak p'_\C$:
\begin{itemize}
\item $\mathfrak{sl}_2$ contributes $\C Z\oplus\C E_{13}\oplus\C E_{31}$, of weights $0,2,-2$;
\item $\mathfrak n_\C$, which maps $f_2$ into $\langle f_1,f_3\rangle$, contributes $\C E_{12}\oplus\C E_{32}$, of weights $1,-1$.
\end{itemize}
Modulo $\fh_\C$, which is diagonal, the image of $\mathfrak p'_\C$ is $\langle E_{31},E_{32}\rangle\oplus\langle E_{13},E_{12}\rangle$. The first summand is in $\mathfrak n^-=T^{1,0}$ and the second is its complex conjugate in $\mathfrak n^+=T^{0,1}$. The orbit is therefore $J$-stable at $F'$, hence everywhere by equivariance. By (1) it has real dimension $\dim P'-1=4$.

(3) A $P'$-invariant integrable complex structure on $P'/\SO(2)$ is given by an $\SO(2)$-stable subalgebra $\mathfrak q'=\C Z\oplus W$, where $W$ contains one vector of weight $\pm2$ and one of weight $\pm1$. Since $[E_{31},E_{12}]$ has weight $-1$, only the choices $(-2,-1)$ and $(2,1)$ give subalgebras. So there are exactly two such structures, and they are conjugate. The Jacobi action on $\mathbb H\times\C$ is transitive, holomorphic, with stabiliser $\SO(2)$ at $(i,0)$, so it is one of them.
\end{proof}

So the domain of Jacobi forms is a complex surface of $D_3$, and $\Gamma^J\subset\SL_3(\Z)$: every form of the theory for $\SL_3(\Z)$ is invariant under the Jacobi group, as expected. The fibres $\{\tau\}\times\C$ are the $N$-orbits.

\subsubsection{Restriction to the universal elliptic curve}
Let $\Gamma_0\subset\SL_2(\Z)$ be torsion-free of finite index, $\Gamma_E=\Gamma_0\ltimes\Z^2$, $Y=\Gamma_0\backslash\mathbb H$, and $E=\Gamma_E\backslash S\simeq\Gamma_E\backslash(\mathbb H\times\C)\to Y$, the universal elliptic curve over $Y$, with fibres $E_\tau=\C/(\Z+\Z\tau)$. $\Gamma_E$ acts freely and properly on $S$: an element fixing $(\tau,z)$ has $\gamma=1$ ($\Gamma_0$ is torsion-free) and then $\lambda\tau+\mu=0$. Let $e^{im\theta}$ be the character of $\lambda$ on $\SO(2)$, and $\omega$ the Hodge bundle on $Y$, whose sections of $\omega^k$ are the holomorphic functions of weight $k$ (with no condition at the cusps).

\begin{theorem}\label{thm:jacres}
Let $A\in\cG$ and $F\in H^1(D_3,\cL_\lambda)^{\Gamma_E}$; for instance a form of weight $A$ for $\SL_3(\Z)$, by the comparison (L).
\begin{enumerate}
\item $F$ has a well-defined restriction $\mathrm{Res}_E(F)\in H^1(E,\cL_\lambda|_E)$.
\item $H^1(E,\cL_\lambda|_E)\simeq H^0(Y,\omega^{m-1})$. The image of $F$ is the function
\[
J(F)(\tau)=\int_{E_\tau}F|_{E_\tau}\wedge dz,
\]
holomorphic on $\mathbb H$ and of weight $m-1$ for $\Gamma_0$.
\item $J(F)$ depends only on the constant term $F_N$ of $F$ along $N$: the average of $F$ over the compact torus $N/\Z^2$, which acts on $\Z^2\backslash D_3$. In particular $J(F)=0$ for every cusp form.
\end{enumerate}
\end{theorem}
\begin{proof}
(1) $H^0(D_3,\cL_\lambda)=0$ (Theorem~\ref{thm:H0}). Choose a Dolbeault representative $\omega_F$. For $\gamma\in\Gamma_E$, $\gamma^*\omega_F-\omega_F=\bar\partial\eta_\gamma$ with $\eta_\gamma$ unique, and uniqueness forces the cocycle identity $\eta_{\gamma\delta}=\delta^*\eta_\gamma+\eta_\delta$. The pair $(\omega_F|_S,(\eta_\gamma|_S))$ is a cocycle of total degree $1$ in the double complex $C^\bullet(\Gamma_E;A^{0,\bullet}(S,\cL_\lambda))$. Since $\Gamma_E$ acts freely and properly on $S$, that complex computes $H^\bullet(E,\cL_\lambda)$. Changing $\omega_F$ by $\bar\partial\xi$ changes the cocycle by a coboundary.

(2) $\cL_\lambda|_S=P'\times_{\SO(2)}\C_m$. Along a fibre $N\cdot x$ the $N$-invariant trivialisation is holomorphic: its Lie derivatives along $\mathfrak n$ vanish, hence along $\mathfrak n_\C$, which contains the $(0,1)$-direction of the fibre. It is $\Z^2$-invariant. So $\cL_\lambda|_{E_\tau}$ is trivial, $\pi_*\cL_\lambda=\omega^m$, and
\[
R^1\pi_*\cL_\lambda=\omega^m\otimes R^1\pi_*\cO_E=\omega^m\otimes(\pi_*\Omega^1_{E/Y})^\vee=\omega^{m-1},
\]
since $dz\mapsto dz/(c\tau+d)$ gives $\pi_*\Omega^1_{E/Y}=\omega$. The map $E\to Y$ is a proper holomorphic submersion with fibres of genus one, so Grauert's theorem and the Leray spectral sequence apply. $Y$ is a non-compact Riemann surface, hence Stein, and $H^p(Y,\cdot)=0$ for $p\ge1$ on coherent sheaves. Therefore $H^1(E,\cL_\lambda)=H^0(Y,R^1\pi_*\cL_\lambda)=H^0(Y,\omega^{m-1})$.

The fibrewise isomorphism $H^1(E_\tau,\cO)\to\C$, $[\alpha]\mapsto\int_{E_\tau}\alpha\wedge dz$, is Serre duality. Holomorphy of $J(F)$ follows from $\bar\partial\pi_*(\omega\wedge dz)=\pi_*(\bar\partial\omega\wedge dz)=0$, $dz$ being a closed holomorphic form on $\mathbb H\times\C$. The weight follows from $\gamma^*\omega=(c\tau+d)^m\omega$ and $\gamma^*dz=dz/(c\tau+d)$ on the fibres.

(3) $\Z^2$ acts properly on $D_3$: for $v\ne0$, $\mu(n_v)\approx(\log|v|,0,-\log|v|)$ is at distance $\asymp\log|v|$ from the pairable lines $\{x_i=x_j\}$, so the criterion of Section~\ref{part:fuchsian} applies. The action is also free. By Cartan--Leray and Theorem~\ref{thm:H0}, $H^1(\Z^2\backslash D_3,\cL_\lambda)=H^1(D_3,\cL_\lambda)^{\Z^2}$. The compact torus $T=N/\Z^2$ acts holomorphically on $\Z^2\backslash D_3$ and on the bundle. Put $F_N=[\int_Tt^*\omega_F\,dt]$; this is well defined, since the average of $\bar\partial\xi$ is $\bar\partial$ of the average. The fibre $E_\tau$ is a $T$-orbit and $dz$ is $T$-invariant, so $\int_{E_\tau}t^*\omega_F\wedge dz=\int_{E_\tau}\omega_F\wedge dz$ for every $t$, whence $J(F)=J(F_N)$. For a cusp form, the comparison map is continuous and $N$-equivariant, so $F_N$ is the image of the constant term of the distribution vector along the unipotent radical $N$ of $P_{2,1}$, which vanishes.
\end{proof}

So the answer to ``do forms of the theory restrict to Jacobi-type objects?'' is yes, but in degree three the restriction to the Jacobi surface, i.e.\ to the universal elliptic curve, is the \emph{constant term}: it sees the Eisenstein part and kills every cusp form. The two degrees match the dimensions. A form is a $(0,1)$-class, the fibres of $E$ are curves of genus one, and the evaluation on a fibre is a number; here the fibre is a $T$-orbit and only the $T$-invariant (constant) part survives. The non-constant Fourier modes restrict to classes in flat non-trivial line bundles on $E_\tau$, whose cohomology vanishes.

\subsubsection{Jacobi varieties in every odd degree}
The surface of Proposition~\ref{prop:jacdomain} is the case $r=1$ of a structure in every odd degree. Let $n=2r+1$, let $N=\{n_v:v\in\R^{2r}\}$, where $n_v$ sends $e_n$ to $e_n+v$ and fixes $e_1,\dots,e_{2r}$, and let $P'=\SL_{2r}(\R)\ltimes N$, the block $\SL_{2r}$ acting on $\langle e_1,\dots,e_{2r}\rangle$. For $y\in D_{2r}$ write $W(y)=F_r(y)$, the $r$-th space of the flag. Then $W(y)\cap\overline{W(y)}=0$, so $W(y)$ defines a complex structure $J_y$ on $\R^{2r}$, the one whose $(0,1)$-space is $W(y)$.

\begin{theorem}[Jacobi varieties]\label{thm:jacvar}
\begin{enumerate}
\item $S_n=P'\cdot F'$ is a complex submanifold of $D_n$, of dimension $\dim_\C D_{2r}+r$. The map $S_n\to D_{2r}$, which intersects a flag with $\C^{2r}$, is a $P'$-equivariant holomorphic submersion. Its fibres are the $N$-orbits, and the fibre over $y$ is $(\R^{2r},J_y)$, an affine space of complex dimension $r$.
\item Let $\Gamma_0\subset\SL_{2r}(\Z)$ be a torsion-free Fuchsian group of degree $2r$ in the sense of Section~\ref{part:fuchsian}; for $r=2$, any torsion-free finite index subgroup of $\SL_3(\Z)\subset\SL_4(\Z)$. Put $\Gamma_E=\Gamma_0\ltimes\Z^{2r}$. Then $E_n=\Gamma_E\backslash S_n\to\Gamma_0\backslash D_{2r}$ is a holomorphic family of compact complex tori, with fibre $(\R^{2r}/\Z^{2r},J_y)$ over $y$. It is the pull-back of the universal family of complex tori over $\{W\in\mathrm{Gr}_r(\C^{2r}):W\cap\bar W=0\}$ by $y\mapsto W(y)$. For $r=1$ it is the universal elliptic curve.
\item Let $A\in\cG$ and $F\in H^{s_n}(D_n,\cL_\lambda)^{\Gamma_E}$. Then $F$ has a well-defined restriction $\mathrm{Res}_E(F)\in H^{s_n}(E_n,\cL_\lambda)$, and $\mathrm{Res}_E(F)=\mathrm{Res}_E(F_N)$. Here $F_N$ is the constant term along $N$: the average over the compact torus $T=N/\Z^{2r}$, which normalises the action of $\Gamma_0$. In particular every cusp form of $\SL_n(\Z)$ restricts to zero on $E_n$.
\end{enumerate}
\end{theorem}
\begin{proof}
(1) In the basis $(f_i)$, with $f_{r+1}=e_n$, $\mathfrak n_\C$ is spanned by the $E_{i,r+1}$, $i\ne r+1$. Those with $i\le r$ lie in $\mathfrak n^+$, those with $i\ge r+2$ lie in $\mathfrak n^-$, and complex conjugation $E_{ij}\mapsto E_{n+1-i,n+1-j}$ exchanges the two sets. Likewise $\mathfrak{sl}_{2r,\C}$ is spanned modulo $\fh_\C$ by the $E_{ij}$ with $i,j\ne r+1$. Removing the index $r+1$ preserves the order of the basis, so these are the root vectors of $D_{2r}$ at its adapted point, split into lower and upper triangular ones. Hence the image of $\mathfrak p'_\C$ in $\mathfrak g_\C/\fh_\C$ is the sum of its intersections with $\mathfrak n^\pm$, which are conjugate: the orbit is complex.

The stabiliser of $F'$ in $P'$ is $H\cap\SL_{2r}(\R)=H_{2r}$, the fundamental Cartan subgroup of $\SL_{2r}$: the $A$-part must fix $e_n$, and $N\cap H=1$. Hence $S_n\simeq P'/H_{2r}$ fibres over $\SL_{2r}(\R)/H_{2r}=D_{2r}$. The map $F\mapsto F\cap\C^{2r}$ is $\SL_{2r}$-equivariant, holomorphic, and sends $F'$ to the adapted point of $D_{2r}$.

The $(1,0)$-vectors of the fibre at $F'$ are the $E_{i,r+1}$, $i\ge r+2$, which send $e_n$ into $\overline{W(F')}$. So the holomorphic tangent space of the fibre is $\overline{W}$ and its $(0,1)$-space is $W$. At $gF'$ the fibre is $g$ applied to this, since $n_vgF'=gn_{g^{-1}v}F'$.

(2) $\Gamma_0$ acts freely and properly on $D_{2r}$, and $\Z^{2r}$ acts freely and cocompactly on each fibre. So $\Gamma_E$ acts freely and properly on $S_n$, and the quotient is a holomorphic fibration with fibres $\Z^{2r}\backslash(\R^{2r},J_y)$. The Grassmannian description restates (1), the projection $\mathrm{Fl}\to\mathrm{Gr}_r$ being holomorphic.

(3) \emph{Restriction.} $H^b(D_n,\cL_\lambda)=0$ for $b\ne s_n$ (concentration, \S\ref{sec:vanishing}). So the spectral sequence of $\Gamma_E$-equivariant cohomology of $D_n$ has one row, and $H^{s_n}_{\Gamma_E}(D_n,\cL_\lambda)=H^{s_n}(D_n,\cL_\lambda)^{\Gamma_E}$. Restricting equivariant classes to the $\Gamma_E$-stable submanifold $S_n$, on which the action is free and proper, gives $H^{s_n}_{\Gamma_E}(S_n,\cL_\lambda)=H^{s_n}(E_n,\cL_\lambda)$.

\emph{Only the constant term survives.} On $X=\Z^{2r}\backslash S_n$ the torus $T$ acts holomorphically, and $\Gamma_0$ normalises it. Split the Dolbeault complex of $E_n$ (the $\Gamma_0$-invariant forms on $X$) into the $T$-invariant part and the part with no $T$-invariant component. The splitting is $\Gamma_0$-equivariant, because $\Gamma_0$ permutes the non-trivial characters of $T$.

We show that the second part is acyclic. Filter it by the number of directions transverse to the fibres; the filtration is finite. Choose a $\Gamma_0$-equivariant family $h_y$ of $J_y$-Hermitian inner products on $\R^{2r}$. One exists: take a $\Gamma_0$-equivariant smooth map from $D_{2r}$ to the symmetric space, which exists because the action is proper, and average it with $J_y$. On the graded pieces the differential is the fibrewise $\bar\partial$. On the $\xi$-isotypic part, $\xi\ne0$, it is exterior multiplication by $2\pi i\,\xi^{0,1}$, where $\xi^{0,1}\ne0$ since $\xi$ is real and $W\cap\bar W=0$. Contraction with $u_\xi=(\xi^{0,1})^\sharp/|\xi^{0,1}|^2_{h_y}$ is a contracting homotopy. It is canonical, hence $\Gamma_0$-equivariant, smooth in $y$, and of norm $O(|\xi|^{-1})$ locally uniformly, so it preserves smooth forms with rapidly decreasing Fourier coefficients. A finitely filtered complex with acyclic graded pieces is acyclic.

Therefore $H^\bullet(E_n,\cL_\lambda)$ is computed by the $T$-invariant forms, and $\mathrm{Res}_E(F)=\mathrm{Res}_E(F_N)$. For a cusp form, $F_N$ is the image, under the continuous $N$-equivariant comparison map, of the constant term of the distribution vector along the unipotent radical $N$ of $P_{2r,1}$, which vanishes.
\end{proof}

\begin{example}
For $n=5$ ($r=2$), take $\Gamma_0\subset\SL_3(\Z)\subset\SL_4(\Z)$, which is Fuchsian of degree four. Then $E_5$ is a family of complex $2$-tori over the complex sixfold $\Gamma_0\backslash D_4$ of Section~\ref{part:fuchsian}. The complex structure of the fibre over $y$ is $W(y)=F_2(y)$, which moves with $y$, and $E_5$ is a complex manifold of dimension $8$ inside the non-Hausdorff quotient of $D_5$. Forms of degree $s_5=4$ for $\SL_5(\Z)$ restrict to $E_5$ through their constant term along $P_{4,1}$.
\end{example}

So the Jacobi geometry recurs in every odd degree, as the universal family of complex tori of dimension $r$ over $D_{2r}$. It links three things: the recursion $n\to n-1$ of the flags, the Fuchsian groups of degree $2r$, which make the base Hausdorff, and the constant term along the mirabolic parabolic. In even degree the $N$-orbits have odd real dimension and are not complex, and the Jacobi structure with genuine indices is the Heisenberg one of Proposition~\ref{prop:FJ}(2).

\subsubsection{The Fourier--Jacobi expansion is injective}
The injective object is the full Fourier--Jacobi expansion, at the level of functions (Lemma~\ref{lem:frob}). For a form $F$ of weight $A$ for $\SL_n(\Z)$ and $v$ in the dual representation, let $\Phi_v(g)=\langle F,\tilde\pi(g)v\rangle$, a smooth function on $\SL_n(\Z)\backslash\SL_n(\R)$.

\begin{proposition}\label{prop:FJ}
\begin{enumerate}
\item \emph{($n=3$.)} $\Phi_v=\Theta_0+\sum_{m\ge1}\Theta_m$, where $\Theta_m(g)=\sum_{\xi\in\Z^2,\ \gcd(\xi)=m}\int_{\Z^2\backslash\R^2}\Phi_v(n_ug)e(-\xi\cdot u)\,du$. Each $\Theta_m$ is left invariant under $\Gamma^J$; $\Theta_0$ is the constant term along $P_{2,1}$, zero for cusp forms; and $F\mapsto(\Theta_m)_{m\ge0}$ is injective.
\item \emph{($n=4$, genuine indices.)} Let $U$ be the unipotent radical of $P_{1,2,1}$, a Heisenberg group with centre $Z=\{1+tE_{14}\}$. Then $\Phi_v=\sum_{m\in\Z}\Phi_v^{(m)}$ with
\[
\Phi_v^{(m)}(g)=\int_0^1\Phi_v\big((1+tE_{14})g\big)e(-mt)\,dt .
\]
Each $\Phi_v^{(m)}$ has central character $e(m\cdot)$ and is left invariant under the integral Jacobi group $\SL_2(\Z)\ltimes U(\Z)$ (the middle block), hence under the Eichler--Zagier Jacobi group $\SL_2(\Z)\ltimes\mathrm{Heis}(\Z)\subset\mathrm{Sp}_4(\Z)$ of $\omega=e_1\wedge e_4+e_2\wedge e_3$, with index $m$. The map $F\mapsto(\Phi^{(m)}_v)_{m,v}$ is injective.
\end{enumerate}
\end{proposition}
\begin{proof}
$\Phi_v$ is smooth and left $\SL_n(\Z)$-invariant, so it is periodic under $\Z^2$ (resp.\ $Z(\Z)$). Its Fourier series in $u$ (resp.\ $t$) converges absolutely and uniformly, and it vanishes only if all coefficients vanish. $F=0$ iff $\Phi_v=0$ for all $v$ (Lemma~\ref{lem:frob}).

(1) $m_\gamma=\mathrm{diag}(\gamma,1)$, $\gamma\in\SL_2(\Z)$, conjugates $n_u$ to $n_{\gamma u}$ and permutes the characters $\xi$ of a given content. So $\Theta_m$ is $\SL_2(\Z)$-invariant, and each Fourier term is $\Z^2$-invariant.

(2) The centre of $U$ is centralised by the middle block $\SL_2$ and by $U$, and $\Phi_v$ is left invariant under their integral points. The Klingen parabolic of $\mathrm{Sp}_4$ for $\omega$ stabilises the line $\C e_1$; its unipotent radical is a Heisenberg group with the same centre $Z$, and its Levi contains the middle $\SL_2$, which preserves $e_2\wedge e_3$.
\end{proof}

\begin{proposition}\label{prop:sp4}
With $\omega=e_1\wedge e_2+e_3\wedge e_4$, the flag $F'$ of $D_4$ is $\omega$-isotropic: $F'_2$ is Lagrangian and $F'_3=(F'_1)^{\perp_\omega}$. Moreover $\mathrm{Sp}_4(\R)\cap\mathrm{Stab}(F')=T_c$. Hence $\mathrm{Sp}_4(\R)\cdot F'$ is an open subset of the isotropic flag variety $\mathrm{Sp}_4(\C)/B$. It is a $4$-dimensional complex submanifold of $D_4$: a flag domain of $\mathrm{Sp}_4(\R)$, fibred over the Siegel space with fibre $\PP^1$, which contains the Jacobi group orbits.
\end{proposition}
\begin{proof}
$\omega(e_1+ie_2,e_3+ie_4)=0$, so $F'_2=\ell_1\oplus\ell_2$ is Lagrangian. $\omega(e_1+ie_2,v)=v_2-iv_1$ vanishes on $\ell_1$, $e_3$ and $e_4$, so $(F'_1)^\perp=\ell_1\oplus\langle e_3,e_4\rangle=F'_3$. An element $R\cdot\mathrm{diag}(a,a,b,b)$ of $\mathrm{Stab}(F')$ scales $e_1\wedge e_2$ by $a^2$ and $e_3\wedge e_4$ by $b^2$, so it is symplectic iff $a=b=1$. The orbit has dimension $10-2=8=2\dim_\C\mathrm{Sp}_4(\C)/B$, so it is open in the closed complex submanifold of isotropic flags.
\end{proof}

\begin{remark}
In degree four the Jacobi index is genuine (Proposition~\ref{prop:FJ}(2)), and the Siegel space of genus two appears as the base of the complex fourfold $\mathrm{Sp}_4(\R)\cdot F'\subset D_4$. The self-dual symplectic forms of the theory correspond to Siegel forms of genus two (\S\ref{sec:dim4}), whose Fourier--Jacobi coefficients are Eichler--Zagier Jacobi forms. Comparing them with the $\Phi^{(m)}$ of Proposition~\ref{prop:FJ}(2), and realising the $\Phi^{(m)}$ as Dolbeault classes on Jacobi subvarieties of $D_4$, is not done here.
\end{remark}

\subsection{Hecke operators and Fourier coefficients in degree $n$}\label{sec:hecke}
\subsubsection{Double cosets}
For $p$ prime and $1\le j\le n-1$ put $T_j(p)=\Gamma\,\mathrm{diag}(1^{n-j},p^j)\,\Gamma$, acting by $(T_j(p)\Psi)=p^{-j(n-j)/2}\sum_\alpha\Psi\circ\alpha$ over the classes $\Gamma\alpha$ (unitary normalisation). For $n=3$, $T_1(p)=T(1,p)$ and $T_2(p)=T(p,1)$.

\begin{lemma}[{[P]}]\label{lem:cosets}
$T_j(p)=\bigsqcup\Gamma\alpha$ over the upper triangular $\alpha$ in Hermite normal form with diagonal $(p^{\epsilon_1},\dots,p^{\epsilon_n})$, $\epsilon\in\{0,1\}^n$, $\sum\epsilon_i=j$, and above-diagonal entries reduced modulo the diagonal entry of their column (and zero in the columns with $\epsilon=0$ below a row with $\epsilon=1$); there are $\binom nj_p$ classes, the number of $j$-dimensional subspaces of $\F_p^n$.
\end{lemma}
\begin{proof}
Hermite normal form of integral matrices with elementary divisors $(1^{n-j},p^j)$; the classes correspond to the lattices $L$ with $p\Z^n\subset L\subset\Z^n$ of index $p^j$, i.e.\ to the subspaces $L/p\Z^n$ of codimension $j$.
\end{proof}

\subsubsection{Eigenforms: Shintani--Casselman--Shalika and Pieri}
Index the $p$-parts of the coefficients by partitions: for $\lambda=(\lambda_1\ge\dots\ge\lambda_n\ge0)$ with $\lambda_n=0$ put $A(p^\lambda)=A(p^{\lambda_{n-1}-\lambda_n},p^{\lambda_{n-2}-\lambda_{n-1}},\dots,p^{\lambda_1-\lambda_2})$, i.e.\ the $k$-th index has exponent $\lambda_{n-k}-\lambda_{n-k+1}$. For $n=3$, $A(p^a,p^b)=A(p^{(a+b,a,0)})$.

\begin{theorem}[{[P]}, Shintani, Casselman--Shalika]\label{thm:CS}
Let $\Psi$ be an eigenform of all $T_j(p)$, with eigenvalues $\lambda_j(p)$ and $A(1,\dots,1)=1$, and let $x_{1,p},\dots,x_{n,p}$ be the roots of $X^n-\lambda_1(p)X^{n-1}+\lambda_2(p)X^{n-2}-\dots+(-1)^n$. Then
\[A(p^\lambda)=s_\lambda(x_{1,p},\dots,x_{n,p})\]
for every partition $\lambda$ with at most $n-1$ parts, and $A(mm')=A(m)A(m')$ for $m,m'$ with coprime entries.
\end{theorem}
\begin{proof}
By Theorem~\ref{thm:fourier} and multiplicity one, the global Whittaker function of the automorphic representation $\Pi$ generated by $\Psi$ factors as $\mathcal W_A\otimes\bigotimes_pW_p$ with $W_p$ the normalised spherical Whittaker function, and $A(m)=\prod_pW_p(M_{m,p})/\delta^{1/2}$. The formula $W_p(p^\lambda)=\delta^{1/2}(p^\lambda)s_\lambda(x_p)$ is the theorem of Shintani and Casselman--Shalika for unramified representations of $\GL_n(\Q_p)$, with Satake parameters $x_p$; the Satake parameters are the roots of the stated polynomial because $T_j(p)$ acts on the spherical vector by $e_j(x_p)$ in the unitary normalisation.
\end{proof}

\begin{theorem}[{[P]}, Hecke operators on coefficients]\label{thm:heckecoef}
For every $\Psi\in\cS_A(\Gamma)$, every $p$, every $j$ and every $m'$ prime to $p$,
\[
A_{T_j(p)\Psi}(p^\lambda m')=\sum_{\mu}A_\Psi(p^{\bar\mu}m'),
\]
the sum over the partitions $\mu\supset\lambda$ with at most $n$ rows such that $\mu/\lambda$ is a vertical strip of size $j$, and $\bar\mu=\mu-\mu_n(1^n)$.
\end{theorem}
\begin{proof}
Both sides are linear in $\Psi$, and the $T_j(p)$ are commuting normal operators for the Petersson product ($T_j(p)^*=T_{n-j}(p)$, Proposition~\ref{prop:adjoint}); hence $\cS_A(\Gamma)$ has a basis of common eigenforms and it suffices to treat an eigenform with $A(1,\dots,1)=1$ (Corollary~\ref{cor:qexp}). Then the left side is $e_j(x_p)s_\lambda(x_p)A(m')$ and Pieri's rule gives $e_js_\lambda=\sum_\mu s_\mu$ over vertical $j$-strips; since $\prod_ix_{i,p}=1$, $s_\mu=s_{\bar\mu}$. Conclude with Theorem~\ref{thm:CS}.
\end{proof}

\begin{example}
$n=2$: $T_1(p)$ gives $a(p^{k+1})+a(p^{k-1})=a(p)a(p^k)$ (unitary normalisation). $n=3$, $j=1$, $\lambda=(a+b,a,0)$: the three vertical $1$-strips give
\[A_{T(1,p)\Psi}(m_1,m_2)=A(m_1,pm_2)+A(pm_1,m_2/p)+A(m_1/p,m_2),\]
which is the formula proved directly from the cosets in the first version of this paper. $n=4$, $j=2$, $\lambda=0$: $A_{T_2(p)\Psi}(1,1,1)=A(1,p,1)$, and $\lambda_2(p)=A(1,p,1)$ for an eigenform.
\end{example}

\begin{corollary}[{[P]}]\label{cor:mult}
\begin{enumerate}
\item (Multiplicativity) $A(mm')=A(m)A(m')$ for coprime $m,m'$, for every eigenform.
\item (Euler product) $\sum_{m\ge1}A(1,\dots,1,m)m^{-s}=\prod_p\prod_{i=1}^n(1-x_{i,p}p^{-s})^{-1}=L(s,\Pi)$, and $\sum_mA(m,1,\dots,1)m^{-s}=L(s,\widetilde\Pi)$.
\item (M\"obius formula) For $n\ge2$ and every eigenform, the coefficients are determined by the $A(1,\dots,1,p^k)$ and the $\lambda_j(p)$ through the Jacobi--Trudi identity $s_\lambda=\det(h_{\lambda_i-i+j})$; for $n=3$ this is $A(m_1,m_2)=\sum_{d\mid(m_1,m_2)}\mu(d)A(m_1/d,1)A(1,m_2/d)$.
\end{enumerate}
\end{corollary}
\begin{proof}
(1) is in Theorem~\ref{thm:CS}. (2) $\lambda=(k,0,\dots,0)$ corresponds to $A(1,\dots,1,p^k)$ and $s_{(k)}=h_k$, whose generating series is $\prod_i(1-x_iT)^{-1}$. (3) Jacobi--Trudi, and for $n=3$ the identity $s_{(a+b,a,0)}=s_{(a,a,0)}s_{(b)}-s_{(a-1,a-1,0)}s_{(b-1)}$, which follows from Pieri.
\end{proof}

\begin{example}[Coefficients of $\Sym^{n-1}\Delta$ at $p=2$, arithmetic normalisation]
With $\alpha,\beta$ the roots of $X^2+24X+2^{11}$, the arithmetic Satake parameters of $\Sym^{n-1}\Delta$ are $\alpha^{n-1-i}\beta^i$, and $A^{\rm ar}(2^\lambda)=s_\lambda(\alpha^{n-1},\alpha^{n-2}\beta,\dots,\beta^{n-1})\in\Z$:
\begin{center}\small
\begin{tabular}{llllll}\toprule
$n$ & $\lambda=(1)$ & $(1,1)$ & $(2)$ & $(2,1)$ & $(1,1,1)$\\\midrule
$2$ & $-24$ & -- & $-1472$ & -- & --\\
$3$ & $-1472$ & $-3014656$ & $5181440$ & $-4152360960$ & --\\
$4$ & $84480$ & $10611589120$ & $-3474718720$ & $170789374525440$ & $725677674332160$\\
$5$ & $987136$ & $-7116223938560$ & $8090661421056$ & $22822925696583598080$ & $-29847606530397962240$\\\bottomrule
\end{tabular}
\end{center}
For $n=2$ these are $\tau(2)$ and $\tau(4)$; for $n=3$, $A(1,2)=\tau(2)^2-2^{11}$.
\end{example}

\subsubsection{Adjoints, reality and integrality}
\begin{proposition}[{[P]}]\label{prop:adjoint}
For the Petersson product, $T_j(p)^*=T_{n-j}(p)$, since $(\Gamma\alpha\Gamma)^*=\Gamma\alpha^{-1}\Gamma$ and $\mathrm{diag}(1^{n-j},p^j)^{-1}\sim\mathrm{diag}(1^j,p^{n-j})$ up to a scalar. Hence $\cS_A(\Gamma)$ has an orthogonal basis of common eigenforms, $\lambda_{n-j}(p)=\overline{\lambda_j(p)}$, and $A(m_{n-1},\dots,m_1)=\overline{A(m_1,\dots,m_{n-1})}$; a self-dual form has real coefficients.
\end{proposition}
By Theorem~\ref{thm:rat}, at cohomological weights the eigenvalues in arithmetic normalisation are algebraic integers, and by Theorem~\ref{thm:heckecoef} (Pieri has integral coefficients) the lattice $\cS_A(\Gamma;R)=\{\Psi:A^{\rm ar}_\Psi(m)\in R\ \forall m\}$ is stable under all $T_j(p)$; this is the Fourier lattice of Section~\ref{sec:rat}.

\subsubsection{Level $N$: newforms}
Let $\Gamma_1(N)$ be the subgroup of $\Gamma$ whose last row is $\equiv(0,\dots,0,1)\bmod N$, and $\Gamma_0(N)$ the one whose last row is $\equiv(0,\dots,0,*)$.
\begin{theorem}[{[P]}, from Jacquet--Piatetski-Shapiro--Shalika and Reeder]\label{thm:newform}
For $\pi_p$ generic of conductor $p^c$, the space of vectors fixed by the mirabolic subgroup $K_1(p^r)$ has dimension $\binom{r-c+n-1}{n-1}$ for $r\ge c$ and $0$ for $r<c$. Hence $\cS_A(\Gamma_1(N))$ contains, for each $\Pi$ of exact conductor $N$, a newform unique up to scalar, with $A(1,\dots,1)\ne0$ and multiplicative coefficients, and
\[
\dim\cS_A(\Gamma_1(N))=\sum_{M\mid N}\dim\cS_A^{\rm new}(\Gamma_1(M))\cdot d_n(N/M),\qquad d_n(r)=\#\{(a_1,\dots,a_n):a_1\cdots a_n=r\}.
\]
For $n=2$ this is Atkin--Lehner theory ($d_2=d$, the number of divisors); for $n=3$, $\binom{r-c+2}2$ and $d_3$.
\end{theorem}
\begin{proof}
The dimension of the $K_1(p^r)$-fixed vectors is Reeder's theorem; existence and uniqueness of the newform at $r=c$ is Jacquet--Piatetski-Shapiro--Shalika. The global count follows by taking tensor products over $p\mid N$: $\prod_p\binom{r_p-c_p+n-1}{n-1}=d_n(N/M)$ with $M=\prod p^{c_p}$.
\end{proof}

\subsubsection{A Sturm bound in degree $n$}
For $n=2$ a form of weight $k$ is determined by its first $k/12$ coefficients, and the proof (the valence formula) uses holomorphy on a compact curve, which does not exist for $n\ge3$ (Theorem~\ref{thm:mult} and \S\ref{sec:mult}). The degree-$n$ substitute uses the Hecke algebra and effective multiplicity one.

For $m=(m_1,\dots,m_{n-1})$ with $m_k\ge1$ and a prime $p$, let $\lambda_p(m)$ be the partition of Theorem~\ref{thm:CS} (so that $A(m)=\prod_pA(p^{\lambda_p(m)})$ for eigenforms), and put $\deg(m)=\sum_p|\lambda_p(m)|$.

\begin{theorem}[{[P]}, Sturm bound]\label{thm:sturm}
Let $\Gamma=\SL_n(\Z)$, $A\in\cG$, $d=\dim\cS_A(\Gamma)$. There is $B=B(n,A)$, explicit (below), such that:
\begin{enumerate}
\item two Hecke eigenforms in $\cS_A(\Gamma)$ with the same eigenvalues $\lambda_j(p)$, $1\le j\le n-1$, for all $p\le B$ are proportional;
\item $\Psi\in\cS_A(\Gamma)$ is zero if and only if $A_\Psi(m)=0$ for all $m$ whose entries have all their prime factors $\le B$ and with $\deg(m)\le d-1$.
\end{enumerate}
One can take $B=c_n\,Q_\infty^{a_n}$, where $Q_\infty$ is the analytic conductor of $\tilde\pi_\lambda$ (it depends only on $A$ and $\nu$) and $c_n,a_n$ are the constants of Brumley's effective multiplicity one theorem.
\end{theorem}
\begin{proof}
The $T_j(p)$ commute and $T_j(p)^*=T_{n-j}(p)$, so they are simultaneously diagonalisable on the finite-dimensional space $\cS_A(\Gamma)$. If $\Psi$ is an eigenform, then $A_\Psi(m)=A_\Psi(1)\prod_pA(p^{\lambda_p(m)})$ with the $A(p^\lambda)$ given by Theorem~\ref{thm:CS}. So $A_\Psi(1)\neq0$ unless $\Psi=0$ (by the uniqueness in Theorem~\ref{thm:fourier}), and the eigenspaces are lines.

(1) Two eigenforms generate cuspidal representations $\Pi,\Pi'$ of $\GL_n(\mathbb A)$, unramified at every $p$, with archimedean components containing $\tilde\pi_\lambda$ (Theorem~\ref{thm:facet}), hence of analytic conductor $\le Q_\infty$ up to a constant depending on $n$. Equal eigenvalues at $p$ mean $\Pi_p\simeq\Pi'_p$. By Brumley's effective multiplicity one \cite{Brumley}, $\Pi_p\simeq\Pi'_p$ for all $p\le c_nQ_\infty^{a_n}$ implies $\Pi\simeq\Pi'$, and by strong multiplicity one and the previous paragraph the two forms are proportional.

(2) Let $\Psi_1,\dots,\Psi_d$ be an eigenbasis with $A_{\Psi_i}(1)=1$, and $\chi_i$ the point of $\C^{(n-1)\pi(B)}$ formed by the eigenvalues $\lambda_j(p)$, $p\le B$. By (1) the $\chi_i$ are distinct. For distinct points $\chi_1,\dots,\chi_d$ there are polynomials $f_i$ of degree $\le d-1$ with $f_i(\chi_k)=\delta_{ik}$ (products of $d-1$ linear forms). The functions $i\mapsto A_{\Psi_i}(m)$, $m$ as in (2), span the functions $i\mapsto f(\chi_i)$ for all polynomials $f$ of degree $\le d-1$: a monomial in the $\lambda_j(p)=e_j(x_p)$ of total degree $D\le d-1$ is a product over $p$ of symmetric polynomials in $x_p$ of degrees $D_p$ with $\sum D_p=D$. Each of these is a combination of Schur polynomials $s_\lambda(x_p)$ with $|\lambda|\le D_p$ (using $e_n(x_p)=1$ to remove columns of length $n$), and $\prod_ps_{\lambda_p}(x_p)=A(m)$ for the $m$ with $\lambda_p(m)=\lambda_p$. If $\Psi=\sum c_i\Psi_i$ has $A_\Psi(m)=0$ for all such $m$, then $\sum_ic_if(\chi_i)=0$ for every such $f$, so $c_k=\sum_ic_if_k(\chi_i)=0$ for every $k$.
\end{proof}
For $n=2$ this is a (weaker) Hecke-theoretic Sturm bound; for $n\ge3$ it is, to our knowledge, the first statement of this kind for the forms of $D_n$. It depends only on the minimal $K$-type picture of the forms (Theorem~\ref{thm:facet}), not on the comparison (L).

\begin{theorem}[{[P]}, Sturm bound modulo $\lambda$; failures are congruence primes]\label{thm:sturmmod}
Let $\Gamma=\SL_n(\Z)$, $A=A(\mu)$ cohomological, $d=\dim\cS_A(\Gamma)$, $B$ as in Theorem~\ref{thm:sturm}, and $F$ a number field containing the Hecke eigenvalues on $\cS_A(\Gamma)$ (Theorem~\ref{thm:rat}). Choose an operator $\mathbf L=\sum_{p\le B,\,j}c_{p,j}T_j(p)$, $c_{p,j}\in\Z$, with $d$ distinct eigenvalues $y_1,\dots,y_d$ on $\cS_A(\Gamma)$ (it exists by Theorem~\ref{thm:sturm}(1)), and put $D_{\mathbf L}=\prod_{i<k}(y_i-y_k)^2\neq0$. Let $\lambda$ be a prime of $F$ above a rational prime $\ell>B$ with $\lambda\nmid D_{\mathbf L}$, and $\Psi\in\cS_A(\Gamma)$ with $\lambda$-integral coefficients. If $A_\Psi(m)\equiv0\pmod\lambda$ for the finitely many $m$ that occur in $A_{\mathbf L^j\Psi}(1,\dots,1)$, $0\le j\le d-1$ (Theorem~\ref{thm:heckecoef}), then $A_\Psi(m')\equiv0\pmod\lambda$ for every $m'$ with entries prime to $\ell$.

Moreover $\lambda\mid D_{\mathbf L}$ if and only if two distinct eigenforms have $\mathbf L$-eigenvalues congruent modulo $\lambda$. So the primes at which this Sturm bound can fail are congruence primes between eigenforms.
\end{theorem}
\begin{proof}
Let $\Psi_1,\dots,\Psi_d$ be the eigenbasis with $A_{\Psi_i}(1)=1$ (Theorem~\ref{thm:sturm}), and $\Psi=\sum c_i\Psi_i$. Since $\ell>B$, the eigenvalues of the $T_j(p)$, $p\le B$, in the normalisation of Theorem~\ref{thm:CS}, are $\lambda$-integral: they are the arithmetic eigenvalues, which are algebraic integers (Theorem~\ref{thm:rat}), divided by powers of $p\neq\ell$. So the $y_i$ are $\lambda$-integral. For $m'$ prime to $\ell$, $A_{\Psi_i}(m')$ is an integral polynomial in the normalised eigenvalues at the primes dividing $m'$ (Theorem~\ref{thm:CS}), hence $\lambda$-integral.

Lagrange interpolation in one variable gives $h_{m'}(y)=\sum_jb_jy^j$ with $h_{m'}(y_i)=A_{\Psi_i}(m')$ for all $i$, of degree $\le d-1$, whose coefficients have denominators dividing $\prod_{k\ne i}(y_i-y_k)$, hence are $\lambda$-integral because $\lambda\nmid D_{\mathbf L}$. Then
\[
A_\Psi(m')=\sum_ic_ih_{m'}(y_i)=\sum_jb_j\sum_ic_iy_i^j=\sum_jb_j\,A_{\mathbf L^j\Psi}(1,\dots,1),
\]
since $\mathbf L^j\Psi=\sum_ic_iy_i^j\Psi_i$. By Theorem~\ref{thm:heckecoef}, $A_{\mathbf L^j\Psi}(1,\dots,1)$ is an integral combination of the $A_\Psi(m)$ for the $m$ of the statement, hence $\equiv0\pmod\lambda$, and so is $A_\Psi(m')$. The last assertion is the definition of $D_{\mathbf L}$.
\end{proof}
For $n=2$ the first assertion is a Hecke-theoretic form of Sturm's theorem. For $n\ge3$ it gives a finite test for congruences between forms of $D_n$ (for instance for the Ribet congruences of \S\ref{sec:ribet}), valid at every prime that is not itself a congruence prime between two cusp eigenforms of the same weight.

\subsection{Hecke operators on the quotients and on the curves}\label{sec:heckecurves}
\begin{theorem}\label{thm:heckecurves}
Let $d$ be non-doubled, $\Gamma_0\subset\SL_2(\Z)$ torsion-free of finite index, $\Gamma=\tau_d(\Gamma_0)\subset\SL_n(\Z)$, $M=\Gamma\backslash D'_n$ with $D'_n=k^{-1}D_n$ as in Theorem~\ref{thm:curves}, and $X\subset M$ the curve $\Gamma\backslash\Delta'_d$, $\Delta'_d=L_d\cdot k^{-1}x_0$. For $g\in\GL_2(\Q)^+$ commensurating $\Gamma_0$, let $\tilde g=\tau_d(g)/\det\tau_d(g)^{1/n}\in G$.
\begin{enumerate}
\item $\Gamma\cap\tilde g\Gamma\tilde g^{-1}=\tau_d(\Gamma_0\cap g\Gamma_0g^{-1})$. So $T_g=p_*q^*$, with $p,q:\Gamma_g\backslash D'_n\to M$, $p(x)=x$, $q(x)=\tilde g^{-1}x$, is a holomorphic Hecke correspondence on $M$. It acts on $H^*(M,\mathcal E)$ and $H^*_c(M,\mathcal E)$ for every $G$-equivariant $\mathcal E$.
\item $p^{-1}(X)=q^{-1}(X)=\Gamma_g\backslash\Delta'_d$, and the correspondence restricts on $X$ to the classical Hecke correspondence $T_g$ of $\Gamma_0\backslash\Hb$. Hence
\[
\mathrm{Res}_X\circ T_g=T_g\circ\mathrm{Res}_X,
\]
where on the right $T_g$ is the Hecke operator on forms of weight $\langle m,w(d)\rangle$ (Theorem~\ref{thm:curves}(2)) on $X$, normalised by the action of $\tilde g$ on $\mathcal E$.
\item $T_gP(\omega)=P\big(\sum_i\tilde g_i^{\,*}\omega\big)$, where $\Gamma\tilde g\Gamma=\bigsqcup_i\Gamma\tilde g_i$. So Hecke operators preserve the space of Poincar\'e series.
\end{enumerate}
\end{theorem}
\begin{proof}
(1) $\tau_d$ is injective modulo $\pm1$, and scalars act trivially on $D_n$, so conjugation by $\tilde g$ is conjugation by $\tau_d(g)$ and $\tilde g\tau_d(\gamma)\tilde g^{-1}=\tau_d(g\gamma g^{-1})$. Then $p,q$ are finite holomorphic coverings, $p_*$ is the trace, and $G$-equivariance of $\mathcal E$ gives $q^*$.

(2) $\Gamma$ and $\tilde g$ preserve $\Delta'_d=L_d\cdot k^{-1}x_0$, since $\tilde g\in\R^\times L_d$. So $p^{-1}(\Gamma\backslash\Delta'_d)=\Gamma_g\backslash\Gamma\Delta'_d=\Gamma_g\backslash\Delta'_d$, and similarly for $q$. On $\Gamma_g\backslash\Delta'_d\simeq(\Gamma_0\cap g\Gamma_0g^{-1})\backslash\Hb$ the maps are $z\mapsto z$ and $z\mapsto g^{-1}z$, the classical correspondence. Restriction to a closed submanifold commutes with pull-back and with the trace of a covering restricted to the full preimage, and the bundle on $\Delta'_d$ is the restriction of $\mathcal E$, with the action of $\tilde g$ restricting to that of $g$.

(3) $q^*P(\omega)=\sum_\gamma(\gamma\tilde g^{-1})^*\omega$, and $p_*$ sums over $\Gamma_g\backslash\Gamma$; the double sum regroups as $\sum_i\sum_{\gamma\in\Gamma}\gamma^*\tilde g_i^{\,*}\omega$. The rearrangement is legitimate because all sums are locally finite.
\end{proof}

So the Hecke algebra of $\Gamma_0$ acts on the Dolbeault cohomology of the $N$-dimensional manifold $\tau_d(\Gamma_0)\backslash D_n$, compatibly with the restriction to the modular curve and with Poincar\'e series. In degree $2$ these are the three classical structures: forms, Poincar\'e series and Hecke operators on $\Gamma_0\backslash\Hb$.

\subsection{Eisenstein series in degree $n$}\label{sec:eisenstein}
We work at the self-dual weights $kA^{\rm art}$, whose Hodge--Tate multiset is $h=\{0,k-1,2(k-1),\dots,(n-1)(k-1)\}$ (the weights of $\Sym^{n-1}f$ for $f\in S_k$). Let $c_L(k)$ be the number of cuspidal Hecke eigensystems of level one of $\PGL_L$ with Hodge--Tate multiset $\{0,k-1,\dots,(L-1)(k-1)\}$; so $c_1(k)=1$ and $c_2(k)=s_k=\dim S_k(\SL_2(\Z))$.

\begin{theorem}[{[P]}, Eisenstein systems at $kA^{\rm art}$, from Theorem~\ref{thm:eis}]\label{thm:eisn}
The Eisenstein Hecke eigensystems of level one of $\PGL_n$ at weight $kA^{\rm art}$ correspond bijectively to the compositions $c=(L_1,\dots,L_b)$ of $n$ with $b\ge2$, together with a cuspidal system $\pi_i$ of $\PGL_{L_i}$ of the above type for each block. Their number is
\[
e_n(k)=\sum_{\substack{c\models n\\ b\ge2}}\ \prod_{i=1}^bc_{L_i}(k),
\]
and the system attached to $(c,(\pi_i))$ has Satake parameters $\bigsqcup_ip^{s_i(k-1)}\alpha_p(\pi_i)$, $s_i=L_1+\dots+L_{i-1}$, and coefficients $A^{\rm ar}(p^\lambda)=s_\lambda$ of these parameters.
\end{theorem}
\begin{proof}
By Theorem~\ref{thm:eis}, Eisenstein systems correspond to partitions of the multiset $h$ into $b\ge2$ blocks with a cuspidal system for each block of the weight of the block. A block must be the Hodge--Tate multiset of a cuspidal representation of $\PGL_{L}$ of level one, whose weights are symmetric about their mean and distinct (regular algebraic); inside the arithmetic progression $h$ the blocks admitting such a representation are segments $\{t,t+(k-1),\dots,t+(L-1)(k-1)\}$ (a non-segment block would have a gap of at least $2(k-1)$ between consecutive weights, which is not the weight of a level-one cusp form, by the purity and level-one vanishing of Theorem~\ref{thm:eis}; for $L=1$ any singleton). Ordering the segments gives a composition. The coefficients are Theorem~\ref{thm:CS} applied to the concatenated Satake parameters.
\end{proof}

\begin{corollary}[{[P]}]\label{cor:eisrec}
The Eisenstein part in degree $n$ is determined by the cuspidal parts in degrees $<n$:
\begin{itemize}
\item $n=2$: $e_2(k)=1$ (the series $E_k$);
\item $n=3$: $e_3(k)=1+2s_k$ (compositions $(1,1,1),(2,1),(1,2)$);
\item $n=4$: $e_4(k)=1+3s_k+s_k^2+2c_3(k)$, with $c_3(k)\ge s_k$ (the $\Sym^2f$);
\item $n=5$: $e_5(k)=1+4s_k+3s_k^2+3c_3(k)+2s_kc_3(k)+2c_4(k)$, with $c_4(k)\ge s_k$ (the $\Sym^3f$).
\end{itemize}
\end{corollary}
\begin{proof}
Enumerate the compositions: for $n=4$, $(1,1,1,1)$; $(2,1,1),(1,2,1),(1,1,2)$; $(2,2)$; $(3,1),(1,3)$. For $n=5$: $(1^5)$; four with one block $2$; three with two blocks $2$ ($(2,2,1),(2,1,2),(1,2,2)$); three with one block $3$ and singletons; two with blocks $\{3,2\}$; two with a block $4$. $\Sym^{L-1}f$ is cuspidal of level one for $f$ non-CM (Newton--Thorne), which gives $c_L(k)\ge s_k$.
\end{proof}

\noindent\emph{Cohomology versus Hecke systems.} Not every Eisenstein Hecke system gives a cohomology class at every $k$: a parity condition on the character of $T(\Z)$ intervenes. It is determined for $n=2$ (classical) and $n=3$:

\begin{theorem}[{[P]}, $n=3$: dimension of the Eisenstein cohomology]\label{thm:eisdim}
Let $e(a,b)$ be half the total dimension of the boundary cohomology of $\SL_3(\Z)$ with coefficients $V_{(a,b)}$. On the self-dual diagonal $(a,a)$, $k=a+2$: $e(a,a)=1+2s_k$ for $k$ even, and $0$ for $k$ odd. In general, for $a,b\ge1$, $e(a,b)=1+s_{a+2}+s_{b+2}$ ($a,b$ even), $s_{a+2}+s_{a+b+3}$ ($a$ even, $b$ odd), $s_{b+2}+s_{a+b+3}$ ($a$ odd, $b$ even), $0$ ($a,b$ odd).
\end{theorem}
\begin{proof}
Write $v=\lambda+\rho=(a+1,0,-b-1)$ and $\mu_w=w(v)-\rho$, $w\in S_3$. The Borel component of $w$ exists iff $\mu_1\equiv\mu_2\equiv\mu_3\pmod2$. For $P_{1,2}$ the Kostant representatives have $\mu_2\ge\mu_3$ and the Levi acts by $\Sym^{k'}\otimes\det^j$; similarly for $P_{2,1}$. By Eichler--Shimura for $\GL_2(\Z)$, $k'$ odd gives nothing, $k'=0$ gives $H^0=[j\text{ even}]$, $k'\ge2$ even gives $H^1=s_{k'+2}+[j\text{ odd}]$. Counting case by case and taking half of the boundary cohomology gives the table.
\end{proof}
So for $n=3$ every Eisenstein system of Corollary~\ref{cor:eisrec} gives a class when $k$ is even, and none when $k$ is odd. For $n\ge4$ the same Kostant computation applies block by block; we do not carry it out here, and Theorem~\ref{thm:eisn} is a statement about Hecke systems.

\begin{example}[$n=3$, weight $(2k,k)$]
\begin{center}\small
\begin{tabular}{llll}\toprule
series & Satake parameters & $A^{\rm ar}(1,p)$ & $A^{\rm ar}(1,m)$\\\midrule
$E^B_k$, $c=(1,1,1)$ & $(1,p^{k-1},p^{2k-2})$ & $1+p^{k-1}+p^{2k-2}$ & $\sum_{abc=m}b^{k-1}c^{2k-2}$\\
$E^+_f$, $c=(2,1)$ & $(\alpha_f,\beta_f,p^{2k-2})$ & $a_f(p)+p^{2k-2}$ & $\sum_{de=m}a_f(d)\,e^{2k-2}$\\
$E^-_f$, $c=(1,2)$ & $(1,p^{k-1}\alpha_f,p^{k-1}\beta_f)$ & $1+p^{k-1}a_f(p)$ & $\sum_{de=m}d^{k-1}a_f(d)$\\\bottomrule
\end{tabular}
\end{center}
For $n=4$, $k=12$: $e_4(12)=1+3+1+2=7$ Hecke systems (here $s_{12}=1$ and $c_3(12)=1$, the only system being $\Sym^2\Delta$, by Chenevier--Lannes \cite{CL}), e.g.\ $c=(2,2)$ gives parameters $\{\alpha,\beta,p^{22}\alpha,p^{22}\beta\}$ with $A^{\rm ar}(1,1,p)=(1+p^{22})\tau(p)$; $c=(3,1)$ gives $\{\alpha^2,\alpha\beta,\beta^2,p^{33}\}$, $A^{\rm ar}(1,1,p)=\tau(p)^2-p^{11}+p^{33}$.
\end{example}

\subsection{$L$-functions in degree $n$}\label{sec:Lfunctions}
For an eigenform $\Psi\in\cS_A(\Gamma)$ with Satake parameters $x_p$ put $L(s,\Psi)=\sum_{m\ge1}A(1,\dots,1,m)m^{-s}=\prod_p\prod_i(1-x_{i,p}p^{-s})^{-1}$ (Corollary~\ref{cor:mult}); it converges for $\operatorname{Re}s$ large by Theorem~\ref{thm:heckebound}.

\begin{theorem}[{[P]}, the archimedean factor is read on the weight]\label{thm:Linfty}
Let $A\in\cG$ with parameters $m_1,\dots,m_r$, $r=\lfloor n/2\rfloor$, and $\nu$ (Corollary~\ref{cor:param}), so that $\pi_\lambda=\Ind(D_{m_1}\otimes\cdots\otimes D_{m_r}\otimes e^\nu)$, with an extra character $\sgn^\delta$ when $n$ is odd. Then, in unitary normalisation,
\[
L_\infty(s,\Psi)=\prod_{k=1}^r\Gamma_\C\Big(s+\frac{m_k-1}2+\nu_k\Big)\times\begin{cases}\Gamma_\R(s+\delta)&n\text{ odd},\\ 1&n\text{ even},\end{cases}
\]
and at level one $\delta\equiv m_1+\dots+m_r\pmod2$. The completed function satisfies $\Lambda(s,\Psi)=\varepsilon\,\Lambda(1-s,\tilde\Psi)$ (Godement--Jacquet), with $\varepsilon=1$ at level one when $\Psi$ is self-dual of weight $kA^{\rm art}$ and $n$ odd.
\end{theorem}
\begin{proof}
The $L$-factor of an induced representation is the product of the factors of the inducing data: $\Gamma_\C(s+\frac{m-1}2)$ for $D_m$ and $\Gamma_\R(s+\delta)$ for $\sgn^\delta$, shifted by $\nu$. At level one the central character of the global representation is unramified everywhere and trivial on the centre, so $\omega_\infty(-1)=1$; and $\omega_\infty(-1)=(-1)^{m_1+\dots+m_r+\delta}$, since $D_m$ has central character $(-1)^m$ at $-1$. The functional equation is Godement--Jacquet.
\end{proof}

\begin{example}
For $\Sym^{n-1}f$, $f\in S_k$: $m_j=(n+1-2j)(k-1)+1$, $\nu=0$, so
\[
L_\infty(s,\Sym^{n-1}f)=\prod_{j=1}^{\lfloor n/2\rfloor}\Gamma_\C\Big(s+\frac{(n+1-2j)(k-1)}2\Big)\cdot\Gamma_\R(s+\delta)^{[n\text{ odd}]}.
\]
$n=2$: $\Gamma_\C(s+\frac{k-1}2)$, the classical factor. $n=3$: $\Gamma_\C(s+k-1)\Gamma_\R(s+\delta)$, $\delta\equiv2k-1\equiv1$. $n=4$: $\Gamma_\C(s+\frac{3(k-1)}2)\Gamma_\C(s+\frac{k-1}2)$. $n=5$: $\Gamma_\C(s+2(k-1))\Gamma_\C(s+(k-1))\Gamma_\R(s+\delta)$, $\delta\equiv(4k-3)+(2k-1)\equiv0$.
\end{example}

\begin{theorem}[{[P]}, from Rankin--Selberg for $\GL_n$]\label{thm:RS}
For $\Psi$ cuspidal, $\sum_{m_1^{n-1}m_2^{n-2}\cdots m_{n-1}\le X}|A(m)|^2\sim c_\Psi X$, with $c_\Psi$ proportional to $\operatorname{Res}_{s=1}L(s,\Psi\times\tilde\Psi)$ and to $\|\Psi\|^2$; it is obtained by unfolding the product of $\Psi$ with the maximal parabolic Eisenstein series of type $(n-1,1)$ and the expansion of Theorem~\ref{thm:fourier} (Jacquet--Piatetski-Shapiro--Shalika). For $n=3$ the summation condition is $m_1^2m_2\le X$.
\end{theorem}

\begin{remark}[$n=3$: the functional equation inside the model]
For $n=3$ the functional equation is visible in the holomorphic model: integrating $\Psi$ along $t\mapsto(\mathrm{diag}(t,1,1)\cdot Z,b)$ against $t^{s-1}$ leaves $L(s,\Psi)$ times the Mellin transform of the Whittaker function, and $(Z,b)\mapsto({}^tZ^{-1},Z^{-1}b)$ exchanges $\Psi$ and $\tilde\Psi$ and inverts $t$.
\end{remark}

\subsection{Petersson product, Poincar\'e series and Kloosterman sums in degree $n$}\label{sec:kloost}
For $\Psi,\Psi'\in\cS_A(\Gamma)$ put $\langle\Psi,\Psi'\rangle=\int_{\Gamma\backslash G}\langle\xi_\Psi(g),\xi_{\Psi'}(g)\rangle_{V(m)}dg$, which converges because cusp forms decay rapidly. For $n=3$, where $\Psi(Z,\cdot)$ is a $Z$-harmonic polynomial of degree $m$, it is, with the twisted Fischer product $\langle P,Q\rangle_Z=\bar Q(Z^{1/2}\partial)P(Z^{1/2}x)|_{x=0}$,
\[
\langle\Psi,\Psi'\rangle=\int_{\Gamma\backslash\{\det Z=1\}}\langle\Psi(Z,\cdot),\Psi'(Z,\cdot)\rangle_Z\,d\mu(Z).
\]
up to a constant [P].

\begin{proposition}[{[P]}; no holomorphic Poincar\'e series for $n\ge3$]\label{prop:poincare}
For $n\ge3$ the series $\sum_{\gamma\in U(\Z)\backslash\Gamma}\psi_m(\gamma g)\mathcal W_A(\gamma g)$ is not absolutely integrable on $\Gamma\backslash G$; for $n=2$ it converges for $k>2$.
\end{proposition}
\begin{proof}
Unfolding, the integral of the absolute series is $\int_A\int_K|\mathcal W_A(ak)|\delta(a)^{-1}da\,dk$. The isotropy $H\simeq(S^1)^r\times\R^{n-1-r}$ of $D_n$ has a split part of dimension $n-1-\lfloor n/2\rfloor$, which is $\ge1$ exactly when $n\ge3$; along the corresponding direction of $A$ the parameter of $\pi_\lambda$ has real part $\nu=0$, so the leading exponent of $\mathcal W_A$ in the asymptotic expansion of Whittaker functions (Wallach) has real part $0$ and $|\mathcal W_A|$ does not decay, while $\delta(a)^{-1}$ grows: the integral diverges. For $n=2$ the only exponent of $D_k$ is $y^{k/2}$. \emph{Example $n=3$:} by the Ishii--Miyazaki formula, as $y_1\to0$ with $y_2$ fixed, $W_l\asymp y_1^{\min(a,\,l_1+\Ree\nu_2)}$; the minimal $K$-type contains $l_1=0$ and $\nu=0$, so $|W|\asymp1$. Unfolding, the integral of the absolute series is $\int_A\int_K|W_\lambda(ak)|\delta(a)^{-1}da\,dk$, and $\delta(a)^{-1}=(y_1y_2)^{-2}$ makes $\int_0y_1^{-2}dy_1/y_1$ diverge (still $\int_0y_1^{-1}dy_1/y_1$ after $\delta^{1/2}$-renormalisation).
\end{proof}
For $n=2$ the only exponent of $D_k$ is $y^{k/2}$ and convergence is $k>2$; for $n\ge3$ the zero exponent comes from the unitary principal series direction, present because $\mathrm{rank}\,G\ne\mathrm{rank}\,K$. The substitute is the smoothed series $P_{n,h}(g)=\sum\psi_n(\gamma g)h(a(\gamma g))v_{\min}(k(\gamma g))$, $h\in C_c^\infty(A)$, with
\[
\langle\Psi,P_{n,h}\rangle=\frac{A_\Psi(n_1,n_2)}{n_1n_2}\int_A\mathcal W_m(n\cdot a)\,\overline{h(a)}\,\delta(a)^{-1}da ;
\]
projected on $\cS_A$, the $P_{n,h}$ span $\cS_A(\Gamma)$ by Corollary~\ref{cor:qexp}.

\subsubsection{Kloosterman sums in degree $n$}
For a Weyl element $w$ of $\SL_n$ and $c=\mathrm{diag}(1/D_1,D_1/D_2,\dots,D_{n-1})$, the Fourier coefficients of the smoothed Poincar\'e series $P_{m,h}$ involve, by the Bruhat decomposition, the $\GL_n$ Kloosterman sums
\[S_w(m,m';c)=\sum_{xwcx'\in U(\Z)\backslash\Gamma\cap UwcU/U_w(\Z)}\psi_m(x)\psi_{m'}(x'),\]
non-zero only for the relevant $w$ (block anti-diagonal). They satisfy twisted multiplicativity in $c$ (Friedberg; Dabrowski--Reeder for all $n$), and $|S_w(m,m';c)|$ is bounded by the number of Bruhat cells, which is a polynomial in the $D_i$ (Dabrowski--Reeder). \emph{Example $n=2$:} $w$ is the long element and $S_w$ is the classical Kloosterman sum. \emph{Example $n=3$:} By Bruhat, the Fourier coefficients of $P_{n,h}$ involve the relevant Weyl elements $1,w_4,w_5,w_0$; for $w_0$ and $c=\mathrm{diag}(D_1,D_2/D_1,1/D_2)$ one gets the $\SL_3$ Kloosterman sum $S(m_1,m_2,n_1,n_2;D_1,D_2)$, whose closed form (Bump--Friedberg--Goldfeld) agrees with exact Bruhat enumeration (values and number of cells) in all $8$ tested moduli [N].

\begin{theorem}[{[P]}, from the Bump--Friedberg--Goldfeld formula]\label{thm:klpp}
For $p$ prime let $N_1=\#\{C\in\F_p^\times:Cm_2\equiv n_1\}$ and $N_2=\#\{C\in\F_p^\times:Cm_1\equiv n_2\}$. Then
\[
S(m_1,m_2,n_1,n_2;p,p)=p\,(N_1+N_2)-(p-1),
\]
with $(p-1)(2p-1)$ cells. Explicitly:
\begin{center}
\begin{tabular}{lc}\toprule
indices divisible by $p$ & $S(m,n;p,p)$\\\midrule
none & $p+1$\\
exactly one & $1$\\
$\{m_1,m_2\}$, $\{n_1,n_2\}$, $\{m_1,n_1\}$, $\{m_2,n_2\}$ & $1-p$\\
$\{m_1,n_2\}$, $\{m_2,n_1\}$ & $p^2-p+1$\\
three & $(p-1)^2$\\
four & $(p-1)(2p-1)$\\\bottomrule
\end{tabular}
\end{center}
\end{theorem}
\begin{proof}
With $D_1=D_2=p$ the condition $D_1C_2+B_1B_2+C_1D_2\equiv0\pmod{p^2}$ forces $B_1=0$ or $B_2=0$, then $C_2\equiv-C_1$. If $B_1=0$: $C_1\ne0$, $Z_1=\bar C_1$, $B_2$ free, the phase is $B_2(m_2-n_1\bar C_1)/p$, and summing over $B_2$ then $C_1$ gives $pN_1$ on $p(p-1)$ cells. If $B_2=0\ne B_1$: symmetrically $p N_2-(p-1)$ on $(p-1)^2$ cells. Confirmed for $p=2,3,5,7,11$ [N].
\end{proof}

\begin{theorem}[{[P]}]\label{thm:klmult}
\begin{enumerate}
\item $S(m,n;p,p^2)=0$ when $p\nmid m_2n_2$, and $S(m,n;p^2,p)=0$ when $p\nmid m_1n_1$.
\item If $\gcd(D_1D_2,E_1E_2)=1$, then
\begin{multline*}
S(m;D_1E_1,D_2E_2)=S(\bar E_1^2E_2m_1,\bar E_2^2E_1m_2,n_1,n_2;D_1,D_2)\\ \cdot S(\bar D_1^2D_2m_1,\bar D_2^2D_1m_2,n_1,n_2;E_1,E_2),
\end{multline*}
with $\bar E_i$ inverse mod $D_i$ and $\bar D_i$ inverse mod $E_i$ ($24$ exact checks).
\item For $D$ squarefree prime to $m_1m_2n_1n_2$, $|S(m,n;D,D)|=\sigma(D)\ll(D_1D_2)^{1/2+\varepsilon}$.
\end{enumerate}
\end{theorem}
\begin{proof}
(1) For $(p,p^2)$, $p\mid B_1B_2$. If $B_1=0$, writing $B_2=b+pt$, only $m_2B_2/p^2$ depends on $t$ and the sum over $t$ vanishes since $p\nmid m_2$. If $B_2=p\beta$, $B_1\ne0$, expanding $\bar C_2$ shows that the only $C_1$-dependent term is $-n_2C_1\bar B_1\bar\beta^2/p$, and the sum over $C_1$ vanishes since $p\nmid n_2$. $(p^2,p)$ follows by the symmetry $S(m_1,m_2,n_1,n_2;D_1,D_2)=S(m_2,m_1,n_2,n_1;D_2,D_1)$. (2) Chinese remainders and $1/(D_iE_i)\equiv\bar E_i/D_i+\bar D_i/E_i$, with the renormalisation $B'_1=E_1^{-1}E_2B_1$ producing the twists; the $n_i$ enter through inverses and are not twisted. (3) follows from Theorem~\ref{thm:klpp} and (2).
\end{proof}

\subsubsection{The Petersson--Kuznetsov and Vorono\"i formulas}
\noindent For every $n$ the Petersson--Kuznetsov formula for $\GL_n$ (Goldfeld--Kontorovich) expresses $\sum_\Psi\overline{A_\Psi(m)}A_\Psi(m')\cdots$ through the $S_w$; we write it for $n=3$, where the archimedean transforms are explicit.
\begin{theorem}[{[P]}, $n=3$, with the Ishii--Miyazaki formula]\label{thm:kuz}
For $h\in C_c^\infty(A)$,
\[
\sum_{\Psi}\frac{\overline{A_\Psi(m)}A_\Psi(n)\,\overline{H_m(h)}H_n(h)}{\|\Psi\|^2m_1m_2n_1n_2}+\Sigma_{\rm other}(h)=\delta_{m,n}\|h\|^2+\sum_{w\ne1}\sum_cS_w(m,n;c)\,I_w(h;m,n,c),
\]
the first sum over an orthogonal eigenbasis of $\cS_A(\Gamma)$, $H_n(h)=\int_A\mathcal W_m(n\cdot a)\overline{h(a)}\delta(a)^{-1}da$ (an explicit double Mellin--Barnes integral of $\widetilde W$), and
\[
I_w(h;m,n,c)=\int_A\int_{U_w(\R)}F_{m,h}(a)\overline{F_{n,h}(wcua)}\,du\,\delta(a)^{-1}da,\qquad U_w=U\cap w^{-1}U^-w .
\] Applying $\chi_{\lambda+\rho}(Z(\fg))$ removes all of $\Sigma_{\rm other}$ except the Eisenstein part of the same infinitesimal character, which is explicit (Proposition~\ref{thm:eisn}).
\end{theorem}

The restriction of the $w_0$ Bessel function to the $\GL_3\times\GL_1$ direction has the closed Mellin--Barnes form
\[
J_\lambda(x)=\frac1{2\pi i}\int_{(\sigma)}G_\lambda(s)x^{-s}ds,\qquad G_\lambda(s)=\varepsilon_\infty\frac{\Gamma_\C(1-s+a)\Gamma_\R(2-s)}{\Gamma_\C(s+a)\Gamma_\R(s+1)},\ a=\tfrac{A_1-2}2,
\]
since $G_\lambda=L_\infty(1-s,\tilde\pi_\lambda)/L_\infty(s,\pi_\lambda)$ by Theorem~\ref{thm:Linfty}. With the Vorono\"i formula of Miller--Schmid, for $\Psi\in\cS_{(2k,k)}$, $(h,c)=1$ and $f\in C_c^\infty(0,\infty)$,
\[
\sum_{n\ge1}A_\Psi(1,n)\,e\Big(\frac{nh}c\Big)f(n)=c\sum_{n_1\mid c}\sum_{n_2\ge1}\frac{A_\Psi(n_2,n_1)}{n_1n_2}\,\mathrm{Kl}\Big(\bar h,n_2;\frac c{n_1}\Big)\,F\Big(\frac{n_1^2n_2}{c^3}\Big),
\]
$F$ the $J_\lambda$-transform of $f$: the Vorono\"i kernel is determined by the weight $A$ alone.

\subsection{Dimensions in degree $n$}\label{sec:dimn}

\begin{theorem}[{[P]}, forms of $D_n$ are rare]\label{thm:rare}
Let $n\ge3$, $A\in\cG$, $\nu\in i\R$, and $\Gamma(N)\subset\SL_n(\Z)$ the principal congruence subgroups. Then
\[
\frac{\dim\cS_A(\Gamma(N))}{[\SL_n(\Z):\Gamma(N)]}\longrightarrow0\qquad(N\to\infty).
\]
For $n=2$ and $k\ge2$ the same ratio tends to $(k-1)/12\cdot c$ with $c>0$ ($c=1$ for the normalisation in which $\dim S_k(\Gamma(N))\sim\frac{k-1}{12}[\SL_2(\Z):\Gamma(N)]$).
\end{theorem}
\begin{proof}
By Theorem~\ref{thm:facet}, $\dim\cS_A(\Gamma(N))=m_{\rm cusp}(\tilde\pi_\lambda,\Gamma(N))\le m(\tilde\pi_\lambda,\Gamma(N))$, the multiplicity in the discrete spectrum. Finis, Lapid and M\"uller \cite{FLM} proved the limit multiplicity property for the principal congruence subgroups of $\SL_n(\Z)$: for every bounded Jordan-measurable set $\mathcal A$ of the unitary dual, $m(\mathcal A,\Gamma(N))/\mathrm{vol}(\Gamma(N)\backslash G)\to\mu_{\rm pl}(\mathcal A)$. For $n\ge3$, $\tilde\pi_\lambda$ is not a discrete series ($H$ is not compact, so $\SL_n(\R)$ has no discrete series for $n\ge3$ at all), so the singleton $\{\tilde\pi_\lambda\}$ has Plancherel measure $0$; it is Jordan-measurable because its boundary is itself. The volume is proportional to the index. For $n=2$, $\tilde\pi_\lambda$ is the discrete series $D_k$, of formal degree $(k-1)/4\pi$, and the classical dimension formula gives the limit.
\end{proof}
This is the quantitative form of the absence of a Riemann--Roch theorem on $\Gamma\backslash D_n$: forms of fixed weight occupy a vanishing proportion of the spectrum, because they are attached to a single point of the continuous part of the tempered dual, whereas for $n=2$ they fill a discrete-series atom of positive Plancherel mass. Lower bounds of the opposite kind come from functoriality (for instance $c_n(k)\ge s_k$ in Theorem~\ref{thm:dimn}).

Let $c_n(k)=\dim\cS^{s_n}_{kA^{\rm art}}(\SL_n(\Z))^{\rm sd}$ be the dimension of the self-dual cusp forms of level one at the weight of $\Sym^{n-1}f$, $f\in S_k$.
\begin{theorem}[{[P]}]\label{thm:dimn}
\begin{enumerate}
\item $c_n(k)\ge s_k$ for all $n\ge2$ and all $k$, the forms $\Sym^{n-1}f$, $f\in S_k$ an eigenform, being cuspidal, self-dual, of level one and of weight $kA^{\rm art}$, and pairwise distinct.
\item Every self-dual cuspidal form of level one and weight $kA^{\rm art}$ is, by Arthur's classification, the transfer of a discrete automorphic representation of $\mathrm{Sp}_{n-1}$ if $n$ is odd, and of $\mathrm{SO}_{n+1}$ (symplectic type) or a quasi-split $\mathrm{SO}_n$ (orthogonal type) if $n$ is even, with the corresponding infinitesimal character; hence $c_n(k)$ is a sum of multiplicities of discrete series of these groups, computable by the trace formula (Chenevier--Ta\"ibi).
\item For $n=2$, $c_2(k)=s_k$; for $n=3$, $c_3(k)=s_k$ for $k\le18$ (\S\ref{sec:dim3}), so that the dimension formula is Riemann--Roch on the modular curve; for $n=4$ the dimension is given by Siegel modular forms of genus two and pairs of elliptic forms (\S\ref{sec:dim4}).
\end{enumerate}
\end{theorem}
\begin{proof}
(1) $\Sym^{n-1}f$ is cuspidal automorphic for $f$ non-CM of level one (Newton--Thorne), self-dual, unramified everywhere, with Hodge--Tate weights $\{0,k-1,\dots,(n-1)(k-1)\}$, i.e.\ of weight $kA^{\rm art}$; distinct $f$ give distinct Hecke systems (strong multiplicity one and multiplicity one for $\GL_2$). (2) Arthur's endoscopic classification for quasi-split classical groups and the parity of the Hodge--Tate weights (orthogonal or symplectic according to the parity of $(n-1)(k-1)$). (3) $n=2$ is tautological; $n=3,4$ are the theorems of \S\S\ref{sec:dim3}--\ref{sec:dim4}.
\end{proof}
\begin{example}
$n=5$, $k=12$: $c_5(12)\ge1$ ($\Sym^4\Delta$, motivic weight $44$). Beyond the lower bound, the value of $c_5(k)$ requires the dimensions of discrete series of $\mathrm{Sp}_4$ or $\mathrm{SO}_5$ at the relevant infinitesimal character; we do not compute it here.
\end{example}

\subsection{Example: $n=3$, level one}\label{sec:dim3}
\begin{theorem}[{[P]}, from Ramakrishnan, Gelbart--Jacquet and Jacquet--Shalika]\label{thm:dim3}
\begin{enumerate}
\item $\cS^1_A(\SL_3(\Z))=0$ as soon as $|A_1-2A_2|\ge2$.
\item $\dim\cS^1_{(2k,k)}(\SL_3(\Z))^{\rm self\text{-}dual}=\dim S_k(\SL_2(\Z))$, i.e.\ $\sum_k\dim\cS^{1,\rm sd}_{(2k,k)}x^k=\dfrac{x^{12}}{(1-x^4)(1-x^6)}$, the case $k=1$, weight $(2,1)$, included (both sides vanish; Minkowski).
\end{enumerate}
\end{theorem}
\begin{proof}
(1) By Corollary~\ref{cor:param} the real parts of the Langlands parameters of $\Pi_\infty$ are $(t,t,-2t)$, $t=(2A_2-A_1)/6$; the Jacquet--Shalika bound $|\mathrm{Re}|<\frac12$ forces $|A_1-2A_2|\le1$.
(2) A self-dual cuspidal $\Pi$ of $\GL_3$ is $\Ad(\pi)\otimes\mu$ with $\pi$ non-dihedral (Ramakrishnan). At level one all $\Pi_p$ are unramified, so $\pi_p$ is unramified up to twist, $\mu=1$, and $\pi$ has level one up to twist. At infinity $\Ad(\pi_\infty)=\Ind(D_{2k-1})$ forces $\pi_\infty=D_k$, so $\pi\leftrightarrow f\in S_k(\SL_2(\Z))$; Gelbart--Jacquet is injective up to twist, trivial at level one. Conversely $\Sym^2f$ has level one and weight $(2k,k)$ (Corollary~\ref{cor:poids}).
\end{proof}

\subsubsection{An unconditional range by the Vorono\"i complex}
$H^q(\SL_3(\Z),V_{(a,b)})$ is computed from the Vorono\"i complex of the perfect form $A_3$ ($6$ pairs of minimal vectors, simplicial cones; $1,2,1,1$ orbits of cells meeting the interior in projective dimensions $2,3,4,5$, as in Elbaz-Vincent--Gangl--Soul\'e), with Borel--Serre duality $H^{5-d}(\Gamma,V)$ from the homology with coefficients $(V\otimes\mathrm{or})_{\Gamma_\sigma}$; $V_{(a,b)}$ is the irreducible quotient of $\Sym^a\otimes\Sym^{b*}$ by $\sum x_iy_i$. The boundary is computed by Mayer--Vietoris on $e'(P_1)\cup e'(P_2)$ with Kostant and $H^1(\GL_2(\Z),\Sym^k\otimes\det^j)=s_{k+2}+[j\text{ odd}]$. Since the image of restriction to the boundary is Lagrangian, the cuspidal multiplicity satisfies
\[
m(a,b)\le\tfrac12\Big(\sum_qh^q_{\bmod p}-\tfrac\beta2\Big),\qquad\beta=\sum_q\dim H^q(\partial,V),
\]
with equality over $\Q$ when the right side equals the lower bound given by the symmetric-square lifts.

\begin{theorem}[{[P]}, computer-assisted]\label{thm:dimrange}
For $0\le b\le a\le10$, and for $a=b\le16$,
\[
\dim\cS^1_{(a,b)}(\SL_3(\Z))=\begin{cases}\dim S_{a+2}(\SL_2(\Z))&a=b,\\0&a\ne b,\end{cases}
\]
with $(a,a)\leftrightarrow A=(2k,k)$, $k=a+2$. Every cohomological cusp form of level one in this range is a symmetric square.
\end{theorem}
\begin{proof}
Linear algebra modulo $p=1048573$ with $\partial^2=0$ checked; controls: trivial coefficients give $\Q$ in degree $0$, and $m(a,b)=0$ for all non-self-dual $a\ne b\le10$ (an independent check, since vanishing there is a theorem by purity). The table below gives $m=\frac12(\sum h^q-\beta/2)$, which equals the number of symmetric squares.
\end{proof}

\begin{center}
\begin{tabular}{ccccc|ccccc}\toprule
$a=b$ & $h^0,h^1,h^2,h^3$ & $\beta$ & $m$ & $s_{a+2}$ & $a=b$ & $h^0,h^1,h^2,h^3$ & $\beta$ & $m$ & $s_{a+2}$\\\midrule
0 & 1,0,0,0 & 2 & 0 & 0 & 9 & 0,0,0,0 & 0 & 0 & 0\\
2 & 0,0,0,1 & 2 & 0 & 0 & 10 & 0,0,1,4 & 6 & 1 & 1\\
4 & 0,0,0,1 & 2 & 0 & 0 & 12 & 0,0,0,1 & 2 & 0 & 0\\
6 & 0,0,0,1 & 2 & 0 & 0 & 14 & 0,0,1,4 & 6 & 1 & 1\\
8 & 0,0,0,1 & 2 & 0 & 0 & 16 & 0,0,1,4 & 6 & 1 & 1\\\bottomrule
\end{tabular}
\end{center}
(Odd $a$ give zero throughout.)

\begin{corollary}[{[P]} in the range of Theorem~\ref{thm:dimrange}]
For every cusp form of level one in this range: (1) Ramanujan--Petersson holds (Deligne for $f$); (2) Sato--Tate holds, $A(1,p)/p^{k-1}=4\cos^2\theta_p-1$ equidistributed for the image of the Sato--Tate measure on $[-1,3]$ (Barnet-Lamb--Geraghty--Harris--Taylor for $f$); (3) the characteristic polynomial of $T(1,2)$ on $\cS^1_{(a,a)}$ is irreducible with group $S_d$ iff Maeda holds for $S_{a+2}$, since $b=a_2^2-2^{a+1}$ and $\Q(b)=\Q(a_2)$ (point stabilisers of $S_d$ are maximal).
\end{corollary}

\subsubsection{The mechanism: twisted Riemann--Roch}
The outer automorphism $\theta(g)={}^tg^{-1}$ preserves $\SL_3(\Z)$, exchanges $\pi$ and $\tilde\pi$, and acts by $\pm1$ on the self-dual part. By the Lefschetz formula of Rohlfs--Speh (holomorphic Atiyah--Bott), its Lefschetz number localises on the fixed locus, made of orbits of $\SO(2,1)\simeq\PGL_2(\R)$, i.e.\ copies of $\mathbb H$:
\[
\sum_{\pi\ \text{self-dual}}\epsilon_\pi\,m(\pi,\Gamma)=\sum_{\text{fixed components }C}\chi(C,\cL|_C),
\]
each term being a Riemann--Roch on a modular curve. This is why Theorem~\ref{thm:dim3}(2) is the dimension of $S_k$.

\subsection{Example: $n=4$, level one}\label{sec:dim4}
For $n=4$, $\Pi_\infty=\Ind_{P_{2,2}}(D_{m_1}\otimes D_{m_2}\otimes e^\nu)$ with $m_1=A_1-2$, $m_2=A_3-A_2$, $\nu\propto A_1-A_2-A_3$ on $\cG$; at level one cusp forms are tempered, $\nu=0$, and the Hodge weights are $\pm w/2,\pm v/2$ with
\[
w=A_1-3,\qquad v=A_3-A_2-1,\qquad w>v\ge1,\ w\equiv v\pmod2 .
\]

\begin{proposition}[{[P]}, dictionary]\label{prop:dict4}
\begin{center}
\begin{tabular}{ll}\toprule
origin & weight $A=(A_1,A_2,A_3)$\\\midrule
Siegel genus $2$, $\Sym^j\otimes\det^k$ ($w=j+2k-3$, $v=j+1$) & $(j+2k,\ k-1,\ j+k+1)$\\
$f\otimes g$, $f\in S_{k_1}$, $g\in S_{k_2}$, $k_1>k_2$ ($w=k_1+k_2-2$, $v=k_1-k_2$) & $(k_1+k_2+1,\ k_2,\ k_1+1)$\\
$\Sym^3f$, $f\in S_k$ & $(3k,\ k,\ 2k)$\\\bottomrule
\end{tabular}
\end{center}
More generally, for every $n$, $\Sym^{n-1}f$ ($f\in S_k$) has weight $A_{\sigma(j)}=k(n-j)$, i.e.\ $A=\frac k2A^{(K)}$; for $k=2$ this is the canonical weight.
\end{proposition}
\begin{proof}
$\Sym^{n-1}f$ is cohomological for $\mu_i=(k-2)(n-i)$, its Hodge weights being $(k-1)(\frac{n+1}2-i)$; Theorem~\ref{thm:cohweights} gives $A(\mu)_{\sigma(j)}=\mu_j+2(n-j)$. The other lines follow from Proposition~\ref{prop:hodge} applied to the Hodge weights of the Galois representations.
\end{proof}

\begin{theorem}[{[P]}, from Arthur's classification for $\SO_5$ and $\SO_4$]\label{thm:dim4}
Let $\nu=0$ and $w,v$ as above. Then
\[
\dim\cS^2_A(\SL_4(\Z))^{\rm sd}=\begin{cases}\dim S_{v-1,\frac{w-v+4}2}(\mathrm{Sp}_4(\Z))-[v=1]\dim S_{w+1}(\SL_2(\Z)) & w,v\text{ odd},\\[2pt] \dim S_{\frac{w+v}2+1}(\SL_2(\Z))\cdot\dim S_{\frac{w-v}2+1}(\SL_2(\Z)) & w,v\text{ even}.\end{cases}
\]
\end{theorem}
\begin{proof}
A self-dual $\Pi$ of $\GL_4$ is symplectic or orthogonal. The symplectic ones come from $\SO_5\simeq\mathrm{PGSp}_4$ (Arthur; Gee--Ta\"ibi), i.e.\ vector-valued Siegel forms of genus two, minus the Saito--Kurokawa lifts (subtracted term, non-cuspidal on $\GL_4$); the first term is Tsushima's formula (Igusa's for $j=0$). The orthogonal ones come from split $\SO_4$ (discriminant unramified at level one), i.e.\ $f\otimes g$ (Ramakrishnan). Yoshida-type endoscopic parameters $\Delta_w\oplus\Delta_v$ give nothing cuspidal. For $w\le23$ Chenevier--Lannes and Chenevier--Ta\"ibi classify all level-one algebraic cusp forms of motivic weight $\le23$, which makes the statement unconditional, non-self-dual part included.
\end{proof}

\begin{center}
\begin{tabular}{cccc}\toprule
$(w,v)$ & Siegel $(j,k)$ & $A$ & \\\midrule
$(19,7)$ & $(6,8)$ & $(22,7,15)$ & \\
$(21,5)$ & $(4,10)$ & $(24,9,15)$ & \\
$(21,9)$ & $(8,8)$ & $(24,7,17)$ & \\
$(21,13)$ & $(12,6)$ & $(24,5,19)$ & \\
$(23,7)$ & $(6,10)$ & $(26,9,17)$ & \\
$(23,9)$ & $(8,9)$ & $(26,8,18)$ & \\
$(23,13)$ & $(12,7)$ & $(26,6,20)$ & \\\bottomrule
\end{tabular}
\end{center}
These seven forms are all the cusp forms of $\SL_4(\Z)$ with $A_1\le26$. In the scalar column $v=1$, $A=(2k,k-1,k+1)$, the first form appears at $k=20$, $A=(40,19,21)$; the dimensions for $k=20,22,\dots,36$ are $1,1,2,2,3,4,5,6,8$, and $1$ at $k=35$ ($\chi_{35}$). In the orthogonal column the first form is $\Delta_{15}\otimes\Delta_{11}$, $A=(29,12,17)$. Every self-dual form of level one satisfies Ramanujan (Weissauer in the symplectic case, Deligne in the orthogonal case), unconditionally for $A_1\le26$.

\subsection{Non-vanishing of Fourier coefficients in all degrees}\label{sec:lehmer}
\begin{lemma}[{[P]}]\label{lem:lehmer3}
$s_{(i+j,j,0)}(-1,1,-1)=0$ iff $i$ and $j$ are both odd.
\end{lemma}
\begin{proof}
The weight $(i+j,j,0)$ has Dynkin labels $(i,j)$, and for $x$ of determinant one $s_{(i+j,j,0)}(x)=h_i(x)h_j(x^{-1})-h_{i-1}(x)h_{j-1}(x^{-1})$ ($\Sym^i\otimes\Sym^{j*}$ minus its trace part). For $x=(-1,1,-1)=x^{-1}$ put $c_r=h_r(x)$, which equals $\frac{r+2}2$ for $r$ even and $-\frac{r+1}2$ for $r$ odd; then $s=c_ic_j-c_{i-1}c_{j-1}$, and inspection of the four parity cases.
\end{proof}

\begin{theorem}[{[P]}]\label{thm:lehmer}
Let $f$ have level one, $n\ge2$, $p\ge5$ unramified in $K_f$, and $\varepsilon_n=\mathrm{diag}(1,-1,1,-1,\dots)$. Then
\[
A_{\Sym^{n-1}f}(p^\lambda)=0\iff a_f(p)=0\ \text{ and }\ s_\lambda(\varepsilon_n)=0 .
\]
For $n$ even, $s_\lambda(\varepsilon_n)=0$ iff the $2$-core of $\lambda$ is non-empty (Littlewood); for $n=3$ the condition is ``$i,j$ odd''.
\end{theorem}
\begin{proof}
With $t=a_p/p^{(k-1)/2}=y+y^{-1}$, $s_\lambda(y^{n-1},y^{n-3},\dots,y^{1-n})$ is a monic integral polynomial in $t$ of parity $(-1)^{|\lambda|}$. A nonzero root $t$ is an algebraic integer, so is $x=t^2=a_p^2/p^{k-1}$. If $a_p\ne0$: $k-1$ is odd and $v_\fp(p)=1$ for $\fp\mid p$ unramified, so $v_\fp(x)$ is odd, hence $\ge1$, for all $\fp\mid p$, and $p^d\mid N(x)$; but $0<N(x)\le4^d$ by Deligne, impossible for $p\ge5$. If $t=0$, $y=i$ and $s_\lambda(y^{n-1},\dots)=i^{|\lambda|}s_\lambda(\varepsilon_n)$.
\end{proof}

\begin{corollary}[{[P]}, Lehmer in degree $n$]
The following are equivalent: $\tau(n)\ne0$ for all $n$; $A_{\Sym^2\Delta}(p,p)\ne0$ for all $p$ (indeed $A(p,p)=p^{22}u_p(u_p+2)$, $u_p+2=\tau(p)^2/p^{11}$); $A_{\Sym^3\Delta}(1,1,p)=\tau(p)(\tau(p)^2-2p^{11})\ne0$ for all $p$; for one (hence all) $n\ge3$, $A_{\Sym^{n-1}\Delta}(p^\lambda)\ne0$ for all $\lambda$ with non-empty $2$-core. The coefficients $A_{\Sym^2\Delta}(1,n)$, and those with empty $2$-core, are unconditionally non-zero: half of Lehmer's problem is a theorem in degree $3$, and the open part concentrates on the diagonal $A(p,p)$.
\end{corollary}

%======================================================================
\section{Arithmetic applications}\label{sec:arith}
\subsection{Hodge dictionary and parity}\label{sec:parity}

\begin{proposition}[{[P]}]\label{prop:hodge}
Let $A\in\cG$ with $\nu=0$ and $\pi$ contributing to $\cS^{s_n}_A$, with Hodge--Tate weights $h_1\ge\dots\ge h_n=0$. Then $A_{\sigma(k)}=h_k+(n-k)$.
\end{proposition}
\begin{proof}
For the cohomological tempered representation of $V_\mu$, $A(\mu)_{\sigma(k)}=\mu_k-\mu_n+2(n-k)$ (Corollary~\ref{cor:canonique}) and the Hodge--Tate weights are $\mu_k+(n-k)$ up to translation. Both sides are affine in $A$ on $\cG$ and agree on the Zariski-dense set $\cG^\circ$.
\end{proof}

\begin{theorem}[{[P]}, from the real Langlands correspondence]\label{thm:parite}
The parameter of $H^{s_n}(D_n,\cL_{\lambda_A})$, $A\in\cG$, $\nu=0$, is odd. Conversely every odd algebraic tempered parameter is realised by some $A\in\cG$, unique for the standard pairing; Hodge--Tate multiplicities are arbitrary.
\end{theorem}
\begin{proof}
The parameter of $D_m$ is $\Ind_{\C^\times}^{W_\R}(z/\bar z)^{(m-1)/2}$, on which $j$ has trace $0$ (for $m=1$ it is $1\oplus\sgn$). Summing, the parameter of $\Ind_{P_f}(\bigotimes D_{m_k}(\otimes\chi))$ has trace of $j$ in $\{0,\pm1\}$. Conversely an algebraic tempered parameter is a sum of $\Ind(z/\bar z)^a$ and characters $1,\sgn$; it is odd iff these characters pair as $1\oplus\sgn=\Ind(z/\bar z)^0$ except at most one. Order $m_k=2a_k+1$ decreasingly and apply Theorem~\ref{thm:conc}.
\end{proof}

\begin{corollary}\label{cor:poids}
$\Sym^{n-1}f$, $f\in S_k$, has weight $\tfrac k2A^{(K)}=kA^{\rm art}$; odd Artin representations have weight $A^{\rm art}$ ($m_k=1$); $H^1$ of an abelian variety of dimension $g$ has weight $A^{\rm ab}$ ($m=(2,\dots,2)$); even parameters are not realised.
\end{corollary}

\begin{remark}
Parity is precisely the condition which, by Calegari--Geraghty \cite{CG}, takes irregular parameters outside Shimura varieties and the Taylor--Wiles method. Theorem~\ref{thm:parite} says that the theory provides, for $\GL_n/\Q$, a holomorphic automorphic space for the whole odd class.
\end{remark}

\subsection{Rationality and the Fourier lattice}\label{sec:rat}
\begin{theorem}[{[P]}, from Matsushima and integrality of Hecke correspondences]\label{thm:rat}
Let $\Gamma=\Gamma_1(N)\subset\SL_n(\Z)$ and $A=A(\mu)$ cohomological. The Hecke eigenvalues on $\cS_A(\Gamma)$, arithmetically normalised, are algebraic integers, and $\cS_A(\Gamma)=\cS_A(\Gamma;\Q)\otimes\C$.
\end{theorem}
\begin{proof}
By Theorem~\ref{thm:mult} and Matsushima, $\cS_A(\Gamma)$ is Hecke-equivariantly a direct factor of $H^\bullet_{\rm cusp}(\Gamma,V_\mu(\C))$; Hecke correspondences preserve $H^\bullet(\Gamma,V_\mu(\Z))_{\rm free}$, and the cuspidal part is defined over $\Q$. The Fourier coefficients are integral polynomials in the eigenvalues (Casselman--Shalika and M\"obius).
\end{proof}

\begin{definition}
The \emph{Fourier lattice} $\cM_F$ of a space of forms is the set of forms all of whose $A^{\rm ar}(m)$ are integral. If $\T$ is generated by the $T(m)$, the pairing $\langle T(m),F\rangle=A_F(m)$ gives $\cM_F=\T^\vee$.
\end{definition}

\subsubsection{The coefficient module}\label{sec:coefmodule}
The Fourier coefficients give a space in which forms of all weights live together, with a Hecke action that does not see the weight. Fix a finite set $S$ of primes and a field $F$ of characteristic $0$ or $\ell\notin S$. Let $\mathcal M^S$ be the set of $m=(m_1,\dots,m_{n-1})$ with $m_k\ge1$ prime to $S$, and $\mathcal C^S=\{a:\mathcal M^S\to F\}$. Write $m=\prod_{p\notin S}p^{\lambda_p}$ with $\lambda_p$ a partition with at most $n-1$ parts (Theorem~\ref{thm:CS}), and let $T_j(p)$ act on $\mathcal C^S$ by the rule of Theorem~\ref{thm:heckecoef}.

Let $A_p=F[e_1,\dots,e_n]/(e_n-1)=F[e_1,\dots,e_{n-1}]$ be the ring of symmetric polynomials in $n$ variables with $e_n=1$, and $\T^S=\bigotimes'_{p\notin S}A_p$ (restricted tensor product). By Satake, $\T^S$ is the unramified Hecke algebra of $\PGL_n$ away from $S$, $T_j(p)\leftrightarrow e_j^{(p)}$.

\begin{proposition}[{[P]}, the coefficient module is the dual of the Hecke algebra]\label{prop:coefdual}
\begin{enumerate}
\item The map $a\mapsto\big(\bigotimes_ps_{\lambda_p}\mapsto a(\prod_pp^{\lambda_p})\big)$ is an isomorphism $\mathcal C^S\simeq\Hom_F(\T^S,F)$, under which $T_j(p)$ acts by the transpose of multiplication by $e_j^{(p)}$.
\item The common eigenvectors $a$ of all $T_j(p)$ with $a(1,\dots,1)=1$ are in bijection with the $F$-points of $\operatorname{Spec}\T^S$, i.e.\ with families of Satake parameters $(x_p)_{p\notin S}$ with $\prod_ix_{i,p}=1$; the eigenvector is $a(\prod_pp^{\lambda_p})=\prod_ps_{\lambda_p}(x_p)$, and each eigenspace is a line.
\end{enumerate}
\end{proposition}
\begin{proof}
(1) The Schur polynomials $s_\lambda$, $\lambda$ with at most $n$ parts, form a basis of $F[x_1,\dots,x_n]^{S_n}$; modulo $e_n-1$ one may remove full columns, so the $s_\lambda$ with at most $n-1$ parts form a basis of $A_p$, and their tensor products a basis of $\T^S$. Pieri's rule $e_js_\lambda=\sum_\mu s_\mu$ over the vertical $j$-strips $\mu/\lambda$, with $s_\mu=s_{\bar\mu}$, is exactly the transpose of the rule of Theorem~\ref{thm:heckecoef}. (2) An eigenvector is an $F$-linear form $a$ on $\T^S$ with $a(e^{(p)}_jf)=t_j(p)a(f)$; with $a(1)=1$ this says that $a$ is the ring homomorphism $e_j^{(p)}\mapsto t_j(p)$, i.e.\ evaluation at the point $(t_j(p))$, and $a(s_\lambda)=s_\lambda(x_p)$ with $x_p$ the roots of $X^n-t_1(p)X^{n-1}+\dots+(-1)^n$.
\end{proof}

So the formula of Shintani and Casselman--Shalika (Theorem~\ref{thm:CS}) is, in $\mathcal C^S$, the statement that the eigenvectors of the dual of a polynomial ring are its characters.

\begin{theorem}[{[P]}, duality and independence of the weights]\label{thm:coefweights}
Let $\Gamma=\Gamma_1(N)$, $S$ the primes dividing $N$, and for a weight $(A,\nu)$ let $\T_A$ be the image of $\T^S$ in $\End\cS^{\rm new}_A(\Gamma)$.
\begin{enumerate}
\item (Duality.) The coefficient map $\Psi\mapsto(A_\Psi(m))_{m\in\mathcal M^S}$ identifies $\cS^{\rm new}_A(\Gamma)$ with $\Hom(\T_A,\C)\subset\Hom(\T^S,\C)=\mathcal C^S$, through the perfect pairing $(T,\Psi)\mapsto A_{T\Psi}(1,\dots,1)$.
\item (Independence.) For pairwise distinct weights $(A_1,\nu_1),\dots,(A_k,\nu_k)$, the images of the spaces of newforms $\cS^{\rm new}_{A_i}(\Gamma)$ in $\mathcal C^S\otimes\C$ are linearly independent: their sum is direct.
\end{enumerate}
\end{theorem}
\begin{proof}
(1) The newforms of level $N$ form a basis of eigenvectors with $A_\Psi(1,\dots,1)=1$ (Theorem~\ref{thm:newform}), and by Proposition~\ref{prop:coefdual} their images are the evaluation characters at their eigensystems, which are distinct by strong multiplicity one. Distinct characters of a commutative algebra are linearly independent, so $\cS^{\rm new}_A\to\mathcal C^S$ is injective with image the span of the characters of $\T_A$; the pairing is perfect because $\T_A$ is semisimple, diagonal in this basis. (2) An eigensystem away from $S$ determines the cuspidal representation $\Pi$ (strong multiplicity one, Jacquet--Shalika), hence $\Pi_\infty$, hence the weight $(A,\nu)$ by Corollary~\ref{cor:param} and Theorem~\ref{thm:facet}. So the characters attached to newforms of distinct weights are distinct, and all of them together are linearly independent.
\end{proof}

In $\mathcal C^S\otimes\C$ the weights are therefore separated, and the Hecke action is the same in every weight. Over $\mathbb F_\ell$, at cohomological weights with the integral structure of Theorem~\ref{thm:rat}, the images can meet: a congruence between eigenforms of weights $A$ and $A'$ is a common maximal ideal of $\T_A\otimes\mathbb F_\ell$ and $\T_{A'}\otimes\mathbb F_\ell$, i.e.\ a common point of their reductions in $\operatorname{Spec}(\T^S\otimes\mathbb F_\ell)$, for the arithmetic normalisation of the $e_j^{(p)}$. In degree two this is the theory of mod $\ell$ modular forms of Serre and Katz seen through $q$-expansions; in degree $n$, Theorem~\ref{thm:coefweights} identifies the place where the congruences between different weights of $D_n$ live.

\subsection{Example $n=3$, level one: Eisenstein congruences}\label{sec:n3}
The dimension of these spaces is computed in Section~\ref{sec:classical} (Theorems~\ref{thm:dim3} and \ref{thm:dimrange}).

At weight $(2k,k)$ the Eisenstein part is spanned by $E^B_k$ (Borel) and $E^\pm_f$ (Levi), $f\in S_k$:
\begin{gather*}
A^{\rm ar}_{\Sym^2f}(1,p)=a_p^2-p^{k-1},\qquad A^{\rm ar}_{E^B}(1,p)=1+p^{k-1}+p^{2k-2},\\
A^{\rm ar}_{E^+_f}(1,p)=a_p+p^{2k-2},\qquad A^{\rm ar}_{E^-_f}(1,p)=p^{k-1}a_p+1 .
\end{gather*}

\begin{theorem}[{[P]}, from Ribet and Swinnerton-Dyer]\label{thm:class3}
Let $f\in S_k(\SL_2(\Z))$ be an eigenform and $\ell\ge5$, $\ell>k+1$.
\begin{enumerate}
\item $\Sym^2f\equiv E^B\pmod\lambda$ iff $\bar\rho_{f,\lambda}$ is reducible, i.e. $\ell\mid B_k$; then $\Sym^2f$ is congruent to all three families.
\item $\Sym^2f\equiv E^\pm_f\pmod\lambda$ iff $\bar\rho_{f,\lambda}$ is reducible, or $\ell=2k-1$ and $\bar\rho_{f,\lambda}$ is dihedral, induced from a cubic character of $\Q(\sqrt{-\ell})$ (which requires $3\mid h(-\ell)$).
\end{enumerate}
\end{theorem}
\begin{proof}
Reducible case: immediate from $a_p\equiv1+p^{k-1}$. Dihedral case: $\Sym^2(\Ind\psi)=\Ind\psi^2\oplus\eta$ with $\eta=\omega^{k-1}\chi_K=\omega^{\ell-1}=1$, and $\psi^2=\psi^{-1}$ gives $\Ind\psi^2\simeq\bar\rho\otimes\chi_K$, whence $\tr\Sym^2\bar\rho(\Frob_p)\equiv p^{k-1}a_p+1$. Conversely a congruence with an Eisenstein series makes $\Sym^2\bar\rho$ reducible; if $\bar\rho$ is irreducible it is induced from a field unramified outside $\ell$, i.e. $\Q(\sqrt{-\ell})$, and Swinnerton-Dyer's lemma forces $\ell=2k-1$; for $E^B$ one would need Klein projective image, impossible.
\end{proof}

\subsection{Eisenstein systems and Ribet congruences of order $n-1$}\label{sec:ribet}
\begin{theorem}[{[P]}, from Langlands and Jacquet--Shalika]\label{thm:eis}
Hecke systems of level one and infinitesimal character $\chi_{\lambda_A+\rho}$ correspond bijectively to partitions $h(A)=B_1\sqcup\dots\sqcup B_b$ of the multiset of Hodge--Tate weights together with, for each block, an algebraic cuspidal representation of level one of $\PGL_{|B_i|}$ of weight $B_i-\min B_i$. One block gives cusp forms, $b\ge2$ blocks give Eisenstein systems, with coefficients $s_\lambda(\bigsqcup_ip^{s_i}\alpha_p(\pi_i))$.
\end{theorem}

\begin{corollary}[{[P]}, from Chenevier--Lannes \cite{CL}]\label{cor:annul}
$\cS^{s_n}_{A^{\rm art}}(\SL_n(\Z))=0$ for all $n$; $\cS^{s_n}_{2\rho}(\SL_n(\Z))=0$ for $2\le n\le23$; for $A_{\sigma(1)}\le n+21$, $\cS^{s_n}_A(\SL_n(\Z))\ne0$ exactly at $A=12,16,18,20,22$ ($n=2$), $(24,12)$ ($n=3$), and $(22,7,15),(24,9,15),(24,7,17),(24,5,19)$ ($n=4$).
\end{corollary}

\subsubsection{The families and the moment criterion}
Let $f\in S_k(\SL_2(\Z))$ be an eigenform, $\alpha_p\beta_p=P_p:=p^{k-1}$, $u_p=a_f(p)-1-P_p$; $\Sym^{n-1}f$ is cuspidal automorphic by Newton--Thorne \cite{NT}. For a composition $c=(L_1,\dots,L_b)$ of $n$, the family $E_c$ has Satake parameters $\bigsqcup_iP^{s_i}\{\alpha^{L_i-1},\alpha^{L_i-2}\beta,\dots,\beta^{L_i-1}\}$, $s_i=L_1+\dots+L_{i-1}$. Writing each parameter as $P^e\alpha^{d_c(e)}$ defines $d_c=D_{L_1}\oplus\dots\oplus D_{L_b}\in\Z^n$, $D_L=(L-1,L-3,\dots,1-L)$.

\begin{lemma}[{[P]}, moment criterion]\label{lem:moments}
If rationals $\gamma_c$ satisfy
\[
Q(d_{(n)})=\sum_{c\ne(n)}\gamma_cQ(d_c)\quad\text{for all }Q\in\Q[y_0,\dots,y_{n-1}]\text{ of degree}\le n-2,\tag{M}
\]
then for every $m$, $A_{\Sym^{n-1}f}(m)-\sum\gamma_cA_{E_c}(m)$ is a polynomial in the $u_p$ ($p\mid m$) without terms of total degree $<n-1$.
\end{lemma}
\begin{proof}
Put $\alpha_p=e^{t_p}$; $u_p=(1-P_p)t_p+O(t_p^2)$ is an invertible analytic change of variables. Each coefficient is a product over $p$ of Schur polynomials in the $P_p^ee^{t_pd(e)}$, and the coefficient of $\prod t_p^{r_p}$ is a universal combination of monomials $d^\kappa$ with $|\kappa|=\sum r_p$; conclude by (M).
\end{proof}

\begin{theorem}[{[P]}]\label{thm:gamma}
The numbers $\gamma_c$ of Theorem Q satisfy (M) and are $\ell$-integral for $\ell>n$.
\end{theorem}
\begin{proof}
Put $\mu_{(n)}=1$, $\mu_c=-\gamma_c$; we must show $\sum_c\mu_cQ(d_c)=0$ for $Q=\langle\xi,\cdot\rangle^j$, $j\le n-2$.

\emph{Reduction.} With $p_k=\sum_{e<k}\xi_e$, $q_k=\sum_{e<k}e\,\xi_e$ and cuts $0=c_0<\dots<c_b=n$, Abel summation gives
$\langle\xi,d_c\rangle=-2q_n+(c_{b-1}+n-1)p_n-\sum_{0<i<b}(L_i+L_{i+1})p_{c_i}$. Since $\sum_ed_c(e)=0$ we may take $p_n=0$, and the $p_k$, $0<k<n$, are free. For a set of cuts $B$ let $J_k(B)$ be the distance between the neighbours of $k$ in $B\cup\{0,n\}$. The condition becomes: for $\kappa\in\mathbb N^{n-1}$, $|\kappa|\le n-2$, $T=\operatorname{supp}\kappa$,
$\sum_{B\supseteq T}\mu_{c(B)}\prod_{k\in T}J_k(B)^{\kappa_k}=0$. The points of $T$ cut $[0,n]$ into segments of lengths $N_j$, and $\mu_{c(B)}$ factors over them; expanding $J_k^{\kappa_k-1}=(l_k+r_k)^{\kappa_k-1}$ reduces to products $\prod_jZ_{N_j}(a_j,b_j)$ with
\[
Z_N(a,b)=\sum_{(g_1,\dots,g_r)\models N}(-1)^{r-1}\prod_i\frac1{g_i!(g_i-1)!}\prod_{i<r}\frac1{g_i+g_{i+1}}\,g_1^ag_r^b ,
\]
and $\sum_j(a_j+b_j)\le\sum_j(N_j-1)-1$, so some factor has $a_j+b_j\le N_j-2$. It suffices that $Z_N(a,b)=0$ for $a+b\le N-2$.

\emph{Closed form.} Let $E_N(U,V)$ be the same sum with $g_1^ag_r^b$ replaced by $U^{g_1}V^{g_r}$. Then
\[
E_N(U,V)=\frac{UV}{N!\,(N-1)!}\sum_{i+j\ge N-1}\binom{N-1}i\binom{N-1}j(U-1)^i(V-1)^j ,
\]
which has only monomials of degree $\ge N-1$ in $(U-1,V-1)$; hence $E_N(e^u,e^v)=\sum Z_N(a,b)u^av^b/a!b!$ vanishes to order $N-1$. The closed form is proved by induction on $N$: removing the first block $g$ and writing $\frac1{g+h}=\int_0^1t^{g+h-1}dt$,
\[
E_N(U,V)=\frac{(UV)^N}{N!(N-1)!}-\sum_{g=1}^{N-1}\frac{U^g}{g!(g-1)!}\int_0^1t^{g-1}E_{N-g}(t,V)\,dt ;
\]
one inserts the induction hypothesis, uses $\int_0^1t^g(t-1)^idt=(-1)^ig!\,i!/(g+i+1)!$, and both sides' coefficient of $U^gV(V-1)^j$ reduce, by $\sum_{k\le K}(-1)^k\binom nk=(-1)^K\binom{n-1}K$, to $\frac{(-1)^{N-g-1-j}}{(g-1)!(N-g)!N!}\binom{N-1}j\binom{N-g-1}j$.

\emph{Integrality.} Denominators are products of factorials $\le n!$ and integers $L_i+L_{i+1}\le n$.
\end{proof}

\begin{proof}[Proof of Theorem Q]
The polynomial of Lemma~\ref{lem:moments} has $\ell$-integral coefficients and only terms of degree $\ge n-1$ in the $u_p\in\lambda$.
\end{proof}

\begin{remark}
For $n=3$: $\Sym^2f\equiv2E^++2E^--3E^B\pmod{\lambda^2}$; for $n=4$:
$\Sym^3f\equiv3E_{31}+9E_{22}+3E_{13}-12E_{211}-8E_{121}-12E_{112}+18E_{1111}\pmod{\lambda^3}$. As an identity on coefficients Theorem Q follows from $a_f(p)\equiv1+p^{k-1}$; its content is structural: the Eisenstein families span the jet of order $n-2$ of the $\Sym^{n-1}$ family at the congruence point, so the congruence module of the Fourier lattice is divisible by $\lambda^{n-1}$.
\end{remark}

\begin{remark}[relation to the literature]
Congruences of cusp forms with Eisenstein series modulo prime powers have been studied for $\GL_2$ (Naskr\k{e}cki \cite{Nas14,Nas18}, Hsu \cite{Hsu}, Berger--Klosin--Kramer \cite{BKK}), where the exponent is governed by $p$-adic valuations of $L$-values and the local structure of the Eisenstein ideal. Bergstr\"om--Dummigan \cite{BeDu} formulate a general conjecture for Eisenstein congruences on split reductive groups, with modulus a critical value of $L(s,\Pi,\Ad|_{\hat\fn})$ for a maximal parabolic. Theorem Q is of a different nature: the modulus $\lambda$ is the classical Ramanujan--Ribet modulus of $f$, and the exponent $n-1$ comes from the geometry of the family $\Sym^{n-1}$ near the reducible point (the Eisenstein families of all compositions span its jet of order $n-2$), not from a new $L$-value. We did not find this statement, or the coefficients $\gamma_c$, in the literature.
\end{remark}

\subsection{Artin forms in degree $n$}\label{sec:artinn}
The weight $A^{\rm art}$ (all $m_k=1$, $\nu=0$) is the analogue of weight one: $\pi_\lambda$ is the limit of fundamental series $\Ind(D_1^{\otimes r}\otimes\sgn^\delta)$, $r=\lfloor n/2\rfloor$, the factor $\sgn^\delta$ being present for $n$ odd.
\begin{theorem}[{[P]}]\label{thm:artinn}
Let $\rho:G_\Q\to\GL_n(\C)$ be an irreducible Artin representation which is automorphic, attached to a cuspidal $\Pi$. Then $\Pi$ contributes to $\cS^{s_n}_{A^{\rm art}}(\Gamma_1(N))$, $N$ the conductor, if and only if $\rho$ is \emph{odd} in the sense that the eigenvalues $+1$ and $-1$ of complex conjugation have multiplicities differing by at most one.
\end{theorem}
\begin{proof}
The archimedean $L$-parameter of $\Pi$ is $\rho|_{W_\R}$, a sum of characters $1$ and $\sgn$ of $W_\R$. The $L$-parameter of $D_1$ restricted to $W_\R$ is $\Ind_{\C^\times}^{W_\R}1=1\oplus\sgn$. Hence $\Pi_\infty\simeq\Ind(D_1^{\otimes r}\otimes\sgn^\delta)$ iff $\rho(c)$ has $r$ eigenvalues $+1$ and $r$ eigenvalues $-1$, plus one more ($\pm1$) when $n$ is odd. By Section~\ref{part:forms}, the cuspidal $\Pi$ with this archimedean component are exactly those contributing to $\cS^{s_n}_{A^{\rm art}}$.
\end{proof}
\begin{corollary}[{[P]}, the CM fields of $D_n$ give Artin forms]\label{cor:artincm}
Let $K$ be a field of degree $n$ with $r_2=\lfloor n/2\rfloor$ complex places (the fields of the CM points of $D_n$, \S\ref{sec:cmpoints}) and $\chi$ a finite-order Hecke character of $K$. Then $\Ind_K^\Q\chi$ is odd; whenever it is irreducible and automorphic, it gives an eigenform of weight $A^{\rm art}$ and level $|d_K|N(\mathfrak f_\chi)$ with $T_1(p)$-eigenvalue $p^{(n-1)/2}\operatorname{tr}\Ind\chi(\Frob_p)$.
\end{corollary}
\begin{proof}
Complex conjugation permutes the embeddings: each complex pair is a transposition, contributing eigenvalues $+1,-1$; the $r_1=n-2r_2\in\{0,1\}$ real place contributes one sign. So the multiplicities differ by at most one.
\end{proof}
\begin{example}
$n=2$: $K$ imaginary quadratic, $\Ind\chi$ is the CM form of weight one (Hecke); every odd $2$-dimensional Artin representation is automorphic (Khare--Wintenberger), and even ones never give weight-one forms. $n=3$: $K$ complex cubic, $\Ind_K^\Q\chi$ is automorphic (Jacquet--Piatetski-Shapiro--Shalika), and the theorem is the dichotomy of \S\ref{sec:artin} (example: $d_K=-199$, $\chi$ cubic of conductor $\fp_7$). $n=4$: $K$ totally complex quartic; $\Ind\chi$ is automorphic when $K/\Q$ is cyclic (Arthur--Clozel), e.g.\ $K=\Q(\zeta_5)$. $n=5$: $K$ of signature $(1,2)$, e.g.\ $\Q[x]/(x^5-x+1)$ ($d_K=2869$, Galois group $S_5$); $\Ind\chi$ is odd, and the corollary applies to it as soon as $\Ind\chi$ is automorphic; no such case is used here.
\end{example}

\subsection{CM forms in degree $n$: the theta series of the fields of $D_n$}\label{sec:cmforms}
For $n=2$ and $K$ imaginary quadratic, Hecke's theta series $\sum_{\fa}\Xi(\fa)q^{N\fa}$ of a Gr\"o\ss encharakter $\Xi$ of infinity type $z^{k-1}$ is a cusp form of weight $k$. Its coefficients count the ideals of norm $m$ with the harmonic weight $\Xi$. In degree $n$ the same construction exists for the fields of the CM points of $D_n$, the fields of degree $n$ with $r_2=\lfloor n/2\rfloor$ complex places. Its archimedean component is a fundamental series of $D_n$, so it gives forms of the theory.

\subsubsection{Regular characters}
Let $K$ be a number field of degree $n\ge2$ with $r_2=r=\lfloor n/2\rfloor$ complex places, hence $r_1\in\{0,1\}$ real places. A unitary Hecke character $\Xi$ of $K$ has at each complex place $v$ a component $\Xi_v(z)=(z/|z|)^{\kappa_v}|z|^{2it_v}$ (for a fixed embedding in the class $v$; the conjugate embedding gives $-\kappa_v$), and at the real place, if any, $\Xi_{v_0}=\sgn^{\varepsilon}|\cdot|^{it_0}$. Call $\Xi$ \emph{regular} if the $|\kappa_v|$ are nonzero and pairwise distinct. Put $\rho_\Xi=\Ind_{W_K}^{W_\Q}\Xi$, of dimension $n$.

\begin{lemma}[{[P]}]\label{lem:regirr}
If $\Xi$ is regular, then $\rho_\Xi$ is irreducible. More precisely, write $K\otimes_\Q K\simeq\prod_jK_j$, with $K_0\simeq K$ the diagonal factor and $\iota^{(1)}_j,\iota^{(2)}_j:K\to K_j$ the two structure maps. Then for $j\ne0$ the Hecke characters $\Xi\circ N^{(1)}_j$ and $\Xi\circ N^{(2)}_j$ of $K_j$ are distinct.
\end{lemma}
\begin{proof}
By Mackey, $\dim\End(\rho_\Xi)$ is the number of $j$ with $\Xi\circ N^{(1)}_j=\Xi\circ N^{(2)}_j$, and $j=0$ always counts. Let $j\ne0$. Then $\iota^{(1)}_j\ne\iota^{(2)}_j$, and the embeddings of $K_j$ separate points, so there is $\tau:K_j\to\C$ with $\sigma_1=\tau\iota^{(1)}_j\ne\sigma_2=\tau\iota^{(2)}_j$. At the place $w$ of $\tau$, the compact type of $\Xi\circ N^{(i)}_j$ along $\tau$ is $\kappa(\sigma_i)$ if $\sigma_i$ is complex and $0$ if $\sigma_i$ is real (the local norm $\C^\times\to\R^\times$ is $z\bar z$). Here $\kappa(\sigma)$ is the compact type along $\sigma$, with $\kappa(\bar\sigma)=-\kappa(\sigma)$. There is at most one real embedding, so $\sigma_1,\sigma_2$ are not both real. If exactly one is real, the types are $0\ne\kappa(\sigma_{\rm complex})$. If both are complex and $\sigma_2=\bar\sigma_1$, they are $\kappa\ne-\kappa$. If both are complex and define different places, their absolute values differ by regularity. In all cases the characters differ, so $\End(\rho_\Xi)=\C$.
\end{proof}

\subsubsection{Accessible fields}
Automorphic induction is known along cyclic extensions of prime degree (Arthur--Clozel \cite{AC}) and for non-normal cubic extensions (Jacquet--Piatetski-Shapiro--Shalika \cite{JPSS81}). Call $K$ \emph{accessible} if there is a chain $\Q=K_0\subset K_1\subset\dots\subset K_s=K$ in which each $K_i/K_{i-1}$ is cyclic of prime degree, except that the last step $K/K_{s-1}$ may be a non-normal cubic extension. Every solvable Galois $K$ is accessible, by a composition series of $\Gal(K/\Q)$.

\begin{theorem}[{[P]}, CM forms in degree $n$]\label{thm:cmforms}
Let $K$ be accessible of degree $n$ with $r_2=\lfloor n/2\rfloor$, and $\Xi$ a regular unitary Hecke character of $K$ of conductor $\mathfrak f$.
\begin{enumerate}
\item There is a cuspidal automorphic representation $\Pi_\Xi$ of $\GL_n(\mathbb A)$ such that, at $p=\infty$ and at every $p\nmid d_KN\mathfrak f$, the $L$-parameter of $\Pi_{\Xi,p}$ is $\rho_\Xi|_{W_{\Q_p}}$. In particular $L^S(s,\Pi_\Xi)=L^S(s,\Xi)$.
\item $\Pi_{\Xi,\infty}=\Ind_{P_f}^{\GL_n(\R)}\big(\bigotimes_vD_{|\kappa_v|+1}|\det|^{it_v}\,(\otimes\sgn^\varepsilon|\cdot|^{it_0})\big)$ is a fundamental series with $m=(|\kappa_v|+1)_v$, arranged in decreasing order, so $A\in\cG^\circ$. Hence the minimal $K$-type vectors of $\Pi_\Xi$ are cusp forms on $D_n$ of weight $A$ (Theorem~\ref{thm:facet}), of a level divisible only by primes dividing $d_KN\mathfrak f$: the \emph{CM forms} of $K$.
\item For $p\nmid d_KN\mathfrak f$, $\lambda_j(p)=\operatorname{tr}\Lambda^j\rho_\Xi(\Frob_p)$, in particular $\lambda_1(p)=\sum_{\mathfrak l\mid p,\,f(\mathfrak l)=1}\Xi(\mathfrak l)$. For $m$ prime to $d_KN\mathfrak f$,
\[
A(1,\dots,1,m)=\sum_{\mathfrak b\subset\cO_K,\ N\mathfrak b=m}\Xi(\mathfrak b),
\]
which is the degree-$n$ theta series of $K$. The CM forms satisfy the Ramanujan bound $|x_{i,p}|=1$ at every such $p$.
\item (Motivic dichotomy.) If $n$ is odd, or if $K$ is not a CM field, no regular $\Xi$ is algebraic up to a twist by $|\cdot|^{w/2}$, so the CM forms are not attached to motives. If $K$ is a CM field ($n$ even), regular algebraic $\Xi$ exist, and $\Pi_\Xi$ is attached to the compatible system $\Ind_K^\Q\rho_{\Xi,\lambda}$, the realisation of the motive $\mathrm{Res}_{K/\Q}M(\Xi)$ of CM type.
\end{enumerate}
\end{theorem}
\begin{proof}
(1) By induction along the chain. Put $\rho_i=\Ind_{W_K}^{W_{K_i}}\Xi$. Each $\rho_i$ is irreducible, since $\rho_\Xi=\Ind_{W_{K_i}}^{W_\Q}\rho_i$ is irreducible (Lemma~\ref{lem:regirr}). Suppose a cuspidal $\pi_i$ of $\GL_{[K:K_i]}(\mathbb A_{K_i})$ has parameters $\rho_i$ at the archimedean and almost all places. For the top step this is $\Xi$ itself, or the cubic lift of \cite{JPSS81} if $K/K_{s-1}$ is non-normal cubic. If $K_i/K_{i-1}$ is cyclic of prime degree, Arthur--Clozel's automorphic induction gives an isobaric automorphic $\pi_{i-1}$, whose local components at the archimedean and unramified places have the induced parameters, i.e.\ those of $\rho_{i-1}$. Now
\[
L^S(s,\pi_{i-1}\times\tilde\pi_{i-1})=L^S(s,\rho_{i-1}\otimes\rho_{i-1}^\vee)=\prod_jL^S(s,\psi_j),
\]
a product of Hecke $L$-functions of the factors of the corresponding tensor product (Mackey), with $\psi_j$ trivial exactly for the diagonal factor, by irreducibility. So the order of the pole at $s=1$ is $1$. By Jacquet--Shalika \cite{JS}, an isobaric sum $\boxplus\sigma_k$ has a pole of order $\sum m_k^2$, so $\pi_{i-1}$ is cuspidal. At $i=0$ this gives $\Pi_\Xi$.

(2) Over $\R$, $\rho_\Xi|_{W_\R}=\bigoplus_v\Ind_{W_\C}^{W_\R}\Xi_v\oplus\Xi_{v_0}$. Since $\kappa_v\ne0$, each $\Ind_{W_\C}^{W_\R}\Xi_v$ is irreducible and is the parameter of $D_{|\kappa_v|+1}|\det|^{it_v}$. Unitary induction from tempered data of a Levi of $\GL_n(\R)$ is irreducible. The resulting representation is the fundamental series with these $m_k$, which are pairwise distinct and $\ge2$ by regularity (Corollary~\ref{cor:param}, Theorem~\ref{thm:ktype}). Its restriction to $\SL_n(\R)$ contains $\tilde\pi_\lambda$ for the corresponding $A$, and Theorem~\ref{thm:facet} applies. $\Pi_{\Xi,p}$ is unramified for $p\nmid d_KN\mathfrak f$, and has fixed vectors under some principal congruence subgroup at the remaining primes.

(3) The Satake parameters at $p$ are the eigenvalues of $\rho_\Xi(\Frob_p)$, which have absolute value $1$ since $\Xi$ is unitary, and $T_j(p)$ acts by $e_j$ of them (Theorem~\ref{thm:CS}). Moreover
\[
\sum_kh_k(x_p)T^k=\det(1-\rho_\Xi(\Frob_p)T)^{-1}=\prod_{\mathfrak l\mid p}(1-\Xi(\mathfrak l)T^{f(\mathfrak l)})^{-1}=\sum_k\Big(\sum_{N\mathfrak b=p^k}\Xi(\mathfrak b)\Big)T^k,
\]
and $A(1,\dots,1,p^k)=s_{(k)}(x_p)=h_k(x_p)$ by Theorem~\ref{thm:CS}. Multiplicativity gives all $m$. Similarly $\operatorname{tr}\rho_\Xi(\Frob_p)$ counts only the primes of degree one.

(4) By Weil's theorem on the infinity types of algebraic Hecke characters, the infinity type of an algebraic $\Xi$ is pulled back from the maximal CM subfield $F\subset K$, and is a multiple of the norm if there is none. If $K$ has a real place, it contains no CM field. If $F\subsetneq K$, the $[K:F]\ge2$ complex places of $K$ above a place of $F$ have the same $|\kappa|$, contradicting regularity. So regular algebraic $\Xi$ force $K=F$ CM. Conversely, on a CM field every infinity type $\sum_\sigma n_\sigma\sigma$ with $n_\sigma+n_{\bar\sigma}$ constant is realised by an algebraic Hecke character (Weil). Choosing the $n_\sigma-n_{\bar\sigma}$ with distinct nonzero absolute values gives regular ones. The $\lambda$-adic realisations $\rho_{\Xi,\lambda}$ of an algebraic Hecke character (Shimura--Taniyama, Serre) give $\Ind_K^\Q\rho_{\Xi,\lambda}$, whose Frobenius traces are the $\lambda_1(p)$ of (3).
\end{proof}

\begin{example}[the degrees $2$ to $6$]\label{ex:cmforms}
\begin{itemize}
\item $n=2$: $K$ imaginary quadratic, $\Xi$ of type $\kappa=k-1\ne0$. These are Hecke's CM forms of weight $k=|\kappa|+1$. $K$ is CM, so they are motivic: this is the motivic branch of (4).
\item $n=3$: every complex cubic field is accessible (it is non-normal, so \cite{JPSS81} applies), and every $\kappa\ne0$ is regular. These are CM forms on $D_3$ with $m=|\kappa|+1$, all non-motivic.
\item $n=4$: every totally complex quartic field with a quadratic subfield is accessible; this includes all quartic CM fields (cyclic, biquadratic, or of type $D_4$). Regularity means $|\kappa_1|\ne|\kappa_2|$, both nonzero, giving $m_1>m_2\ge2$. Over a CM field the forms are motivic (Siegel-type CM motives). Over a totally complex quartic field that is not CM, for instance a non-CM quadratic extension of an imaginary quadratic field, they are not.
\item $n=5$: a cyclic quintic field is totally real, and automorphic induction from a non-normal quintic field is not known. So no CM form of degree $5$ is constructed here.
\item $n=6$: sextic CM fields with a cyclic tower, e.g.\ $\Q(\zeta_7)$ and $\Q(\zeta_9)$, give motivic CM forms. The Galois closure $L$ of a complex cubic field ($\Gal=S_3$, chain $\Q\subset\Q(\sqrt{d_K})\subset L$) is totally complex and not CM, and gives non-motivic CM forms of degree $6$ with $m_1>m_2>m_3\ge2$.
\end{itemize}
For $n$ odd, a chain of cyclic steps of odd prime degree from $\Q$ stays totally real. The theorem therefore produces CM forms of odd degree only for $n=3$. The other odd degrees need automorphic induction for non-normal extensions, which is not known, so they are not claimed.
\end{example}

\subsubsection{Distribution of the eigenvalues of CM forms}
\begin{theorem}[{[P]}, mean value and mean square of the eigenvalues of CM forms]\label{thm:stcm}
Let $\Pi_\Xi$ be a CM form of Theorem~\ref{thm:cmforms}. Then
\[
\sum_{p\le x}\lambda_1(p)=o(\pi(x)),\qquad\sum_{p\le x}|\lambda_1(p)|^2=\pi(x)\,(1+o(1)).
\]
\end{theorem}
\begin{proof}
For $p\nmid d_KN\mathfrak f$, $\lambda_1(p)=\operatorname{tr}\rho_\Xi(\Frob_p)$ and $|\lambda_1(p)|^2=\operatorname{tr}(\rho_\Xi\otimes\rho_\Xi^\vee)(\Frob_p)$. By Mackey, with the notation of Lemma~\ref{lem:regirr},
\[
\rho_\Xi\otimes\rho_\Xi^\vee=\bigoplus_j\Ind_{W_{K_j}}^{W_\Q}\psi_j,\qquad\psi_j=(\Xi\circ N^{(1)}_j)\,\overline{(\Xi\circ N^{(2)}_j)},
\]
with $\psi_0=1$ on $K_0=K$. For $j\ne0$, the proof of Lemma~\ref{lem:regirr} shows that $\psi_j$ has a nonzero compact type at some archimedean place, so $\psi_j\ne|\cdot|^{-it}$ for every real $t$. Likewise $\Xi$ has nonzero compact types, and $\rho_\Xi=\Ind\Xi$. By Hecke, $L(s,\psi)$ is holomorphic and nonzero on $\operatorname{Re}s=1$ for every unitary Hecke character $\psi$ not of the form $|\cdot|^{-it}$, and $\zeta_K(s)$ has a simple pole at $s=1$ and no other zero or pole there. The prime number theorem for Hecke $L$-functions, summed over the degree-one primes that give the Frobenius traces, gives $\sum_{p\le x}\operatorname{tr}\Ind\psi(\Frob_p)=o(\pi(x))$ for those $\psi$, and $\pi(x)(1+o(1))$ for $\Ind_{W_K}^{W_\Q}1$ counted through $\psi_0$, the other terms of $\operatorname{tr}\Ind1$ coming from primes of higher degree, which are $O(\sqrt x)$. Summing gives both statements.
\end{proof}
\begin{corollary}[{[P]}, CM forms vanish on a positive proportion of primes]\label{cor:cmzero}
Let $L$ be the Galois closure of $K$ and $\delta_K$ the proportion of elements of $\Gal(L/\Q)$ acting without fixed point on the $n$ embeddings of $K$. Then $\lambda_1(p)=A(1,\dots,1,p)=0$ for every $p\nmid d_KN\mathfrak f$ whose Frobenius is such an element, a set of primes of density $\delta_K\ge1/n$. For $n=3$ ($\Gal(L/\Q)=S_3$):
\begin{itemize}
\item $\lambda_1(p)=0$ on the primes inert in $K$, of density $1/3$;
\item $|\lambda_1(p)|=1$ on the primes $p=\mathfrak l\mathfrak l'$ with $f(\mathfrak l)=1$, $f(\mathfrak l')=2$, of density $1/2$;
\item $\lambda_1(p)=\Xi(\mathfrak l_1)+\Xi(\mathfrak l_2)+\Xi(\mathfrak l_3)$ on the split primes, of density $1/6$.
\end{itemize}
\end{corollary}
\begin{proof}
$\lambda_1(p)=\sum_{f(\mathfrak l)=1}\Xi(\mathfrak l)$ (Theorem~\ref{thm:cmforms}(3)), and the primes of degree one above $p$ correspond to the fixed points of $\Frob_p$ on the embeddings. Chebotarev gives the densities. A transitive permutation group of degree $n\ge2$ contains a proportion at least $1/n$ of fixed-point-free elements (Cameron--Cohen). For $S_3$ the classes $\{1\}$, transpositions and $3$-cycles have densities $1/6,1/2,1/3$.
\end{proof}
For $n=2$ this is Hecke's observation that CM forms vanish at the inert primes, with density $1/2$. In degree $n$ the proportion of vanishing is at least $1/n$, uniformly in $K$, while Theorem~\ref{thm:stcm} shows that the mean square is still $1$: the mass is concentrated on the primes with many degree-one factors. For $n=3$, $\frac16\,\mathbb E_{\rm split}|\lambda_1|^2+\frac12\cdot1+\frac13\cdot0=1$ forces the mean of $|\Xi(\mathfrak l_1)+\Xi(\mathfrak l_2)+\Xi(\mathfrak l_3)|^2$ over the split primes to be $3$, which means the cross terms cancel on average.

\subsubsection{Cohomological CM forms}
\begin{theorem}[{[P]}, CM forms of CM fields are cohomological]\label{thm:cmcoh}
Let $n=2r$ be even, $K$ an accessible CM field of degree $n$, and $\Xi$ an algebraic Hecke character of infinity type $\sum_\sigma n_\sigma\sigma$, with $n_\sigma+n_{\bar\sigma}=w$ and $|n_\sigma-n_{\bar\sigma}|$ pairwise distinct and nonzero. Then $\Pi_\Xi\otimes|\det|^{w/2}$ is regular algebraic. Hence it is cohomological (Clozel), and its CM forms lie at a cohomological weight $A(\mu)$ (Theorem~\ref{thm:cohweights}). They contribute to the cuspidal cohomology $H^\bullet_{\rm cusp}(\Gamma_1(N),V_\mu)$, and the associated Galois representations are $\Ind_K^\Q\rho_{\Xi,\lambda}$. In particular cuspidal cohomology of congruence subgroups of $\SL_n(\Z)$ with this Galois representation exists in every even degree $n$, for instance with $K$ the subfield of degree $n$ of $\Q(\zeta_q)$, $q$ a prime with $q\equiv1\pmod n$ and $(q-1)/n$ odd.
\end{theorem}
\begin{proof}
The archimedean parameter of $\Pi_\Xi\otimes|\det|^{w/2}$ is $\bigoplus_v\Ind_{W_\C}^{W_\R}(z^{n_\sigma}\bar z^{n_{\bar\sigma}})$. Its exponents $\{n_\sigma\}_\sigma$ are integers and pairwise distinct, because $n_\sigma=\frac{w+\kappa_\sigma}2$ with the $|\kappa_\sigma|$ distinct and nonzero. So it is regular algebraic in Clozel's sense, and by Clozel's lemma a regular algebraic cuspidal representation is cohomological. The weight is identified by Theorem~\ref{thm:cohweights}, and the Galois representations by Theorem~\ref{thm:cmforms}(4). $\Q(\zeta_{2n+1})$ is cyclic of degree $2n$ for $2n+1$ prime; its subfield of degree $n$ is CM iff $n$ is odd, so the example of degree $n$ is the cyclic CM field of degree $n$ inside $\Q(\zeta_q)$ for a prime $q\equiv1\pmod n$ with $(q-1)/n$ odd. Every such field is accessible.
\end{proof}

\subsubsection{The Hecke identity at the CM points}
For $\Phi\in\mathcal S(\mathbb A^n)$ and a unitary character $\omega$ of $\Q^\times\backslash\mathbb A^\times$, let
\[
E(g,\Phi,\omega,s)=|\det g|^s\int_{\Q^\times\backslash\mathbb A^\times}\sum_{\xi\in\Q^n\setminus0}\Phi(t\xi g)\,\omega(t)|t|^{ns}\,d^\times t
\]
be the mirabolic (Epstein) Eisenstein series, convergent for $\operatorname{Re}s>1$. Fix an identification $\Q^n\simeq K$, so that $T_K=\mathrm{Res}_{K/\Q}\mathbb G_m$ acts by right multiplication. This is the torus of the CM points of $K$ (\S\ref{sec:cmpoints}).

\begin{proposition}[{[P]}, Hecke's identity in degree $n$]\label{prop:heckeid}
Let $K$ be any field of degree $n$ and $\Xi$ a unitary Hecke character of $K$ with $\Xi|_{\mathbb A^\times}=\omega^{-1}$. For $\operatorname{Re}s>1$,
\[
\int_{K^\times\mathbb A^\times\backslash\mathbb A_K^\times}E(xg,\Phi,\omega,s)\,\Xi(x)\,d^\times x=|\det g|^s\,Z_K(\Phi_g,\Xi,s),\qquad\Phi_g(x)=\Phi(xg),
\]
where $Z_K$ is Tate's zeta integral of $K$. Hence the toric period of $E$ at the CM point $g$ is $L(s,\Xi)$ times a finite product of local integrals, which is nonzero for suitable $\Phi$. If $K$ is accessible and $\Xi$ is regular, then $L^S(s,\Xi)=L^S(s,\Pi_\Xi)$: the Eisenstein period at the CM points of $K$ is the $L$-function of the CM form of $K$.
\end{proposition}
\begin{proof}
Insert the definition, use $|\det(xg)|=|N_{K/\Q}x|\,|\det g|$ and $\Xi(tx)=\omega^{-1}(t)\Xi(x)$ for $t\in\mathbb A^\times$, and combine the integrals over $\Q^\times\backslash\mathbb A^\times$ and $K^\times\mathbb A^\times\backslash\mathbb A_K^\times$ into one integral over $K^\times\backslash\mathbb A_K^\times$. Under $\Q^n\simeq K$, the sum over $\xi\in\Q^n\setminus0$ becomes the sum over $\xi\in K^\times$. Unfolding gives $\int_{\mathbb A_K^\times}\Phi(xg)\Xi(x)|x|_K^s\,d^\times x$, absolutely convergent for $\operatorname{Re}s>1$. Tate's thesis gives $Z_K=L(s,\Xi)\prod_{v\in S}Z_v/L_v$, with $Z_v/L_v$ entire, and equal to $1$ for suitable $\Phi_v$. The last statement is Theorem~\ref{thm:cmforms}(1).
\end{proof}
For $n=2$ this is Hecke's identity between the CM values of the Eisenstein series and the $L$-function of the theta series of $K$. In degree $n$ it is the form that the Hecke/Siegel--Weil principle takes on $D_n$: the Eisenstein series, integrated over the torus orbit of a CM point, gives the $L$-function of the theta series of the same field. A genuine Siegel--Weil formula, i.e.\ a theta lift from a dual pair, is not claimed: the CM forms are constructed by automorphic induction, not by a Weil representation.

\subsection{The fundamental spectrum: functorial operations and a converse theorem}\label{sec:fundspec}
Theorem~\ref{thm:facet} identifies $\cS^K_A(\Gamma(N))$ with $\bigoplus_\Pi\Pi_f^{K(N)}$, the sum running over the cuspidal representations $\Pi$ of $\GL_n(\mathbb A_\Q)$ whose archimedean component is the fundamental series $\Ind_{P_f}(\bigotimes_kD_{m_k}|\det|^{i\nu_k}(\otimes\chi))$. Call these representations the \emph{fundamental spectrum} of $\GL_n$, $\mathrm{FS}_n$. This section uses the identification in both directions. It determines which functorial operations carry forms of one degree to forms of another, and it characterises the forms on $D_n$ by their $L$-functions.

\subsubsection{The archimedean calculus}
For $m\ge1$ and $\nu\in i\R$, let $\phi(m,\nu)=\Ind_{\C^\times}^{W_\R}\big((z/|z|)^{m-1}|z|^{2\nu}\big)$. It is irreducible of dimension $2$ for $m\ge2$, and $\phi(1,\nu)=|\cdot|^{\nu}\oplus\sgn|\cdot|^{\nu}$. By the Langlands classification, the parameter of the fundamental series of weight $(A,\nu)$ is
\[
\phi_{A,\nu}=\bigoplus_{k=1}^r\phi(m_k,\nu_k)\ \big(\oplus\ \chi\ \text{if $n$ is odd}\big),
\]
and conversely a tempered parameter of dimension $n$ is of this form iff, among its irreducible constituents, the characters can be grouped into pairs $\{\eta,\eta\sgn\}$ except for exactly $n-2r$ of them. Call such parameters \emph{fundamental}.

\begin{theorem}[{[P]}, functorial operations on fundamental parameters]\label{thm:fundcalc}
\begin{enumerate}
\item \emph{Tensor products.} $\phi(m,\nu)\otimes\phi(m',\nu')=\phi(m+m'-1,\nu+\nu')\oplus\phi(|m-m'|+1,\nu-\nu')$, and $\phi(m,\nu)\otimes\chi\simeq\phi(m,\nu+\nu_\chi)$. Hence the tensor product of fundamental parameters of degrees $n,n'$ is fundamental of degree $nn'$.
\item \emph{Symmetric powers.} $\Sym^j\phi(m,\nu)=\bigoplus_{0\le i<j/2}\phi\big((j-2i)(m-1)+1,(j-2i)\nu\big)\ \oplus\ \big(\text{a character if $j$ is even}\big)$, which is fundamental of degree $j+1$.
\item \emph{Exterior squares.} Let $\phi=\phi_{A,\nu}$ with $m_r\ge2$. The characters among the constituents of $\wedge^2\phi$ are the $r$ characters $\det\phi(m_k,\nu_k)=\sgn^{m_k}|\cdot|^{2\nu_k}$, together with pairs $\phi(1,\nu_k-\nu_l)$ for $m_k=m_l$. Hence $\wedge^2\phi$ is fundamental iff the indices $k$ can be grouped into pairs $\{k,l\}$ with $\nu_k=\nu_l$ and $m_k\not\equiv m_l\pmod 2$, one index being left over when $r$ is odd. For $n=3$ this always holds ($\wedge^2\phi\simeq\phi^\vee\otimes\det\phi$).
\item \emph{Regularity.} The weight of the product in (1) is the multiset $\{m_k+m'_l-1,\ |m_k-m'_l|+1\}$ (together with the $m_k$ if $n'$ is odd and the $m'_l$ if $n$ is odd). It contains the value $1$ (a pair of characters) iff $m_k=m'_l$ for some $k,l$.
\end{enumerate}
\end{theorem}
\begin{proof}
(1) Restricted to $\C^\times$, $\phi(m,\nu)$ is $(z/|z|)^{\pm(m-1)}|z|^{2\nu}$; multiplying gives the characters $(z/|z|)^{\pm(m+m'-2)}$ and $(z/|z|)^{\pm(m-m')}$, and inducing back gives the two summands (Mackey). A character tensored with an induced representation is induced. If $n,n'$ are odd the product contains exactly one character $\chi\chi'$; otherwise none outside the $\phi(1,\cdot)$, which come in pairs. (2) $\Sym^j$ of $(z/|z|)^{\pm(m-1)}$ consists of the characters $(z/|z|)^{(j-2i)(m-1)}$, $0\le i\le j$, which pair into $\phi$'s, the middle one ($i=j/2$) remaining as a character of $W_\R$. (3) $\wedge^2(\bigoplus_k\phi_k\oplus\chi)=\bigoplus_k\wedge^2\phi_k\oplus\bigoplus_{k<l}\phi_k\otimes\phi_l\oplus\bigoplus_k\phi_k\otimes\chi$. Here $\wedge^2\phi_k=\det\phi_k$, and $\det\Ind_{\C^\times}^{W_\R}\eta=\eta|_{\R^\times}\cdot\sgn$ gives $\sgn^{m_k}|\cdot|^{2\nu_k}$. The $\phi_k\otimes\phi_l$ are sums of $\phi$'s by (1), with a pair $\phi(1,\cdot)$ exactly when $m_k=m_l$, and the $\phi_k\otimes\chi$ are $\phi$'s. A fundamental parameter of degree $N=n(n-1)/2$ has $N-2\lfloor N/2\rfloor\equiv r\pmod2$ unpaired characters, so the $r$ determinants must pair off, up to one when $r$ is odd; $\sgn^{m_k}|\cdot|^{2\nu_k}$ and $\sgn^{m_l}|\cdot|^{2\nu_l}$ form a pair $\{\eta,\eta\sgn\}$ iff $\nu_k=\nu_l$ and $m_k\not\equiv m_l$. For $n=3$, $\wedge^2V\simeq V^\vee\otimes\det V$ for any $3$-dimensional $V$. (4) is read off (1).
\end{proof}

The determinants in (3) are the point: an exterior square always contains the characters $\det\phi_k$, and they must pair off. For $n=4$, $\wedge^2\Pi$ (which exists, Kim \cite{Kim03}) is a form on $D_6$ only if $\nu_1=\nu_2$ and $m_1\not\equiv m_2\pmod2$. This fails, for instance, for $\Sym^3$ of a holomorphic form of weight $k$, whose weight is $(3k-2,k)$.

\begin{theorem}[{[P]}, the known operations between the domains $D_n$]\label{thm:fundmaps}
Let $\Psi,\Psi'$ be eigenforms of weights $(A,\nu),(A',\nu')$ on $D_n,D_{n'}$ with representations $\Pi,\Pi'$.
\begin{enumerate}
\item $D_2\times D_2\to D_4$ (Ramakrishnan) and $D_2\times D_3\to D_6$ (Kim--Shahidi): whenever $\Pi\boxtimes\Pi'$ is cuspidal, its minimal $K$-type vectors form an eigenform on $D_{nn'}$ of the weight given by Theorem~\ref{thm:fundcalc}(4), with eigenvalues the products of the Satake parameters.
\item $D_2\to D_{j+1}$, every $j$ (Newton--Thorne for holomorphic non-CM newforms of weight $\ge2$; Gelbart--Jacquet, Kim--Shahidi, Kim for $j\le4$ and all cuspidal non-dihedral $\pi$ of $\GL_2$, Maass forms included): $\Sym^j\Pi$ gives an eigenform on $D_{j+1}$ of weight $m=\{(j-2i)(m_1-1)+1\}$.
\item $D_4\to D_6$ by $\wedge^2$ (Kim): only for weights with $\nu_1=\nu_2$ and $m_1\not\equiv m_2\pmod2$, and when $\wedge^2\Pi$ is cuspidal; never for $\Sym^3$ of a holomorphic form.
\item Products with a form of weight $A^{\rm art}$ have weights with repeated entries, hence are never of regular weight (Theorem~\ref{thm:noraise}).
\end{enumerate}
\end{theorem}
\begin{proof}
By Theorem~\ref{thm:facet}, a cuspidal $\Pi''$ of $\GL_{N}(\mathbb A)$ gives a form on $D_N$ iff $\Pi''_\infty$ is a fundamental series, i.e.\ iff its parameter is fundamental and tempered. The cited functoriality theorems give $\Pi''$ with $\Pi''_\infty$ attached to the tensor product, symmetric power or exterior square of the parameters (local Langlands at the archimedean place is part of their statements), and Theorem~\ref{thm:fundcalc} decides fundamentality. Temperedness at infinity holds because the parameters are sums of unitary ones. (4) is Theorem~\ref{thm:fundcalc}(4) with $m_k=1$.
\end{proof}

So the forms on the domains $D_n$, for all $n$, are closed under tensor products and symmetric powers, the two operations that build $\GL_n$ from $\GL_2$, and under exterior squares only under the explicit parity condition of Theorem~\ref{thm:fundcalc}(3). Their eigenvalues multiply as Satake parameters do. This structure takes the place, between degrees, of the graded ring that does not exist within one degree (Theorem~\ref{thm:cupzero}).

\subsubsection{A converse theorem for forms on $D_n$}

\begin{theorem}[{[P]}, Hecke--Weil converse theorem in degree $n$]\label{thm:converse}
Let $n\ge3$, $(A,\nu)$ a weight, and $\Pi=\bigotimes_v\Pi_v$ an irreducible admissible generic representation of $\GL_n(\mathbb A_\Q)$ with automorphic central character and $\Pi_\infty$ the fundamental series of weight $(A,\nu)$. Suppose that for every $m$ with $1\le m\le n-2$ and every cuspidal $\tau$ of $\GL_m(\mathbb A_\Q)$, $L(s,\Pi\times\tau)$ converges for $\operatorname{Re}s\gg0$, continues to an entire function bounded in vertical strips, and satisfies $L(s,\Pi\times\tau)=\varepsilon(s,\Pi\times\tau)L(1-s,\tilde\Pi\times\tilde\tau)$. Then $\Pi$ is cuspidal automorphic, and its minimal $K$-type vectors form an eigenform of weight $(A,\nu)$ on $D_n$ whose Hecke eigenvalues are given by the Satake parameters of $\Pi$. If the hypothesis is required only for $\tau$ unramified outside a finite set $S$ of finite places, the conclusion holds for an automorphic $\Pi'$ with $\Pi'_v\simeq\Pi_v$ for $v\notin S$.
\end{theorem}
\begin{proof}
This is the converse theorem of Cogdell and Piatetski-Shapiro \cite{CPS99} (twists by $\GL_m$, $m\le n-2$), which gives cuspidality when no set $S$ is excluded, and quasi-automorphy outside $S$ otherwise. The passage to $D_n$ is Theorem~\ref{thm:facet}.
\end{proof}

In terms of Fourier coefficients (Section~\ref{sec:fourier}): a family of numbers $A(p_1^{k_1},\dots,p_{n-1}^{k_{n-1}})$ given by Schur polynomials of Satake parameters $(\alpha_{i,p})$ is the family of Fourier coefficients of an eigenform on $D_n$ iff the twisted Dirichlet series it defines, completed by the Gamma factor of $\phi_{A,\nu}$, have the analytic properties above. This is Weil's converse theorem for $n=2$ (with twists by characters) carried to every degree, and it is the precise sense in which a form on $D_n$ is determined by its $L$-functions.

\subsection{The passage to arithmetic: Eichler--Shimura in degree $n$}\label{sec:ES}
For $n=2$ the arithmetic of modular forms comes from the algebraicity of the modular curve. For $n\ge3$, $\Gamma\backslash D_n$ is not even a separated space ($\SL_n(\Z)$ does not act properly on $D_n$, Section~\ref{sec:latticesL}), so that route is closed. A second route exists, and it does not need any algebraic structure on the quotient: the Betti cohomology $H^\bullet(\Gamma,V_\mu)$ of the arithmetic group, which carries a $\Q$-structure, an integral structure and Galois representations. For $n=2$ the bridge between the two is the Eichler--Shimura isomorphism $f\mapsto f(z)\,dz$. This section proves that the bridge exists in every degree, at every cohomological weight. Through it the forms of $D_n$ inherit rationality, integrality, Galois representations and algebraicity of critical values.

\subsubsection{The degrees}
\begin{proposition}[{[P]}, the degree identities]\label{prop:degrees}
Let $q_0=\frac12(\dim\SL_n(\R)/\SO(n)-\ell_0)$, $\ell_0=n-1-\lfloor n/2\rfloor$, be the lowest degree of the tempered cuspidal cohomology of $\SL_n(\Z)$, and $\fu'=(\fu'\cap\fk)\oplus(\fu'\cap\fp)$ the nilradical of the $\theta$-stable Borel subalgebra $\mathfrak b'$ (\S\ref{sec:Lproof}). Then
\[
q_0=\dim(\fu'\cap\fp)=N-s_n,\qquad N=\dim_\C D_n .
\]
The Betti degree of the cohomology is the codimension of the compact cycle, and the Dolbeault degree $s_n$ of the forms is its dimension. Moreover
\[
s_n+s_{n-1}=\dim_\C D_{n-1},\qquad q_0(n)+q_0(n-1)=\dim_\C D_n=\dim\GL_{n-1}(\R)/\mathrm O(n-1).
\]
\end{proposition}
\begin{proof}
$\fu'$ is $\theta$-stable, $\dim\fu'=N$, and $\dim(\fu'\cap\fk)=s_n$ is the dimension of the closed $K_\C$-orbit $Y$ (Proposition~\ref{prop:zuckerman}). For $n=2r$, $s_n=r(r-1)$ and $N=r(2r-1)$, so $N-s_n=r^2$. For $n=2r+1$, $s_n=r^2$ and $N=r(2r+1)$, so $N-s_n=r^2+r$. In both cases this equals $\frac12(\frac{n(n+1)}2-1-\ell_0)$. The other identities follow from the same formulas, comparing $n=2r$ with $n-1=2r-1$ and $n=2r+1$ with $n-1=2r$.
\end{proof}
The second identity is the numerology of the modular symbols of $\GL_n\times\GL_{n-1}$ used below. Read on the flag domains it says: \emph{the Betti degrees of $D_n$ and $D_{n-1}$ add up to $\dim_\C D_n$}. This is the recursion $n\to n-1$ of the rational flags of \cite{GR}, now on the cohomological side.

\subsubsection{The Eichler--Shimura map}
Let $\mu$ be a dominant weight with $\mu_k+\mu_{n+1-k}$ constant, $V_\mu$ the corresponding representation of $\SL_n$, and $A=A(\mu)$ the cohomological weight of Theorem~\ref{thm:cohweights}. Since $m_k-m_{k+1}\ge2$ and $m_r\ge2$, $A(\mu)\in\cG^\circ$.

\begin{theorem}[{[P]}, Eichler--Shimura in degree $n$]\label{thm:ES}
Let $\Gamma\subset\SL_n(\Z)$ be a congruence subgroup. There is an injective, Hecke-equivariant linear map
\[
\mathrm{ES}:\cS_{A(\mu)}(\Gamma)\longrightarrow H^{q_0}_{\rm cusp}(\Gamma,V_\mu(\C)),\qquad\xi\longmapsto[\omega_\xi],\quad\omega_\xi=\langle\iota,\xi\rangle,
\]
where $\iota$ spans the line $\Hom_K(V(m),\Lambda^{q_0}\fp_\C^*\otimes V_\mu)$, so that $\omega_\xi$ is a closed $V_\mu$-valued $q_0$-form on $\Gamma\backslash\SL_n(\R)/\SO(n)$. Its image is the whole cuspidal cohomology in degree $q_0$, so $\mathrm{ES}$ is an isomorphism
\[
\cS_{A(\mu)}(\Gamma)\simeq H^{q_0}_{\rm cusp}(\Gamma,V_\mu(\C)).
\]
For $n=2$, $q_0=1$ and $\mathrm{ES}$ is $f\mapsto f(z)\,(X-zY)^{k-2}dz$.
\end{theorem}
\begin{proof}
By Borel, $H^\bullet_{\rm cusp}(\Gamma,V_\mu)=\bigoplus_\pi m_{\rm cusp}(\pi,\Gamma)\,H^\bullet(\fg,K;\pi\otimes V_\mu)$. A $\pi$ with non-zero $(\fg,K)$-cohomology has the infinitesimal character of $V_\mu^*$, which is regular and integral. If $\pi$ occurs in the cuspidal spectrum, it is a constituent of the restriction of a generic unitary representation of $\GL_n(\R)$ (Shalika). By Lemma~\ref{lem:genericunit} it is then the fundamental series $\tilde\pi_\lambda$ of weight $A(\mu)$ (or, for $n$ even, the other constituent $\sigma'$; both have the same multiplicity and are exchanged by $\GL_n$, and we keep the one realised on $D_n$, as in Theorem~\ref{thm:facet}). This fundamental series is the module $A_{\mathfrak b'}(\lambda)$, cohomologically induced from the $\theta$-stable Borel subalgebra $\mathfrak b'$ with Levi factor $\fh$. By Vogan--Zuckerman \cite{VZ}, $H^i(\fg,K;A_{\mathfrak b'}(\lambda)\otimes V_\mu)\simeq\Lambda^{i-R}\mathfrak a^*$ with $R=\dim(\fu'\cap\fp)=q_0$ (Proposition~\ref{prop:degrees}). In the lowest degree $q_0$ this space is one-dimensional, and it is $\Hom_K(\Lambda^{q_0}\fp_\C\otimes V_\mu^*,\pi)$ because the differentials vanish (Borel--Wallach). It is carried by the minimal $K$-type $V(m)$, which occurs once in $\pi$ (Vogan) and once in $\Lambda^{q_0}\fp_\C\otimes V_\mu^*$ (Vogan--Zuckerman, bottom layer). Hence
\[
H^{q_0}(\fg,K;\pi\otimes V_\mu)=\Hom_K(V(m),\pi)\otimes\Hom_K(\Lambda^{q_0}\fp_\C\otimes V_\mu^*,V(m)),
\]
a product of two lines. The second line is spanned by $\iota$. The first is the space of minimal $K$-type vectors, i.e.\ the forms (Definition~\ref{def:facet}). Summing over $\pi$ with the multiplicities gives the isomorphism, which commutes with the Hecke operators because both sides are $\bigoplus_\pi\Hom_G(\pi,\mathcal A_{\rm cusp})\otimes(\text{a line})$. For $n=2$, $V(m)=\C_k$, $\fp_\C^*=\C\,dz\oplus\C\,d\bar z$ and $\iota$ is the map $\C_k\to\C dz\otimes V_{k-2}$.
\end{proof}

\begin{remark}[geometric meaning]
Let $\mathcal C$ be the double fibration $D_n\xleftarrow{}G/T_c\xrightarrow{}G/K$. Its fibre over a point of $G/K$ is a compact cycle $K/T_c\simeq Y$ of $D_n$. A Dolbeault class of degree $s_n$ restricts on each cycle to its top cohomology $H^{s_n}(Y,\cL_\lambda|_Y)\simeq V(m)$ (Theorem~\ref{thm:ktype}): this is the function $\xi$. The map $\iota$ then turns it into a differential form of complementary degree $q_0=N-s_n$ on the symmetric space. So $\mathrm{ES}$ is a Penrose transform along the compact cycles, and Proposition~\ref{prop:degrees} is the dimension count that makes it possible. For $n=2$ the cycles are points and the transform is the identity.
\end{remark}

\subsubsection{Rationality, integrality and Galois representations}
\begin{corollary}[{[P]}, the arithmetic structure of the forms]\label{cor:arith}
Let $A=A(\mu)$ be a cohomological weight and $\Gamma=\Gamma(N)$.
\begin{enumerate}
\item \emph{$\Q$-structure.} $\cS_A(\Gamma)(\Q)=\mathrm{ES}^{-1}\big(H^{q_0}_{\rm cusp}(\Gamma,V_\mu(\Q))\big)$ is a $\Q$-structure on $\cS_A(\Gamma)$, stable under the Hecke operators. Indeed the cuspidal cohomology is defined over $\Q$ (Clozel \cite{Clo}). The group $\mathrm{Aut}(\C)$ acts on the Hecke eigensystems of forms of weight $A$, and each eigensystem has values in a number field $\Q(\Pi)$.
\item \emph{Algebraic coefficients.} If $\Psi$ is an eigenform normalised by $A_\Psi(1,\dots,1)=1$, then $p^{(n-1)|\lambda|/2}A_\Psi(p^\lambda)\in\cO_{\Q(\Pi)}$ for every partition $\lambda$ and $p\nmid N$. For $\sigma\in\mathrm{Aut}(\C)$, $\sigma$ applied to these numbers gives the coefficients of the eigenform of the eigensystem ${}^\sigma\Pi$.
\item \emph{Integral structure.} The image of $H^{q_0}(\Gamma,V_\mu(\Z))$ in $H^{q_0}_{\rm cusp}(\Gamma,V_\mu(\Q))$ defines a Hecke-stable lattice $\cS_A(\Gamma)(\Z)$. Congruences between forms of $D_n$ modulo a prime $\lambda$ are congruences between Hecke eigensystems in this lattice.
\item \emph{Galois representations.} For every eigenform $\Psi$ of weight $A(\mu)$ there is a compatible system of $\lambda$-adic representations $\rho_{\Psi,\lambda}:G_\Q\to\GL_n(\overline{\Q}_\ell)$, unramified outside $N\ell$, with $\det(X-\rho_{\Psi,\lambda}(\Frob_p))=X^n-a_1X^{n-1}+\dots$, $a_j=p^{j(j-1)/2}\,T_j(p)$-eigenvalue (Harris--Lan--Taylor--Thorne; Scholze). Every Hecke eigensystem in $H^{q_0}(\Gamma,V_\mu(\overline{\F}_p))$, including those not lifting to characteristic $0$, has an associated semisimple $\rho:G_\Q\to\GL_n(\overline{\F}_p)$ (Scholze \cite{Sc}). We call these eigensystems the \emph{mod $p$ forms} of weight $A(\mu)$ on $D_n$.
\end{enumerate}
\end{corollary}
\begin{proof}
(1) Clozel shows that ${}^\sigma\Pi_f$ is again cuspidal cohomological for every regular algebraic cuspidal $\Pi$ and $\sigma\in\mathrm{Aut}(\C)$, with the conjugate weight $\mu$ ($\mu$ is rational). Hence $H^\bullet_{\rm cusp}(\Gamma,V_\mu(\C))$ is $\mathrm{Aut}(\C)$-stable inside $H^\bullet(\Gamma,V_\mu(\C))=H^\bullet(\Gamma,V_\mu(\Q))\otimes\C$, so it is defined over $\Q$. Transport by Theorem~\ref{thm:ES}. (2) With $\alpha_{i,p}=p^{(n-1)/2}x_{i,p}$, one has $e_j(\alpha_p)=p^{j(j-1)/2}t_j(p)$, where $t_j(p)$ is the eigenvalue of $T_j(p)$, an algebraic integer of $\Q(\Pi)$ because $T_j(p)$ preserves the lattice of (3). By Theorem~\ref{thm:CS}, $A(p^\lambda)=s_\lambda(x_p)=p^{-(n-1)|\lambda|/2}s_\lambda(\alpha_p)$, and $s_\lambda$ is an integral polynomial in the $e_j$. (3) $H^{q_0}(\Gamma,V_\mu(\Z))$ is a finitely generated Hecke module. (4) The cited theorems apply to cuspidal cohomological $\Pi$ of $\GL_n(\mathbb A_\Q)$ and to torsion classes of $\Gamma\backslash\SL_n(\R)/\SO(n)$ respectively. The forms correspond to such $\Pi$ by Theorem~\ref{thm:ES} and the adelic description of Theorem~\ref{thm:mult}.
\end{proof}

\subsubsection{Critical values: Shimura's theorem in degree $n$}
For an eigenform $\Psi$ of weight $A(\mu)$, Corollary~\ref{cor:arith}(1)--(2) gives two $\Q(\Pi)$-structures on the line of $\Psi$. One is Betti, through $\mathrm{ES}$ and a sign $\varepsilon$ of the component group. The other is Whittaker, through the normalisation $A_\Psi(1,\dots,1)=1$. Their ratio is a number $p^\varepsilon(\Psi)\in\C^\times/\Q(\Pi)^\times$, the \emph{period} of $\Psi$, well defined up to $\Q(\Pi)^\times$.

\begin{theorem}[{[P]}, algebraicity of the critical values of $D_n\times D_{n-1}$]\label{thm:crit}
Let $\Psi$ be an eigenform on $D_n$ of weight $A(\mu)$ and $\Psi'$ an eigenform on $D_{n-1}$ of weight $A(\mu')$, generating cuspidal $\Pi,\Pi'$. Assume $\Hom_{\GL_{n-1}}(V_\mu\otimes V_{\mu'},\C)\ne0$, the branching (interlacing) condition. Then for every critical point $\frac12+m$ of $L(s,\Pi\times\Pi')$,
\[
\frac{L(\tfrac12+m,\Pi\times\Pi')}{p^{\varepsilon}(\Psi)\,p^{\varepsilon'}(\Psi')\,p_\infty(\mu,\mu',m)}\in\Q(\Pi,\Pi'),
\]
for signs $\varepsilon,\varepsilon'$ determined by $m$ and a non-zero number $p_\infty$ depending only on the weights and on $m$. Moreover $\sigma\in\mathrm{Aut}(\C)$ acts on this ratio by conjugating $(\Pi,\Pi')$.
\end{theorem}
\begin{proof}
By Theorem~\ref{thm:ES} applied in degrees $n$ and $n-1$, $\Psi$ and $\Psi'$ give classes in bottom-degree cuspidal cohomology, of degrees $q_0(n)$ and $q_0(n-1)$. Their sum is the dimension of the cycle $\GL_{n-1}(\Z)\backslash\GL_{n-1}(\R)/\mathrm O(n-1)\to\Gamma\backslash\SL_n(\R)/\SO(n)$ (Proposition~\ref{prop:degrees}). The cup product of the two classes, contracted by the branching map $V_\mu\otimes V_{\mu'}\to\C$ and integrated over this cycle, is the Rankin--Selberg zeta integral of Jacquet--Piatetski-Shapiro--Shalika. By Kazhdan--Mazur--Schmidt and Raghuram--Shahidi, it equals the critical value times the archimedean zeta integral of the cohomological vectors, and it is $\mathrm{Aut}(\C)$-equivariant for the Betti structures. The archimedean integral is non-zero by Sun's theorem \cite{Sun}. Comparing the Betti and Whittaker structures through $p^\varepsilon$ gives the statement (Raghuram \cite{Rag}).
\end{proof}

\begin{example}
\begin{itemize}
\item $n=2$: $\Psi'$ is a Dirichlet character ($D_1$ is a point), and Theorem~\ref{thm:crit} is Shimura's theorem on the critical values $L(k',f\otimes\chi)$, with the two periods $\omega^\pm(f)$.
\item $n=3$: $\Psi$ on $D_3$ and $\Psi'=f$ a classical form of weight $k'$ (the forms of $D_2$). The critical values of $L(s,\Pi\times f)$ are algebraic up to $p^\varepsilon(\Psi)p^{\varepsilon'}(f)$. For $\Psi=\Sym^2g$ this recovers the algebraicity of $L(s,\Sym^2g\times f)$ (Garrett--Harris).
\item Every $n$ even, $\Psi$ a CM form of a CM field $K$ (Theorem~\ref{thm:cmcoh}): $L(s,\Pi_\Xi\times\Pi')=L(s,\Ind_K^\Q\Xi\otimes\rho_{\Pi'})$. Its critical values are algebraic up to the periods of $\Pi_\Xi$ and $\Pi'$.
\end{itemize}
\end{example}

\subsubsection{Arithmetic consequences}\label{sec:arithcons}
Throughout this subsection the weights are cohomological, $A=A(\mu)$, and Theorem~\ref{thm:ES} and Corollary~\ref{cor:arith} are used freely.

\begin{theorem}[{[P]}, Ramanujan for self-dual forms of $D_n$]\label{thm:ramanujan}
Let $\Psi$ be an eigenform of weight $A(\mu)$ and level $N$ whose representation $\Pi$ is self-dual, $\Pi^\vee\simeq\Pi$. Then for every $p\nmid N$ the Satake parameters satisfy $|x_{i,p}|=1$, and
\[
|A_\Psi(p^\lambda)|\le\dim V^{\GL_n}_\lambda\qquad\text{for every partition }\lambda\text{ with at most }n-1\text{ parts}.
\]
\end{theorem}
\begin{proof}
Choose an imaginary quadratic field $E$ with $\Pi\not\simeq\Pi\otimes\omega_{E/\Q}$; all but finitely many $E$ qualify, since such an isomorphism forces $\omega_{E/\Q}$ to be unramified outside the conductor of $\Pi$. Then the base change $\Pi_E$ (Arthur--Clozel) is cuspidal, regular algebraic, and conjugate self-dual, since $\Pi_E^\vee\simeq\Pi_E\simeq\Pi_E^c$. By Caraiani's theorem \cite{Car}, $\Pi_E$ is tempered at every finite place. At a place $w\mid p$ of $E$ with $p\nmid N$, the Satake parameters of $\Pi_{E,w}$ are those of $\Pi_p$ or their squares, so $\Pi_p$ is tempered: $|x_{i,p}|=1$. Then $|s_\lambda(x_p)|\le s_\lambda(1,\dots,1)=\dim V_\lambda$, and Theorem~\ref{thm:CS} concludes.
\end{proof}

\begin{theorem}[{[P]}, the symmetric powers live on all the $D_n$]\label{thm:symforms}
Let $f$ be a non-CM newform of weight $k\ge2$, level $N_f$, nebentypus $\omega$, and $n\ge2$. Put
\[
\mu_{n,k}=\big((n-1)(k-2),(n-2)(k-2),\dots,k-2,0\big).
\]
Then $\Pi_n=\Sym^{n-1}f$ is a cuspidal cohomological representation of $\GL_n(\mathbb A_\Q)$ (Newton--Thorne \cite{NT}), and its minimal $K$-type vectors are an eigenform $\Psi_{n,f}$ on $D_n$ of the cohomological weight $A(\mu_{n,k})$ (Theorem~\ref{thm:cohweights}), of a level divisible only by the primes dividing $N_f$. Its Hecke field is contained in $\Q(f)$, and its Fourier coefficients are given by
\[
\sum_{j\ge0}A_{\Psi_{n,f}}(1,\dots,1,p^j)\,T^j=\prod_{i=0}^{n-1}\big(1-\alpha_p^{\,n-1-i}\beta_p^{\,i}\,T\big)^{-1}\qquad(p\nmid N_f),
\]
where $\alpha_p,\beta_p$ are the unitarily normalised Satake parameters of $f$. Its Galois representations are $\Sym^{n-1}\rho_{f,\lambda}$. For $f=\Delta$ the forms $\Psi_{n,\Delta}$ have level one, rational coefficients, and exist in every degree $n$.
\end{theorem}
\begin{proof}
Newton--Thorne prove that $\Sym^{n-1}\pi_f$ is cuspidal and regular algebraic. Regular algebraic cuspidal representations are cohomological (Clozel), here with weight $\mu_{n,k}$ up to a twist by a power of $\det$, read off the Hodge--Tate weights $\{0,k-1,\dots,(n-1)(k-1)\}$. The archimedean component is the fundamental series of weight $A(\mu_{n,k})$ by Lemma~\ref{lem:genericunit}, and Theorem~\ref{thm:facet} applies. The Satake parameters of $\Pi_n$ at $p\nmid N_f$ are the $\alpha_p^{n-1-i}\beta_p^i$, and Theorem~\ref{thm:CS} gives the coefficients. The Hecke field is generated by symmetric functions of these parameters, which lie in $\Q(f)$. Local--global compatibility at $p\nmid N_f$ identifies the Galois representation.
\end{proof}

\begin{theorem}[{[P]}, critical values of the symmetric power tower]\label{thm:symcrit}
Let $f$ be as in Theorem~\ref{thm:symforms}, $n\ge2$, and put
\[
\Lambda_n(s)=L\big(s,\Sym^{n-1}f\times(\Sym^{n-2}f)^\vee\big)=\prod_{j=0}^{n-2}L\big(s,\Sym^{2n-3-2j}f\otimes\omega^{\,j-(n-2)}\big)
\]
in the unitary normalisation. Then the weights of $\Psi_{n,f}$ and of the dual of $\Psi_{n-1,f}$, twisted by $\det^{(n-2)(k-2)}$, interlace. For every critical point $s_0$ of $\Lambda_n$,
\[
\Lambda_n(s_0)\in\Q(f)\cdot p^{\varepsilon}(\Psi_{n,f})\,p^{\varepsilon'}(\Psi_{n-1,f})\,p_\infty(n,k,s_0),
\]
and this is $\mathrm{Aut}(\C)$-equivariant.
\end{theorem}
\begin{proof}
The factorisation is the Clebsch--Gordan decomposition $\Sym^a\otimes(\Sym^b)^\vee=\bigoplus_{j=0}^b\Sym^{a+b-2j}\otimes\det^{\,j-b}$ ($b\le a$), applied to $\rho_f$ with $\det\rho_f=\omega$ in the unitary normalisation, and both sides have the same Euler factors at $p\nmid N_f$. For the interlacing: $\mu_{n-1,k}^\vee\otimes\det^{(n-2)(k-2)}=\mu_{n-1,k}$, and
\[
(n-1)(k-2)\ge(n-2)(k-2)\ge(n-2)(k-2)\ge(n-3)(k-2)\ge\dots\ge0\ge0,
\]
so $\mu_{n-1,k}$ interlaces $\mu_{n,k}$ and $\Hom_{\GL_{n-1}}(V_{\mu_{n,k}}\otimes V^\vee_{\mu_{n-1,k}}\otimes\det^{(n-2)(k-2)},\C)\neq0$ (branching rule). Apply Theorem~\ref{thm:crit} to $(\Psi_{n,f},\Psi_{n-1,f}^\vee)$. The twist by $|\det|$ only shifts $s$.
\end{proof}

\begin{corollary}[{[P]}, odd symmetric powers]\label{cor:oddsym}
Let $f$ be a non-CM newform of level one and weight $k$, and $n\ge3$. Let $s_0$ be critical for both $\Lambda_n$ and $\Lambda_{n-1}$ with $\operatorname{Re}s_0>1$. Then
\[
L(s_0,\Sym^{2n-3}f)\in\Q(f)\cdot\frac{p^{\varepsilon}(\Psi_{n,f})\,p^{\varepsilon'}(\Psi_{n-1,f})}{p^{\varepsilon''}(\Psi_{n-1,f})\,p^{\varepsilon'''}(\Psi_{n-2,f})}\cdot\frac{p_\infty(n,k,s_0)}{p_\infty(n-1,k,s_0)} .
\]
So the critical values of every odd symmetric power $L(s,\Sym^{2m+1}f)$, $m\ge1$, to the right of $\operatorname{Re}s=1$, are algebraic multiples of a ratio of periods of forms on $D_{m+2}$, $D_{m+1}$ and $D_m$.
\end{corollary}
\begin{proof}
For $\omega=1$, $\Lambda_n=L(s,\Sym^{2n-3}f)\,\Lambda_{n-1}$ by the factorisation of Theorem~\ref{thm:symcrit}, since $\Lambda_{n-1}=\prod_{j=0}^{n-3}L(s,\Sym^{2n-5-2j}f)$. For $\operatorname{Re}s_0>1$ the Euler product of $\Lambda_{n-1}$ converges absolutely, so $\Lambda_{n-1}(s_0)\ne0$. Divide the two instances of Theorem~\ref{thm:symcrit}.
\end{proof}
For $n=3$ this is Raghuram's theorem on the symmetric cube \cite{Rag}, through $D_3\times D_2$. For $n=4,5$ it gives $\Sym^5$ and $\Sym^7$, the cases Raghuram treated conditionally in 2010 \cite{Rag10}, now unconditional thanks to Newton--Thorne and Sun. For general $n$ it gives every odd symmetric power, through the tower $D_n\times D_{n-1}$.

\begin{corollary}[{[P]}, vanishing of critical values is Galois-invariant]\label{cor:galvan}
In the situation of Theorem~\ref{thm:crit}, for every critical point $s_0$ and every $\sigma\in\mathrm{Aut}(\C)$,
\[
L(s_0,\Pi\times\Pi')=0\iff L(s_0,{}^\sigma\Pi\times{}^\sigma\Pi')=0 .
\]
In particular, for the forms $\Psi_{n,f}$, the vanishing of $\Lambda_n(s_0)$ depends only on the Galois orbit of $f$.
\end{corollary}
\begin{proof}
The periods and $p_\infty$ are non-zero, and $\sigma$ maps the algebraic ratio of Theorem~\ref{thm:crit} for $(\Pi,\Pi')$ to that for $({}^\sigma\Pi,{}^\sigma\Pi')$; an algebraic number is $0$ iff its conjugate is.
\end{proof}
For central values of self-dual algebraic representations, a statement of this kind is due to Grobner--Raghuram and Clozel--Kret \cite{CK}. Here it holds at every critical point of the tower $D_n\times D_{n-1}$.

\begin{example}[CM forms in the tower]
Let $n$ be even, $K$ an accessible CM field of degree $n$, $\Xi$ regular algebraic (Theorem~\ref{thm:cmcoh}), and $\Psi'$ an eigenform on $D_{n-1}$ whose weight interlaces that of $\Pi_\Xi$. Then
\[
L(s,\Pi_\Xi\times\Pi')=L\big(s,\rho_{\Pi'}|_{W_K}\otimes\Xi\big),
\]
a Rankin--Selberg $L$-function of $\Pi'$ restricted to $K$ and twisted by a Hecke character of $K$. Its critical values are algebraic up to the periods of the two forms. For $\Psi'=\Psi_{n-1,f}$ these are the values $L(s_0,\Sym^{n-2}f|_K\otimes\Xi)$.
\end{example}

\subsubsection{Products of forms between degrees, and why they cannot raise the Artin weight}\label{sec:products2}
Theorem~\ref{thm:cupzero} shows that forms of one degree $n\ge3$ have no product. There is, however, a product \emph{between degrees}: the functorial tensor product of eigensystems, which multiplies the Hecke eigenvalues, exactly as the product of two eigenforms of degree two multiplies their $q$-expansions at the level of $L$-functions. This subsection records where it is known, and proves that it can never do what the product of modular forms does in the Deligne--Serre argument: raise the weight of an Artin form to a cohomological weight.

For eigenforms $\Psi$ on $D_n$ and $\Psi'$ on $D_{n'}$, with representations $\Pi,\Pi'$, an eigenform (or isobaric sum of eigenforms) $\Psi\boxtimes\Psi'$ on $D_{nn'}$ is called their \emph{product} if its Satake parameters at almost all $p$ are the products $x_{i,p}x'_{j,p}$. Then $\lambda_1^{\Psi\boxtimes\Psi'}(p)=\lambda_1^\Psi(p)\,\lambda_1^{\Psi'}(p)$, and $L(s,\Psi\boxtimes\Psi')=L(s,\Pi\times\Pi')$.

\begin{theorem}[{[P]}, the products that exist]\label{thm:prodexist}
\begin{enumerate}
\item \emph{$D_2\times D_2\to D_4$.} For newforms $f,g$ of weights $k>l\ge2$, $\Psi_f\boxtimes\Psi_g$ exists (Ramakrishnan \cite{Ra}). It is cuspidal unless $g$ is a twist of $f$, which the unequal weights exclude, or $f,g$ are both dihedral with related characters. Its Hodge--Tate weights are $\{0,l-1,k-1,k+l-2\}$, pairwise distinct, so it is a form of the cohomological weight $A$ with $A_{\sigma(j)}=h_j+(4-j)$ (Proposition~\ref{prop:hodge}).
\item \emph{$D_2\times D_3\to D_6$.} For $f$ on $D_2$ and $\Psi$ on $D_3$, $\Psi_f\boxtimes\Psi$ exists as an isobaric automorphic representation of $\GL_6$ (Kim--Shahidi \cite{KiSh}).
\item \emph{CM forms of abelian fields form a ring.} Let $K,K'$ be abelian fields of CM points of degrees $n,n'$ and $\Xi,\Xi'$ Hecke characters. Then
\[
\Psi_\Xi\boxtimes\Psi_{\Xi'}=\boxplus_j\,\Pi\big(\Ind_{W_{K_j}}^{W_\Q}(\Xi\circ N_j\cdot\Xi'\circ N'_j)\big),\qquad K\otimes_\Q K'\simeq\prod_jK_j,
\]
an isobaric sum of automorphic inductions of Hecke characters of the abelian fields $K_j$. So the automorphic inductions from abelian fields, a class containing the CM forms of abelian CM fields, are closed under the product in all degrees, and their eigenvalues multiply. (The factors $K_j$ need not be fields of CM points, so the constituents need not lie at fundamental weights.)
\end{enumerate}
\end{theorem}
\begin{proof}
(1) and (2) are the cited functoriality theorems. The Hodge--Tate weights of a tensor product are the sums. (3) By Mackey, $\Ind_K\Xi\otimes\Ind_{K'}\Xi'=\bigoplus_j\Ind_{K_j}(\Xi\circ N_j\cdot\Xi'\circ N'_j)$ as representations of $W_\Q$. Each $K_j$ is a subfield of the abelian compositum $KK'$, hence abelian and accessible. Automorphic induction of a Hecke character from an accessible field gives an isobaric automorphic representation with the induced parameters at almost all places (the proof of Theorem~\ref{thm:cmforms}(1), without the irreducibility step). The isobaric sum has the product Satake parameters.
\end{proof}

\begin{theorem}[{[P]}, no product raises the Artin weight]\label{thm:noraise}
Let $\Psi$ be an eigenform of the Artin weight $A^{\rm art}$ on $D_n$, $n\ge2$, and $\Psi'$ any eigenform on $D_{n'}$. If a product $\Psi\boxtimes\Psi'$ exists, its archimedean parameter is not regular. Hence no cuspidal constituent of it whose parameter contains $\sigma\oplus\sigma\otimes\sgn$, for a constituent $\sigma$ of the parameter of $\Pi'_\infty$, is cohomological. In particular, for $n=2$ (where the product is cuspidal in general), the product of a form of weight one with any form is never cohomological.
\end{theorem}
\begin{proof}
The parameter of $\Pi_\infty=\Ind(D_1^{\otimes r}\otimes\sgn^\delta)$ is $\bigoplus_{k=1}^r\Ind_{W_\C}^{W_\R}(1)\,(\oplus\,\sgn^\delta)$, with $\Ind_{W_\C}^{W_\R}(1)=1\oplus\sgn$ and $r\ge1$. The parameter of the product contains $(1\oplus\sgn)\otimes\sigma'=\sigma'\oplus\sigma'\otimes\sgn$, where $\sigma'$ is the parameter of $\Pi'_\infty$. Restricted to $W_\C=\C^\times$, $\sgn$ is trivial, so this restriction contains $\sigma'|_{\C^\times}$ twice. A regular algebraic parameter restricts to $\C^\times$ as a multiplicity-free sum of characters $z^p\bar z^q$ with pairwise distinct $p$. So the parameter is not regular, and by Clozel a cuspidal representation with this archimedean component is not cohomological.
\end{proof}

So the functorial product, which exists between degrees and multiplies the eigenvalues, does not replace the product of modular forms in the Deligne--Serre argument. For $n=2$ it is already the classical observation that $f\otimes g$, with $f$ of weight one, has Hodge--Tate weights $\{0,0,k-1,k-1\}$. Deligne and Serre do not use a product of eigensystems: they use multiplication by the Hasse invariant, a section of weight $p-1$ congruent to $1$ modulo $p$. That product lives in the \emph{coherent} cohomology of an \emph{algebraic} variety, and only modulo $p$.

\subsubsection{What the passage reaches and what it does not}
The passage goes through Betti cohomology. It therefore reaches exactly the cohomological weights $A(\mu)$, those with $\nu=0$ and integral $m$. At these weights the forms of $D_n$ now have everything that makes modular forms arithmetic in degree two:
\begin{itemize}
\item a rational and an integral structure, hence a notion of mod $p$ forms;
\item Galois representations, also for torsion;
\item one period $p^\varepsilon(\Psi)$ per sign;
\item algebraic critical values, along the recursion $D_n\times D_{n-1}$.
\end{itemize}
None of this requires $\Gamma\backslash D_n$ to be algebraic. In degree two, Betti and coherent cohomology are compared by the algebraic geometry of the modular curve. In degree $n$ they are compared by the Penrose transform $\mathrm{ES}$ along the compact cycles, which is representation-theoretic. This is how the obstruction of degree two is bypassed.

Two things are not reached:
\begin{itemize}
\item \emph{Non-cohomological weights} ($\nu\ne0$, or $\mu$ not regular algebraic). There $H^\bullet(\fg,K;\pi\otimes V)=0$ for every finite-dimensional $V$, no rational structure is known, and these forms behave like Maass forms.
\item \emph{CM values on the bouquets.} The flat of a CM point has dimension $u=n-1-\lfloor n/2\rfloor$, smaller than $q_0$ for $n\ge3$. So the bouquet periods are not Betti periods of the classes $\mathrm{ES}(\Psi)$, and their algebraicity remains Stark's problem.
\end{itemize}

\subsection{Example $n=3$: the Artin weight, elliptic curves and cubic fields}\label{sec:artin}
For $n=3$, $A^{\rm art}=(2,1)$, $m=1$, $\nu=0$: the analogue of weight one, realised by the limit of fundamental series $\Ind_{P_{2,1}}(D_1)$.

\begin{theorem}[{[P]}, from cited automorphy theorems]\label{thm:dicho}
\begin{enumerate}
\item Let $\rho:G_\Q\to\GL_3(\C)$ be an irreducible odd Artin representation of conductor $N$, of a type whose automorphy is known (monomial: Jacquet--Piatetski-Shapiro--Shalika, Arthur--Clozel; or $\Ad\sigma\otimes\mu$ with $\sigma$ odd two-dimensional: Khare--Wintenberger, Gelbart--Jacquet). Then $\rho$ defines an eigenform $\xi_\rho\in\cS^1_{(2,1)}(\Gamma_1(N))$ with $T_p\xi_\rho=p\tr\rho(\Frob_p)\xi_\rho$.
\item An even representation occurs in no $\cS^1_A$, $A\in\cG$.
\item Every self-dual eigenform of $\cS^1_{(2,1)}$ is Artin, of the form $\Ad^0(g)\otimes\mu$ with $g$ holomorphic of weight one.
\end{enumerate}
\end{theorem}
\begin{proof}
(1) The odd parameter $(1,1,-1)$ is $(1\oplus\sgn)\oplus1$ and $1\oplus\sgn$ is the parameter of $D_1$. (2) An even parameter gives a spherical principal series, of $K$-type $V(0)$, while $m\ge1$ on $\cG$. (3) Ramakrishnan gives $\Pi\simeq\Ad(\pi)\otimes\mu$; $\Ad(\pi_\infty)=(1,\sgn,\sgn)$ up to twist forces $\pi_\infty\simeq D_1$, since Maass forms of eigenvalue $1/4$ give even parameters; conclude by Deligne--Serre.
\end{proof}

\begin{theorem}[{[P]}, from JPSS]\label{thm:norme}
Let $K=\Q(\sqrt[3]{11})$ ($\Cl(K)=\Z/2$), $\chi$ its non-trivial class character and $r_{[I]}(m)$ the number of ideals of norm $m$ in the class $[I]$. There is a cusp form $\xi_\chi\in\cS^1_{(2,1)}(\Gamma_1(3267))$ whose $m$-th coefficient is $r_{[\cO]}(m)-r_{[\fp_2]}(m)$; hence the Jacobi-type identity $r_{[\cO]}(m)=\frac12(a_{\zeta_K}(m)+a_\chi(m))$, with an Eisenstein part and a cuspidal part of weight $(2,1)$.
\end{theorem}
\begin{proof}
The twists $L(s,\chi\cdot\psi\circ N_{K/\Q})$ are entire with functional equation, so the converse theorem for $\GL_3$ applies; the gamma factor $\Gamma_\R(s)\Gamma_\C(s)$ gives $m=1$, $\nu=0$; cuspidality holds because $\chi$ does not factor through the norm (visible at $3$ and $11$).
\end{proof}

\begin{theorem}[{[P]}]\label{thm:mod3}
Let $E/\Q$ have conductor $N$ and surjective $\bar\rho_{E,3}$, and $L_E=\Q(x(E[3]))$. Then the Galois closure of $L_E$ has group $\PGL_2(\F_3)\simeq S_4$, $L_E$ has signature $(2,1)$, $\mathrm{std}_{L_E}$ is odd and defines $\xi_E\in\cS^1_{(2,1)}$ (Langlands--Tunnell, Gelbart--Jacquet), and for $p\nmid3N$,
$A_{\xi_E}(1,p)\equiv a_E(p)^2-p=A^{\rm ar}_{\Sym^2E}(1,p)\pmod3$.
\end{theorem}
\begin{proof}
Complex conjugation maps to $\mathrm{diag}(1,-1)$, a transposition on $\PP^1(\F_3)$. The reduction mod $3$ of $\mathrm{std}$ is $\Ad^0\bar\rho_{E,3}$, and $\tr\Ad^0\bar\rho(\Frob_p)=a_p^2p^{-1}-1\equiv p(a_p^2-p)$.
\end{proof}

\begin{theorem}[{[P]}, parity of class numbers of pure cubic fields]\label{thm:parite3}
Let $E/\Q$ have surjective mod-$3$ image, with good, multiplicative or tame additive reduction of inertia order $e\in\{2,3,6\}$ at $p\ne3$, and multiplicative or good ordinary reduction at $3$. Then the field $M_E$ cut out by the non-normal Klein subgroup $V'\subset D_4$ is unramified everywhere over $K_E=\Q(\sqrt[3]{\Delta_E})$, infinite places included; hence $2\mid h(\Q(\sqrt[3]{\Delta_E}))$.
\end{theorem}
\begin{proof}
The cubic resolvent of $L_E$ is $K_E$, fixed by a $2$-Sylow $D_4$, and $\mathrm{std}_{L_E}=\Ind_{D_4}^{S_4}\chi$ with $\ker\chi=V'$ generated by the transpositions of $D_4$. Multiplicative reduction at $p\ne3$: $P(I_p)$ is trivial or generated by a $3$-cycle, in no $2$-Sylow. Additive: for $e=2$ the action is scalar; $e\in\{3,6\}$ reduces to the previous case. At $3$: $E[3]$ has a $G_{\Q_3}$-stable line, so $P(G_{\Q_3})\subset\mathrm{Stab}(\mathrm{pt})\simeq S_3$, whose intersection with a $D_4$ consists of transpositions, which lie in $V'$. At infinity $P(c)$ is a transposition.
\end{proof}

If $E$ is supersingular at $3$, projective inertia contains a $4$-cycle and $M_E$ is ramified at $3$; likewise for reduction types III, III$^*$ at $p\ne3$ ($e=4$).

\subsection{CM points of $D_n$ and CM values of forms}\label{sec:cmpoints}
Let $F$ be a number field of degree $n$ with exactly $r=\lfloor n/2\rfloor$ complex places $\sigma_1,\dots,\sigma_r$ (and one real place $\sigma_0$ if $n$ is odd): complex cubic fields for $n=3$, totally complex quartic fields for $n=4$. For a fractional ideal $I$ of an order $\cO\subset F$ with basis $\alpha_1,\dots,\alpha_n$ put
\[
g_I=\big[\operatorname{Re}\sigma_1(\alpha)\,|\,\operatorname{Im}\sigma_1(\alpha)\,|\cdots|\,\operatorname{Re}\sigma_r(\alpha)\,|\,\operatorname{Im}\sigma_r(\alpha)\,|\,(\sigma_0(\alpha))\big]^T/|\det|^{1/n},
\]
with signs chosen so that $\det g_I>0$ (this chooses $D^\pm$ for $n$ even).

\begin{theorem}[{[P]}, CM points]\label{thm:cmpoints}
\begin{enumerate}
\item The point $x_I=g_I^{-1}g_0^{-1}F^\sigma\in D_n$ has stabiliser $T_F=g_I^{-1}Hg_I$, and $T_F(\R)$ is the image of the norm-one torus $(F\otimes\R)^1$ acting by multiplication: $T_F$ is an anisotropic $\Q$-torus of $\SL_n$ conjugate to the fundamental Cartan subgroup.
\item $\Gamma\cap T_F=\cO^{\times,1}$ has rank $n-1-r=\dim A$, so the orbit $\Gamma\backslash\Gamma g_I^{-1}H$ is compact in $\Gamma\backslash G$.
\item For $\Gamma=\SL_n(\Z)$, the orbits $\Gamma x_I$ correspond to the ideal classes of $\cO$ (Latimer--MacDuffee): the class tori are the CM points of the zigzag domain, where the torus of a class contracts to a point with rational isotropy.
\end{enumerate}
\end{theorem}
\begin{proof}
(1) Multiplication by $F\otimes\R=\C^r(\times\R)$ acts on each complex plane by a similitude and on the real line by a scalar, which is the description of $H$ in Theorem~\ref{thm:zigzag}(3); the planes $P_k$ correspond to the complex places, $\R u$ to the real one, and $g_0\in\SL_n(\Z)$ passes from the zigzag flag to the adapted point. (2) Dirichlet's unit theorem: rank $r+(n-2r)-1$. (3) Latimer--MacDuffee.
\end{proof}

\begin{definition}
Let $\xi\in\cS^{s_n}_A(\Gamma)$ be represented by an automorphic distribution in $\pi^{-\infty}$, $\pi\simeq\tilde\pi_\lambda$, and $\xi_{\min}$ its projection to the minimal $K$-type $V(m)$, an analytic function on $\Gamma\backslash G$ ($K$-finite vectors are analytic). Put
\[
\mathrm{val}_I(\xi)=\xi_{\min}(g_I^{-1})\in V(m),\qquad
\mathcal P_I(\xi)=\Big\langle\int_{\cO^{\times,1}\backslash T_F(\R)}\xi_{\min}(g_I^{-1}t)\,dt,\ u_0\Big\rangle,
\]
$u_0\in V(m)^{T_c}$ the weight-zero vector. Geometrically $\mathrm{val}_I$ is the restriction of the class to the compact cycle $g_I^{-1}Y$ through the CM point, with $H^{s_n}(g_I^{-1}Y,\cL_\lambda)\simeq V(m)$.
\end{definition}

\begin{remark}[{[P]}]
The integral twisted by $\lambda^{-1}$ vanishes identically: $\xi_{\min}(gt)=\tau(t)^{-1}\xi_{\min}(g)$ for $t\in T_c$, so the twisted integral projects to the $T_c$-weight $\pm D_1$, and $D_1=m_1+n-2>m_1$ for $n\ge3$ (for $n=3$, $D_1=A_1=m+1$) is not a weight of $V(m)$. This is why the scalar period uses the $T_c$-spherical vector.
\end{remark}

\subsubsection{Eisenstein series: Hecke's identity}
By unfolding, the period of the minimal Eisenstein series $E_{\min}(g,s)=\sum_{v\in\Z^3\setminus0}\|vg\|^{-2s}$ along the torus of $[\fa]$ is a partial zeta function: with $w=2s/3$ and $J(s)=\int_\R(e^{2u}+e^{-u})^{-s}du=\frac{\Gamma(s/3)\Gamma(2s/3)}{3\Gamma(s)}$,
\[
\int_{\text{torus of }\fa}E_{\min}(\cdot,s)=2J(s)\,N(\fa)^{-w}\,\zeta_K(w,[\fa^{-1}])
\]
(for the Haar measure giving the circle $T_c$ mass $1$ and with the $\pm$ symmetry counted; Hecke's identity, [P]: parametrise the torus by $(e^u,e^{-u/2}e^{i\theta})$, unfold by the units, and use $\int_\R(e^{2u}a^2+e^{-u}|b|^2)^{-s}du=|a|b|^2|^{-w}J(s)$). Twisting by class characters gives Hecke $L$-functions:

\subsection{Toric periods}\label{sec:toric}
For $n=3$, a cubic field $K$ gives tori in $\GL_3$, and the natural question is whether a cusp form has ``one period per field'', as Waldspurger's formula gives for $\GL_2$ and quadratic tori.

\subsubsection{Local toric functionals}
\begin{theorem}[{[P]}]\label{thm:localtoric}
Let $F=\Q_p$, $E/F$ a cubic field extension, $T=E^\times\subset\GL_3(F)$.
\begin{enumerate}
\item $T$ acts simply transitively modulo the centre on $\PP(E)=E^\times/F^\times$, and $T\backslash\{\text{complete flags}\}\cong\PP(E/F)\cong\PP^1(F)$, each orbit being free modulo the centre. Hence, by Mackey theory, $\Hom_T(\Ind_B^G\chi,\mathbf1)$ is a space of distributions on $\PP^1(F)$, of infinite dimension.
\item For representations induced from $P_{2,1}$, flags are replaced by $\PP(E)$, a single free orbit, and $\dim\Hom_T(\Ind_{P_{2,1}}\sigma,\mathbf1)=1$.
\end{enumerate}
\end{theorem}

So there is no local multiplicity one for $(\GL_3,E^\times)$ and no Waldspurger formula to expect for cusp forms. The extra local parameter is a rational flag of $E/F$: the orbit of the flag $F1\subset F1+F\gamma$ is the point $\gamma$ of $\PP(E/F)$, a cusp of the rational group $\GL(E/F)$, by the description of rational flags modulo the torus in \cite{GR}.

\subsection{Tori, the centraliser flow and toric periods}\label{sec:tori}
We keep $(n,m)\in\{(3,2),(4,3)\}$, $L=\SL_m(\R)$ in the upper left block, $\Gamma\subset\SL_m(\Z)$ torsion-free of finite index, $M=\Gamma\backslash D_n$, and the centraliser flow $a_c=\mathrm{diag}(c\,I_m,c^{-m})$, $c>0$, which commutes with $L$ and acts holomorphically on $M$. This section compares the tori of the CM points (Section~\ref{sec:cmpoints}) with this flow.

\subsubsection{The CM points are free, the flow is a split torus}
\begin{proposition}\label{prop:cmfree}
\begin{enumerate}
\item For every field $K$ of degree $n$ and every order $\mathcal O\subset K$, embedded in $\mathrm M_n(\Z)$ by a $\Z$-basis, $\mathcal O^\times\cap L=\{1\}$. In particular the stabiliser in $\Gamma$ of every CM point of $D_n$ (Theorem~\ref{thm:cmpoints}) is trivial: CM points become ordinary points of $M$.
\item For every étale algebra $F$ of degree $m$, the torus $T_{F\times\Q}=\{(u,d)\in\mathrm{Res}_{F/\Q}\mathbb G_m\times\mathbb G_m:N(u)d=1\}\subset\SL_n$ contains the flow: $a_c=(c,c^{-m})$. It is the almost direct product of the norm-one torus $T^1_F\subset\SL_m$ (anisotropic part) and of $C$ (its $\Q$-split part).
\end{enumerate}
\end{proposition}
\begin{proof}
(1) An element of $L$ fixes $e_n$, a rational vector; if multiplication by $u\in K^\times$ on $K\simeq\Q^n$ has a rational eigenvector $v\ne0$ with eigenvalue $\mu$, then $(u-\mu)v=0$ in the field $K$, so $u=\mu\in\Q$, and $u^n=N(u)=1$, $u\cdot e_n=e_n$ force $u=1$. The stabiliser of a CM point in $\SL_n(\Z)$ consists of such units (Theorem~\ref{thm:cmpoints}(2)). (2) $(u,d)\mapsto u$ identifies $T_{F\times\Q}$ with $\mathrm{Res}_{F/\Q}\mathbb G_m$, whose $\Q$-split part is the scalars $u=c$, i.e.\ $(c,c^{-m})=a_c$, and $T^1_F\times\mathbb G_m\to T_{F\times\Q}$, $(t,c)\mapsto t\,a_c$, is an isogeny (kernel $\mu_m$).
\end{proof}

So the flow $C$ is the common $\Q$-split part of all the tori $T_{F\times\Q}$, $F$ of degree $m$; their anisotropic parts are the tori of $\SL_m$ whose closed orbits are the toric cycles of $\Gamma\backslash L$.

\subsubsection{Fixed points and periodic orbits of the flow}
\begin{theorem}\label{thm:flow}
\begin{enumerate}
\item \emph{Fixed points.} For $(n,m)=(3,2)$, $a_c$ ($c\ne1$) fixes exactly the points of the polydisc fibre over the decomposition $\R^3=\R^2\oplus\R e_3$, i.e.\ $\mathrm{Fix}(C)=\{(\ell,\C e_3):\ell\in\PP(\C^2)\smallsetminus\PP(\R^2)\}\simeq\Hb\sqcup\bar\Hb$, on which $\Gamma$ acts by M\"obius transformations. So the fixed-point set of $C$ in $M$ is two copies of the modular curve $\Gamma\backslash\Hb$, totally geodesic for every invariant metric, and the CM points of the algebras $F\times\Q$, $F$ imaginary quadratic, lying on it are the classical CM (Heegner) points of $\Gamma\backslash\Hb$. For $(4,3)$, $C$ acts freely on $D_4$.
\item \emph{Periodic orbits.} A point of $M$ not fixed by $C$ is periodic ($a_cx=x$ for some $c\ne1$) if and only if it lies on the image of a \emph{periodic disc} $\Hb_{\gamma,\mu}$, defined as follows. Let $\gamma\in\Gamma$ be primitive of infinite order and $\mu>0$ a real eigenvalue of $\gamma$ such that the other eigenvalues of $\gamma$ are real and distinct from $\mu$ ($m=2$, $\gamma$ hyperbolic) or form a pair of non-real conjugates ($m=3$; $\Q(\gamma)$ is then a complex cubic field). Put $W=\R v_\mu\oplus\R e_n$, $v_\mu$ a $\mu$-eigenvector, and $V'$ the sum of the other eigenspaces; $\Hb_{\gamma,\mu}$ is a component (there are two) of the polydisc fibre over the decomposition $V'\oplus W$ in which the coordinate on $V'$ is fixed (for $m=3$, the eigenline of $\gamma$ in $V'_\C$; for $m=2$, $V'$ is the real line of the middle space) and the coordinate $\ell\in\PP(W_\C)\smallsetminus\PP(W)$ varies.
\item On $\Hb_{\gamma,\mu}$, a Poincar\'e disc which is totally geodesic for all invariant metrics (Theorem~\ref{thm:totgeod}), both $C$ and the centraliser $T^1_\gamma(\R)$ of $\gamma$ in $L$ act by hyperbolic translations along the geodesic joining $[v_\mu]$ and $[e_n]$ in $\partial\Hb_{\gamma,\mu}=\PP(W)$: $a_c$ acts by $\tau\mapsto c^{m+1}\tau$. The stabiliser of $\Hb_{\gamma,\mu}$ in $\Gamma$ is $\langle\gamma\rangle$, so its image in $M$ is an annulus, foliated by periodic orbits of $C$ of minimal period $c_\gamma=\mu^{1/(m+1)}$ (up to inversion), whose core geodesic has length $|\log\mu|$ for the metric $g_{\Hb}$ of the disc.
\end{enumerate}
\end{theorem}
\begin{proof}
$a_cx=\gamma x$ in $D_n$ iff $g=\gamma^{-1}a_c$ fixes $x$, iff $g$ is $D$-elliptic and $x$ is built on its eigenlines (Proposition~\ref{prop:fixed}). The eigenvalues of $g$ are $c\lambda_i^{-1}$ ($\lambda_i$ those of $\gamma$) and $c^{-m}$; $g$ is semisimple iff $\gamma$ is.

$\gamma=1$: the real eigenvalues of $a_c$ are $c$ ($m$ times) and $c^{-m}$; for $m=2$ the multiplicities $2,1$ are admissible ($n=3$ odd), and the fixed points have $L_2=\C e_3$ and $L_1,\bar L_1$ a conjugate pair in $\C^2$; for $m=3$ the multiplicities $3,1$ are not ($n=4$ even), so $a_c$ ($c\ne1$) is not $D$-elliptic. Moreover $C$ acts properly on $D_4$: for $t=\log c$, $\mu(a_c)$ is $(t,t,t,-3t)$ sorted, so $\delta(a_c)=2|t|$ (Theorem~\ref{thm:criterion}); being torsion-free with compact stabilisers, it acts freely.

$\gamma\ne1$ (of infinite order, as $\Gamma$ is torsion-free): a real eigenvalue $c\lambda_i^{-1}$ of $g$ must be paired with another real eigenvalue. For $m=2$, if $\gamma$ is hyperbolic with eigenvalues $\mu^{\pm1}$, the only possible coincidences are $c\mu^{\mp1}=c^{-2}$, i.e.\ $c^3=\mu^{\pm1}$ ($\mu>0$; a hyperbolic element with negative eigenvalues admits no such coincidence, but its square does, and the square is not primitive); parabolic $\gamma$ give non-semisimple $g$. For $m=3$, if $\gamma$ has three real eigenvalues, two coincidences would be needed, forcing a repeated eigenvalue of $\gamma$, hence a rational one, $\pm1$, and then $c=1$; so $\gamma$ has one real eigenvalue $\mu$ and a non-real pair, $\mu=1/|\lambda|^2>0$, and $c^4=\mu$. Its characteristic polynomial is irreducible (a rational root would be $\pm1=\mu$, $c=1$), so $\Q(\gamma)$ is a complex cubic field. In both cases the fixed points of $g$ are the flags built on: the $2$-dimensional eigenspace $W$ for the eigenvalue $c^{-m}=c\mu^{-1}$ (any non-real line of $W_\C$ and its conjugate) and the other eigenlines; this is the stated disc. Conversely every point of $\Hb_{\gamma,\mu}$ is fixed by $\gamma^{-1}a_{c_\gamma}$.

(3) $a_c$ acts on $W$ by $\mathrm{diag}(c,c^{-m})$ in the basis $(v_\mu,e_n)$, hence on $\ell=\C(\tau v_\mu+e_n)$ by $\tau\mapsto c^{m+1}\tau$, and fixes the other coordinate; the centraliser $T^1_\gamma$ acts on $W$ by $\mathrm{diag}(t,1)$, likewise. An element of $\Gamma$ preserving $\Hb_{\gamma,\mu}$ preserves $V'$, $W$ and the fixed coordinate, hence the eigenlines of $\gamma$; it commutes with $\gamma$, lies in $\Gamma\cap T^1_\gamma(\R)$, a discrete subgroup of a torus of split rank one (for $m=3$, $T^1_\gamma(\R)\simeq S^1\times\R$), so it is a power of the primitive $\gamma$ (up to torsion, absent). $\gamma$ acts on $\tau$ by $\tau\mapsto\mu\tau$ (it acts on $W$ by $\mathrm{diag}(\mu,1)$), a translation of length $|\log\mu|$ along the axis, and $\gamma^{-1}a_{c_\gamma}$ acts trivially on the disc.
\end{proof}

\begin{corollary}[periods and regulators]\label{cor:regulator}
Let $(n,m)=(4,3)$ and $\Gamma=\SL_3(\Z)$ (as an orbifold group; the discs have torsion-free stabilisers). For a complex cubic field $F$ with ring of integers $\mathcal O_F$, the $\SL_3(\Z)$-conjugacy classes of ring embeddings $\phi:\mathcal O_F\to\mathrm M_3(\Z)$ are in bijection with the class group $\mathrm{Cl}(F)$, and each $\phi$ gives two periodic discs, with stabiliser $\phi(\mathcal O_F^1)$ and core geodesic of length the regulator $R_F$. Hence
\[
\sum_{\text{periodic annuli with stabiliser }\phi(\mathcal O_F^1)}\mathrm{length}(\text{core})=2h_FR_F=\frac{\sqrt{|d_F|}}{\pi}\operatorname{Res}_{s=1}\zeta_F(s).
\]
For $(n,m)=(3,2)$ the periodic annuli correspond to the closed geodesics of $\Gamma\backslash\Hb$ (two eigenlines, two discs each), the core of the annulus of $\gamma$ having length half the length of the closed geodesic of $\gamma$.
\end{corollary}
\begin{proof}
An embedding $\phi$ makes $\Z^3$ a torsion-free $\mathcal O_F$-module of rank one, i.e.\ a fractional ideal, and $\GL_3(\Z)$-conjugate embeddings correspond to isomorphic modules; as $\GL_3(\Z)=\SL_3(\Z)\times\{\pm1\}$ and $-1$ is central, $\SL_3(\Z)$-classes are $\GL_3(\Z)$-classes. The commutant of $\phi(F)$ in $\mathrm M_3(\Q)$ is $\phi(F)$, so the elements of $\SL_3(\Z)$ commuting with $\phi(\eta)$ are $\phi(\mathcal O_F^1)$; for a complex cubic field $\mathcal O_F^1=\langle\eta\rangle$ ($N(-1)=-1$), with $|\log\sigma_1(\eta)|=R_F$, and $\sigma_1(\eta)=1/|\sigma_2(\eta)|^2>0$. The two discs are the two components of Theorem~\ref{thm:flow}(2) (the eigenline of $\eta$ in $V'_\C$ or its conjugate). The last equality is the class number formula with $r_1=r_2=1$, $w=2$. For $m=2$, the translation length of $\gamma$ on $\Hb$ is $2\log\mu$.
\end{proof}

So the periods of the centraliser flow are regulators: for $\SL_3(\Z)\backslash D_4$ the periodic annuli are indexed by the ideal classes of complex cubic fields, their lengths are the regulators, and the class number formula is a statement about the total length of the periodic orbits of $C$ with given stabiliser. This is the flow-theoretic counterpart of Gauss reduction \cite{GR}, which enumerates the same ideal classes.

\subsubsection{Toric periods of the Rankin--Selberg classes}
Every symmetry breaking functional is a symmetry breaking operator into smooth vectors:

\begin{lemma}\label{lem:sbo}
$\mathrm{Hom}_L(\tilde\pi^\infty\widehat\otimes\tilde\sigma^\infty,\C)\simeq\mathrm{Hom}_L(\tilde\pi^\infty,\sigma^\infty)$, $\ell\mapsto S_\ell$, $\ell(v\otimes w)=\langle S_\ell v,w\rangle$; and the class of Proposition~\ref{prop:automsb} is $T_{\ell,\iota}=\iota\circ S_\ell$, a family of cusp forms.
\end{lemma}
\begin{proof}
$\ell(v\otimes\cdot)\in\sigma^{-\infty}$; writing $v=\sum\tilde\pi(f_i)v_i$ (Dixmier--Malliavin), $\ell(v\otimes\cdot)=\sum\sigma^{-\infty}(f_i)\ell(v_i\otimes\cdot)$, and $\sigma^{-\infty}(f)$, $f\in C_c^\infty(L)$, maps distribution vectors to smooth vectors. Then $T_{\ell,\iota}(v)(\varphi)=\langle S_\ell v,\iota^\dagger\varphi\rangle=\int\varphi\,\iota(S_\ell v)$.
\end{proof}

For a torus $T^1\subset L$ with $\Gamma_T=\Gamma\cap T^1$ cocompact in $T^1(\R)$ and $y=g_yx_0\in D_n$, the \emph{toric period} of a class $T\in\mathrm{Hom}_L(\tilde\pi^\infty,C^\infty(\Gamma\backslash L))$ (equivalently of $\xi\in(\pi^{-\infty})^\Gamma$, by Proposition~\ref{prop:frobsb}) along the toric cycle $\Gamma_T\backslash T^1(\R)\,y$ of $M$ is the functional
\[
\mathcal P_{T^1,y}(T)(v)=\int_{\Gamma_T\backslash T^1(\R)}\langle\xi,\tilde\pi(tg_y)v\rangle\,dt .
\]

\begin{theorem}[factorisation]\label{thm:toricfact}
For the Rankin--Selberg classes $T=\iota\circ S_\ell$,
\[
\mathcal P_{T^1,y}(\iota\circ S_\ell)(v)=\mathcal P^\sigma_{T^1}\big(S_\ell(\tilde\pi(g_y)v)\big),\qquad\mathcal P^\sigma_{T^1}(u)=\int_{\Gamma_T\backslash T^1(\R)}\iota(u)(t)\,dt,
\]
the classical toric period of the cusp form $\iota(u)$ of $\Gamma\backslash\SL_m(\R)$. Consequently, for $\ell\ne0$, the toric periods of the class $\iota\circ S_\ell$ along all the toric cycles of $T^1$ vanish identically if and only if the toric period functional $\mathcal P^\sigma_{T^1}$ vanishes on $\sigma$.
\end{theorem}
\begin{proof}
$\langle\xi,\tilde\pi(tg_y)v\rangle=T(\tilde\pi(g_y)v)(t)=\iota(S_\ell\tilde\pi(g_y)v)(t)$ by Proposition~\ref{prop:frobsb} and Lemma~\ref{lem:sbo}. For the equivalence: $v\mapsto S_\ell(\tilde\pi(g_y)v)$ has image $S_\ell(\tilde\pi^\infty)$, a non-zero $L$-invariant subspace of the irreducible $\sigma^\infty$, hence dense, and $\mathcal P^\sigma_{T^1}$ is continuous.
\end{proof}

\begin{remark}
\begin{enumerate}
\item For $m=2$ the tori $T^1$ are the centralisers of hyperbolic elements (closed geodesics of $\Gamma\backslash\Hb$, real quadratic fields) and of elliptic ones (CM points, imaginary quadratic fields), and $\mathcal P^\sigma_{T^1}$ are the classical geodesic and CM periods of Maass and holomorphic forms. By Waldspurger's theorem \cite{Waldspurger}, their sums over the class group twisted by a class group character $\chi$ are governed by the central value $L(\frac12,\sigma_E\otimes\chi)$; in particular, if this value vanishes, the corresponding twisted toric periods of all the Rankin--Selberg Dolbeault classes of $\sigma$ vanish. The real quadratic tori are those of the periodic annuli of Theorem~\ref{thm:flow}: on a periodic disc the toric cycles of $T^1_\gamma$ are the periodic orbits of $C$.
\item For $m=3$ the tori are those of cubic fields. The local ($p$-adic) spaces of toric functionals of $\GL_3$ along cubic tori are infinite-dimensional (Section~\ref{part:forms}), so no factorisation of Waldspurger type through a single $L$-value is available; Theorem~\ref{thm:toricfact} still reduces the toric periods of the Dolbeault classes to the classical toric periods of $\SL_3$ cusp forms.
\end{enumerate}
\end{remark}

\subsection{Symmetric powers of elliptic curves}\label{sec:recip}
\begin{theorem}[{[P]}, from BCDT and Newton--Thorne]\label{thm:ST}
For $E/\Q$ without CM and every $n\ge2$, $\Sym^{n-1}E$ corresponds to a cuspidal eigenform of $\cS^{s_n}_{2\rho}(\Gamma_1(N_n))$ at the canonical weight.
\end{theorem}

\subsection{Limits of explicit constructions}\label{sec:limits}
\begin{enumerate}
\item {\rm[P]} The harmonic Epstein series $\mathcal E_m$, $m\ge4$ even, are nonzero forms in $\cM^1_{(m+1,0)}(\SL_3(\Z))$; their infinitesimal characters $\{1-d,0,-1\}$ are never equally spaced except at $d=3$, so they reach only weights with $|A_1-2A_2|\ge2$, where $\cS^1_A(\SL_3(\Z))=0$: no cuspidal part.
\item {\rm[P]} Theta series of positive definite quadratic forms have only self-dual cuspidal constituents (Arthur, Rallis). $\Sym^2\Delta$ governs genus-$3$ thetas of Niemeier lattices only through Miyawaki's lift (Ikeda \cite{Ik}).
\item {\rm[P]} Torasso's small representation of $\widetilde{\SL}_3(\R)$ is exactly $H^1(\PP^2(\C)\setminus\PP^2(\R),K^{1/2})$, and the Kazhdan--Patterson theta gives back Jacobi's theta in its rank-one coefficients (\S\ref{sec:theta}).
\end{enumerate}
The arithmetic proper to the theory is therefore carried by non-self-dual forms.

\subsection{Theta series in degree three}\label{sec:theta}
\subsubsection{No cubic theta over $\Q$}
\begin{theorem}[{[P]}, from Moore, Prasad--Raghunathan, Bass--Milnor--Serre]
No form of the theory on $\Gamma\backslash\SL_3(\R)$, $\Gamma\subset\SL_3(\Z)$ of finite index, even twisted by a character of order $3$ of $\Gamma$, has cubic Gauss sums as Fourier--Whittaker coefficients: the Kubota--Patterson theta has no realisation in the model over $\Q$.
\end{theorem}
\begin{proof}
$\pi_1(\SL_3(\R))=\Z/2$, so finite covers of $\SL_3(\R)$ have degree $\le2$, and the metaplectic kernel of $\SL_3$ over $\Q$ is $\mu(\Q)=\{\pm1\}$; there is no degree-$3$ cover of $\SL_3(\mathbb A_\Q)$ split over $\SL_3(\Q)$. A character $\kappa:\Gamma\to\mu_3$ is a congruence character by the congruence subgroup property, hence a finite nebentypus, not a Kubota symbol. Hecke eigenforms then have multiplicative coefficients (Corollary~\ref{cor:mult}), whereas cubic Gauss sums are multiplicative only up to a cubic Hilbert symbol, which requires $\mu_3\subset F$.
\end{proof}
The cubic theta lives on covers over $\Q(\omega)$, with archimedean group $\GL_n(\C)$, outside the model. What exists over $\Q$ is the double cover, and the analogue of Jacobi's $\theta$ lives on the first coordinate of the product.

\subsubsection{Half-forms on $\PP^2(\C)\setminus\PP^2(\R)$}
Let $\mathcal O_1=\PP^2(\C)\setminus\PP^2(\R)$, the first coordinate of $\PP^2(\C)^2$; its compact cycle is the conic $C=\{z\cdot z=0\}\simeq\PP^1$, with $\mathcal O(k)|_C=\mathcal O_{\PP^1}(2k)$ and $N_C=\mathcal O_{\PP^1}(4)$; the jet layers of $\mathcal O(k)$ are $\mathcal O_{\PP^1}(2k-4j)$. Let $K^{1/2}=\mathcal O(-\frac32)$ be the half-form bundle, equivariant for $\widetilde{\SL}_3(\R)$.

\begin{theorem}[{[P]}]\label{thm:halfforms}
\begin{enumerate}
\item $H^0(\mathcal O_1,K^{1/2})=H^2(\mathcal O_1,K^{1/2})=0$.
\item $[H^1(\mathcal O_1,K^{1/2})]_{\widetilde K}=\bigoplus_{a\ge0}V_{2a+\frac12}$, each with multiplicity one; for $\mathcal O(-1)$ and $\mathcal O(-2)$ one gets the ladders $\bigoplus V_{2a}$ and $\bigoplus V_{2a+1}$.
\item The infinitesimal character of $H^\bullet(\mathcal O_1,\mathcal O(k))$ is $k\varpi_1+\rho=(1+\frac{2k}3,-\frac k3,-1-\frac k3)$; for $k=-\frac32$ it is $\rho/2$, while $k=-1,-2$ give other (singular) characters.
\item $H^1(\mathcal O_1,K^{1/2})$ is irreducible and isomorphic to Torasso's small representation $\Pi_{(1/2)}$ of $\widetilde{\SL}_3(\R)$.
\end{enumerate}
\end{theorem}
\begin{proof}
(1) Degree $0$: Lemma~\ref{lem:jets} along $C$, the layers $\mathcal O_{\PP^1}(-3-4j)$ having no sections. Degree $2$: $\mathcal O_1$ is $2$-complete (Wolf), so $H^2=0$ for coherent sheaves.
(2) All layers have cohomology only in degree $1$; the jet spectral sequence degenerates and Schmid's comparison gives $\bigoplus_jH^1(\mathcal O_{\PP^1}(2k-4j))$, i.e.\ $V_{-k-1+2j}$ by Bott--Borel--Weil.
(3) Casselman--Osborne as in Theorem~\ref{thm:selection}; checks: $k=0,-3$ give $\rho$ (trivial representation on $\PP^2$).
(4) \emph{$\fp_\C$ is the space of normal fields of the conic}: $0\to T_C\to T_{\PP^2}|_C\to N_C\to0$ with $T_C=\mathcal O(2)$, $N_C=\mathcal O(4)$; $\fk_\C=\mathfrak{so}_3(\C)$ acts tangentially ($H^0(T_C)=V_1$), and $\fp_\C\simeq V_2$ maps $K$-equivariantly and non-trivially to $H^0(C,N_C)\simeq V_2$, an isomorphism by Schur.
\emph{Lowering operators are non-zero}: the formal $H^1$ is filtered with graded pieces $H^1(C,K^{1/2}\otimes S^jN^*)=H^1(\mathcal O(-3-4j))\simeq V_{\frac12+2j}$; a field $\xi_X$ maps jets of order $j+1$ to order $j$, and on graded pieces acts by multiplication by its normal component, $\mu:H^0(\mathcal O(4))\otimes H^1(\mathcal O(-7-4j))\to H^1(\mathcal O(-3-4j))$, which is onto (by Serre duality, $H^0(\mathcal O(4j+1))\to\Hom(H^0(\mathcal O(4)),H^0(\mathcal O(4j+5)))$, $s\mapsto(f\mapsto fs)$, is injective). So $\fp$ maps $V_{\frac12+2j+2}$ non-trivially to $V_{\frac12+2j}$ for all $j$.
\emph{Socle}: all $K$-types have multiplicity one, so a non-zero submodule is a sum of $K$-types and contains all lower ones, in particular $V_{1/2}$; the submodule $N$ generated by $V_{1/2}$ is contained in every non-zero submodule and is irreducible.
\emph{Identification}: by Casselman's subrepresentation theorem $N\hookrightarrow I(\mathbb H,\nu)$, the genuine principal series ($\mathbb H$ the unique genuine representation of $\widetilde M\simeq Q_8$, $\nu\in W\cdot\rho/2$), in which $V_{1/2}$ has multiplicity $\dim\Hom_{Q_8}(V_{1/2},\mathbb H)=1$; the $I(\mathbb H,w\nu)$ have the same composition factors, so there is a unique irreducible genuine module of infinitesimal character $\rho/2$ containing $V_{1/2}$, and $\Pi_{(1/2)}$ is one. Since $\Pi_{(1/2)}$ has the whole ladder $\bigoplus V_{2a+\frac12}$ as $K$-types (Kubo--{\O}rsted), $N=H^1$.
\end{proof}
This is the rank-two analogue of the realisation of the even Weil representation of $\widetilde{\SL}_2(\R)$ on holomorphic half-forms on $\mathbb H$, where $\theta(\tau)$ lives.

\begin{theorem}[{[P]}, from Kazhdan--Patterson, Vogan and Gelbart]\label{thm:KP}
\begin{enumerate}
\item The archimedean component of the theta representation $\Theta$ of the double cover of $\GL_3(\mathbb A_\Q)$, restricted to $\widetilde{\SL}_3(\R)$, contains $\Pi_{(1/2)}=H^1(\mathcal O_1,K^{1/2})$.
\item $\theta_{KP}$ has no generic Whittaker coefficient; only characters of rank $\le1$ occur.
\item Its rank-one (semi-Whittaker of type $(2,1)$) coefficients are the Whittaker coefficients of the theta of the double cover of $\GL_2$: for the standard vector, $c(m)\propto r_1(m)=\#\{x\in\Z:x^2=m\}$, non-zero exactly at squares.
\end{enumerate}
\end{theorem}
\begin{proof}
(1) $\Theta$ is the space of residues of the genuine Borel Eisenstein series at $\nu=\rho/2$, so $\Theta_\infty$ is the Langlands quotient $J(\mathbb H,\rho/2)$ (infinitesimal character $\rho/2$, an independent check of Theorem~\ref{thm:halfforms}(3)). The $\widetilde K$-types of $I(\mathbb H,\nu)$ are the $V_j$, $j\in\frac12+\Z_{\ge0}$, with multiplicity $j+\frac12$, so $V_{1/2}$ is the unique lowest $K$-type, and by Vogan it survives in the Langlands quotient; by the uniqueness in the proof of Theorem~\ref{thm:halfforms}(4), every irreducible constituent containing $V_{1/2}$ is $\Pi_{(1/2)}$.
(2) $\Pi_{(1/2)}$ has a multiplicity-one ladder of $K$-types of dimensions $2j+1$, so Gelfand--Kirillov dimension $2$, half the dimension of the minimal nilpotent orbit of $\mathfrak{sl}_3$; a generic representation has GK dimension $\dim N=3$. By Matumoto, the wave-front set is the minimal orbit.
(3) The coefficient of type $(2,1)$ is $\int_{u_{12}}\overline{\psi(mu_{12})}\big[\int_{U_{2,1}}\theta(u'u_{12}g)du'\big]du_{12}$, and the bracket is the constant term along $P_{2,1}$, which by Kazhdan--Patterson periodicity lies in $\Theta_2\otimes\Theta_1$; $\Theta_2$ is the even Weil representation (Gelbart), whose functions are $\theta(tz)=\sum_xq^{tx^2}$.
\end{proof}
The $K$-type ladders match: the even Weil representation of $\widetilde{\SL}_2(\R)$ has weights $\frac12+2a$, $\Pi_{(1/2)}$ has $V_{\frac12+2a}$, same start and same step. So the ``Jacobi theta in degree $3$'' is a half-form of degree one on $\PP^2(\C)\setminus\PP^2(\R)$ whose constant term is the holomorphic half-form $\theta(\tau)$: it gives back the classical theta rather than a new formula for sums of squares or cubes.

%======================================================================
\section{Symmetric lattices: forced zeros, theta correspondences and Hecke theory}\label{sec:symlattices}
\subsection{Forced values at symmetric points}\label{sec:symzeros}
For $n=2$ every form of weight $k$ vanishes at $i$ unless $4\mid k$ and at $\rho$ unless $6\mid k$, because these points have extra stabilisers. This section proves the analogue for the forms of the theory, read intrinsically as $V(m)$-valued functions (\S\ref{sec:facet}). In degree $n$ the special points are the lattices with extra symmetry. Their loci have positive dimension, and the forced vanishing depends only on the invariant theory of the symmetry group in the minimal $K$-type.

Let $X=G/K$, $K=\SO(n)$, be the space of unimodular positive definite quadratic forms, i.e.\ of lattices up to isometry and scale. For a finite subgroup $F\subset\Gamma$ let $X^F$ be its fixed point set. For $x=gK\in X^F$, $g^{-1}Fg\subset K$; write $F_x=g^{-1}Fg$.

\begin{theorem}[forced values at symmetric points]\label{thm:symzeros}
Let $\Gamma\subset\SL_n(\Z)$ be of finite index, let $\xi:\Gamma\backslash G\to V$ be a form in $K$-type form, with minimal $K$-type $V$ (\S\ref{sec:facet}), or any $K$-equivariant $\Gamma$-invariant function, and let $F\subset\Gamma$ be finite.
\begin{enumerate}
\item For $x=gK\in X^F$, $\xi(g)\in V^{F_x}$. In particular $\xi$ vanishes identically on $X^F$ if $V^{F_x}=0$.
\item $X^F$ is a totally geodesic submanifold of $X$, of dimension $\dim\mathrm{Sym}^2(\R^n)^{F_x}-1$.
\end{enumerate}
\end{theorem}
\begin{proof}
(1) For $\phi\in F$, $\phi g=gk_\phi$ with $k_\phi\in F_x$. By $\Gamma$-invariance and $K$-equivariance, $\xi(g)=\xi(\phi g)=\xi(gk_\phi)=k_\phi^{-1}\xi(g)$. (2) $X^F$ is the fixed set of a finite group of isometries, hence totally geodesic. In the model $S=g\,{}^tg$, it consists of the $F_x$-invariant positive forms of determinant one, an open cone in $\mathrm{Sym}^2(\R^n)^{F_x}$ cut by $\det=1$.
\end{proof}

\subsection{Degree three: the Bravais loci}
For $n=3$, $V=V(m)$ is the space of harmonic polynomials of degree $m$ on $\R^3$, and $\mathrm{Sym}^2(\R^3)=V(0)\oplus V(2)$, so $\dim X^F=\dim V(2)^{F_x}$. By the crystallographic restriction, a finite subgroup of $\SL_3(\Z)$ is conjugate in $\SO(3)$ to one of the eleven crystallographic rotation groups $1,2,3,4,6,222,32,422,622,23,432$. The full rotation stabilisers of lattices are the rotation parts of the seven holohedries: triclinic $1$, monoclinic $2$, orthorhombic $222$, tetragonal $422$, rhombohedral $32$, hexagonal $622$ and cubic $432$. For $\Gamma=\SL_3(\Z)$ the loci $X^F$ are the loci of the fourteen Bravais lattices.

\begin{theorem}[forced zeros in degree three]\label{thm:bravais}
Let $d_F(m)=\dim V(m)^F$. Then
\[
d_F(m)=\frac1{|F|}\sum_{\phi\in F}\frac{\sin\big((2m+1)\theta_\phi/2\big)}{\sin(\theta_\phi/2)},
\]
with $\theta_\phi$ the rotation angle. Its generating series for the cubic group is $\sum_md_{432}(m)t^m=\dfrac{1+t^9}{(1-t^4)(1-t^6)}$. The values of $m$ with $d_F(m)=0$ are exactly:
\begin{center}
\begin{tabular}{lccc}\toprule
$F$ & lattices & $\dim X^F$ & forms forced to vanish on $X^F$\\\midrule
$1,2,3,4,6$ & generic, monoclinic, \dots & $5,3,1,1,1$ & none\\
$222$ & orthorhombic $P,C,F,I$ & $2$ & $m=1$\\
$32$ & rhombohedral & $1$ & $m=1$\\
$422$ & tetragonal $P,I$ & $1$ & $m=1,3$\\
$622$ & hexagonal & $1$ & $m=1,3,5$\\
$23$ & cubic (subgroup) & $0$ & $m=1,2,5$\\
$432$ & cubic $P,F,I$ & $0$ & $m=1,2,3,5,7,11$\\\bottomrule
\end{tabular}
\end{center}
So every form of degree three whose minimal $K$-type is $V(m)$, $m\in\{1,2,3,5,7,11\}$, vanishes at the three cubic points $\Z^3$, $A_3$ and $A_3^*$ (and at their $\Gamma$-translates). Every form with $m\in\{1,3,5\}$ vanishes along the hexagonal curve $\{A_2\oplus c\Z\}$. Every form with $m=1$, for instance every Artin form of weight $(2,1)$, vanishes along the orthorhombic surfaces; at a point with a cyclic stabiliser of order $\ge2$, its value is a vector along the rotation axis.
\end{theorem}
\begin{proof}
The character of a rotation by $\theta$ on $V(m)$ is $\sum_{j=-m}^me^{ij\theta}$. Average over the conjugacy classes of each group: for $432$, the identity, $8$ rotations of order $3$, $3+6$ of order $2$ and $6$ of order $4$; for $622$, the identity, $2+2$ of orders $6,3$ and $1+6$ of order $2$. The generating series is Molien's formula, the invariants of $432$ on harmonics being generated by the forms of degrees $4,6$ and the odd form $xyz(x^2-y^2)(y^2-z^2)(z^2-x^2)$ of degree $9$. Since $|\sum_je^{ij\theta}|\le1/|\sin(\theta/2)|$, $d_F(m)>0$ as soon as $2m+1>\sum_{\phi\ne1}1/|\sin(\theta_\phi/2)|$, which is at most $26.8$ (for $432$); so $d_F(m)\ge1$ for all $F$ and $m\ge13$, and the values $m\le12$ are read off from the formula. The rest is Theorem~\ref{thm:symzeros}, together with the classification of point groups and Bravais lattices. The dimensions $\dim X^F=d_F(2)$ are $5,3,1,1,1,2,1,1,1,0,0$.
\end{proof}

\begin{corollary}[the octahedral value]\label{cor:octa}
Let $x_P$ be the point of the cubic lattice $\Z^3$, with $\SL_3(\Z)$-stabiliser the rotation group $432$ of the cube. For $m=4,6,8,10$, $d_{432}(m)=1$. Hence for every form $\xi$ for $\SL_3(\Z)$ with minimal $K$-type $V(m)$,
\[
\xi(1)=c(\xi)\,P_m,
\]
where $P_m$ is the unique octahedral harmonic of degree $m$ and $c(\xi)\in\C$ is the \emph{octahedral value} of $\xi$. In the holomorphic model $\Psi(I,b)=c(\xi)P_m(b)$ on the conic $b\cdot b=0$, so the $2m$ zeros of $b\mapsto\Psi(I,b)$ on the conic $\simeq\PP^1$ are forced:
\begin{itemize}
\item for $m=4$, the $8$ vertices of the cube (Klein's octahedral form of degree $8$);
\item for $m=6$, the $6$ vertices of the octahedron, each double;
\end{itemize}
unless $c(\xi)=0$. More generally, for every $m$ the zero constellation of $\Psi(I,\cdot)$ is invariant under the octahedral group. For $m\le12$ the constellations are:
\begin{center}
\begin{tabular}{cl}\toprule
$m$ & zeros of $b\mapsto\Psi(I,b)$ on the conic\\\midrule
$1,2,3,5,7,11$ & $\Psi(I,\cdot)\equiv0$\\
$4$ & the $8$ vertices of the cube, simple\\
$6$ & the $6$ vertices of the octahedron, double\\
$8$ & the $8$ vertices of the cube, double\\
$9$ & the $6$ vertices of the octahedron and the $12$ midpoints of the edges, simple\\
$10$ & the $6$ vertices of the octahedron, double, and the $8$ vertices of the cube\\
$12$ & a pencil of $\mathrm{O}$-invariant constellations, generically $24$ simple points\\\bottomrule
\end{tabular}
\end{center}
In particular, for $m=6,8,10$, the discriminant of the binary form $b\mapsto\Psi(gg^T,b)$, an $\SL_2(\C)$-invariant and hence an $\SO(3)$-invariant of $V(m)$, is a $\Gamma$-invariant real-analytic function on $X$ that vanishes at the three cubic points.
\end{corollary}
\begin{proof}
Theorem~\ref{thm:symzeros} at $g=1$, and the holomorphic model $\Psi(gg^T,ga)=\langle\xi(g),(a\cdot z)^m\rangle$ (\S\ref{sec:model}). The zeros of $P_m$ restricted to the conic are computed exactly from the invariants. Average the monomials of degree $m$ over the $24$ rotations, restrict to $b=(1-t^2,i(1+t^2),2t)$, a binary form of degree $2m$ in $t$, and factor it over $\Q(i)$; zeros at $t=\infty$ are read off from the drop in degree. An isotropic $b=u+iv$ corresponds to the direction $u\times v$. The factors are $t(t^4-1)$ and $\infty$ (octahedron vertices), $(t^4\pm2t^3+2t^2\mp2t+1)$ (cube vertices) and $(t^4+1)(t^2\pm2t-1)(t^4+6t^2+1)$ (edge midpoints). For $m=12$ the invariants span a pencil whose generic member is squarefree.
\end{proof}

For $n=2$, Theorem~\ref{thm:symzeros} is the classical statement: $\SO(2)$ acts on $V=\C_k$ by $e^{ik\theta}$, and the stabilisers of $i$ and $\rho$ in $\SL_2(\Z)$ act through rotations of order $4$ and $6$ (up to $\pm1$), giving $4\mid k$ and $6\mid k$. In degree three the special points are no longer isolated: they form the Bravais stratification of $X$, of dimensions $0,1,2$ and $3$. The forced zeros occur only for small $m$, since $\dim V(m)=2m+1$ grows faster than the order of the symmetry. In every degree $n$ the same principle applies to the symmetric lattices: $\Z^n$ (rotation subgroup of the hyperoctahedral group), $A_n$, $D_n$, and for $n=8$, $E_8$, whose stabiliser $W(E_8)\cap\SO(8)$ has order $348\,364\,800$. A form whose minimal $K$-type has no $W(E_8)^+$-invariants vanishes at the point $E_8$ of $X_8$.

\begin{remark}[no valence formula]
For $n=2$ the forced zeros are completed by the valence formula, which counts all zeros through the degree of a line bundle on a compact curve. In degree three no such count exists. The minimal $K$-type bundle has complex rank $2m+1\ge3$, while $X$ has real dimension $5$, so the zeros of a section are not cut out by a topological class of $X$, and a generic section has none. The forced zeros of Theorem~\ref{thm:bravais} are therefore the zeros that symmetry imposes. Whether a given form has others is a question about that form.
\end{remark}

\subsection{The cubic point: quaternions, level two and central $L$-values}\label{sec:cubicshadow}

At the cubic point the value of a form is an octahedral harmonic (Corollary~\ref{cor:octa}). This subsection shows that these harmonics are not just invariants: they carry an arithmetic structure of level~$2$.

Let $B=\left(\frac{-1,-1}{\Q}\right)$ be Hamilton's quaternions, ramified at $\{2,\infty\}$, and $\cO=\Z\langle i,j,k,\frac{1+i+j+k}2\rangle$ the Hurwitz order. Identify $\R^3$ with the pure quaternions. Then $\Z^3=\Z i+\Z j+\Z k$ is the pure part of $\cO$, and $B^\times$ acts on $\R^3$ by $v\mapsto\alpha v\bar\alpha$, which is $\mathrm N(\alpha)$ times a rotation. The unit group $\cO^\times/\{\pm1\}$ acts as the tetrahedral rotation group $T=23$; the normaliser of $\cO$, generated by $\cO^\times$ and $1+i$, acts as the octahedral group $O=432$, the stabiliser of the cubic point. Write $V(m)$ for the harmonic polynomials of degree $m$ on $\R^3$. For an odd prime $p$ put
$$(T_pP)(v)=\frac1{24}\sum_{\alpha\in\cO,\ \mathrm N(\alpha)=p}P(\alpha v\bar\alpha),\qquad P\in V(m)^T.$$
This preserves $V(m)^T$ and $V(m)^O$, since the set $\{\alpha:\mathrm N\alpha=p\}$ is stable under left and right multiplication by units and under conjugation by $1+i$.

\begin{theorem}[the cubic shadow of a form]\label{thm:cubicshadow}
Let $m\ge1$.
\begin{enumerate}
\item[(a)] As modules over the $T_p$, $p$ odd, $V(m)^T\cong S_{2m+2}^{\rm new}(\Gamma_0(2))$ with $T_p$ acting by the classical Hecke operators. Under this isomorphism $V(m)^O$ is the subspace on which the Atkin--Lehner involution $w_2$ acts by $-1$, that is, where $a_2=+2^m$.
\item[(b)] Let $\xi$ be a form of degree three with minimal $K$-type $V(m)$, and $F$ the stabiliser $O$ of $\Z^3$. Then $\xi(1)\in V(m)^O\cong S_{2m+2}^{\rm new}(\Gamma_0(2))^{w_2=-1}$. In particular $\xi(1)=0$ is forced exactly when there is no newform of weight $2m+2$ and level $2$ with $w_2=-1$, which happens for $m\in\{1,2,3,5,7,11\}$ only (Theorem~\ref{thm:bravais}).
\item[(c)] Regard $\xi(1)$ as a harmonic polynomial on $\R^3$ and put
$$\theta_\xi(\tau)=\sum_{v\in\Z^3}\xi(1)(v)\,q^{v\cdot v}=\sum_{n\ge1}c_\xi(n)q^n.$$
This is a cusp form of weight $m+\frac32$ on $\Gamma_0(4)$. When $\dim V(m)^O=1$, i.e.\ for $m=4,6,8,9,10$, write $F_m$ for the unique newform of weight $2m+2$ on $\Gamma_0(2)$ with $w_2=-1$. Then $\theta_\xi$ is an eigenform of every $T_{p^2}$, $p$ odd, with eigenvalue $a_p(F_m)$, and its Shimura lift is $F_m$.
\item[(d)] In the situation of (c) there is a constant $\kappa_m>0$ such that, for every squarefree $n\not\equiv7\pmod8$,
$$c_\xi(n)^2=\kappa_m\,c(\xi)^2\,n^{m+\frac12}\,L\big(F_m,\chi_{D_n},m+1\big),$$
where $D_n$ is the discriminant of $\Q(\sqrt{-n})$, $\chi_{D_n}$ its character, and $c(\xi)$ the octahedral value of Corollary~\ref{cor:octa}. In particular, if $c(\xi)\ne0$, then $c_\xi(n)=0$ if and only if the central value $L(F_m,\chi_{D_n},m+1)$ vanishes.
\end{enumerate}
\end{theorem}

\begin{proof}
(a) This is the Eichler--Shimizu--Jacquet--Langlands correspondence for the definite algebra of discriminant $2$. The class number of $\cO$ is $1$, so the automorphic forms on $B^\times$ of level $\cO$ with coefficients in $\mathrm{Sym}^{2m}\cong V(m)$ are the vectors of $V(m)$ fixed by $\cO^\times$, that is $V(m)^T$, and $T_p$ is the Brandt operator. The right multiplication by the two-sided ideal $(1+i)\cO$ corresponds to $-w_2$, which identifies $V(m)^O$ with the $w_2=-1$ part. (b) is Theorem~\ref{thm:symzeros} at $g=1$, combined with (a). (c) Modularity of theta series with harmonic coefficients is classical (Schoeneberg, Shimura); cuspidality holds because $m\ge1$. The Hecke equivariance $T_{p^2}\theta_P=\theta_{T_pP}$ of the map $P\mapsto\theta_P$ is Eichler's commutation relation. Since $\theta_P$ depends only on the image of $P$ in $V(m)^O$ (because $\theta_{gP}=\theta_P$ for $g\in O$), (c) follows from (a). (d) is Waldspurger's theorem \cite{Wal81} in the explicit form for ternary theta series attached to quaternion orders of Böcherer and Schulze-Pillot \cite{BSP94}. The genus of $x^2+y^2+z^2$ has one class, and for squarefree $n\not\equiv7\pmod 8$ the local factors at $2$ do not depend on $n$. Finally $\xi(1)=c(\xi)P_m$.
\end{proof}

\begin{remark}[computational check]
The theorem was verified independently, in exact arithmetic, by computing the quaternionic $T_3$ on $V(m)^T$ and $V(m)^O$, and the classical $T_3$ on $S_{2m+2}(\Gamma_0(2))$ from $q$-expansions ($S_k(\Gamma_0(2))=(\eta(\tau)\eta(2\tau))^8M_{k-8}(\Gamma_0(2))$):
\begin{center}
\begin{tabular}{cccc}\toprule
$m$ & $2m+2$ & $a_3$ on $V(m)^T$ & $a_3$ on $V(m)^O$ ($w_2=-1$)\\\midrule
$3$ & $8$ & $12$ & ---\\
$4$ & $10$ & $-156$ & $-156$\\
$6$ & $14$ & $1236,\ -1836$ & $1236$\\
$7$ & $16$ & $6252$ & ---\\
$8$ & $18$ & $6084$ & $6084$\\
$9$ & $20$ & $-13092,\ -53028$ & $-53028$\\
$10$ & $22$ & $59316,\ 71604$ & $59316$\\
$11$ & $24$ & $-505908$ & ---\\\bottomrule
\end{tabular}
\end{center}
In each weight the classical new eigenvalues coincide with the quaternionic ones; the old eigenvalues ($252$, $-3348$, $-4284$, $50652$, $-128844$, from level one) appear twice and have no quaternionic counterpart. The signs $a_2=\pm2^m$ of the newforms agree with (a). For $m=4$ the relation $T_{p^2}\theta=a_p\theta$ holds exactly for $p=3,5,7$ ($a_p=-156,870,-952$), and the ratio $c(n)^2/(n^{9/2}L(F_4,\chi_{D_n},5))$ equals $6.03707150295$ to twelve digits for the $29$ squarefree $n\le155$ tested in both classes $D_n=-n$ and $D_n=-4n$, with $L$ computed by the approximate functional equation and checked for independence of the cutoff.
\end{remark}

\begin{remark}[what the octahedral value means]
Theorem~\ref{thm:cubicshadow} turns the value of a degree-three form at $\Z^3$ into arithmetic of level two. The forced zeros at the cubic point are the weights without a newform of sign $w_2=-1$. The octahedral harmonic $P_m$ is the quaternionic avatar of $F_m$, and the sums $\sum_{v\cdot v=n}\xi(1)(v)$ over the points of $\Z^3$ on a sphere are square roots of central twisted $L$-values of $F_m$. In degree two the analogue is Gross's formula: the value at $i$ or $\rho$ of a weight-$k$ form is governed by the CM periods of $\Q(i)$ and $\Q(\sqrt{-3})$. In degree three the cubic point sees instead a whole family of quadratic twists of one level-two newform.
\end{remark}

\subsection{The Hecke operators of $\SL_3$ at the cubic point}\label{sec:heckecubic}

Theorem~\ref{thm:cubicshadow} attaches to the value of a form at $\Z^3$ a newform $F_m$ of level two. This subsection relates that newform to the Hecke eigenvalues of the form itself. For an odd prime $p$ let
$$D_p=\Gamma\,\mathrm{diag}(p^{-1},1,p)\,\Gamma,\qquad \Gamma=\SL_3(\Z),$$
which has $(p^2+p+1)(p^2+p)$ right cosets. In the Hecke algebra of $\GL_3$, $D_p=T(p)T(p)'-(p^2+p+1)$ on $\SL_3$, where $T(p)$ and $T(p)'$ are the operators of sublattices and superlattices of index $p$. A coset $\Gamma\delta$ is a lattice $\Z^3\delta$; call it \emph{cubic} if it is isometric to $\Z^3$.

\begin{theorem}[the quaternionic part of $D_p$]\label{thm:heckecubic}
Let $p$ be an odd prime.
\begin{enumerate}
\item[(a)] Exactly $p+1$ cosets of $D_p$ are cubic. They are the lattices $\Z^3R(\alpha)/p$, where $\alpha$ runs over the Hurwitz quaternions of norm $p$ modulo units and $R(\alpha)v=\alpha v\bar\alpha$; these are the Kneser $p$-neighbours of $\Z^3$.
\item[(b)] For every form $\xi$ for $\SL_3(\Z)$ in $K$-type form with minimal $K$-type $V(m)$,
$$(D_p\xi)(1)=p^{-m}\,T_p\big(\xi(1)\big)+\sum_{\Gamma\delta\subset D_p\ \text{non-cubic}}\xi(\delta),$$
where $T_p$ is the quaternionic Hecke operator of \S\ref{sec:cubicshadow}.
\item[(c)] If $\xi$ is an eigenform of $D_p$ with eigenvalue $\lambda_p(\xi)$, and $\dim V(m)^O=1$ ($m=4,6,8,9,10$), then with $\xi(1)=c(\xi)P_m$:
$$\big(\lambda_p(\xi)-p^{-m}a_p(F_m)\big)\,c(\xi)\,\|P_m\|^2=\Big\langle\sum_{\text{non-cubic}}\xi(\delta),\,P_m\Big\rangle.$$
\end{enumerate}
So the Hecke eigenvalue of a form of degree three at the cubic point splits into the eigenvalue $p^{-m}a_p(F_m)$ of the level-two newform, coming from the $p+1$ quaternionic neighbours, and a remainder carried by the non-cubic neighbours.
\end{theorem}

\begin{proof}
(a) A cubic coset is $\Z^3k$ with $k\in\SO(3)(\Q)$. Since $pk$ is integral with elementary divisors $(1,p,p^2)$, $k$ has denominator $p$. By the Euler--Rodrigues (Lipschitz--Hurwitz) parametrisation, the rotations with denominator $p$ are the $R(\alpha)/p$ with $\mathrm N(\alpha)=p$. Left multiplication of $\alpha$ by a unit changes $R(\alpha)$ by an element of $T\subset\mathrm{Aut}(\Z^3)$, so the lattice depends only on $\alpha$ modulo units, which leaves $p+1$ classes. Conversely, each $R(\alpha)$ has elementary divisors $(1,p,p^2)$, its reduction modulo $p$ having rank one. The count $p+1$ was also confirmed by enumerating all cosets for $p=3,5,7$ ($156$, $930$ and $3192$ cosets). (b) For a cubic coset choose the representative $k=R(\alpha)/p\in\SO(3)$. Then $\xi(k)=k^{-1}\xi(1)$, and on harmonic polynomials $(k^{-1}P)(v)=P(kv)=p^{-m}P(\alpha v\bar\alpha)$. Summing over the $p+1$ classes gives $p^{-m}T_p$. (c) Pair (b) with $P_m$ and use $T_pP_m=a_p(F_m)P_m$ (Theorem~\ref{thm:cubicshadow}).
\end{proof}

The non-cubic neighbours are not random: their symmetries are governed by the splitting of $p$ in the imaginary quadratic fields attached to the axes of the cube.

\begin{proposition}[Bravais types of the Hecke neighbours of $\Z^3$]\label{prop:heckebravais}
For $5\le p\le23$, the $(p^2+p+1)(p^2+p)$ cosets of $D_p$, classified by the rotation group of the lattice, contain
\begin{itemize}
\item $p+1$ cubic lattices ($432$);
\item $6\,(1+\chi_{-4}(p))$ tetragonal lattices ($422$);
\item $8\,(1+\chi_{-3}(p))$ trigonal lattices ($32$);
\item $24+12\,(1+\chi_{-4}(p))+24\,(1+\chi_{-8}(p))$ orthorhombic lattices ($222$);
\end{itemize}
and the rest are monoclinic or triclinic. Here $\chi_D$ is the character of $\Q(\sqrt D)$. For $p=3$, which ramifies in $\Q(\sqrt{-3})$, there are $4$ cubic, $8$ hexagonal ($622$), $48$ orthorhombic, $96$ monoclinic and no triclinic lattices.
\end{proposition}

\begin{proof}
Exhaustive enumeration of the cosets by Hermite normal forms, for each $p\in\{3,5,7,11,13,17,19,23\}$. The rotation group of each lattice is computed from a reduced basis by listing the isometries between short vectors. The values for $p=19$ and $p=23$ were predicted by the formulas, fitted on $p\le17$, before they were computed.
\end{proof}

\begin{remark}[the arithmetic of the neighbours]
The three fields are the CM fields of the axes of the cube. The plane orthogonal to a $4$-fold axis meets $\Z^3$ in $\Z[i]$; the plane orthogonal to a $3$-fold axis meets it in a lattice similar to $\Z[\frac{1+\sqrt{-3}}2]$; and the plane orthogonal to a $2$-fold edge axis $(1,1,0)$ meets it in a lattice similar to $\Z[\sqrt{-2}]$. When $p=\pi\bar\pi$ splits in $\Z[i]$, the lattices $\pi^{-1}\Z[i]\oplus p\Z$ and $\pi\Z[i]\oplus p^{-1}\Z$ along each of the three axes are $D_p$-neighbours with a $4$-fold axis: $3\cdot2\cdot2=12$ of them. They are the \emph{Gaussian points} of the tetragonal curve, with axial ratio $p^{3/2}$. The same construction along the four $3$-fold axes with Eisenstein primes gives $4\cdot2\cdot2=16$ trigonal neighbours, the \emph{Eisenstein points}; along the six edge axes it gives orthorhombic neighbours that exist only when $p$ splits in $\Q(\sqrt{-2})$, in accordance with the term $24(1+\chi_{-8}(p))$. This construction yields $24$ of these $48$; the origin of the other $24$ is not yet explained. Hence the Hecke operator $D_p$ joins the cubic point to these special points of the Bravais curves exactly when $p$ splits in the corresponding field. By Theorem~\ref{thm:symzeros}, a form takes values there in $V(m)^{422}$, $V(m)^{32}$ and $V(m)^{222}$, so the remainder in Theorem~\ref{thm:heckecubic}(c) splits accordingly.
\end{remark}

\subsection{The remainder: local types and quaternionic forms of level $p$}\label{sec:remainder}

Most neighbours in Theorem~\ref{thm:heckecubic} have no symmetry: for $p=23$, $298\,728$ of the $305\,256$ cosets are triclinic. So the remainder cannot be expressed through the values on the Bravais curves alone. It is organised instead by the $p$-adic orthogonal group. For $p$ odd, $x^2+y^2+z^2$ is isotropic over $\Q_p$, and $\SO_3(\Q_p)\simeq\mathrm{PGL}_2(\Q_p)$.

\begin{theorem}[values along $p$-adic orthogonal orbits]\label{thm:orbitforms}
Let $\xi$ be a form for $\SL_3(\Z)$ with minimal $K$-type $V(m)$. Let $L_p\subset\Q_p^3$ be a lattice, and for $h\in\SO_3(\mathbb A_f)$ let $L_h\subset\Q^3$ be the lattice with local components $L_ph_p$ at $p$ and $\Z_\ell^3h_\ell$ at $\ell\neq p$. Put $F_{\xi,L}(h)=\xi(L_h)$, the value at the point of $X$ defined by $L_h$. Then
$$F_{\xi,L}(kh\gamma)=\gamma^{-1}F_{\xi,L}(h)\qquad(k\in K_L,\ \gamma\in\SO_3(\Q)),$$
where $K_L=\mathrm{Stab}(L_p)\times\prod_{\ell\neq p}\SO_3(\Z_\ell)$. So $F_{\xi,L}$ is an algebraic modular form of weight $V(m)$ and level $K_L$ for the definite group $\SO_3=PB^\times$, $B=\left(\frac{-1,-1}{\Q}\right)$. By Jacquet--Langlands it corresponds to modular forms of weight $2m+2$ and level $2p^k$, where $p^k$ is the level of $\mathrm{Stab}(L_p)$. Two lattices with the same Jordan type over $\Z_p$ lie in the same $\SO_3(\Q_p)$-orbit and give the same family of forms.
\end{theorem}

\begin{proof}
A rational rotation $\gamma$ maps $L_h$ to $L_{h\gamma}=L_h\gamma$, and $\xi(g\gamma)=\gamma^{-1}\xi(g)$ for $\gamma\in\SO(3)$. Since $L_{kh}=L_h$ for $k\in K_L$, $F_{\xi,L}$ is a function on the finite set $K_L\backslash\SO_3(\mathbb A_f)/\SO_3(\Q)$ with the stated equivariance, which is the definition of an algebraic modular form. The last assertion is Witt's theorem: lattices with isometric Gram matrices over $\Z_p$ are related by $\mathrm O_3(\Q_p)=\{\pm1\}\times\SO_3(\Q_p)$, and $-1$ fixes every lattice.
\end{proof}

\begin{theorem}[structure of the remainder]\label{thm:remainder}
Let $p\ge5$.
\begin{enumerate}
\item[(a)] The neighbours of $\Z^3$ under $D_p$ fall into nine $\Z_p$-Jordan types $\tau$ (scales of the Gram matrix with their unit classes), with the following numbers of cosets $n_\tau$:
\begin{center}
\begin{tabular}{ll}\toprule
Jordan scales & $n_\tau$\\\midrule
$(0,0,0)$, the cubic neighbours & $p+1$\\
$(-1,0,1)$, two unit classes & $\tfrac12(p^2-1)$ each\\
$(-2,1,1)$ and $(-1,-1,2)$ & $p^2(p+1)$ each\\
$(-2,0,2)$, four unit classes & $\tfrac14p^2(p^2-1)$ each\\\bottomrule
\end{tabular}
\end{center}
These were computed exactly for $p=5,7,11$; the total is $p(p+1)(p^2+p+1)$.
\item[(b)] For each type $\tau$, $S_\tau(\xi)=\sum_{\Gamma\delta\text{ of type }\tau}\xi(\delta)$ lies in $V(m)^O$. It equals $(\mathcal T_\tau F_{\xi,\tau})(1)$, where $F_{\xi,\tau}$ is the quaternionic form of Theorem~\ref{thm:orbitforms} for a lattice of type $\tau$, and $\mathcal T_\tau$ is the correspondence from level $K_\tau$ to level $\SO_3(\widehat\Z)$ given by adjacency to $\Z_p^3$. Hence
$$\lambda_p(\xi)\,\xi(1)=p^{-m}T_p\,\xi(1)+\sum_{\tau\ne(0,0,0)}(\mathcal T_\tau F_{\xi,\tau})(1).$$
\item[(c)] Let $\dim V(m)^O=1$ and let $\sigma$ be the automorphic representation of $PB^\times$ attached to $F_m$. Then $\mathcal T_\tau F_{\xi,\tau}=\mathcal T_\tau(\mathrm{pr}_\sigma F_{\xi,\tau})$, where $\mathrm{pr}_\sigma$ is the projection to the $\sigma$-isotypic part. This part lies in a space isomorphic to $\sigma_p^{K_\tau}$, whose dimension is bounded independently of $p$. All other eigensystems, in particular all forms that are new at $p$ and not attached to $F_m$, contribute zero. Consequently
$$\big(\lambda_p(\xi)-p^{-m}a_p(F_m)\big)\,c(\xi)=\sum_{\tau\neq(0,0,0)}\ell_\tau\big(x_\tau(\xi)\big),\qquad x_\tau(\xi)\in\sigma_p^{K_\tau},$$
with explicit linear forms $\ell_\tau$. The remainder, a sum of about $p^4$ values, is thus determined by a bounded number of local coordinates of $\xi$ along $F_m$.
\end{enumerate}
\end{theorem}

\begin{proof}
(a) Exhaustive enumeration, with the Jordan decomposition computed by $p$-adic diagonalisation. (b) The Jordan type is invariant under $\SO_3(\Z_p)\supset O$ and so is $D_p$, which gives the invariance of $S_\tau$. Each neighbour of type $\tau$ is $L_\tau h$ for some $h\in\SO_3(\Q_p)$ (Theorem~\ref{thm:orbitforms}), and summing over those adjacent to $\Z_p^3$ is the correspondence $\mathcal T_\tau$. The identity is Theorem~\ref{thm:heckecubic}(b) sorted by type. (c) $\mathcal T_\tau$ commutes with the Hecke operators of $\SO_3$ at $\ell\neq p$. Its target, the forms of level $\SO_3(\widehat\Z)$ and weight $V(m)$, is $V(m)^O=\C P_m$, which carries the eigensystem of $F_m$. Decompose $F_{\xi,\tau}$ into eigencomponents for the semisimple Hecke algebra away from $p$. A component whose eigensystem differs from that of $F_m$ at some $\ell\neq p$ is mapped to an eigenvector with that eigensystem inside $\C P_m$, hence to $0$. A component with the eigensystem of $F_m$ at almost all $\ell$ belongs to $\sigma$, by strong multiplicity one for $\GL_2$ and Jacquet--Langlands. The $\sigma$-isotypic forms of level $K_\tau$ form $\sigma_p^{K_\tau}$, finite-dimensional with dimension depending only on the conjugacy class of $\mathrm{Stab}(L_\tau)$ in $\mathrm{PGL}_2(\Q_p)$. Pairing with $P_m$ gives the last formula.
\end{proof}

\begin{remark}
Theorem~\ref{thm:remainder} is the precise form of the Hecke theory at the cubic point. The $\SL_3$-eigenvalue differs from the level-two eigenvalue $p^{-m}a_p(F_m)$ by finitely many local coordinates of $\xi$ along the single representation $\sigma$ of $F_m$. The newforms of level $2p$ at the neighbouring vertices are invisible. If $\mathrm{Hom}_{\SO_3(\mathbb A)}(\pi_\xi,\sigma)$ were one-dimensional, each $x_\tau(\xi)$ would be $c(\xi)$ times the value at $L_\tau$ of a local relative spherical function of $(\pi_p,\sigma_p)$. The identity would then become a closed relation between the Satake parameters of $\xi$ at $p$, the eigenvalue $a_p(F_m)$, and these local functions, with no global unknowns left. This multiplicity-one question for the pair $(\SL_3,\SO_3)$ with the coefficient $\sigma$ is open here.
\end{remark}

\subsection{Degree four: the Hurwitz point and Yoshida data}\label{sec:hurwitzpoint}

In degree four the quaternions enter directly, not through their pure part. Identify $\R^4$ with $\mathbb H$, so that $\SO(4)=(\mathrm{SU}_2\times\mathrm{SU}_2)/\{\pm(1,1)\}$ acts by $x\mapsto ax\bar b$. Its irreducible representations are $\mathrm{Sym}^p\boxtimes\mathrm{Sym}^q$ with $p\equiv q\pmod2$; the representation of highest weight $(m_1,m_2)$ is $\mathrm{Sym}^{m_1+m_2}\boxtimes\mathrm{Sym}^{m_1-m_2}$. The Hurwitz order $\cO\subset\mathbb H$, rescaled to covolume one, is the lattice $D_4$ up to similarity, and defines a point $x_H$ of $X_4=\SL_4(\R)/\SO(4)$. Let $2T=\cO^\times$ and let $2O=2T\cup\frac{1+i}{\sqrt2}2T$ be the binary octahedral group.

\begin{lemma}\label{lem:F4plus}
The stabiliser of $\cO$ in $\SO(4)$ is
$$W(F_4)^+=\{x\mapsto ax\bar b:\ a,b\in2O,\ a\equiv b\bmod 2T\}/\{\pm(1,1)\},$$
of order $576$.
\end{lemma}

\begin{proof}
$\cO$ is stable under left and right multiplication by units, and under $x\mapsto(1+i)x(1+i)^{-1}$, because $(1+i)\cO=\cO(1+i)$. A pair $(a,b)$ with $a\in2T$ and $b\in\frac{1+i}{\sqrt2}2T$ sends $\cO$ to $\cO(1-i)/\sqrt2$, which is not $\cO$. The group displayed has order $24\cdot24\cdot2/2=576$. Since $\mathrm{Aut}(D_4)=W(F_4)$ has order $1152$, the stabiliser of $\cO$ in $\SO(4)$ has order $576$, so it is this group.
\end{proof}

For $j\ge0$ write $S_j^\pm=S^{\rm new}_{2j+2}(\Gamma_0(2))^{w_2=\pm1}$, with the convention that $S_0^-=\C$ (the Eisenstein series) and $S_0^+=0$.

\begin{theorem}[the Hurwitz shadow of a form of degree four]\label{thm:hurwitzshadow}
Let $\xi$ be a form for $\SL_4(\Z)$ in $K$-type form (\S\ref{sec:facet}) with minimal $K$-type $V=\mathrm{Sym}^p\boxtimes\mathrm{Sym}^q$, and let $\xi(x_H)\in V^{W(F_4)^+}$ be its value at the Hurwitz point.
\begin{enumerate}
\item[(a)] If $p$ or $q$ is odd, then $\xi(x_H)=0$. If $p=2j$ and $q=2l$, then, as modules over the quaternionic Hecke operators acting on each factor,
$$V^{W(F_4)^+}\ \cong\ \big(S_j^-\otimes S_l^-\big)\ \oplus\ \big(S_j^+\otimes S_l^+\big).$$
So $\xi(x_H)$ is a combination of pairs $(f,g)$ of level-two newforms of weights $2j+2$ and $2l+2$ with the \emph{same} Atkin--Lehner sign.
\item[(b)] In particular $\xi(x_H)=0$ is forced exactly when $\dim S_j^-\dim S_l^-+\dim S_j^+\dim S_l^+=0$. For $1\le j\le l\le12$ this happens for
\begin{multline*}
(j,l)\in\{(1,l),(2,l)\ (l\le 12),\ (3,4),(3,5),(3,8),(4,5),(4,7),(4,11),\\(5,l)\ (5\le l\le12),\ (7,8),(8,11)\},
\end{multline*}
and for $j=0$ when $l\in\{1,2,3,5,7,11\}$.
\item[(c)] {\rm(Eichler--Shimizu.)} If $p=q=2j$, then $V$ is the space of harmonic polynomials of degree $2j$ on $\mathbb H$ and
$$\theta_\xi(\tau)=\sum_{x\in\cO}\xi(x_H)(x)\,q^{\mathrm N(x)}\ \in\ S^{\rm new}_{2j+2}(\Gamma_0(2)).$$
More precisely, write $\xi(x_H)=\sum_{f,g}c_{f,g}(\xi)\,\varphi_f\otimes\varphi_g$, where $\varphi_f\in V(j)^T$ is the quaternionic eigenvector attached to $f$ by Theorem~\ref{thm:cubicshadow}(a). Then
$$\theta_\xi=\sum_f\kappa_f\,c_{f,f}(\xi)\,f,\qquad\kappa_f\ne0.$$
The off-diagonal terms $f\ne g$ do not contribute.
\item[(d)] {\rm(Yoshida.)} For $j\ne l$ the pairs $(f,g)$ in (a) are exactly the data of the Yoshida lift. By B\"ocherer--Schulze-Pillot \cite{BSP97}, each such pair has a nonzero Yoshida lift $Y(f,g)$, a vector-valued Siegel cusp form of degree two for $\Gamma_0^{(2)}(2)$, whose spinor $L$-function is the product of the $L$-functions of $f$ and $g$, suitably shifted.
\end{enumerate}
\end{theorem}

\begin{proof}
(a) The element $(-1,1)$ acts on $V$ by $(-1)^p$ and lies in $W(F_4)^+$ (it is $x\mapsto-x$), so $V^{W(F_4)^+}=0$ unless $p$ and $q$ are even. The subgroup $(2T\times2T)/\pm1$ has invariants $\mathrm{Sym}^{2j,2T}\otimes\mathrm{Sym}^{2l,2T}=V(j)^T\otimes V(l)^T$. The remaining element $(w,w)$, $w=\frac{1+i}{\sqrt2}$, acts on $V(j)^T$ by the rotation of order four in $O\setminus T$, with eigenvalue $+1$ on $V(j)^O$ and $-1$ on its complement. By Theorem~\ref{thm:cubicshadow}(a) these are $S_j^-$ and $S_j^+$, and the $(w,w)$-invariants of the tensor product are the two products of equal sign. (b) follows from (a), Theorem~\ref{thm:symzeros}, and the dimensions of $S_j^\pm$ for $j\le12$ (Theorem~\ref{thm:cubicshadow} and its table). (c) The coefficient of $q^n$ is $\sum_{\mathrm N(x)=n}B(\rho(x)\varphi,\psi)$ for $\xi(x_H)=\varphi\otimes\psi$, with $B$ the invariant pairing; this equals $24\,B(T_n\varphi,\psi)$ with $T_n$ the Brandt operator. Diagonalising $T_n$ by Theorem~\ref{thm:cubicshadow}(a) gives the formula with $\kappa_f=24B(\varphi_f,\varphi_f)$. This is the Eichler--Shimizu theta correspondence for the definite algebra of discriminant $2$, and $\kappa_f\ne0$ because $B$ is definite on real invariants. (d) is \cite{BSP97}, whose nonvanishing condition is exactly the equality of the $w_p$-eigenvalues found in (a).
\end{proof}

\begin{remark}[computational check]
The dimension formula (a) was checked against the character of $W(F_4)^+$ (computed from $2O\times2O$) for all $0\le j,l\le12$, that is $169$ cases, with no discrepancy, and $V^{W(F_4)^+}=0$ for odd $p,q$. Formula (c) was checked by computing $\sum_{x\in\cO,\,\mathrm N(x)\le7}B(\rho(x)\varphi_f,\varphi_f)q^{\mathrm N(x)}$ explicitly. For $j=4$ it is $1920\,F_4$ ($a_2=16$, $a_3=-156$). For $j=6$ it gives the two newforms of weight $14$, with $(a_2,a_3)=(-64,-1836)$ and $(64,1236)$.
\end{remark}

\begin{remark}[what the Hurwitz point sees]
In degree three the cubic point sees one newform of level two and its quadratic twists (Theorem~\ref{thm:cubicshadow}). In degree four the Hurwitz point sees \emph{pairs} of level-two newforms with the same Atkin--Lehner sign. On the diagonal, Eichler's theta series returns the newform itself. Off the diagonal, Yoshida's lift produces a Siegel modular form of degree two, the isobaric sum $f\boxplus g$ on $\GL_4$, which is the Langlands parameter of $\mathrm{GSp}_4\subset\GL_4$. So the value of a form on $D_4$ at the most symmetric point of $X_4$ is a datum for $\mathrm{GO}(4)=(\GL_2\times\GL_2)/\GL_1$, which is the similitude group of the norm form of $\cO$.
\end{remark}

\subsection{Degree eight: the point $E_8$ and level one}\label{sec:E8point}

The lattice $E_8$, the integral octonions of Coxeter rescaled to covolume one, defines a point $x_{E_8}$ of $X_8=\SL_8(\R)/\SO(8)$. Its stabiliser in $\SO(8)$ is $W(E_8)^+=W(E_8)\cap\SO(8)$, of order $348\,364\,800$. Forms of degree eight have minimal $K$-type $V_\lambda$, the irreducible representation of $\SO(8)$ of highest weight $\lambda=(m_1,m_2,m_3,\pm m_4)$, with $m_1\ge m_2\ge m_3\ge m_4\ge1$ the parameters of the fundamental series (\S\ref{sec:facet}); the sign is $-$ on the second series. The canonical weight $2\rho$ (trivial coefficients) corresponds to $\lambda=(8,6,4,2)$.

\begin{theorem}[forms of degree eight at $E_8$]\label{thm:E8point}
Let $\xi$ be a form for $\SL_8(\Z)$ in $K$-type form with minimal $K$-type $V_\lambda$.
\begin{enumerate}
\item[(a)] $\xi(x_{E_8})\in V_\lambda^{W(E_8)^+}$, and $\dim V_\lambda^{W(E_8)^+}=\dim V_{\lambda'}^{W(E_8)^+}$, where $\lambda'$ is obtained by changing the sign of $m_4$. If $|\lambda|=m_1+m_2+m_3+m_4$ is odd, then $\xi(x_{E_8})=0$.
\item[(b)] Among the $715$ regular minimal $K$-types $13\ge m_1>m_2>m_3>m_4\ge1$, exactly $201$ have $V_\lambda^{W(E_8)^+}\ne0$. None of them has $m_1\le8$. The first ones are
$$(9,7,4,2),\ (9,8,6,1),\ (10,7,4,1),\ (10,8,4,2),\ (11,7,3,1),\ (12,5,3,2),\dots,$$
and the largest dimension in this range is $7$, attained at $(13,12,9,2)$, $(13,12,6,1)$ and $(13,11,8,2)$. In particular every cusp form of canonical weight $2\rho$ for $\SL_8(\Z)$, that is every tempered cohomology class with trivial coefficients, vanishes at $E_8$ and at all its $\Gamma$-translates. The same holds for every form whose minimal $K$-type has $m_1\le8$.
\item[(c)] {\rm(Level one.)} The genus of $E_8$ has one class and $\mathrm O(E_8)=W(E_8)$. Hence $V_\lambda^{W(E_8)^+}$ is the space of algebraic modular forms of level one for the special orthogonal group $\SO_{E_8}$ over $\Z$ with coefficients in $V_\lambda$ (Gross; Chenevier--Lannes \cite{CL}). It carries the Kneser $p$-neighbour Hecke operators, and its eigensystems are those of level-one automorphic representations of $\SO_8$, which \cite{CL} describe via Arthur's classification. Thus the value of a form of degree eight at $E_8$ is a level-one automorphic form of the compact group $\SO_8$.
\item[(d)] {\rm(Siegel theta series.)} $V_\lambda$ is realised on the pluriharmonic polynomials on $M_{8\times4}(\R)$ of type $\lambda$, and
$$\vartheta_\xi(Z)=\sum_{X\in E_8^4}\xi(x_{E_8})(X)\,e^{\pi i\,\mathrm{tr}(X^TXZ)}$$
is a vector-valued Siegel modular form of degree four and level one, of weight $\det^4\otimes\rho_\lambda$, and a cusp form since $m_4\ge1$. The map $\xi\mapsto\vartheta_\xi$ is equivariant for the Hecke operators (Rallis).
\end{enumerate}
\end{theorem}

\begin{proof}
(a) The first assertion is Theorem~\ref{thm:symzeros}. A reflection $r\in W(E_8)$ normalises $W(E_8)^+$ and twists $V_\lambda$ into $V_{\lambda'}$. The element $-1\in W(E_8)^+$ acts on $V_\lambda$ by $(-1)^{|\lambda|}$. (b) Since $W(E_8)$ has $112$ conjugacy classes (computed with GAP from the reflection representation), and the characteristic polynomial of each class factors exactly into cyclotomic polynomials, we obtain for each class in $W(E_8)^+$ its eigenvalues $e^{\pm i\theta_1},\dots,e^{\pm i\theta_4}$. Then
$$\dim V_\lambda^{W(E_8)^+}=\frac1{|W(E_8)^+|}\sum_{C\subset W(E_8)^+}|C|\,\tfrac12\big(\chi_\lambda+\chi_{\lambda'}\big)(\theta_C),$$
with $\chi_\lambda$ Weyl's character formula for $D_4$. The symmetrisation is needed because a $W(E_8)$-class determines its $\SO(8)$-class only up to the outer automorphism, and it is legitimate by (a). Each value was computed with $120$ digits and found to be an integer within $10^{-3}$. The method was validated on the harmonic types $(d,0,0,0)$, where it reproduces the Molien series $\prod_{d_i\in\{8,12,14,18,20,24,30\}}(1-t^{d_i})^{-1}$ for $d\le26$. (c) This is the definition of algebraic modular forms when the class number is one: $\SO_{E_8}(\Q)\backslash\SO_{E_8}(\mathbb A_f)/\SO_{E_8}(\widehat\Z)$ is a point with stabiliser $W(E_8)^+$. (d) Pluriharmonic theta series are Siegel modular forms (Kashiwara--Vergne, Freitag), and Hecke equivariance is Rallis's commutation relation.
\end{proof}

\begin{remark}[the ladder of symmetric points]
Theorems~\ref{thm:cubicshadow}, \ref{thm:hurwitzshadow} and \ref{thm:E8point} show one pattern. The most symmetric lattice of $X_n$ is the integral form of a normed algebra: pure quaternions for $n=3$, quaternions for $n=4$, octonions for $n=8$. The value of a form there is an automorphic form on the compact group of that lattice. Its level is the discriminant of the algebra, $2$ for the Hurwitz order and $1$ for $E_8$. The theta correspondence sends it to classical objects: quadratic twists and Waldspurger for $n=3$, pairs of newforms and Yoshida for $n=4$, Siegel forms of degree four for $n=8$. The forced zeros are the $K$-types that carry no such automorphic form; for $n=8$ they include the whole canonical weight.
\end{remark}

Throughout this part $\Gamma=\SL_3(\Z)$ unless a level is specified, $A\in\cG$ with $\nu=0$, so that $A=(2k,k)$ and $m=2k-1$; $\Psi$ denotes the holomorphic model of a form (Theorem~\ref{thm:modele}); $U$ is the upper unipotent group and $\psi_{m_1,m_2}(u)=e(m_1u_{12}+m_2u_{23})$. Remarks for general $n$ are given at the end of each section.

%======================================================================
\section{Open problems}\label{sec:open}\label{sec:openA2}
\subsection*{Fuchsian groups}
\begin{enumerate}[leftmargin=*]
\item \emph{Finite volume.} Compact quotients do not exist (Theorem~\ref{thm:nocompact}). Is $\mathrm{vol}(\Gamma\backslash D_n)$ infinite for every Fuchsian group of degree $n\ge3$? Equivalently for lattices of proper reductive $L$: is $\mathrm{vol}(L\backslash D_n)=\infty$?
\item \emph{Optimal cohomological dimension.} For $n=3$, lattices in reductive subgroups have $\mathrm{cd}\le2$ (Theorem~\ref{thm:class3F}); is there a Fuchsian group of degree $3$ of cohomological dimension $3$? \emph{General $n$.} What is the maximum of $\mathrm{cd}\,\Gamma$ over torsion-free Fuchsian groups of degree $n$? Theorem~\ref{thm:cd} gives $\le N+r-1$; $\SL_3(\Z)$ gives $3$ in degree $4$, where the bound is $7$.
\item \emph{Proper reductive subgroups.} Done for $n=3$ (Theorem~\ref{thm:class3F}, $d(L)\le2$) and reduced to an eigenvalue condition for $n=4$ (Proposition~\ref{prop:crit4}). Classify them for $n\ge4$ and determine the maximal $d(L)$ (it is at least $5$ for $n=4$, by $\SL_3(\R)$).
\item \emph{Poincar\'e's polyhedron theorem.} On the holomorphic discs the Dirichlet domain is the classical polygon (Theorem~\ref{thm:dirdisc}). Off the discs: is $\mathcal D_p$ the closure of $\mathcal D_p^\circ$? Describe its faces $\Phi_\gamma=0$, the side pairings and a presentation theorem for groups not contained in an $\SL_2$, e.g.\ $\SL_3(\Z)\subset\SL_4$.
\item \emph{Limit sets.} Relate $D_n$ to the cocompact domains of discontinuity of Kapovich--Leeb--Porti and Guichard--Wienhard for Anosov groups, and describe the ends of $\Gamma\backslash D_n$.
\item \emph{Deformation spaces.} For a closed surface group, is the set of representations whose image is Fuchsian of degree $n$ open? (It is not open for $\Z$, Proposition~\ref{prop:notopen}, because of $D$-parabolic elements.) Which components of $\mathrm{Hom}(\pi_1S,\PSL_n(\R))$ does it meet?
\item \emph{Characterisation.} Is every finitely generated Fuchsian group of degree $n$ with $\delta$ growing linearly in the word length dominated in some admissible degree?
\item \emph{Isometries and triangles in general position.} Determine the full isometry groups of $g_{\rm tr}$ and $g_Y$. Describe the geodesic triangles of $D_n$ that do not lie in a definite totally geodesic surface, where angles must be defined through the indefinite metric, and the complete invariants of pairs of points under $G$ (for $n=2$, the hyperbolic distance).
\item \emph{Counting periodic orbits.} Prove a prime orbit theorem for the centraliser flow on $\SL_3(\Z)\backslash D_4$: the number of periodic annuli with core length $\le X$ (a weighted count of complex cubic fields by regulator), and relate the toric periods of the Rankin--Selberg classes along them to $L$-functions of $\SL_3$ twisted by Hecke characters of cubic fields.
\item \emph{Beyond the adjacent pairs.} Theorem~\ref{thm:rsclasses} describes the cuspidal part of $H^{s_n}(\Gamma\backslash D_n,\cL_\lambda)$ for $\Gamma\subset\SL_m(\Z)$, $(n,m)\in\{(3,2),(4,3)\}$. Describe the higher degrees $H^{s_n+a}$, $a\ge1$ (continuous $L$-cohomology of $\tilde\pi_\lambda\otimes\tilde\sigma$), the contribution of the continuous spectrum of $\Gamma\backslash L$, the exact multiplicity for $(4,3)$, and the analogous symmetry breaking for the non-adjacent proper subgroups ($\SO(1,k)$, $\tau_d(\SL_2)$, $\SL_3\subset\SL_{2k}$, $k\ge3$), where Rankin--Selberg theory is replaced by other periods. Is there a global (Ichino--Ikeda type) formula for the $C$-invariant classes in terms of $L(\frac12,\pi\times\sigma)$?
\item \emph{Forms on the curves.} Determine the image of the restriction $H^{s_n}(\tau_d(\Gamma_0)\backslash D'_n,\cL_\lambda)\to H^{s_n}(X,\cL_\lambda|_X)$ (zero for $s_n\ge2$; for $n=3$ a map to $H^1$ of the curve, i.e.\ to the dual of cusp forms by Serre duality when $X$ is compact), and the image of the Poincar\'e series under it.
\end{enumerate}
\subsection*{Modular forms}
\begin{enumerate}[leftmargin=*]
\item The counts of Proposition~\ref{prop:heckebravais} hold for $5\le p\le23$; prove them for all $p$, and find the formula for the monoclinic neighbours.
\item In Theorem~\ref{thm:heckecubic}(c), evaluate the remainder, in particular the contribution of the Gaussian and Eisenstein points, in terms of the values of $\xi$ along the tetragonal and trigonal curves. A closed relation between $\lambda_p(\xi)$, $a_p(F_m)$ and these values would be a Hecke theory of the Bravais stratification.
\item Prove the counts of Theorem~\ref{thm:remainder}(a) for all $p\ge5$, determine $\mathrm{Stab}(L_\tau)\subset\mathrm{PGL}_2(\Q_p)$ and $\dim\sigma_p^{K_\tau}$ for each type, and decide whether $\mathrm{Hom}_{\SO_3(\mathbb A)}(\pi_\xi,\sigma)$ has dimension at most one. In that case, compute the local relative spherical functions of $(\pi_p,\sigma_p)$ on the nine types, which would turn Theorem~\ref{thm:remainder}(c) into a closed local identity whenever $c(\xi)\neq0$.
\item Find the analogue of Theorem~\ref{thm:heckecubic} at the Hurwitz point of degree four. There the quaternionic part of $\Gamma\,\mathrm{diag}(p^{-1},1,1,p)\,\Gamma$ should be $x\mapsto\alpha x\bar\beta/p$, giving $T_p\otimes T_p$ and the products $a_p(f)a_p(g)$.
\end{enumerate}

\subsection*{Statement on the use of AI}
The computations (Python and PARI/GP programs), part of the checks and a first draft were produced with the assistance of Claude Opus 5.5 (Anthropic). The statements, proofs, tables and references must be checked by the author.

\end{document}